\documentclass[11pt,reqno,a4paper]{amsart}
\usepackage[T1]{fontenc}
\usepackage{amsmath,amsthm,verbatim,amscd,amssymb,setspace,hyperref,esint,mathtools}
\usepackage{exscale,color}

\usepackage{mathrsfs}

\usepackage{enumitem}

\usepackage[colorinlistoftodos,prependcaption]{todonotes}

\renewcommand{\epsilon}{\varepsilon}
\newcommand{\N}{\mathbb{N}}

\newcommand{\R}{\mathbb{R}}
\newcommand{\C}{\mathbb{C}}

\renewcommand{\Re}{\operatorname{Re}}

\newtheorem{mtheorem}{Theorem}

\newcommand{\vol}{\rm vol}
\newcommand{\p}{\partial}
\newcommand{\norm}[1]{\Vert #1 \Vert}

\newcommand{\Ric}{\operatorname{Ric}}

\def\RR{\operatorname{R}}
\newcommand{\Rm}{\operatorname{Rm}}

\providecommand{\norm}[1]{\lVert#1\rVert}

\def\tr{\operatorname{tr}}

\def\inj{\operatorname{inj}}

\def\Id{\operatorname{Id}}

\def \t {\mathfrak{t}}
\def \bp {\bar{\partial}}

\def\tr{\operatorname{tr}}
\def\Ric{\operatorname{Ric}}
\def\tr{\operatorname{tr}}

\def\inj{\operatorname{inj}}

\def\Id{\operatorname{Id}}
\def\RR{\operatorname{R}}

\def\vol{\operatorname{vol}}

\newtheoremstyle{fancy}{}{}{\itshape}{}{\textbf\bgroup}{.\egroup}{ }{}
\newtheoremstyle{fancy2}{}{}{\rm}{}{\textbf\bgroup}{.\egroup}{ }{}

\theoremstyle{fancy}
\newtheorem{theorem}{Theorem}[section]
\newtheorem{lemma}[theorem]{Lemma}
\newtheorem{corollary}[theorem]{Corollary}

\newtheorem{prop}[theorem]{Proposition}

\theoremstyle{fancy2}
\newtheorem{definition}[theorem]{Definition}

\newtheorem{remark}[theorem]{Remark}

\newtheorem{claim}[theorem]{Claim}

\setlist{leftmargin=*}

\numberwithin{equation}{section}
\allowdisplaybreaks[1]
\usepackage{tabularx,booktabs}

\begin{document}
\title{Properness of the Ding functional implies the existence of a shrinker on a resolution of a K\"ahler cone}
\date{\today}

\author{Charles Cifarelli}
\address{Department of Mathematics, Tufts University, 177 College Avenue, Medford, MA 02155}
\email{charles.cifarelli@tufts.edu}
\author{Ronan J.~Conlon}
\address{Department of Mathematical Sciences, The University of Texas at Dallas, Richardson, TX 75080}
\email{ronan.conlon@utdallas.edu}
\author{Alix Deruelle}
\address{Universit\'e Paris-Saclay, CNRS, Laboratoire de math\'ematiques d'Orsay, 91405, Orsay, France}
\email{alix.deruelle@universite-paris-saclay.fr}

\date{\today}

\begin{abstract}
Under a polar decomposition assumption on the group of automorphisms commuting with the soliton vector field, we prove that properness of the Ding functional modulo this group implies the existence of a shrinking gradient K\"ahler-Ricci soliton on a resolution of a K\"ahler cone. This provides the first analytic criterion to determine the existence of a shrinking gradient K\"ahler-Ricci soliton on a resolution of a K\"ahler cone. We demonstrate an application of this result by constructing a new three-dimensional non-toric asymptotically conical shrinking gradient K\"ahler-Ricci soliton and show that this example completes the classification of such solitons in this dimension. 
\end{abstract}

\maketitle
\markboth{Charles Cifarelli, Ronan J.~Conlon, and Alix Deruelle}{Properness of the Ding functional implies the existence of a shrinker}

\setcounter{tocdepth}{1}
\tableofcontents

\section{Introduction}

\subsection{Overview}
A \emph{Ricci soliton} is a triple $(M,\,g,\,X)$, where $M$ is a Riemannian manifold endowed with a complete Riemannian metric $g$
and a complete vector field $X$, such that
\begin{equation}\label{hot}
\Ric(g)+\frac{1}{2}\mathcal{L}_{X}g=\lambda g
\end{equation}
for some $\lambda\in\mathbb{R}$. The vector field $X$ is called the
\emph{soliton vector field}. If $X=\nabla^{g} f$ for some smooth real-valued function $f$ on $M$,
then we say that $(M,\,g,\,X)$ is \emph{gradient}. In this case, the soliton equation \eqref{hot}
becomes $$\Ric(g)+\operatorname{Hess}_{g}(f)=\lambda g,$$
and we call $f$ the \emph{soliton potential}. In the case of gradient Ricci solitons, the completeness of $X$ is guaranteed by the completeness of $g$
\cite{zhang12}.

Let $(M,\,g,\,X)$ be a Ricci soliton. If $g$ is K\"ahler with K\"ahler form $\omega$ and $X$ is real holomorphic, then we say that $(M,\,g,\,X)$ 
(or $(M,\,\omega,\,X)$) is a \emph{K\"ahler-Ricci soliton}. If $(M,\,g,\,X)$ is in addition gradient, then \eqref{hot} may be rewritten as
\begin{equation*}
\rho_{\omega}+i\partial\bar{\partial}f=\lambda\omega,
\end{equation*}
where $\rho_{\omega}$ is the Ricci form of $\omega$ and $f$ is the soliton potential.

Finally, a Ricci soliton and a K\"ahler-Ricci soliton are called \emph{steady} if $\lambda=0$, \emph{expanding}
if $\lambda<0$, and \emph{shrinking} if $\lambda>0$ in \eqref{hot}.
One can always normalise $\lambda$, when non-zero, to satisfy $|\lambda|=1$. We henceforth assume that this is the case.

Ricci solitons are interesting both from the point of view of canonical metrics and of the Ricci flow. On one hand, they represent one direction in which the notion of an Einstein manifold can be generalised. On compact manifolds, shrinking K\"ahler-Ricci solitons are known to exist in several instances where there are obstructions to the existence of K\"ahler-Einstein metrics; see, for example, \cite{soliton}. By the maximum principle, there are no non-trivial expanding or steady Ricci solitons on compact manifolds. However, there are many examples on non-compact manifolds; see, for example, \cite{Cao-KR-sol, FIK, Wang, con-der, conlon33, schafer2, schaffer, heather}. On the other hand, one can associate to a Ricci soliton a self-similar solution of the Ricci flow, and gradient shrinking Ricci solitons in particular provide models for finite-time Type I singularities of the flow \cite{naber, topping}. From this perspective, it is important to 
study such solitons in order to better understand singularity formation in the Ricci flow.

In this article, we show that properness of the Ding functional modulo automorphisms commuting with the flow of the soliton vector field implies the existence of a shrinking gradient K\"ahler-Ricci soliton on a resolution of a K\"ahler cone under a reductivity assumption on the aforesaid automorphism group. We use this criterion to construct a new three-dimensional asymptotically conical non-toric shrinking gradient K\"ahler-Ricci soliton, and in doing so complete the classification of such solitons in this dimension.

\subsection{Main results}
Our first main result provides a non-compact analogue of a result of Darvas-Rubinstein \cite{yanir} and can be stated as follows.
\begin{mtheorem}[Ding properness$\implies$existence]\label{mainthm}
Let $C_{0}$ be a K\"ahler cone and let $\pi:M\to C_{0}$ be a simply connected quasi-projective resolution of $C_{0}$ with complex structure $J$
such that $-K_{M}$ is $\pi$-ample. Let $T$ be a maximal torus with Lie algebra $\mathfrak{t}$ in the automorphism group of $M$ 
with respect to which the induced action on $C_{0}$ generates the Reeb vector field of a K\"ahler cone metric on $C_{0}$. 

Then there exists a unique complete real holomorphic vector field $JX\in\mathfrak{t}$ such that after pulling back by a biholomorphism, $X$ is the soliton
vector field of any complete shrinking gradient K\"ahler-Ricci soliton on $M$.
Suppose that the identity component $G$ of the
group of automorphisms of $M$ commuting with the flow of $X$ admits a compact subgroup $K$ with Lie algebra
$\mathfrak{k}$ such that $G=K\exp(J\mathfrak{k})$ and $k^*\nu=\nu$
for every $k\in K$, where $\nu=e^{F-f}\omega^n$ is as in \eqref{ast-t} below. If the Ding functional is proper 
modulo $G$ (cf.~Definition \ref{properness-ding}), then there exists a $T$-invariant asymptotically conical shrinking gradient K\"ahler-Ricci soliton $(M,\,g,\,X)$ with $JX\in\mathfrak{t}$, unique up to pullback by biholomorphisms commuting with the flow of $X$.
\end{mtheorem}

Note that a maximal torus always exists in the automorphism group of $M$ (cf.~\cite[p.42]{Esp25}) and that
our hypotheses on the resolution $\pi:M\to C_{0}$ are in fact necessary for $M$ to admit a shrinking K\"ahler-Ricci soliton (see \cite[Proposition 3.1]{conlon321}).
This also follows from \cite{JunshengSong}; see in addition \cite{carlos}. We also require the fixed point set of $T$ to be compact, but this is clear from the fact that $T$ induces a Reeb vector field on $C_{0}$. Any shrinking gradient K\"ahler-Ricci soliton on $M$ with soliton vector field $X$ is invariant under a
maximal torus in the Lie group of automorphisms of $M$ commuting with $X$, which necessarily contains $JX$ in its Lie algebra.
This follows from the Matsushima theorem proved in 
\cite{cding:CD, carlosjun}. This maximal torus is then maximal in the automorphism group of $M$, and so by Esparza's Iwasawa theorem for maximal tori in the automorphism group of $M$ \cite[Proposition 5.17]{Esp25}, 
after pulling back by a biholomorphism of $M$, we can assume that every shrinking gradient K\"ahler-Ricci soliton on $M$ is invariant under the torus $T$ of Theorem \ref{mainthm} and that $JX\in\mathfrak{t}$. Uniqueness of the $T$-invariant shrinking soliton up to pullback by biholomorphisms commuting with the flow of $X$ follows from \cite{conlon321, carlosjun}, whereas the asymptotics are immediate from \cite{conlon321}. There is also an algebraic criterion to determine when the 
torus action induces a Reeb vector field on $C_{0}$; see \cite{collins123}. If the resolution $\pi:M\to C_{0}$ is equivariant with respect to the torus action on $C_{0}$ induced by the Reeb vector field of some K\"ahler cone metric, then this is automatic.

We first identify the existence of a real holomorphic vector field $X$ that can be the soliton vector field of a shrinking gradient K\"ahler-Ricci soliton on $M$ by exploiting 
properness of the weighted volume functional on a resolution of a K\"ahler cone. This was previously known in the toric case \cite{charlie}. Here, we use the characterisation of the domain of the weighted volume functional given in \cite[Appendix A.5]{cds} for resolutions of cones to achieve this fact. Details are provided in Proposition \ref{fat-proper}. Once the soliton vector field has been identified, its uniqueness follows directly from \cite{conlon321, carlosjun}. Having identified $X$, we can then identify the group of automorphisms of $M$ commuting with $X$. 

Our approach to prove existence is to implement the Aubin continuity path that was introduced for K\"ahler-Einstein metrics \cite[Section 7.26]{Aubin}. Specifically, we consider the path
with smooth data $F$:
\begin{equation}\label{ast-t}
\left\{
\begin{array}{rl}
(\omega+i\partial\bar{\partial}\varphi_{t})^{n}=e^{F+\frac{X}{2}\cdot\varphi_{t}-t\varphi_{t}}\omega^{n},&\quad\varphi_{t}\in C^{\infty}(M),\quad\mathcal{L}_{JX}\varphi_{t}=0,\quad\omega+i\partial\bar{\partial}\varphi_{t}>0,\quad t\in[0,\,1],\\
\int_{M}e^{F-f}\omega^{n}=\int_{M}e^{-f}\omega^{n}. &
\end{array} \right.\tag{$\ast_{t}$}
\end{equation}
Working in the functional spaces defined in Section \ref{fuckionspaces}, a solution of the path at $t=0$ was provided in \cite{babu} under the assumption that the resolution is toric. This was used in two places, namely:
\begin{itemize}
\item To find the soliton vector field $X$ via properness of the weighted volume functional in the toric setting \cite{charlie};
\item To achieve a uniform infimum bound of the solution along the continuity path.
\end{itemize}
The first is removed by Proposition \ref{fat-proper}, whereas the second is removed in Proposition \ref{miami} by using the ABP method to achieve the desired lower bound on the solution. 

Another difficulty that must be dealt with is that the K\"ahler potentials $\varphi_{t}$ along the path \eqref{ast-t} are unbounded.
Properness of the Ding functional modulo the automorphism group specified in Theorem \ref{mainthm} yields a weighted uniform $C^{0}$-bound to control these potentials at infinity. Details are spelt out in Section \ref{japanese}. Contrary to the compact case, there is no uniform equivalence between the $I_{\omega,\,X}$- and $J_{\omega,\,X}$-functionals on a non-compact K\"ahler manifold
and so the usual proof of properness does not go through. Properness is assumed with respect to the difference $I_{\omega,\,X}-J_{\omega,\,X}$ in Definition \ref{properness-ding}, 
which, through Lemma \ref{lemma-inf-sol-t} and Corollary \ref{coro-bds-ene}, yields a uniform upper bound on this difference along the path \eqref{ast-t}.
This results in a uniform upper bound on the growth of $\varphi_{t}$ in Proposition \ref{ireland} in terms of the extrinsic geometry, that is the geometry of the background metric, and a uniform lower bound on its growth in Proposition \ref{rough-unif-low-bd} in terms of the intrinsic geometry, that is the geometry along the path.
Together these estimates give rise to an extrinsic lower bound on the growth of $\varphi_{t}$ in Proposition \ref{uk}, the final result being a 
two-sided bound on $\varphi_{t}$ in terms of the extrinsic geometry given in Theorem \ref{fuckmeee}. This is then used to show that the Hamiltonian potentials of $X$ in 
both geometries are equivalent in Corollary \ref{coro-f-t-f}. Higher order derivative estimates for the equation are derived in Section \ref{section-higher-order}, with the weighted estimates derived in Section \ref{imfat}. Together, these estimates show that the path parameter is closed. Openness is proved in Theorem \ref{Imp-Def-Kah-Ste}. It follows that \eqref{ast-t} has a solution at $t=1$, resulting in the desired shrinking soliton of Theorem \ref{mainthm}. We expect Theorem \ref{mainthm} to hold true without the reductivity assumption on $G$ and that the corresponding converse statement holds true.

One caveat in constructing shrinking K\"ahler-Ricci solitons is that it is a free boundary problem. Geometrically, this is reflected by the fact that 
we lose track of the tangent cone at infinity along the continuity path as $t\to1$. Analytically, we see this in that our function spaces vary in a nested way as a function of $t$. However, thanks to \cite[Theorem A]{conlon321}, we see that the soliton has quadratic curvature decay, hence is asymptotically conical, without knowing the tangent cone at infinity a priori.

As an application of Theorem \ref{mainthm}, following the strategy of \cite{zhu-tian} in the K\"ahler-Einstein case to prove the required properness, we construct a new example of a three-dimensional non-toric asymptotically conical shrinking gradient K\"ahler-Ricci soliton by exploiting the underlying symmetry. 
\begin{mtheorem}[Example]\label{mainthm2}
Let $\pi:M=\operatorname{Bl}_0(C_0)\to C_0$ be the blowup of the K\"ahler cone
$C_0=\left\{(z_1,z_2,z_3,w)\in\mathbb C^4
\ \middle|\ z_1^2+z_2^2+z_3^2+w^3=0\right\}$ at the origin.
Then $M$ admits a complete asymptotically conical
shrinking gradient K\"ahler-Ricci soliton invariant under the action of 
$SO(3)\times S^1$.
\end{mtheorem}
\noindent Here, $SO(3,\,\mathbb{R})$ acts by rotations on $z=(z_1,z_2,z_3)$, and
$e^{i\theta}\in S^1$ acts by $(z,w)\mapsto(e^{3i\theta}z,e^{2i\theta}w)$.
Theorem \ref{mainthm} also recovers the existence result of
Collins-Huang-Tong-Xu \cite[Theorem 1.2]{collinss} for toric resolutions
of toric K\"ahler cones. Indeed, the required properness estimate along the torus-invariant Aubin path
follows by combining the first author's coercivity estimate for the modified
Ding functional \cite[Theorem 4.56]{charlie123} with a toric
adaptation of the second estimate of Claim \ref{convexpropernessestimates}.

As it turns out, the shrinking soliton of Theorem \ref{mainthm2} is the last asymptotically conical shrinking gradient K\"ahler-Ricci soliton to be found in three complex dimensions. 
Indeed, the classification of threefold
contractions in \cite{AW2, MoriAnnals} leads to the following classification result.
\begin{mtheorem}[3D AC classification]\label{mainthm3}
Let $(M,g,X)$ be a complete shrinking gradient
K\"ahler-Ricci soliton of complex dimension three. Suppose that $g$
is asymptotically conical, or equivalently, that $M$ is a resolution
of a K\"ahler cone with smooth link. Then, up to pullback by
biholomorphism, $(M,g,X)$ is one of the following:
\begin{center}
\small
\renewcommand{\arraystretch}{1.25}
\begin{tabular*}{\linewidth}{@{\extracolsep{\fill}}ll@{}}
\toprule
\textnormal{Underlying complex manifold}
  & \textnormal{Reference} \\
\midrule
$\mathbb C^3$
  & Gaussian shrinker \\
$\mathcal O_{\mathbb P^2}(-1)\to\mathbb{P}^{2}$
  & Feldman-Ilmanen-Knopf \cite{FIK} \\
$\mathcal O_{\mathbb P^2}(-2)\to\mathbb{P}^{2}$
  & Feldman-Ilmanen-Knopf \cite{FIK} \\
$  \mathcal O_{\mathbb P^1\times\mathbb P^1}(-1,-1)\to\mathbb{P}^{1}\times\mathbb{P}^{1}$
  & Dancer-Wang \cite{Wang} \\
$\operatorname{Bl}_{\ell}\left(\operatorname{Bl}_0\mathbb C^3\right)$
  & Collins-Huang-Tong-Xu \cite{collinss} \\
$\operatorname{Bl}_{0} V$
  & Theorem \ref{mainthm2} \\
\bottomrule
\end{tabular*}
\end{center}
Here, $\ell$ is a line in the exceptional plane of
$\operatorname{Bl}_0\mathbb C^3$ and $V=\left\{(z_1,z_2,z_3,w)\in\mathbb C^4
       \,\big|\, z_1^2+z_2^2+z_3^2+w^3=0\right\}.$
\end{mtheorem}
\noindent The equivalence of the conditions in the hypotheses of Theorem \ref{mainthm3} was proven in \cite{conlon321}.

\subsection{Outline of Paper}
We begin in Section \ref{sec-srs} by recalling the geometry of K\"ahler
cones and asymptotically conical (AC) manifolds. We also introduce the
weighted volume functional associated to a resolution of a K\"ahler
cone and prove that it is proper in Proposition \ref{fat-proper}. Together
with strict convexity, this yields a unique minimiser, which we use in
Section \ref{Section-App-Met} to identify the candidate soliton vector
field. We then recall from \cite{babu} the construction of a background AC K\"ahler metric and the reduction of the existence problem to solving the complex Monge-Amp\`ere equation
\eqref{e:soliton}.

As previously explained, to solve this equation, we use the Aubin
path \eqref{ast-t}. In Section \ref{linear-theory-section}, we introduce the weighted
function spaces within which we will work and prove openness for $0<t<1$ in Theorem
\ref{Imp-Def-Kah-Ste}. In Section \ref{sec-int-path}, we study the
intrinsic geometry of the metrics along the path and derive estimates
for the corresponding Hamiltonian potentials $f_t$ of $X$.

Sections \ref{ding}--\ref{imfat} are devoted to the a priori estimates
needed to achieve closedness of the continuity path.
We introduce the Ding functional in Section
\ref{ding} and show in Section \ref{japanese} that its properness modulo
$G$ gives rise to a uniform $C^0$-bound along the continuity path. The higher
order estimates are taken care of in Section \ref{section-higher-order}
before the weighted estimates are tackled in Section
\ref{imfat}. This concludes the closedness part of the continuity argument, 
with details being spelt out in Section \ref{sec-proof-main-thm}. 
The estimates from Sections \ref{sec-int-path}, \ref{section-higher-order}, and \ref{imfat}
should be robust enough to be applicable to other
geometric situations.

In Section \ref{examplees}, we verify that the Ding functional is proper on 
the blowup of $\{z_1^2+z_2^2+z_3^2+w^3=0\}$ at the
origin. Via Theorem \ref{mainthm}, this yields the shrinking
soliton of Theorem \ref{mainthm2}. Finally, in Section \ref{excellent}, we prove
Theorem \ref{mainthm3} by classifying the underlying complex manifolds of three-dimensional
AC shrinking gradient K\"ahler-Ricci solitons.

\subsection{Acknowledgements}
The authors wish to thank Yuji Odaka for drawing our attention to \cite{AW2, MoriAnnals}, both Cristiano Spotti and Yuji Odaka for discussions that led to the proof of 
Proposition \ref{classss}, and Jeff Viaclovsky for suggesting that we study the properness of the Ding functional.

The first author is supported by NSF Grant DMS-2506521, and the second author is supported by a Simons Travel Grant. The third author is partially supported by grants from the French National Research Agency ANR-24-CE40-0702 (Project OrbiScaR) and the Fondation Charles Defforey-Institut de France via the project
``KRIS''. He also benefits from a Junior Chair from the Institut Universitaire de France.

\subsection{Declaration on the Use of AI} 
The authors used ChatGPT 6.1-Astra to assist with literature review, checking mathematical arguments, and improving the language and presentation. 
It also helped to develop the ideas in Sections \ref{ding} and \ref{C0-poo} and provided an initial draft of the proof of Proposition \ref{yoyoma}.
The authors retain exclusive responsibility for the correctness, accuracy, and validity of the results presented in this work.

\section{Preliminaries}\label{sec-srs}

\subsection{Riemannian cones}\label{cones1}
 For us, the definition of a Riemannian cone will take the following form.
\begin{definition}\label{cone}
Let $(S, g_{S})$ be a closed Riemannian manifold. The \emph{Riemannian cone} $C_{0}$ with \emph{link} $S$ is defined to be $\R_{>0}\times S$ with metric $g_0 = dr^2 \oplus r^2g_{S}$ up to isometry. The radius function $r$ is then characterized intrinsically as the distance from the apex in the metric completion.
\end{definition}

We shall say that ``$\alpha=O(r^{\lambda})$ with $g_{0}$-derivatives'' whenever $|(\nabla^{g_0})^{k}\alpha|_{g_{0}}=O(r^{\lambda-k})$ as $r\to\infty$ for every $k \in \N_0$, where $\nabla^{g_{0}}$ is the Levi-Civita connection of $g_{0}$. We will then also say that $\alpha$ has ``rate at most $\lambda$'', or sometimes, for simplicity, ``rate $\lambda$'', although it should be understood that (at least when $\alpha$ is purely polynomially behaved and does not contain any $\log$ terms) the rate of $\alpha$ is really the infimum of all $\lambda$ for which this holds.

\subsection{K\"ahler cones}\label{conekahler}
We may further impose that a Riemannian cone is K\"ahler, as the next definition demonstrates.
\begin{definition}A \emph{K{\"a}hler cone} is a Riemannian cone $(C_{0},g_0)$ such that $g_0$ is K{\"a}hler, together with a choice of $g_0$-parallel complex structure $J_0$. This will in fact often be unique up to sign. We then have a K{\"a}hler form $\omega_0(X,Y) = g_0(J_0X,Y)$, and $\omega_0 = \frac{i}{2}\p\bar{\p} r^2$ with respect to $J_0$.
\end{definition}

The vector field $r\partial_{r}$ is real holomorphic and $\xi:=J_{0}r\partial_r$ is real holomorphic and Killing \cite[Appendix A]{Yau}. This latter vector field is known as the \emph{Reeb vector field}. The closure of its flow in the isometry
group of the link of the cone generates the holomorphic isometric action of a real torus on $C_{0}$ that
fixes the apex of the cone. 

Every K\"ahler cone is affine algebraic.
\begin{theorem}\label{t:affine}
For every K{\"a}hler cone $(C_{0},g_0,J_0)$, the complex manifold $(C_{0},J_0)$ is isomorphic to the smooth part of a normal algebraic variety $V \subset \C^N$ with one singular point. In addition, $V$ can be taken to be invariant under a $\C^*$-action $(t, z_1,\ldots,z_N) \mapsto (t^{w_1}z_1,\ldots,t^{w_N}z_N)$ such that all $w_i $ are positive.
\end{theorem}
\noindent This can be deduced from arguments written down by van Coevering in \cite[\S 3.1]{vanC4}.

The holomorphic torus action on a K\"ahler cone leads to the notion of an \emph{equivariant resolution}.
\begin{definition}\label{equivariantt}
Let $C_0$ be a K\"ahler cone and let $\pi:M\to C_0$ be a resolution of $C_0$. We say that
$\pi:M\to C_0$ is an \emph{equivariant resolution} (or a \emph{$G$-equivariant resolution}) with respect to the holomorphic action of a Lie group $G$ on $C_{0}$ if that group
action lifts via $\pi$ to a holomorphic action on $M$.
\end{definition}
Such a resolution of a K\"ahler cone always exists; see \cite[Proposition 3.9.1]{kollar}.

\subsection{Asymptotically conical K\"ahler manifolds}\label{cones2}

We have the following definition.

\begin{definition}\label{d:ACK}
Let $(M,\,g)$ be a complete K\"ahler manifold with complex structure $J$ and let $(C_0,g_0)$ be a K\"ahler cone with a choice of $g_0$-parallel complex structure $J_0$. We call $M$ \emph{asymptotically conical} (AC) \emph{K\"ahler} with tangent cone $C_{0}$ if there exists a diffeomorphism $\Phi: C_0\setminus K \to M \setminus K'$ with $K,K'$ compact, such that $\Phi^*g - g_0 = O(r^{-\epsilon})$ with $g_0$-derivatives
and $\Phi^*J - J_0 = O(r^{-\epsilon})$ with $g_0$-derivatives for some $\epsilon > 0$. 
\end{definition}

We implicitly only allow for one end in Definition \ref{d:ACK}. This is because shrinking gradient K\"ahler-Ricci solitons only have one end \cite{munteanu}.
Furthermore, for our applications, the map $\Phi$ in Definition \ref{d:ACK} will always be a biholomorphism.

\subsection{Basics of metric measure spaces}\label{metricmeasure}

We take the following from \cite{fut}.

A smooth metric measure space is a Riemannian manifold endowed with a weighted volume.
\begin{definition}
A \emph{smooth metric measure space} is a triple $(M,\,g,\,e^{-f}d\mu_{g})$, where $(M,\,g)$ is a complete Riemannian manifold with Riemannian metric $g$,
$d\mu_{g}$ is the volume form associated to $g$, and $f:M\to\mathbb{R}$ is a smooth real-valued function.
\end{definition}
\noindent A shrinking gradient Ricci soliton $(M,\,g,\,X)$ with $X=\nabla^g f$ naturally defines a smooth metric measure space $(M,\,g,\,e^{-f}d\mu_{g})$.
On such a space, we define the weighted Laplacian $\Delta_{f}$ by
$$\Delta_{f}u:=\Delta u-g(\nabla^g f,\,\nabla u)$$
on smooth real-valued functions $u\in C^{\infty}(M)$. There is a natural $L^{2}$-inner product $\langle\cdot\,,\,\cdot\rangle_{L^{2}_{f}}$ on the space $L^{2}_{f}$ of square-integrable smooth real-valued functions on $M$
with respect to the measure $e^{-f}d\mu_g$ defined by $$\langle u,\,v\rangle_{L_{f}^{2}}:=\int_{M}uv\,e^{-f}d\mu_{g},\qquad u,\,v\in L_{f}^{2}.$$
As one can easily verify, the operator $\Delta_{f}$ is symmetric with respect to $\langle\cdot\,,\,\cdot\rangle_{L_{f}^{2}}$.

\subsection{Hamiltonian actions}\label{hamilton}

Recall what it means for an action to be Hamiltonian.

\begin{definition}
Let $(M,\,\omega)$ be a symplectic manifold and let $T^{n}$ be a real torus acting by symplectomorphisms on $(M,\,\omega)$.
Denote by $\mathfrak{t}$ the Lie algebra of $T^{n}$ and by $\mathfrak{t}^{*}$ its dual. Then we say that the action of $T^{n}$ is \emph{Hamiltonian}
if there exists a smooth map $\mu_{\omega}:M\to\mathfrak{t}^{*}$ such that for all $\zeta\in\mathfrak{t}$,
\begin{equation*}
-\omega\lrcorner\zeta=du_{\zeta},
\end{equation*}
where $u_{\zeta}(x)=\langle\mu_{\omega}(x),\,\zeta\rangle$ for all $\zeta\in\mathfrak{t}$ and $x\in M$
and $\langle\cdot\,,\cdot\rangle$ denotes the dual pairing between $\mathfrak{t}$ and $\mathfrak{t}^{*}$.
We call $\mu_{\omega}$ the \emph{moment map} of the $T^{n}$-action and we call $u_{\zeta}$ a \emph{Hamiltonian (potential)} of $\zeta$.
This is defined up to a constant.
\end{definition}

One argues as in \cite[Proposition 5.12]{cds} to show that the following definition makes sense.

\begin{definition}[{cf.~\cite[Definition 5.13]{cds}}]\label{moments}
Let $(M,\,g,\,J)$ be a K\"ahler manifold with K\"ahler
form $\omega$ and Ricci form $\rho_{\omega}$, and let $K$ be a compact Lie group with Lie algebra
$\mathfrak{k}$ acting holomorphically, isometrically, and in a
Hamiltonian fashion on $M$. Suppose that there exists 
a $K$-invariant function $F\in C^\infty(M)$ satisfying
$$\rho_\omega+i\partial\bar{\partial}(f-F)=\omega,$$
where $JX\in\mathfrak{k}$ and 
$X=\nabla^g f$ for a smooth real-valued function $f:M\to\mathbb{R}$, and let $\langle\cdot\,,\,\cdot\rangle$ denote the natural pairing between $\mathfrak{k}$ and $\mathfrak{k}^{*}$.
We define the \emph{moment map $\mu:M\to\mathfrak{k}^{*}$ for the action of $K$ on $M$} by
$$u_{Y}(x)=\langle\mu(x),\,Y\rangle,\qquad x\in M,\qquad\textrm{$Y\in\mathfrak{k}$},$$
where $u_{Y}$ is such that $\nabla^g u_{Y}=-JY$, $\mathcal{L}_{JX}u_{Y}=0$, and $\Delta_{\omega}u_{Y}+u_{Y}+\frac{1}{2}(JY)\cdot(f-F)=0.$
\end{definition}
\noindent Then at any point $p\in M$ at which $Y(p)=0$, we have that
\begin{equation*}
-u_{Y}(p)=(\Delta_{\omega}u_{Y})(p)+\underbrace{\frac{1}{2}((JY)\cdot(f-F))(p)}_{=\,0}=-\frac{1}{2}\operatorname{div}_{g}(JY)(p).
\end{equation*}

\subsection{The weighted volume functional}\label{fat}

\subsubsection{Definition}
Let $(M,\,g,\,X)$ be a complete shrinking gradient K\"ahler-Ricci soliton of complex dimension $n$ with complex structure $J$, K\"ahler form $\omega$, and soliton vector field $X=\nabla^g f$ for $f:M\to\mathbb{R}$ smooth. Let $G_{0}^{X}$ denote the connected component of the holomorphic isometries of $(M,\,g)$ commuting with the soliton vector field $X$. This was shown to be a compact Lie group in \cite[Lemma 2.8]{conlon321}. Since $JX$ is complete by \cite[Lemma 2.6]{cding:CD}, the closure of the flow of $JX$ in $G_{0}^{X}$ generates the action of a real torus $T$ with Lie algebra $\mathfrak{t}$ acting holomorphically, effectively, and isometrically on $(M,\,g,\,J)$ with $JX\in\mathfrak{t}$. 
The Lie algebra $\mathfrak{t}$ can be identified with real holomorphic Killing vector fields on $M$. Since $M$ is simply connected
\cite{carlos, JunshengSong}, the action of $T$ is automatically Hamiltonian, and so there is a moment map for the action. Recall from
Definition \ref{moments} the definition of the moment map for such an action, where, since we are working with a shrinking soliton, we take $F=0$.

We can now define the weighted volume functional
for complete shrinking gradient K\"ahler-Ricci solitons.
\begin{definition}[{Weighted volume functional, cf.~\cite[equation (2.3)]{tianzhu2}}]\label{modfut}
Let $(M,\,g,\,X)$ be a complete shrinking gradient K\"ahler-Ricci soliton of complex dimension $n$ with complex structure $J$, K\"ahler form $\omega$, and with soliton vector field $X=\nabla^{g}f$ for a smooth real-valued function $f:M\to\mathbb{R}$, endowed with the holomorphic, effective, isometric action of a real torus $T$ with Lie algebra $\mathfrak{t}$ containing $JX$. (As explained above, one can always find such a torus.)
Let $\mu$ denote the moment map of the action as prescribed in Definition \ref{moments}.
Let $Y\in\mathfrak{t}$ and let $u_{Y}:=\langle\mu,\,Y\rangle$ be the
Hamiltonian potential of $Y$ so that
$\mathcal{L}_{JX}u_{Y}=0$ and $\Delta_{\omega}u_{Y}+u_{Y}+\frac{1}{2}(JY)\cdot f=0$. Finally, let
$$\Lambda:=\{Y\in\mathfrak{t}:\textrm{$u_{Y}$ is proper and bounded below}\}\subseteq\mathfrak{t}.$$
Then the \emph{weighted volume functional} $F$ is defined by
\begin{equation*}
F:\Lambda\longrightarrow\mathbb{R}_{>0},\qquad F(Y)=\int_{M}e^{-\langle\mu,\,Y\rangle}\omega^{n}=\int_{M}e^{-u_{Y}}\omega^{n}.
\end{equation*}
\end{definition}

The set $\Lambda$ is an open cone in $\mathfrak{t}$ which is determined by the image of $M$ under $\mu$;
see \cite[Proposition A.4]{cds}. Since $f$ is proper and bounded below, $JX$, which by assumption lies in $\mathfrak{t}$, lies in $\Lambda$ so that $\Lambda$ is non-empty.
Thus, since the zero set of $X$ is compact \cite{JunshengSong}, 
the Duistermaat-Heckman theorem (cf.~\cite[Theorem A.3]{cds}) guarantees that $F$ is well-defined.

\subsubsection{Properness}
We prove properness of the weighted volume functional in the conical setting. Our set-up is as follows. Let $(C_{0},\,g_{0})$ be a K\"ahler cone with apex $o$, complex structure $J_{0}$, and radial function $r$ so that $g_{0}=dr^{2}+r^{2}g_{S}$
for a Riemannian metric $g_{S}$ on the link $S=\{r=1\}$ of $C_{0}$. 
Set $\xi:=J_{0}r\partial_{r}$ and let $T$ be a real torus with Lie algebra
$\mathfrak{t}$ acting effectively on $C_{0}$ by holomorphic isometries of $g_{0}$
such that $\xi\in\mathfrak{t}$. (We do not assume that $T$ is the closure of the
flow of $\xi$.) Every $Y\in\mathfrak{t}$ then commutes with
$r\partial_{r}=-J_{0}\xi$ and is tangent to the link $S$.
Let $\pi:M\to C_{0}$ be a quasi-projective resolution of $C_{0}$ with exceptional
set $E$ that is equivariant with respect to this action, and let $g$ be a
K\"ahler metric on $M$ with
\begin{equation}\label{honeybunch}
|\pi_{*}g-g_{0}|_{g_{0}}=O(r^{-2})
\end{equation}
with respect to which $T$ acts isometrically in a Hamiltonian fashion with moment map
$\mu:M\to\mathfrak{t}^{*}$. Write $u_{Y}(x):=\langle\mu(x),\,Y\rangle, x\in M,$ for the Hamiltonian potential
of $Y\in\mathfrak{t}$ so that $du_{Y}=-\omega\lrcorner Y$, $\omega$ here the K\"ahler form of $g$, and set
$$\Lambda:=\{Y\in\mathfrak{t}:\textrm{$u_{Y}$ is proper and bounded below}\}.$$
We assume that the hypotheses of Definition \ref{moments} hold true and  
normalise the Hamiltonian potentials as stated there.
Then we have the following characterisation of $\Lambda$ which can be derived from \cite{cds}:
\begin{theorem}[{\cite[Section A.5]{cds}}]\label{fme}
In the setting above, $\Lambda=\{Y\in\mathfrak{t}:g_{S}(Y,\,\xi)>0\}$.
\end{theorem}

\noindent This we use to prove the properness of the weighted volume functional in the above situation.
\begin{prop}[Properness on a resolution of a K\"ahler cone]
\label{fat-proper}
In the setting above, $F:\Lambda\to\mathbb{R}_{>0}$ is proper, i.e., $F(Y_i)\to+\infty$ as $Y_{i}\to\infty$
in $\Lambda$ or $Y_{i}\to\partial\Lambda$ as $i\to\infty$.
\end{prop}

\begin{proof}
Throughout, we identify the complement of a compact subset of $M$ with the end of the cone $(R,\infty)\times S$ via $\pi$
for some $R>0$. Thanks to the asymptotics \eqref{honeybunch}, $g$ and $g_0$
are uniformly equivalent along this end.
For $Y\in \Lambda$, write $h_Y(x):=g_S(Y,\xi)(x)$ for $x\in S$. This is strictly positive by Theorem \ref{fme}. Also set
$H_Y(r,\,x):=\frac{1}{2}r^{2}h_Y(x)$.
Then it is clear that $dH_Y=-\omega_0\lrcorner Y$, i.e., $\nabla^{g_0}H_Y=-J_0Y$.

Suppose that $Y_i\in\Lambda$ and that $Y_i\to Y_0\in\partial\Lambda$. By Theorem \ref{fme},
the function $h_{Y_{0}}:S\to\mathbb{R}$ is non-negative
and has a zero at some point $x_{0}\in S$. As a minimum, we see that $dh_{Y_0}(x_0)=0$. Consequently, we find that
$dH_{Y_0}(r,x_{0})=0$ so that $Y_0(r,x_0)=0$
for all $r>R$. Since the action is equivariant, this holds true for the lifted vector field on $M$. In particular, it follows that the normalised Hamiltonian potential $u_{Y_{0}}$ of $Y_{0}$ with respect to $g$ is constant, equal to $b\in\mathbb{R}$ say, along this half-line in $M$.

We next thicken this ray into a tube. Indeed, for $a>0$ sufficiently small, set
$$\mathcal U
  :=\left\{(r,x)\in (R,\,\infty)\times S\,|\,
       r>R,\ d_{g_{S}}(x,x_0)<\frac{a}{r}\right\}.$$
Then since $Y_{0}(x_{0})=0$, we have that
$$ |Y_0|_{g_S}(x)
  \leq L d_S(x,x_0)$$
for all $x$ in a neighbourhood of $x_{0}$ for some $L>0$ depending only on $Y_{0}$.
Hence on $\mathcal U$, the asymptotics \eqref{honeybunch} give us that
$$|\nabla^g u_{Y_0}|_g
  =|Y_0|_g
  \leq C r|Y_0|_{g_S}
  \leq CLa.$$
For $(r,x)\in\mathcal U$, let $\gamma$ be a
$g_S$-minimising geodesic from $x_0$ to $x$, and
let $\widetilde\gamma$ denote its lift to
$\{r\}\times S$.
Every point of $\gamma$ has distance at most
$d_{g_S}(x_0,x)<\frac{a}{r}$ from $x_0$, so
$\widetilde\gamma$ stays in $\mathcal U$. Moreover,
\[
  \operatorname{length}_g(\widetilde\gamma)
  \leq Cr\,d_{g_S}(x_0,x)
  \leq Ca
\]  
for some constant $C>0$ depending only on the asymptotics. Since $u_{Y_0}(r,x_0)=b$ and
$|\nabla^g u_{Y_0}|_g\leq CLa$ on $\mathcal U$,
integrating along $\widetilde\gamma$ yields the bound
$$  |u_{Y_0}(r,\,x)-b|
  \leq
  \sup_{\widetilde\gamma}|\nabla^g u_{Y_0}|_g\,
  \operatorname{length}_g(\widetilde\gamma)
  \leq C_1a^2$$
for some $C_1>0$ independent of $r$.

Now, it is clear that 
  $$\operatorname{vol}_{g_S}
    B_{g_S}\left(x_0,\,\frac{a}{r}\right)
  \geq c_1\left(\frac{a}{r}\right)^{2n-1}$$
and that 
 $$\omega^n\geq c_2r^{2n-1}\,dr\wedge d\mu_{g_S}$$
by equivalence of the metrics, where 
 $d\mu_{g_S}$ denotes the volume form of $g_{S}$ and $c_{1},\,c_{2}>0$ are constant. It follows that
$$ \int_M e^{-u_{Y_0}}\omega^n
  \geq c_2e^{-b-C_1a^2}
    \int_R^\infty r^{2n-1}
      \operatorname{vol}_{g_S}
        B_{g_S}\left(x_0,\,\frac{a}{r}\right)\,dr\geq c_3\int_R^\infty dr
   =+\infty.$$
Since $u_{Y_i}\to u_{Y_0}$ pointwise, Fatou's lemma now implies that
\begin{equation*}
  \liminf_{i\to\infty}F(Y_i)
  \geq
  \int_M e^{-u_{Y_0}}\omega^n
  =+\infty.
\end{equation*}

Next suppose for the sake of a contradiction that there exist $Y_i\in\Lambda$ with $t_i:=\norm{Y_i}\to\infty$
as $i\to\infty$ such that $F(Y_i)$ is uniformly bounded. Here,
$\norm{\cdot}$ is any fixed norm on $\t$.
Normalise $Y_{i}$ by setting 
$Z_i:=\frac{Y_i}{t_i}$. Then passing to a subsequence, we can find $Z\in \mathfrak{t}$ with $\norm{Z}=1$
such that $Z_i\to Z$ as $i\to\infty$.
Now, each $u_{Z_i}$ is proper and bounded below, hence
attains a global minimum at some point $p_i\in M$. Since $h_{Z_i}>0$,
the vector field $Z_i$ has no zeroes along the cone end. Then since $\nabla^g u_{Z_i}=-JZ_i$, every $p_i$ 
lies in the exceptional set $E$ of the resolution.
Being compact, after passing to a further subsequence, we may assume that $p_i\to p\in E$ as $i\to\infty$.

Since $u_{Z_{i}}\to u_{Z}$ in $C^{\infty}_{\operatorname{loc}}(M)$, we see that necessarily $Z(p)=0$ so that $p$ is a global minimum of $u_{Z}$. This means that $\operatorname{Hess}_{g}(u_Z)(p)\geq0$. From the normalisation, it follows that
 $$u_Z(p)=-\Delta_\omega u_Z(p)\leq0.$$
This inequality must be strict. Indeed, if $u_Z(p)=0$,
then $\Delta_\omega u_Z(p)=0$. Consequently, $\operatorname{Hess}_{g}(u_Z)(p)=0$. As $J$ is parallel, we know that
$$\operatorname{Hess}_{g}(u_Z)(V,\,W)=-g(J\nabla_VZ,\,W).$$ Thus, $Z(p)=0$ and $\nabla Z(p)=0$. 
Being $g$-Killing, $Z$ must be identically zero. This contradicts the fact that $\norm{Z}=1$ and so $u_Z(p)<0$, as claimed.

Choose $c>0$ and a relatively compact open neighbourhood
$U$ of $p$ such that $u_Z\leq-2c$ on the closure $\overline{U}$.
Local smooth convergence tells us that $u_{Z_i}\leq-c$ on $U$ for all $i$ sufficiently large. Linearity then implies that
$$  F(Y_i)
  =\int_M e^{-t_i u_{Z_i}}\omega^n
  \geq e^{ct_i}\int_U\omega^n
  \longrightarrow+\infty,$$
a contradiction to the boundedness of $F$ along $Y_{i}$. We therefore conclude that $F$ is proper.
\end{proof}

\section{The complex Monge-Amp\`ere equation}\label{Section-App-Met}

\subsection{Setup of the complex Monge-Amp\`ere equation}

Our starting point in this section is to set up the complex Monge-Amp\`ere equation whose solution will give us the shrinking soliton we desire. Much of the work in this direction
was written down in \cite{babu}, from whose results we can deduce:
\begin{prop}[{\textnormal{cf.~\cite[Theorem A]{babu}}}]\label{mainprop}
Let $C_{0}$ be a K\"ahler cone and let $\pi:M\to C_{0}$ be a simply-connected quasi-projective resolution of $C_{0}$ with complex structure $J$ and exceptional set $E$
such that $-K_{M}$ is $\pi$-ample. Let $T$ be a maximal torus with Lie algebra $\mathfrak{t}$ in the automorphism group of $M$ 
with respect to which the induced action on $C_{0}$ generates the Reeb vector field of a K\"ahler cone metric on $C_{0}$. 
Then:
\begin{enumerate}
\item There exists a unique complete real holomorphic vector field $JX\in\mathfrak{t}$ such that after pulling back by a biholomorphism, $X$ is the soliton vector field of any complete shrinking gradient K\"ahler-Ricci soliton on $M$.
 \item There exists a $T$-invariant K\"ahler cone metric $g_{0}$ on $C_{0}$ with radial function $r$ such that
$J_{0}r\partial_{r}\in\mathfrak{t}$ and $d\pi(X)=r\partial_{r}$.
      \item  There exists a complete K\"ahler metric $\omega$ on $M$ invariant under the action of $T$ such that
outside a compact subset of $M$ containing $E$, $\omega=\pi^{*}(\omega_{0}+\rho_{\omega_{0}})$. Here, $\omega_{0}$ is the K\"ahler form of $g_{0}$ and $\rho_{\omega_{0}}$ is the associated Ricci form. In particular, $\omega-\pi^{*}\omega_{0}=O(r^{-2})$ with $g_{0}$-derivatives.
\item There exists a unique $T$-invariant function $f\in C^{\infty}(M)$ with
$-\omega\lrcorner JX=df$ such that outside a compact subset of $M$ containing $E$, $f=\pi^{*}\left(\frac{r^{2}}{2}-n\right)$ and
$\Delta_{\omega}f+f-\frac{X}{2}\cdot f=-\frac{X}{2}\cdot F$, 
where $C^{\infty}(M)\ni F-c_{0} + \frac{s_{\omega_{0}}}{2} = O(r^{-4})$ with $g_{0}$-derivatives for a constant $c_{0}\in\mathbb{R}$ determined by the fact that
$$\rho_{\omega}+\frac{1}{2}\mathcal{L}_{X}\omega-\omega=i\partial\bar{\partial}F\qquad\textrm{and}\qquad\int_{M}(e^{F}-1)e^{-f}\omega^{n}=0.$$
Here, $\rho_{\omega}$ and $s_{\omega_{0}}$ denote the Ricci form and scalar curvature of $\omega$ and $\omega_{0}$, respectively.
In particular,
\begin{equation*}
\Delta_{\omega}f+f-\frac{X}{2}\cdot f=O(f^{-1})\qquad\textrm{on $M\setminus K$}
\end{equation*}
for some compact subset $K\subseteq M$ containing $E$, and
$f\to+\infty$ as $r\to+\infty$, hence is proper. Moreover,
\begin{equation*}
|X\cdot f-2f|\leq C\qquad\textrm{and}\qquad|\nabla^{g,\,k}(\nabla^{g,\,2}f-g)|_{g}\leq \frac{C_{k}}{(f+C)^{1+\frac{k}{2}}}\qquad\textrm{for all $k\geq 0$}.
\end{equation*}

\item Every $T$-invariant shrinking gradient K\"ahler-Ricci soliton on $M$ with soliton vector field $X$ is of the form
  $\omega+i\partial\bar{\partial}\varphi$ for some smooth real-valued $T$-invariant function $\varphi\in C^{\infty}(M)$ with $\omega+i\partial\bar{\partial}\varphi>0$
  satisfying the complex Monge-Amp\`ere equation
\begin{equation}\label{e:soliton}
(\omega+i\partial\bar{\partial}\varphi)^{n}=e^{F+\frac{X}{2}\cdot\varphi-\varphi}\omega^{n},
\end{equation}
where $F$ is as in part (iv).
\end{enumerate}
\end{prop}
Note that such a maximal torus always exists; cf.~\cite[p.42]{Esp25}. Moreover, the action of $T$ on $M$ does indeed descend 
to a holomorphic action on $C_{0}$ since the action of $T$ must preserve the exceptional set $E$ of the resolution $\pi:M\to C_{0}$ \cite[Lemma 2.6]{cds}. 
Thus, $\pi:M\to C_{0}$ is a $T$-equivariant resolution.

\begin{proof}[Proof of Proposition \ref{mainprop}]
Let $\tilde{\xi}$ denote the Reeb vector field in $\mathfrak{t}$ induced on $C_{0}$ and choose a 
compatible K\"ahler cone metric $\tilde{g}_{0}$ with K\"ahler form $\tilde{\omega}_{0}$. By averaging, we can assume that $\tilde{g}_{0}$ is invariant under the action of $T$.
Since $-K_{M}$ is $\pi$-ample, $-K_{M}$ admits a hermitian metric with strictly positive curvature form $i\Theta$. This follows from
\cite[Remark 1.7.4]{lazarfeld} because $C_{0}$ is affine by Theorem \ref{t:affine} and $M$ is quasi-projective by assumption. 
By proceeding as in the proof of \cite[Proposition 3.4(i)]{conlon321}, one can then construct a $T$-invariant AC K\"ahler metric $\tilde{g}$
on $M$ with $\tilde{g}-\tilde{g}_{0}=O(r^{-2})$ with $\tilde{g}_{0}$-derivatives with K\"ahler form $\tilde{\omega}$
of the form $\tilde{\omega}_{0}+\rho_{\tilde{\omega}_{0}}$ outside a compact subset of $M$
which differs from $i\Theta$ by $i\partial\bar{\partial}$ of a function. Since $T$ acts isometrically on $(M,\,\tilde{g})$ and $M$ is simply connected, the action of $T$ is
Hamiltonian. Properness of the weighted volume functional $\tilde{F}$ of $\tilde{g}$ given by Proposition \ref{fat-proper} 
and the strict convexity given by \cite[Lemma 3.5(i)]{cding:CD} then guarantee that it achieves a unique minimum at some point $\xi$ in its domain of definition. As explained in \cite[Lemma 5.15]{cds}, because $\tilde{\omega}$ and the shrinking soliton lie in the same cohomology class and thanks to their normalisations, 
the weighted volume functional $F$ of any $T$-invariant shrinking gradient K\"ahler-Ricci soliton on $M$ with soliton vector field $X$ with $JX\in\mathfrak{t}$ agrees with $\tilde{F}$ on the intersection of their domains of definition. We know from \cite[Lemma 3.5]{cding:CD} that $JX$ is the unique minimiser of $F$ on its domain of definition.
The arguments of \cite[p.322]{cds} then show that $JX=\xi$. This identifies the soliton vector field and proves part (i). The remainder of the proof now proceeds as in
the proof of \cite[Proposition 3.2]{babu}.
\end{proof}

\section{Linear theory}\label{linear-theory-section}

Recall the setup of Theorem \ref{mainthm}: $\pi:M\to C_{0}\cup\{o\}$ is a $T$-equivariant resolution with exceptional set $E$ of the apex $o$ in the metric completion of 
the K\"ahler cone $(C_{0},\,\omega_{0})$ with radial function $r$, and
$\omega$ is as in Proposition \ref{mainprop}(iii). We write $g$ for the K\"ahler metric associated to $\omega$. Then in particular, $\pi_{*}g-g_{0}=O(r^{-2})$ with $g_{0}$-derivatives.
Recall that $X$ is the soliton vector field on $M$ with $d\pi(X)=r\partial_{r}$ and $X=\nabla^{g}f$ for a smooth real-valued function $f:M\to\mathbb{R}$ satisfying the conditions
of Proposition \ref{mainprop}(iv), and $J$ is the complex structure on $M$. The vector field $JX$ is then holomorphic and $g$-Killing on $M$.
Throughout, we identify $C_{0}$ with $M\setminus E$ via $\pi$.

In this section, we introduce the function spaces and set up the linear theory for K\"ahler metrics on $M$ asymptotic to $g_{0}$.
Openness along the continuity path \eqref{ast-t}
will then follow from the invertibility of the drift Laplacian between our function spaces. Although Theorem \ref{mainthm} holds true for $T$-invariant functions, in order
to remain as broad as possible, we present the linear theory under minimal assumptions,
namely for $JX$-invariant functions.

\subsection{Main setting and basic properties}\label{setup}
Let $\tilde{g}$ be any $JX$-invariant K\"ahler metric on $M$ with K\"ahler form $\tilde{\omega}$. Let $\rho$ be any strictly positive, $JX$-invariant smooth function on $M$ equal to $f+n$ outside a compact subset and bounded below by $1$ (for instance a smooth $JX$-invariant  interpolation between $f+n$ and $f-\inf_Mf+n$ would do). Our assumptions on $\tilde{\omega}$ (or equivalently on $\tilde{g}$) are then: 
\begin{equation}\label{hyp-basic-ass}
\lim_{f\,\rightarrow \,+\infty}|\tilde{\omega}-\omega|_g=0,\quad\sup_{M}\left[\rho^{\frac{i}{2}}\left|\nabla^{g,\,i}\left(\tilde{\omega}-\omega\right)\right|_{g}\right]<\infty\quad\textrm{for all $i\geq 1$}.\tag{$\operatorname{H}$}
\end{equation}

Let $(\varphi^{X}_{\tau})_{\tau\,<\,0}$ denote the flow of $\frac{X}{2(-\tau)}$ such that $\varphi^{X}_{\tau}\big|_{\tau\,=\,-1}=\Id_M$.
Let $\tilde{g}$ be any $JX$-invariant K\"ahler metric on $M$ with K\"ahler form $\tilde{\omega}$. For $\tau<0$, define $\tilde{\omega}(\tau):=(-\tau)(\varphi^{X}_{\tau})^*\tilde{\omega}$, let $\tilde{g}(\tau)$ denote the corresponding K\"ahler metric, and
set $g(\tau):=(-\tau)(\varphi^{X}_{\tau})^*g$. For $(x,\,\tau)\in M\times(-\infty,0)$, define the parabolic neighbourhood $P_r(x,\tau)$ of $(x,\,\tau)$ of radius $r>0$ by
\begin{equation*}
P_r(x,\tau):=B_{g}(x,r)\times(\tau-r^2,\tau].
\end{equation*}
For
$x\in M$, set $r:=\iota_0$ and
$P(x):=P_r(x,\tau_0)$, where $\iota_{0}\in (0,\inj_{g}M)$ and $\tau_0\in (-1,\min\{0,-1+\iota_0^2\})$ are fixed once and for all. This is possible because $g$ is asymptotically conical, a property that implies in particular that $\operatorname{inj}_{x}(g)$ grows linearly with respect to the distance from a fixed point.

Our first lemma sums up the main properties and consequences of the condition \eqref{hyp-basic-ass}.

\begin{lemma}\label{lemma-basic-equiv-ass}
With the notations introduced above,
\begin{enumerate}
\item If the K\"ahler form $\tilde{\omega}$ satisfies \eqref{hyp-basic-ass}, then $\tilde{\omega}(\tau)\to\pi^{*}\omega_{0}$ pointwise on $M\setminus E$ as $\tau\to0^{-}$ and 
\begin{equation}\label{hyp-basic-ass-III}
\begin{split}
&\lim_{\rho\rightarrow +\infty}\rho^{\frac{i}{2}}|\nabla^{g,\,i}(\tilde{g}-g)|_{g}=0,\quad\textrm{ for all $i\geq 0$,}\\
&\sup_M\rho^{1+\frac{i}{2}}|\nabla^{\tilde{g},\,i}\Rm(\tilde{g})|_{\tilde{g}}<\infty\quad\textrm{for all $i\geq 0$,}\\
&\lim_{\rho\rightarrow +\infty}\rho^{\frac{i}{2}}|\nabla^{\tilde{g},\,i}\left(\mathcal{L}_X\tilde{g}-2\tilde{g}\right)|_{\tilde{g}}=0\quad\textrm{for all $i\geq 0$}.
\end{split}
\end{equation}

\item Condition \eqref{hyp-basic-ass} is equivalent to the following:
\begin{equation}\label{hyp-basic-ass-II}
\begin{split}
&\lim_{\tau\,\rightarrow\, 0^-}|\tilde{\omega}(\tau)-\omega(\tau)|_{\omega(\tau)}=0\quad\textrm{on $M\setminus E$,}\\
&\sup_{x\,\in\,M}\left[\rho(x)^{\frac{i}{2}}\cdot\sup_{P(x)}\left|\nabla^{g,\,i}\left(\partial_{\tau}^{(j)}\left(\tilde{\omega}(\tau)-\omega(\tau)\right)\right)\right|_{g}\right]<\infty\quad\textrm{for all $i,\,j\geq 0$}.
\end{split}
\end{equation}
\end{enumerate}
In particular, if the K\"ahler form $\tilde{\omega}$ satisfies \eqref{hyp-basic-ass}, then
\begin{equation}\label{sch-est-applicability}
\sup_{x\,\in\,M}\sup_{P(x)}\left|\nabla^{g,\,i}\left(\partial_{\tau}^{(j)}\tilde{\omega}(\tau)\right)\right|_{g}<\infty\quad\textrm{for all $i,\,j\geq 0$}.
\end{equation}
\end{lemma}

\begin{remark}
The second and third series of estimates \eqref{hyp-basic-ass-III} of this lemma are equivalent to:
\begin{equation*}
\begin{split}
&\sup_M\rho^{1+\frac{i}{2}}|\nabla^{g,\,i}\Rm(\tilde{g})|_{g}<\infty\quad\textrm{for all $i\geq 0$,}\\
&\lim_{\rho\rightarrow +\infty}\rho^{\frac{i}{2}}|\nabla^{g,\,i}\left(\mathcal{L}_X\tilde{g}-2\tilde{g}\right)|_{g}=0,\quad\textrm{for all $i\geq 0$}.
\end{split}
\end{equation*}
 \end{remark}

\begin{proof}[Proof of Lemma \ref{lemma-basic-equiv-ass}]
\begin{enumerate}
\item Regarding the first series of estimates of \eqref{hyp-basic-ass-III}, by interpolation inequalities, for a given $p\in M$ and $0\leq i\leq k$, there exists $C_{i,\,k}>0$ such that for all $x\in M$,
\begin{equation*}
\begin{split}
\sup_{B_g\left(x,\,\frac{r_p(x)}{4}\right)}\rho^{\frac{i}{2}}|\nabla^{g,\,i}(\tilde{g}-g)|_g&\leq C_{i,\,k}\sup_{B_g\left(x,\,\frac{r_p(x)}{2}\right)}|(\tilde{g}-g)|_g^{1-\frac{i}{k}}\left(\sum_{j=0}^k\rho^{\frac{j}{2}}|\nabla^{g,\,j}(\tilde{g}-g)|_g\right)^{\frac{i}{k}}.
\end{split}
\end{equation*}
Fixing $i\geq 1$ and $k>i$ and invoking \eqref{hyp-basic-ass} leads to the desired asymptotic behaviour for $\rho^{\frac{i}{2}}|\nabla^{g,\,i}(\tilde{g}-g)|_g$.

As for the second series of estimates of   \eqref{hyp-basic-ass-III}, notice that they hold with $g$ in place of $\tilde{g}$ by Proposition \ref{mainprop}. Now, recall that 
\begin{equation*}
\begin{split}
\Rm(\tilde{g})-\Rm(g)&=\nabla^{g,\,2}(\tilde{g}-g)+\Rm(g)\ast(\tilde{g}-g)\\
&\quad+\Rm(g)\ast(\tilde{g}-g)\ast (\tilde{g}-g)+ \nabla^g(\tilde{g}-g)\ast \nabla^g(\tilde{g}-g)+(\tilde{g}-g)\ast \nabla^{g,\,2}(\tilde{g}-g),
\end{split}
\end{equation*}
 so that differentiating the previous formula and invoking \eqref{hyp-basic-ass} repeatedly leads to the desired quadratic curvature decay with derivatives of $\tilde{g}$.

Finally, write 
  \begin{equation}
  \begin{split}\label{lin-lie-der}
  \mathcal{L}_X\tilde{g}-2\tilde{g}&=\mathcal{L}_Xg-2g+\mathcal{L}_X(\tilde{g}-g)-2(\tilde{g}-g)\\
  &=\mathcal{L}_Xg-2g+\nabla^{g}_X(\tilde{g}-g)+(\tilde{g}-g)\ast (\mathcal{L}_Xg-2g),
  \end{split}
  \end{equation}
  where we have used the fact that $\mathcal{L}_XT(U,V)=\nabla^g_XT(U,V)+T(\nabla_{U}^gX,V)+T(U,\nabla^g_VX)$ for a $(0,2)$-tensor $T$ and vector fields $U,V,X$ on $M$ together with the fact that $X=\nabla^gf$.
  Proposition \ref{mainprop} ensures that the first term on the right-hand side of \eqref{lin-lie-der} decays quadratically with derivatives. In particular, it satisfies $\lim_{\rho\rightarrow +\infty}\rho^{\frac{i}{2}}|\nabla^{g,\,i}\left(\mathcal{L}_Xg-2g\right)|_{g}=0$ for each $i\geq 0$. So does the term $(\tilde{g}-g)\ast (\mathcal{L}_Xg-2g)$. We are therefore left with checking that for each $i\geq 0$, 
  $\lim_{\rho\rightarrow +\infty}\rho^{\frac{i}{2}}|\nabla^{g,\,i}\left(\nabla^{g}_X(\tilde{g}-g)\right)|_{g}=0$ . This in turn is implied by the first series of estimates of \eqref{hyp-basic-ass-III} we just established above.
  
\item That \eqref{hyp-basic-ass-II} implies \eqref{hyp-basic-ass} follows by applying \eqref{hyp-basic-ass-II} for a given $i\geq 0$ and $j=0$ and evaluating at $\tau=-1$: the asymptotic behaviours, either phrased at spatial infinity or as $\tau\rightarrow 0^-$ are equivalent by definition of $\tilde{\omega}(\tau)$ and the fact that for $x\in M\setminus E$, $f(\varphi_{\tau}(x))\rightarrow +\infty$ as $\tau\rightarrow 0^-$.

From now on, let us assume that \eqref{hyp-basic-ass} holds true. Let us prove that \eqref{hyp-basic-ass-II} holds. To do so, we begin with the following claim.
\begin{claim}\label{claim-cov-der-g}
For all $i\geq 0$, there exists $C_i>0$ such that
\begin{equation*}
\sup_{x\in M}\rho(x)^{\frac{i}{2}}\cdot\sup_{P(x)}|(\nabla^{g})^i(g(\tau)-g)|_{g}\leq C_{i}.
\end{equation*}
Moreover, $\sup_{x\in M}\sup_{P(x)}\tr_{g(\tau)}g<\infty.$
\end{claim}

\begin{proof}[Proof of Claim \ref{claim-cov-der-g}]
Since $g-g_{0}=O(r^{-2})$ with $g_{0}$-derivatives by Proposition \ref{mainprop}(iii), the computations on \cite[p.301]{cds}
tell us that for all $i\geq0$, there exists a constant $C_{i}>0$ such that for all $x\in M\setminus E$,
$$\textrm{$|(\nabla^{g_{0}})^i(g(\tau)-g_{0})|_{g_{0}}(x)\leq C_{i}(-\tau)r(x)^{-2-i}$ for all $\tau<0$}.$$
Because $g$ and $g_{0}$ are asymptotic with derivatives, this is equivalent to
the fact that for all $i\geq0$, there exist constants $C_{i}>0$ such that for all $x\in M\setminus E$,
$$\textrm{$r(x)^{i}|(\nabla^{g})^i(g(\tau)-g)|_{g}(x)\leq C_{i}(-\tau)r(x)^{-2}$ for all $\tau<0$.}$$
Finally, as we are working in $P(x)$ where $\tau_0-\iota_0^{2}<\tau\leq\tau_0$, the claim follows outside a compact
subset of $M$.
\end{proof}

For a given tensor $T$ on $M$, recall that $\nabla^{g(\tau)}T=\nabla^gT+g(\tau)^{-1}\ast\nabla^g(g(\tau)-g)\ast T$, where all contractions are with respect to $g$. By induction on $i\geq 1$
using Claim \ref{claim-cov-der-g}, one can then prove that for all $i\geq1$, there exists a constant $C_i>0$ such that
\begin{equation}\label{abstract-switch-cov-der}
\begin{split}
\rho(x)^{\frac{i}{2}}\cdot\sup_{P(x)}&|\nabla^{g(\tau),\,i}T-\nabla^{g,\,i}T|_g\leq \\
&C_i\sum_{k\,=\,0}^{i-1}\rho(x)^{\frac{i-k}{2}}\cdot\left[\sup_{P(x)}\sum_{ i_1+...+i_p=i-k}\prod_{j\,=\,1}^{p}|\nabla^{g,\,i_j}g(\tau)|_g\right] \rho(x)^{\frac{k}{2}}\cdot\sup_{P(x)}|\nabla^{g,\,k}T|_g.
\end{split}
\end{equation}
If one applies the previous inequality \eqref{abstract-switch-cov-der}  to $T:=\partial_{\tau}^{(j)}(\tilde{g}-g)(\tau)$ for $j\geq 0$, then one can see by Claim \ref{claim-cov-der-g}  that  we are left with proving that 
\begin{equation*}
\begin{split}
&\sup_{x\,\in\,M}\left[\rho(x)^{\frac{i}{2}}\cdot\sup_{P(x)}\left|\nabla^{g(\tau),\,i}\left(\partial_{\tau}^{(j)}\left(\tilde{\omega}(\tau)-\omega(\tau)\right)\right)\right|_{g(\tau)}\right]<\infty\quad\textrm{for all $i,\,j\geq 0$}.
\end{split}
\end{equation*}
Now, for $j\geq 1$, $\partial_{\tau}^{(j)}\left(\tilde{\omega}(\tau)-\omega(\tau)\right)=\partial_{\tau}^{(j-1)}\left(\varphi_{\tau}^*\left[\mathcal{L}_{\frac{X}{2}}(\tilde{\omega}-\omega)-\left(\tilde{\omega}-\omega\right)\right]\right).$ The following claim will allow us to conclude:
\begin{claim}\label{claim-nab-T-lie-der}
If $T$ is a tensor satisfying $\sup_M\rho^{\frac{i}{2}}|\nabla^{g,\,i}T|_g<\infty$ for all $i\geq 0$ then 
\begin{equation*}
\sup_M\rho^{\frac{i}{2}}|\nabla^{g,\,i}(\mathcal{L}_XT)|_g<\infty,\quad\textrm{ for all $i\geq 0$.}
\end{equation*}
\end{claim}
\begin{proof}[Proof of Claim \ref{claim-nab-T-lie-der}]
Invoking the fact that $\mathcal{L}_XT=\nabla^g_XT+T\ast\mathcal{L}_Xg$ together with Proposition \ref{mainprop} yields the desired claim.
\end{proof}

Define $T:=\mathcal{L}_{\frac{X}{2}}(\tilde{\omega}-\omega)-\left(\tilde{\omega}-\omega\right)$ so that $\partial_{\tau}^{(j)}\left(\tilde{\omega}(\tau)-\omega(\tau)\right)=\partial_{\tau}^{(j-1)}(\varphi_{\tau}^*T)$. If $j=1$, then
\begin{equation*}
\begin{split}
\sup_{x\in M}\rho(x)^{\frac{i}{2}}\sup_{P(x)}\left|\nabla^{g(\tau),\,i}\left(\partial_{\tau}^{(j)}\left(\tilde{\omega}(\tau)-\omega(\tau)\right)\right)\right|_{g(\tau)}&\leq C_i\sup_{x\in M}\rho(x)^{\frac{i}{2}}\sup_{P(x)}\ \varphi_{\tau}^*|\nabla^{g,\,i}T|_{g}<\infty,
\end{split}
\end{equation*}
according to the third series of estimates of \eqref{hyp-basic-ass-III}.
An induction argument on $j\geq 1$ based on $\partial_{\tau}^{(j)}\left(\tilde{\omega}(\tau)-\omega(\tau)\right)=\partial_{\tau}^{(j-1)}(\varphi_{\tau}^*T)$ and Claim \ref{claim-nab-T-lie-der} allows us to conclude the proof of \eqref{hyp-basic-ass-II}.
\end{enumerate}

Regarding \eqref{sch-est-applicability}, recall from Proposition \ref{mainprop}(iii) that $\omega=\omega_0+\rho_{\omega_0}$ outside a fixed compact set $K$ of $M$ containing $E$. Since
  $(-\tau)\varphi_{\tau}^*\omega_0=\omega_0$ on $C_{0}$ for all $\tau<0$ so that $\varphi_{\tau}^*\rho_{\omega_0}=\rho_{\varphi_{\tau}^*\omega_0}=\rho_{(-\tau)^{-1}\omega_0}=\rho_{\omega_0}$ on
  $C_{0}$ for all $\tau<0$, we see that $\omega(\tau):=(-\tau)\varphi_{\tau}^*\omega=\omega_0+(-\tau)\rho_{\omega_0}$ on $P(x)$ for all $x\in M$ with $r(x)$ sufficiently large.
  Next notice that for all such $x$,
  $\partial_{\tau}^{(j)}\omega(\tau)=0$ for $j\geq 2$ and $\partial_{\tau}\omega(\tau)=-\rho_{\omega_0}$ on $P(x)$, the latter being time-independent and decaying quadratically with derivatives at (spatial) infinity. From these observations, for each $i,\,j\geq 0$, there exists $C_{i,\,j}>0$ such that
\begin{equation*}
\begin{split}
\sup_{x\,\in\,M}\sup_{P(x)}\left|\nabla^{g,\,i}\left(\partial_{\tau}^{(j)}\tilde{\omega}(\tau)\right)\right|_{g}&\leq \sup_{x\,\in\,M}\sup_{P(x)}\left|\nabla^{g,\,i}\left(\partial_{\tau}^{(j)}\left(\tilde{\omega}(\tau)-\omega(\tau)\right)\right)\right|_{g}+ \sup_{x\,\in\,M}\sup_{P(x)}\left|\nabla^{g,\,i}\left(\partial_{\tau}^{(j)}\omega(\tau)\right)\right|_{g}\\
&\leq \sup_{x\,\in\,M}\rho(x)^{\frac{i}{2}}\sup_{P(x)}\left|\nabla^{g,\,i}\left(\partial_{\tau}^{(j)}\left(\tilde{\omega}(\tau)-\omega(\tau)\right)\right)\right|_{g}+ C_{i,\,j}\\
&\leq 2\,C_{i,\,j},
\end{split}
\end{equation*}
  where we have used \eqref{hyp-basic-ass-II} in the last line (and the fact that $\rho\geq 1$ on $M$).

\end{proof}

We write $\nabla^{\tilde{g}}$ for the Levi-Civita connection of $\tilde{g}$ and
$X=\nabla^{\tilde{g}}\tilde{f}$ for some smooth real-valued function $\tilde{f}:M\rightarrow \R$, a function defined up to an additive constant
that is guaranteed to exist because, as already remarked, $M$ is simply connected. As we are identifying $M\setminus E$ with $C_{0}$ via $\pi$, we can write
 $X=r\partial_{r}$ on $M\setminus E$.
Since $\nabla^{g}f=X=\nabla^{\tilde{g}}\tilde{f}$, it follows from \eqref{hyp-basic-ass} that $|f-\tilde{f}|=o(\rho)$ as $\rho\to+\infty$. We write $\tilde{\rho}$ for any smooth positive $JX$-invariant function equal to $\tilde{f}$ outside a compact set.
 In particular, there exists a positive constant $C$ such that outside a compact subset of $M$, $C^{-1}f\leq \tilde{f}\leq Cf.$
Henceforth, we denote $\Delta_{\tilde{g},\,X}:=\Delta_{\tilde{g}}-X$.

\subsection{Function spaces}\label{fuckionspaces}
We next introduce the function spaces within which we will work.
\begin{itemize}
\item 
Let $(\varphi^{X}_{\tau})_{\tau<0}$ denote the flow of $\frac{X}{2(-\tau)}$ such that $\varphi^{X}_{\tau}\big|_{\tau=-1}=\Id_M$. Define for a real-valued function $u:M\rightarrow\R$ the following time-dependent function:
\begin{equation*}
\tilde{u}(x,\tau):=(\varphi^X_{\tau})^*u(x),\qquad x\in M,\qquad\tau<0.
\end{equation*}
\item For $r=\iota_0\in (0,\inj_{\tilde{g}}M)$ and $\tau_0\in (-1,\min\{0,-1+\iota_0^2\})$ fixed once and for all as in the previous section, for $k\geq 0$ and $\alpha\in\left(0,\frac{1}{2}\right)$, denote the standard $C^{2k,\,2\alpha}$-norm of tensors on $P(x)$ by\linebreak $\|\cdot\|_{C^{2k,\,2\alpha}(P(x))}$:
\begin{equation*}
\|T\|_{C^{2k,\,2\alpha}(P(x))}:=\sum_{i+2j\,\leq\, 2k}\sup_{P(x)}|\nabla^{\tilde{g},\,i}(\partial_{\tau}^{(j)})T|_{\tilde{g}}+\sum_{i+2j\,=\,2k}\left[\nabla^{\tilde{g},\,i}(\partial_{\tau}^{(j)})T\right]
_{C^{0,\,2\alpha}(P(x))},
\end{equation*}
where $[\,\cdot\,]_{C^{0,2\alpha}}$ denotes the $2\alpha$-semi-norm on tensors on $M$ induced by $\tilde{g}$.

 For $\beta\in \R$, define $C_{X,\,\beta}^{2k,\,2\alpha}(M)$ to be the space of $JX$-invariant continuous functions $u$ on $M$ such that
\begin{equation*}
\norm{u}_{C^{2k,\,2\alpha}_{X,\,\beta}} :=\sup_{x\,\in\,M}\tilde{\rho}(x)^{\frac{\beta}{2}}\|\tilde{u}\|_{C^{2k,\,2\alpha}(P(x))} < \infty.
\end{equation*}
We also write $\norm{u}_{C^{0}_{X,\,\beta}}:=\sup_{M}\tilde{\rho}^{\frac{\beta}{2}}|u|$
for the corresponding weighted supremum norm.
\begin{remark}\label{trump}
Thanks to \eqref{hyp-basic-ass}, this norm is equivalent to that defined with respect to the background metric $g$, hence we may
use either $\tilde{g}$ or $g$ with our particular choice depending on the situation. Moreover, in light of Lemma \ref{lemma-basic-equiv-ass}(ii),
this norm is equivalent to that defined by $g(\tau)$ for $\tau\in(\tau_0-\iota_0^2,\tau_0]$. Similarly, as $f$ and $\tilde{f}$ are equivalent at infinity, i.e.,
there exists $C>0$ such that $C^{-1}f\leq \tilde{f}\leq Cf$ on $M$, these function
spaces can be defined in terms of either of these two potential functions.
\end{remark}
\begin{lemma}\label{lemma-basic-prop-fct-space}
\begin{enumerate}
\item For $\beta_1<\beta_2$, the embedding $C^{2k,\,2\alpha}_{X,\,\beta_2}(M)\rightarrow C^{2k,\,2\alpha}_{X,\,\beta_1}(M)$ is continuous.
\item For $\beta_i\in \mathbb{R}$, $i=1,2$, the product map $(u,v)\in C^{2k,\,2\alpha}_{X,\,\beta_1}(M)\times C^{2k,\,2\alpha}_{X,\,\beta_2}(M)\rightarrow u\cdot v\in C^{2k,\,2\alpha}_{X,\,\beta_1+\beta_2}(M)$ is continuous.
\end{enumerate}
\end{lemma}
\item For $\beta\in\R$, the source function space is defined as
\begin{equation*}
\mathcal{D}_{X,\,\beta}^{4,\,2\alpha}(M):=\left\{u\in C^{4,\,2\alpha}_{\operatorname{loc}}(M)\,|\,\tilde{\rho}^{\frac{j}{2}}(\nabla^{\tilde{g}})^ju\in C^{2,\,2\alpha}_{X,\,\beta}(M),\quad j=0,1,2,\quad\textrm{and}\quad X\cdot u\in C^{2,\,2\alpha}_{X,\,\beta}(M)\right\},
\end{equation*}
endowed with the norm
\begin{equation*}
\|u\|_{\mathcal{D}_{X,\,\beta}^{4,\,2\alpha}}:=\sum_{j\,=\,0}^2\|\tilde{\rho}^{\frac{j}{2}}(\nabla^{\tilde{g}})^ju\|_{C^{2,\,2\alpha}_{X,\,\beta}}+\|X\cdot u\|_{C^{2,\,2\alpha}_{X,\,\beta}}.
\end{equation*}
\item The target function space is defined as
\begin{equation*}
\mathcal{C}_{X,\,\beta}^{2,\,2\alpha}(M):=\left\{u\in C^{2,\,2\alpha}_{\operatorname{loc}}(M)\,|\,\tilde{\rho}^{\frac{j}{2}}(\nabla^{\tilde{g}})^ju\in C^{0,\,2\alpha}_{X,\,\beta}(M),\quad j=0,1,2,\quad\textrm{and}\quad X\cdot u\in C^{0,\,2\alpha}_{X,\,\beta}(M)\right\},
\end{equation*}
endowed with the norm
\begin{equation*}
\|u\|_{\mathcal{C}_{X,\,\beta}^{2,\,2\alpha}}:=\sum_{j\,=\,0}^2\|\tilde{\rho}^{\frac{j}{2}}(\nabla^{\tilde{g}})^ju\|_{C^{0,\,2\alpha}_{X,\,\beta}}+\|X\cdot u\|_{C^{0,\,2\alpha}_{X,\,\beta}}.
\end{equation*}

\begin{remark}
  Note that the condition on $X \cdot u$ here is redundant because it is already implied by the $j = 1$ term in the first summand on the right-hand side. 
  \end{remark}

\item Finally, we define the space
\begin{equation*}
\begin{split}
\mathcal{M}^{4,\,2\alpha}_{X,\,\beta}(M)&:=\left\{\varphi\in C^2_{\operatorname{\operatorname{loc}}}(M)\,|\,\tilde{\omega}+i\partial\bar{\partial}\varphi>0\right\}\bigcap \mathcal{D}^{4,\,2\alpha}_{X,\,\beta}(M).
\end{split}
\end{equation*}

Notice that for each $\beta\in(-2,0]$, the spaces $\mathcal{M}^{4,\,2\alpha}_{X,\,\beta}(M)$ depend on the choice of a background metric $\tilde{\omega}$ (and a weight $\tilde{\rho}$).
However, these spaces are all equivalent as soon as $\tilde{\omega}$ satisfies \eqref{hyp-basic-ass}. We also observe that for $\beta_1\leq \beta_2$, $\mathcal{M}^{4,\,2\alpha}_{X,\,\beta_2}(M)\subset \mathcal{M}^{4,\,2\alpha}_{X,\,\beta_1}(M)$.

We need to show that $\mathcal{M}^{4,\,2\alpha}_{X,\,\beta}(M)$ is an open convex subset of $\mathcal{D}^{4,\,2\alpha}_{X,\,\beta}(M)$. This is true for $\beta>-2$.
\begin{lemma}\label{nice-cosy-lemma}
If $\beta>-2$, then the space of K\"ahler potentials $\mathcal{M}^{4,\,2\alpha}_{X,\,\beta}(M)$ is an open convex subset of $\mathcal{D}^{4,\,2\alpha}_{X,\,\beta}(M)$.
\end{lemma}
\noindent For a proof, see \cite[Lemma 7.2]{babu}.

\item Let us define a ``universal'' space of K\"ahler potentials for an integer $k\geq 2$:
\begin{equation*}
\begin{split}
\mathcal{M}^{k}_{X}(M)&:=\left\{\varphi\in C^2_{\operatorname{loc}}(M)\,|\,\omega+i\partial\bar{\partial}\varphi>0\right\}\bigcap \left\{ \rho^{\frac{i}{2}-1}|\nabla^{g,\,i}\varphi|_g=o(1),\quad\textrm{$i=0,...,k$}\right\},
\end{split}
\end{equation*}
endowed with the norm $\|\psi\|_{\mathcal{M}^{k}_{X}}:=\sum_{i=0}^k\sup_M\rho^{\frac{i}{2}-1}|\nabla^{g,\,i}\psi|_g$. This norm turns the space $\mathcal{M}^{k}_{X}(M)$ into an open convex subset of the Banach space $\left\{\rho^{\frac{i}{2}-1}|\nabla^{g,\,i}\varphi|_g=o(1),\quad\textrm{$i=0,...,k$}\right\}$.

We also denote the intersection of the spaces $\mathcal{M}^{k}_{X}(M)$ by $\mathcal{M}^{\infty}_{X}(M)$:
\begin{equation*}
\mathcal{M}^{\infty}_{X}(M):=\bigcap_{k\,\geq\, 2}\mathcal{M}^{k}_{X}(M).
\end{equation*}

\begin{lemma}\label{lemma-link-psi-kah-met}
\begin{enumerate}
\item If $\psi \in \mathcal{M}^{\infty}_{X}(M)$, then $\omega+i\partial\bar{\partial}\psi$ satisfies \eqref{hyp-basic-ass} (or equivalently \eqref{hyp-basic-ass-II}). 
\item If $\psi\in \mathcal{M}^{4,\,2\alpha}_{X,\,\beta}(M)$ for some $\alpha\in(0,\frac{1}{2})$ and $\beta>-2$, then $\psi \in \mathcal{M}^{2}_{X}(M)$.
\end{enumerate}
\end{lemma}
\begin{proof}
Since $\psi\in \mathcal{M}^{\infty}_{X}(M)$, 
\begin{equation*}
\sup_M\rho^{\frac{i}{2}}|\nabla^{g,\,i}\left(i\partial\bar{\partial}\psi\right)|_g\leq C_i\sup_M\rho^{\frac{i}{2}}|\nabla^{g,\,i+2}\psi|_g=C_i\sup_M\rho^{\frac{i+2}{2}-1}|\nabla^{g,\,i+2}\psi|_g<\infty.
\end{equation*}
By interpolation inequalities, for a given $p\in M$, there exists $C>0$ such that for all $x\in M$,
\begin{equation*}
\begin{split}
\sup_{B_g\left(x,\,\frac{r_p(x)}{4}\right)}|(\omega+i\partial\bar{\partial}\psi)-\omega|_g&\leq C\sup_{B_g\left(x,\,\frac{r_p(x)}{2}\right)}|\psi|^{\frac{1}{3}}\left(\sum_{i=0}^3\rho^{-\frac{3-i}{2}}|\nabla^{g,\,i}\psi|_g\right)^{\frac{2}{3}}\\
&\leq C \Biggl(\underbrace{\sup_{B_g\left(x,\,\frac{r_p(x)}{2}\right)}\rho^{-1}|\psi|}_{\rightarrow \,0\,\text{as $\rho\rightarrow +\infty$}}\Biggr)^{\frac{1}{3}}\left(\sum_{i=0}^3\sup_M\rho^{\frac{i}{2}-1}|\nabla^{g,\,i}\psi|_g\right)^{\frac{2}{3}},
\end{split}
\end{equation*}
which completes the proof of the first item of the lemma.

As for the second part, by definition of $\mathcal{M}^{4,\,2\alpha}_{X,\,\beta}(M)$, $|\psi|=O(\rho^{-\frac{\beta}{2}})=o(\rho)$ since $\beta>-2$. By definition of $\mathcal{M}^{4,\,2\alpha}_{X,\,\beta}(M)$ again, $\rho^{\frac{i}{2}}|\nabla^{g,\,i}\psi|_g=O(\rho^{-\frac{\beta}{2}})=o(\rho)$ for each $i=1,2$ which implies not only that $\sup_M\rho^{\frac{i}{2}-1}|\nabla^{g,\,i}\psi|_g<\infty$ for each $i=1,2$ but also that $\rho^{\frac{i}{2}-1}|\nabla^{g,\,i}\psi|_g=o(1)$. This proves that $\psi\in \mathcal{M}^{2}_{X}(M).$
\end{proof}
\end{itemize}

We now identify a good barrier function for our geometric situation.
\begin{lemma}\label{lemma-sub-sol-barrier}
For all $\delta\in(0,\,1)$, there exists $R(\delta)>0$ such that the function $e^{\delta f}$ is a sub-solution of the following equation:
\begin{equation*}
\begin{split}
\Delta_{\tilde{g},\,X}e^{\delta f}&\leq 0\qquad\text{on $f\geq R(\delta)$}.
\end{split}
\end{equation*}
Moreover, the polynomial powers of $f:=\frac{r^2}{2}-n$ satisfy for all $\delta \neq0$,
\begin{equation*}
\begin{split}
\Delta_{\tilde{g},\,X}f^{-\delta}-2\delta f^{-\delta}=O(f^{-\delta-1})
\qquad\textrm{ with $g$-derivatives.}
\end{split}
\end{equation*}
\end{lemma}
\begin{remark}\label{rk-lemma-ext}
One can check that Lemma \ref{lemma-sub-sol-barrier} holds true if $X$ is replaced by a complete vector field $\tilde{X}$ satisfying
$\tilde{X}-X=O(f^{-\frac{1}{2}})$. For example, this applies to $\tilde{X}:=X+c_1\nabla^{\tilde{g}}\log f+c_2\nabla^{\tilde{g}}f^{-1}$ for any real constants $c_i$, $i=1,2$.
\end{remark}
\begin{proof}
Using \eqref{hyp-basic-ass}, we compute that
\begin{equation*}
\begin{split}
\Delta_{\tilde{g},\,X} e^{\delta f}&=\delta\left(\Delta_{\tilde{g},\,X}f+\delta|\nabla^{\tilde{g}}f|^2_{\tilde{g}}\right) e^{\delta f}\\
&=\delta\left( \Delta_{g,\,X}f+(\Delta_{\tilde{g},\,X}-\Delta_{g,\,X})f+\delta|\nabla^{\tilde{g}}f|^2_{\tilde{g}}\right)e^{\delta f}\\
&=\delta\left(-2f+O(f^{-1})+O(|\tilde{g}-g|_{\tilde{g}})+\delta|\nabla^{\tilde{g}}f|^2_{\tilde{g}}\right)e^{\delta f}\\
&=\delta\left(-2f+o(1)+\delta \left(|X|^2_g+o(f)\right)\right)e^{\delta f}\\
&=\delta\left(-2f+o(1)+\delta \left(2f+o(f)\right)\right)e^{\delta f}\\
&\leq 0
\end{split}
\end{equation*}
outside a sufficiently large compact subset $K$ of $M$ depending on $\delta$. Here we have also used the fact that $|X|^2_g=X\cdot f=r^{2} = 2f + 2n$ outside a compact set from Proposition \ref{mainprop}(ii) and (iv), and $\delta \in(0,\,1)$ in the last line. 

A similar computation based on the asymptotics of $\tilde{g}$ given by \eqref{hyp-basic-ass} shows that
\begin{equation*}
\begin{split}
\Delta_{\tilde{g},\,X}f^{-\delta}&=(\Delta_{\tilde{g}}-X)(f^{-\delta})\\
&=-\delta f^{-\delta-1}(\Delta_{\tilde{g}}f-X\cdot f)+\delta(\delta+1)f^{-\delta-2}|\nabla^{\tilde{g}}f|_{\tilde{g}}^{2}\\
&=-\delta f^{-\delta-1}(\Delta_{g}f-X\cdot f)-\delta f^{-\delta-1}(\Delta_{\tilde{g}}f-\Delta_{g}f)+\delta(\delta+1)f^{-\delta-2}|\nabla^{\tilde{g}}f|_{\tilde{g}}^{2}\\
&=2\delta f^{-\delta}+O(f^{-\delta-2})-\delta f^{-\delta-1}\underbrace{(\Delta_{\tilde{g}}f-\Delta_{g}f)}_{=\,O(|\tilde{g}-g|_{g})}+\delta(\delta+1)f^{-\delta-2}\underbrace{|\nabla^{\tilde{g}}f|_{\tilde{g}}^{2}}_{=\,O(|X|^{2}_{g})\,=\,O(f)}\\
&=2\delta f^{-\delta}+O(f^{-\delta-1}).
\end{split}
\end{equation*}
\end{proof}

\subsection{Preliminaries and Fredholm properties of the linearised operator}\label{linear}
We proceed with the same set-up as in Section \ref{setup}.
We first need to clarify what we mean by a $C^1$-path of K\"ahler potentials.
\begin{definition}\label{defn-C1-path}
A path $s\in[0,1]\rightarrow \varphi_s\in \mathcal{M}^{2}_{X}(M)$ is a ${C^1}$-path if for all $s_0\in[0,1]$,
there exists $\eta>0$ such that the map $$s\in(s_0-\eta,s_0+\eta)\,\cap\,[0,1]\rightarrow \varphi_s\in \left\{\sup_M\rho^{\frac{i}{2}-1}|\nabla^{g,\,i}\varphi|_g=o(1),\quad\textrm{$i=0,...,2$}\right\},$$ is $C^1$ in the Banach sense.
\end{definition}

We next state and prove the following useful observation.
\begin{lemma}\label{lemma-preserved-int}
Let $(\psi_s)_{s\in[0,\,1]}\subset\mathcal{M}^{2}_{X}(M)$ be a $C^1$-path of smooth functions in the sense of Definition \ref{defn-C1-path} and write
$\omega_{\psi_{s}}:=\omega+i\partial\bar{\partial}\psi_{s}>0$ and $f_{\psi_{s}}:=f+\frac{X}{2}\cdot\psi_{s}$ so that $-\omega_{\psi_{s}}\lrcorner JX=df_{\psi_{s}}$.
\begin{enumerate}
  \item
 Let $G:\R\rightarrow \R$ be a $C^1$-function such that for some $-\infty<\alpha<1$, $|G(x)|+|G'(x)|\leq e^{\alpha x}$ for $x\geq -C$.
Then
\begin{equation*}
\int_MG(f_{\psi_{s}})\,e^{-f_{\psi_{s}}}\omega_{\psi_{s}}^n=\int_MG(f_{\psi_{0}})\,e^{-f_{\psi_{0}}}\omega_{\psi_{0}}^n,\qquad s\in(0,\,1).
\end{equation*}
  \item $\int_{0}^{1}\int_{M}|\dot{\psi}_{s}|\,e^{-f_{\psi_{s}}}\omega^{n}_{\psi_{s}}\,ds<+\infty$ and $\int_{0}^{1}\int_{M}|\dot{\psi}_{s}|\,e^{-f}\omega^{n}\,ds<+\infty$.
\end{enumerate}
\end{lemma}

\begin{proof}
\begin{enumerate}
\item First notice that Definition \ref{defn-C1-path} ensures that for all $s_0\in[0,\,1]$,
there exist $\eta>0$ and $C>0$ such that for $s\in (s_0-\eta,s_0+\eta)\cap[0,1]$, $f_{\psi_s}\geq C^{-1}f\geq -C$ on $M$.
In particular, observe that the partial derivative of the integrand $G(f_{\psi_{s}})\,e^{-f_{\psi_{s}}}\omega^{n}_{\psi_{s}}$ can be bounded pointwise in the following way:
\begin{equation}
\begin{split}\label{fact-DCT-I}
\left|\frac{\partial}{\partial s}\left(G(f_{\psi_{s}})\,e^{-f_{\psi_{s}}}\omega^n_{\psi_{s}}\right)\right|&=\left|G'(f_{\psi_{s}})\left(\frac{X}{2}\cdot \dot{\psi}_s\right)+G(f_{\psi_{s}})\left(\Delta_{\omega_{\psi_{s}}}\dot{\psi}_s-\frac{X}{2}\cdot \dot{\psi}_s\right)\right|\,e^{-f_{\psi_{s}}}\omega_{\psi_{s}}^n\\
&\leq \left(\left|\frac{X}{2}\cdot \dot{\psi}_s\right|+\left|\Delta_{\omega_{\psi_{s}}}\dot{\psi}_s-\frac{X}{2}\cdot \dot{\psi}_s\right|\right)\,e^{-(1-\alpha)f_{\psi_{s}}}\omega_{\psi_{s}}^n,
\end{split}
\end{equation}
where we have used the exponential growth assumption on $G$ and $G'$ in the last line.
Now, Definition \ref{defn-C1-path} again guarantees that for all $s_0\in[0,1]$, there exists $\eta>0$ and a positive constant $C$ such that for $s\in (s_0-\eta,s_0+\eta)\cap[0,1]$,
\begin{equation}
\begin{split}\label{fact-DCT-II}
\left|\frac{X}{2}\cdot \dot{\psi}_s\right|+\left|\Delta_{\omega_{\psi_{s}}}\dot{\psi}_s-\frac{X}{2}\cdot \dot{\psi}_s\right|&\leq C\rho\qquad\textrm{and}\qquad
e^{-(1-\alpha)f_{\psi_{s}}}\omega_{\psi_{s}}^n\leq Ce^{-(1-\alpha)C^{-1}\rho}\omega^n.
\end{split}
\end{equation}

Estimates \eqref{fact-DCT-I} and \eqref{fact-DCT-II} now allow us to differentiate under the integral sign by the Dominated Convergence Theorem. This yields for each $s\in(0,\,1)$,
\begin{equation*}
\begin{split}
\frac{\partial}{\partial s}\left(\int_MG(f_{\psi_{s}})\,e^{-f_{\psi_{s}}}\omega_{\psi_{s}}^n\right)&=\int_MG'(f_{\psi_{s}})\left(\frac{X}{2}\cdot \dot{\psi}_s\right)\,e^{-f_{\psi_{s}}}\omega_{\psi_{s}}^n+\int_MG(f_{\psi_{s}})\left(\Delta_{\omega_{\psi_{s}}}\dot{\psi}_s-\frac{X}{2}\cdot \dot{\psi}_s\right)\,e^{-f_{\psi_{s}}}\omega_{\psi_{s}}^n\\
&=\int_MG'(f_{\psi_{s}})\left(\frac{X}{2}\cdot \dot{\psi}_s\right)\,e^{-f_{\psi_{s}}}\omega_{\psi_{s}}^n-\frac{1}{2}\int_MG'(f_{\psi_{s}})\left(\nabla^{\omega_{\psi_{s}}}f_{\psi_{s}}\cdot \dot{\psi}_s\right)\,e^{-f_{\psi_{s}}}\omega_{\psi_{s}}^n\\
&=0.
\end{split}
\end{equation*}
Here, we have used integration by parts (cf.~Section \ref{metricmeasure}), together with the fact that $X=\nabla^{g_{\psi_{s}}}f_{\psi_{s}}$
for all $s\in[0,\,1)$, where $g_{\psi_{s}}$ denotes the Riemannian metric induced by the K\"ahler form $\omega_{\psi_{s}}.$

\item By compactness of $[0,\,1]$, Definition \ref{defn-C1-path} ensures that there is $C>0$ such that for all $s\in[0,\,1]$, $f_{\psi_s}\geq C^{-1}f$ and $|\dot{\psi}_{s}|\leq Cf$  on $M$. Therefore,
$|\dot{\psi}_{s}|e^{-f_{\psi_{s}}}\omega_{\psi_{s}}^{n}\leq Cfe^{-C^{-1}f}\omega^n$. This implies the first desired integrability result.
The second integrability result follows easily since $|\dot{\psi}_{s}|e^{-f}\omega^{n}\leq Cfe^{-f}\omega^n$ is clearly integrable on $M$.
\end{enumerate}
\end{proof}

Next, define the following map as in \cite{siepmann}:
\begin{equation*}
\begin{split}
MA_{\tilde{\omega}}:u\in&\left\{\varphi\in C^2_{\operatorname{\operatorname{\operatorname{\operatorname{loc}}}}}(M)\,|\,\tilde{\omega}_{\varphi}:=\tilde{\omega}+i\partial\bar{\partial}\varphi>0\right\}\mapsto
\log\left(\frac{\tilde{\omega}_{u}^n}{\tilde{\omega}^n}\right)
-\frac{X}{2}\cdot u+tu\in C_{\textrm{loc}}^{0}(M).
\end{split}
\end{equation*}
For any $\varphi\in C_{\operatorname{\operatorname{\operatorname{\operatorname{loc}}}}}^{2}(M)$, let
$\tilde{g}$ (respectively $\tilde{g}_{s\varphi}$) denote the K\"ahler metric associated to the K\"ahler form $\tilde{\omega}$
(resp.~$\tilde{\omega}_{s\varphi}$ for any $s\in[0,\,1]$). Brute force computations show that
\begin{equation}
\begin{split}
MA_{\tilde{\omega}}(0)&=0,\nonumber\\
D_{\psi}MA_{\tilde{\omega}}(u)&=\Delta_{\tilde{\omega}_{\psi}}u-\frac{X}{2}\cdot u+tu,\quad u\in C^2_{\operatorname{\operatorname{\operatorname{\operatorname{loc}}}}}(M),\nonumber\\
\frac{d^2}{ds^2}\left(MA_{\tilde{\omega}}(s\psi)\right)&=\frac{d}{ds}(\Delta_{\tilde{\omega}_{s\psi}}\psi)=-|\partial\bar{\partial}\psi|^2_{\tilde{g}_{s\psi}}
\quad\textrm{for $s\in[0,\,1]$},\label{equ:sec-der}
 \end{split}
 \end{equation}

\begin{equation}\label{equ:taylor-exp}
 \begin{split}
 MA_{\tilde{\omega}}(\psi)&=MA_{\tilde{\omega}}(0)+\left.\frac{d}{ds}\right|_{s\,=\,0}MA_{\tilde{\omega}}(s\psi)+\int_0^1\int_0^{s'}\frac{d^2}{ds^2}(MA_{\tilde{\omega}}(s\psi))\,ds\,ds'\\
 &=\Delta_{\tilde{\omega}}\psi-\frac{X}{2}\cdot\psi+t\psi-\int_0^1\int_0^{s'}|\partial\bar{\partial}\psi|^2_{\tilde{g}_{s\psi}}\,ds\,ds'.
 \end{split}
 \end{equation}

We recall the following lower bound on the $L^2(e^{-\tilde{f}}\tilde{\omega}^n)$-spectrum of the drift Laplacian $\Delta_{\tilde{\omega},\,X}$.
This results from the K\"ahler property as well as from the key property of the Aubin continuity path--the lower bound of the Bakry-\'Emery tensor given by \eqref{ast-t}.

\begin{prop}[{cf.~\cite[Lemma 2.2(ii)]{Tian-Zhu-I}}]\label{prop-bd-below-spec}
Let $\tilde{\omega}$ be a complete K\"ahler form satisfying $\rho(\tilde{\omega})+\frac{1}{2}\mathcal{L}_{X}\tilde{\omega}>t\tilde{\omega}$.
Then the first non-zero eigenvalue $\lambda_t$ of the negative drift Laplacian $-\Delta_{\tilde{\omega},\,X}$ on $JX$-invariant
functions satisfies $\lambda_t> t$.
\end{prop}

The main result of this section is that the drift Laplacian of $\tilde{g}$ is an isomorphism between polynomially weighted function spaces.
\begin{theorem}\label{iso-sch-Laplacian-pol}
Let $t\in(0,1)$, $\alpha\in\left(0,\,\frac{1}{2}\right)$ and $\beta\in(-2,-2t)$. 
Let $\tilde{g}$ satisfy \eqref{hyp-basic-ass} and be such that $\Ric(\tilde{g})+\frac{1}{2}\mathcal{L}_X(\tilde{g})> t\tilde{g}$ on $M$. Then 
\begin{equation*}
\begin{split}
\Delta_{\tilde{\omega},\,X}+t\Id:\mathcal{D}^{4,\,2\alpha}_{X,\,\beta}(M)\rightarrow \mathcal{C}^{2,\,2\alpha}_{X,\,\beta}(M)
\end{split}
\end{equation*}
is an isomorphism of Banach spaces.
\end{theorem}

\begin{remark}
Observe that both the source and the target spaces are modelled on functions with the same polynomial growth at infinity.
In order to produce solutions to \eqref{ast-t} for $t>0$ close to a given $t_0\in(0,1)$, we must further impose that
$\beta\in (-2,\,-2t_0)$ so that the non-linear terms are well-defined within these function spaces. 
This also explains why we work with functions that are four times differentiable, as standard parabolic regularity theory at the local scale $\iota_0>0$ does not improve the decay of higher derivatives.
\end{remark}

\begin{proof}
We first show that the map in question is well-defined and continuous between the stated Banach spaces.

\begin{claim}\label{claim-c0-map}
  $\Delta_{\tilde{\omega},\,X}+t\Id:\mathcal{D}^{4,\,2\alpha}_{X,\,\beta}(M)
\rightarrow \mathcal{C}^{2,\,2\alpha}_{X,\,\beta}(M)$ is a well-defined continuous map.
\end{claim}

\begin{proof}[Proof of Claim \ref{claim-c0-map}]
The proof can be adapted (almost verbatim) from the proof of \cite[Claim $7.6$]{babu} and will therefore be omitted.
\end{proof}
Observe next that the drift Laplacian $\Delta_{\tilde{\omega},\,X}+t\Id$ is symmetric with respect to the
weighted measure $e^{-\tilde{f}}\tilde{\omega}^n$, a measure with finite volume. Denote by
\begin{equation*}
\begin{split}
H^1_{\tilde{f}}(M)&:=\left\{u\in H^1_{\operatorname{\operatorname{loc}}}(M)\quad\text{$JX$-invariant}\quad |\quad  u\in L^2(e^{-\tilde{f}}\tilde{\omega}^n),\, \nabla^{\tilde{g}}u\in L^2(e^{-\tilde{f}}\tilde{\omega}^n)\right\},\\
W^2_{\tilde{f}}(M)&:=\left\{u\in H^1_{\tilde{f}}(M)\,\quad|\quad \Delta_{\tilde{\omega},\,X}u\in L^2(e^{-\tilde{f}}\tilde{\omega}^n)\right\},
\end{split}
\end{equation*}
endowed with the obvious norms induced by that of $L^2(e^{-\tilde{f}}\tilde{\omega}^n)$, which we denote by $\|\cdot\|_{L^2_{\tilde{f}}}$.
It can be further proved that the operator $\Delta_{\tilde{\omega},\,X}+t\Id$ restricted to compactly supported smooth $JX$-invariant functions admits a unique self-adjoint extension to $W^2_{\tilde{f}}(M)$
whose domain is contained in $H_{\tilde{f}}^1(M)$, and has discrete $L^2(e^{-\tilde{f}}\tilde{\omega}^n)$-spectrum; see \cite[Theorem 4.6]{Gri-Boo} and \cite[Proposition 6.13]{Der-Com-Egs} in the context of expanding gradient Ricci solitons but whose proof can be adapted to this situation.

Next, Proposition \ref{prop-bd-below-spec} ensures that 
$0$ is not an eigenvalue of the operator $\Delta_{\tilde\omega,X}+t\Id$
for $t\in(0,1)$. In particular, this estimate, together with the fact that $\Delta_{\tilde{\omega},\,X}$ has discrete $L^2(e^{-\tilde{f}}\tilde{\omega}^n)$-spectrum,
shows that the operator $\Delta_{\tilde{\omega},\,X}+t\Id$ is an isomorphism of Banach spaces when interpreted as an operator from $W^2_{\tilde{f}}(M)$ to
the $JX$-invariant subspace of $L^2(e^{-\tilde{f}}\tilde{\omega}^n)$.

Given data $G$ in $\mathcal{C}^{2,\,2\alpha}_{X,\,\beta}(M)$, we can consider this function as an element of the weighted $L^2$-space $L^2(e^{-\tilde{f}}\tilde{\omega}^n)$, and so standard theory tells us that there exists a unique weak solution $u\in H^1_{\tilde{f}}(M)$ to the equation
\begin{equation}\label{love-drift-lap}
\Delta_{\tilde{\omega},\,X} u+tu=G.
\end{equation}
Moreover, we have the estimate
\begin{equation}
\begin{split}\label{weak-apriori-bd-lin-th}
\|u\|_{L^2(e^{-\tilde{f}}\tilde{\omega}^n)}+\|\nabla^{\tilde{g}} u\|_{L^2(e^{-\tilde{f}}\tilde{\omega}^n)}&\leq C\|G\|_{L^2(e^{-\tilde{f}}\tilde{\omega}^n)}\leq C\|G\|_{C^0_{X,\beta}}
\end{split}
\end{equation}
for some positive constant $C$ independent of $u$ and $G$ that may vary from line to line. This estimate essentially follows from the weighted $L^2$-Poincar\'e inequality with respect to the drift Laplacian $\Delta_{\tilde{\omega},\,X}$. We improve on the regularity of $u$ through a series of claims. From now on, we will focus on the Riemannian version of \eqref{love-drift-lap}, that is,
\begin{equation}\label{love-drift-lap-bis1}
\Delta_{\tilde{g},\,X} u+2tu=2G.
\end{equation}

\begin{claim}\label{claim-first-rough-growth}
There exists a positive constant $C=C(\tilde{\omega},n)$ such that $$|u(x)|\leq Ce^{\frac{\tilde{f}(x)}{2}}\|G\|_{C^0_{X,\beta}},\qquad x\in M.$$
\end{claim}

\begin{proof}[Proof of Claim \ref{claim-first-rough-growth}]
By conjugating \eqref{love-drift-lap-bis1} with a suitable weight, notice that the function $v:=e^{-\frac{\tilde{f}}{2}}u$ satisfies
\begin{equation*}
\begin{split}
\Delta_{\tilde{g}}v&=2e^{-\frac{\tilde{f}}{2}}G+\left(\frac{1}{4}|\nabla^{\tilde{g}}\tilde{f}|^2_{\tilde{g}}-\frac{1}{2}\Delta_{\tilde{g}}\tilde{f}-2t\right)v.
\end{split}
\end{equation*}
This implies that $|v|$ satisfies the following differential inequality in the weak sense:
\begin{equation}\label{love-drift-lap-conj}
\Delta_{\tilde{g}}|v|\geq -C|v|-C\|G\|_{C^0_{X,\beta}}.
\end{equation}
Here, we have used \eqref{hyp-basic-ass-III} to bound
$\Delta_{\tilde g}\tilde f=\frac{1}{2}\tr_{\tilde g}\mathcal L_X\tilde g$,
together with the fact that $e^{-\frac{\tilde{f}}{2}}\tilde\rho^{-\frac{\beta}{2}}$ is bounded.

We perform a local Nash-Moser iteration on \eqref{love-drift-lap-conj} in each ball $B_{\tilde{g}}(x,\,r)$, $x\in M$, with $r<r_0$ where $r_0$ is an arbitrary fixed positive constant. This leads to the bound:
\begin{equation*}
\begin{split}
\sup_{B_{\tilde{g}}(x,\,\frac{r}{2})}|v|\leq&\, C\left(\|v\|_{L^2(B_{\tilde{g}}(x,\,r))}+\|G\|_{C^0_{X,\beta}}\right)\\
\leq&C\left(\|u\|_{L^2(e^{-\tilde{f}}\tilde{\omega}^{n})}+\|G\|_{C^0_{X,\beta}}\right)\\
\leq&C\|G\|_{C^0_{X,\beta}}\\
\end{split}
\end{equation*}
for $r=\frac{r_0}{2}$, where $C=C(r_0,\,\tilde{\omega},n)$. Here we have made use of \eqref{weak-apriori-bd-lin-th} in the last line.
This estimate yields an a priori local $C^0$-estimate which is uniform on the center of the ball $B_{\tilde{g}}(x,\,\frac{r}{2})$, i.e.,
$|v(x)|\leq C\|G\|_{C^0_{X,\beta}}$. Unravelling the definition of $v$, one obtains the expected a priori uniform exponential growth, namely
\begin{equation*}
|u(x)|\leq Ce^{\frac{\tilde{f}}{2}}\|G\|_{C^0_{X,\beta}},\qquad x\in M.
\end{equation*}
\end{proof}

Thanks to Claim \ref{claim-first-rough-growth}, by local Schauder elliptic estimates we actually see that $u$ lies in $C^{4,\,2\alpha}_{\operatorname{\operatorname{\operatorname{loc}}}}$ and that we have the estimates
\begin{equation*}
\|u\|_{C^{4,\,2\alpha}(\{f<R\})}\leq C\|G\|_{C^{2,\,2\alpha}_{X,\,\beta}},
\end{equation*}
for some positive constant $C=C(R,\,\tilde{\omega},n)$. We now proceed to prove the expected a priori weighted estimates on $u$ and on its derivatives.

\begin{claim}\label{claim-sec-rough-growth}
There exists a positive constant $A=A(\tilde{\omega},\,n)$ such that
\begin{equation*}
|u(x)|\leq A\rho^{-\frac{\beta}{2}}(x)\|G\|_{C^0_{X,\,\beta}}.
\end{equation*}
\end{claim}

\begin{proof}[Proof of Claim \ref{claim-sec-rough-growth}]
Thanks to Claim \ref{claim-first-rough-growth}, it suffices to prove Claim \ref{claim-sec-rough-growth} on a set $\{f\geq R\}$ with $R$ arbitrarily large such that $\rho$ and $f$ are comparable. We now demonstrate that $u(x)\leq Af^{-\frac{\beta}{2}}(x)\|G\|_{C^0_{X,\beta}}$ for some positive constant $A=A(\tilde{\omega},\,n)$ on a set $\{f\geq R\}$. This suffices to prove one half of the expected estimate, namely that $u(x)\leq A \rho^{-\frac{\beta}{2}}(x)\|G\|_{C^0_{X,\beta}}$ for $x\in M$. In what follows, we apply each of the differential inequalities only where the corresponding test function is positive.

We begin by computing the drift Laplacian of $f^{\frac{\beta}{2}}\cdot u$ in the following way:
\begin{equation}
\begin{split}\label{first-tilde-u}
\Delta_{\tilde{g},\,X}\left(f^{\frac{\beta}{2}}\cdot u\right)&=\left(\Delta_{\tilde{g},\,X}f^{\frac{\beta}{2}}\right)\cdot u+2\tilde{g}(\nabla^{\tilde{g}}f^{\frac{\beta}{2}},\nabla^{\tilde{g}}u)+f^{\frac{\beta}{2}}\Delta_{\tilde{g},\,X}u\\
&=\left(\Delta_{\tilde{g},\,X}f^{\frac{\beta}{2}}\right)\cdot u+2\tilde{g}(\nabla^{\tilde{g}}\log f^{\frac{\beta}{2}},\nabla^{\tilde{g}}(f^{\frac{\beta}{2}}\cdot u))-2|\nabla^{\tilde{g}}\log f^{\frac{\beta}{2}}|^2_{\tilde{g}}f^{\frac{\beta}{2}}\cdot u+f^{\frac{\beta}{2}}\Delta_{\tilde{g},\,X}u\\
&=(-\beta +O(f^{-1}))f^{\frac{\beta}{2}}\cdot u+2\tilde{g}(\nabla^{\tilde{g}}\log f^{\frac{\beta}{2}},\nabla^{\tilde{g}}(f^{\frac{\beta}{2}}\cdot u))-2|\nabla^{\tilde{g}}\log f^{\frac{\beta}{2}}|^2_{\tilde{g}}f^{\frac{\beta}{2}}\cdot u+f^{\frac{\beta}{2}}\Delta_{\tilde{g},\,X}u\\
&\geq \left(-\beta-2t-Cf^{-1}\right)(f^{\frac{\beta}{2}}\cdot u)+2\tilde{g}(\nabla^{\tilde{g}}\log f^{\frac{\beta}{2}},\nabla^{\tilde{g}}(f^{\frac{\beta}{2}}\cdot u))-C\|G\|_{C^0_{X,\,\beta}}.
\end{split}
\end{equation}
Here we have made use of Lemma \ref{lemma-sub-sol-barrier} in the third line, together with the fact that $|\nabla^{\tilde{g}}f|_{\tilde{g}}^2=O(f)$ thanks to the uniform equivalence of the metrics $\tilde{g}$ and $g$ given by \eqref{hyp-basic-ass}.

In light of estimate \eqref{first-tilde-u}, we next define an auxiliary function $\tilde{u}:=f^{\frac{\beta}{2}}\cdot u$ together with the vector field $\tilde{X}:=X+\beta\nabla^{\tilde{g}}\log f$.
We are now in a position to apply the maximum principle.

Let $\varepsilon>0$ be arbitrary and consider the function $\tilde{u}-\varepsilon e^{\frac{3}{4}f}$. Then
$\lim_{f\rightarrow+\infty}\left(\tilde{u}-\varepsilon e^{\frac{3}{4}f}\right)=-\infty$ by virtue of Claim \ref{claim-first-rough-growth}.
We have outside a compact set $\{f> R\}$ for $R>0$ sufficiently large, the inequality
\begin{equation*}
\begin{split}
\Delta_{\tilde{g},\,\tilde{X}}\left(\tilde{u}-\varepsilon e^{\frac{3}{4}f}\right)&\geq \left(-\beta-2t-Cf^{-1}\right)\tilde{u}-\varepsilon\Delta_{\tilde{g},\,\tilde{X}}e^{\frac{3}{4}f}-C\|G\|_{C^0_{X,\,\beta}}\\
&\geq \left(-\beta-2t-Cf^{-1}\right)\left(\tilde{u}-\varepsilon e^{\frac{3}{4}f}\right)+\varepsilon\left(\left(-\beta-2t-Cf^{-1}\right)e^{\frac{3}{4}f}- \Delta_{\tilde{g},\,\tilde{X}}e^{\frac{3}{4}f}\right)-C\|G\|_{C^0_{X,\,\beta}}\\
&\geq \underbrace{\left(-\frac{\beta}{2}-t\right)}_{>0}\left(\tilde{u}-\varepsilon e^{\frac{3}{4}f}\right)-C\|G\|_{C^0_{X,\,\beta}}.
\end{split}
\end{equation*}
Here Lemma \ref{lemma-sub-sol-barrier} has been applied with $\delta =\frac{3}{4}$, together with Remark \ref{rk-lemma-ext} and the definition of $\tilde{X}$. Appealing to the maximum principle then yields the bound
\begin{equation*}
\max_{\{f\geq R\}}\left(\tilde{u}-\varepsilon e^{\frac{3}{4}f}\right)\leq\max\left\{C\|G\|_{C^0_{X,\,\beta}},\,\max_{\{f= R\}}\left(\tilde{u}-\varepsilon e^{\frac{3}{4}f}\right)\right\}.
\end{equation*}
Next, letting $\varepsilon\to0$ and unravelling the definitions, we find, thanks to Claim \ref{claim-first-rough-growth}, that on $\{f\geq R\}$,
\begin{equation*}
f^{\frac{\beta}{2}}\cdot u\leq \tilde{u}\leq \max\{\max_{\{f=R\}}\tilde u,\,C\|G\|_{C^0_{X,\beta}}\}\leq \max\{C,\,C(R)\}\|G\|_{C^0_{X,\,\beta}}.
\end{equation*}
Applying the same argument to $-u$ concludes the proof of the claim.
\end{proof}
In order to get higher covariant derivatives on the solution $u$ or equivalently, in order to show that $u$ lies in the function space $\mathcal{D}^{4,\,2\alpha}_{X,\,\beta}(M)$, we turn the equation \eqref{love-drift-lap-bis1} with drift $X$ satisfied by $u$ into a parabolic equation satisfied by $\tilde{u}(x,\tau):=\varphi_{\tau}^*u(x)$. 
\begin{claim}\label{claim-a-priori-rough-bd-hih-der}
The function $u$ lies in $C^{2,\,2\alpha}_{X,\,\beta}(M)$ and there exists a positive uniform constant $C>0$ such that
\begin{equation*}
\|u\|_{C^{2,\,2\alpha}_{X,\,\beta}}\leq C\|G\|_{C^{0,\,2\alpha}_{X,\,\beta}}.
\end{equation*}
\end{claim}
\begin{proof}[Proof of Claim \ref{claim-a-priori-rough-bd-hih-der}]
As suggested above, the trick here is to convert the elliptic equation with drift $X$, namely \eqref{love-drift-lap-bis1}, into a parabolic equation with time-dependent coefficients in order to apply standard interior parabolic Schauder estimates: see \cite[Theorem 8.12.1]{Kry-Boo}. To do so, consider the flow $(\varphi_{\tau})_{\tau<0}$ of $\frac{X}{2(-\tau)}$ such that $\varphi_{\tau}\big|_{\tau=-1}=\Id_M$ and define the metrics $g(\tau):=(-\tau)\varphi_{\tau}^*g$ and $\tilde{g}(\tau):=(-\tau)\varphi_{\tau}^*\tilde{g}$ for $\tau<0$. Define $\tilde{u}(\tau):=\varphi_{\tau}^*u$ so that $\tilde{u}(\tau)$ satisfies the following non-homogeneous linear parabolic equation:
\begin{equation}
\begin{split}\label{new-eqn-parab-U}
&\left(\partial_{\tau}-\frac{1}{2}\Delta_{\tilde{g}(\tau)}\right)\tilde{u}(\tau)-\frac{t}{(-\tau)}\tilde{u}(\tau)=-\tilde{G}(\tau),\quad \tilde{G}(\tau):=\frac{\varphi_{\tau}^*G}{(-\tau)}.
\end{split}
\end{equation}
By Lemma \ref{lemma-basic-equiv-ass}, for $x\in M$ and $\tau\in\left(\tau_0-\iota_0^2,\,\tau_0\right]$, the metrics $\tilde{g}(\tau)$
are uniformly equivalent and their covariant derivatives (with respect to $g$) and time derivatives are bounded on $P(x)$, uniformly with respect to $x\in M$. Standard interior parabolic Schauder estimates \cite[Theorem 8.12.1]{Kry-Boo} applied to \eqref{new-eqn-parab-U} on $P(x)$ therefore ensure the existence of a uniform positive constant $C>0$ such that the following holds uniformly with respect to $x\in M$:
\begin{equation}\label{est-sch-loc-para}
\|\tilde{u}\|_{C^{2,\,2\alpha}\left(P_{\frac{\iota_0}{2}}(x,\,\tau_0)\right)}\leq C\left(\|\tilde{u}\|_{C^{0}\left(P(x)\right)}+\|\tilde{G}\|_{C^{0,\,2\alpha}\left(P(x)\right)}\right).
\end{equation}
Multiplying across \eqref{est-sch-loc-para} by $\rho(x)^{\frac{\beta}{2}}$ and considering the supremum over $x\in M$ leads to the desired estimate once we invoke Claim \ref{claim-sec-rough-growth}: this ends the proof of the claim.
\end{proof}

\begin{claim}\label{claim-second-step-u-overline}
    There exists a positive uniform constant $C$ such that
\begin{equation*}
\sum_{j\,=\,1}^2\|\tilde{\rho}^{\frac{j}{2}}\nabla^{\tilde{g},\,j}u\|_{C^{2,\,2\alpha}_{X,\,\beta}}+\|X\cdot u\|_{C^{2,\,2\alpha}_{X,\,\beta}}\leq C\|G\|_{\mathcal{C}^{2,\,2\alpha}_{X,\,\beta}}.
\end{equation*}
\end{claim}

\begin{proof}[Proof of Claim \ref{claim-second-step-u-overline}]
We compute the following commutator for a given function $v\in C^4_{\operatorname{loc}}(M)$ and $j=1,\,2$:
\begin{equation*}
\begin{split}
\left[\Delta_{\tilde{g},\,X},\tilde{\rho}^{\frac{j}{2}}\nabla^{\tilde{g},\,j}\right]v&=\left(\Delta_{\tilde{g},\,X}\tilde{\rho}^{\frac{j}{2}}\right)\nabla^{\tilde{g},\,j}v+j\nabla^{\tilde{g}}_{\nabla^{\tilde{g}}\log\tilde{\rho}}\left(\tilde{\rho}^{\frac{j}{2}}\nabla^{\tilde{g},\,j}v\right)-\frac{j^2}{2}|\nabla^{\tilde{g}}\log\tilde{\rho}|^2_{\tilde{g}}\left(\tilde{\rho}^{\frac{j}{2}}\nabla^{\tilde{g},\,j}v\right)\\
&\quad+\tilde{\rho}^{\frac{j}{2}}\left[\Delta_{\tilde{g},\,X},\nabla^{\tilde{g},\,j}\right]v.
\end{split}
\end{equation*}
Thanks to commutation formulae for the rough Laplacian acting on tensors, one has that
\begin{equation*}
\begin{split}
\left[\Delta_{\tilde{g}},\nabla^{\tilde{g},\,j}\right]v&=\sum_{k\,=\,0}^j\nabla^{\tilde{g},\,j-k}\Rm(\tilde{g})\ast_{\tilde{g}} \nabla^{\tilde{g},\,k}v,\\
\left[\nabla^{\tilde{g}}_{X},\nabla^{\tilde{g},\,j}\right]v&=-j\nabla^{\tilde{g},\,j}v+\sum_{k\,=\,0}^j\nabla^{\tilde{g},\,j-k}\Rm(\tilde{g})\ast_{\tilde{g}} \nabla^{\tilde{g},\,k}v+\sum_{k\,=\,0}^j\nabla^{\tilde{g},\,j-k}\left(\mathcal{L}_{\frac{X}{2}}\tilde{g}-\tilde{g}\right)\ast_{\tilde{g}} \nabla^{\tilde{g},\,k}v.
\end{split}
\end{equation*}
The last identity can be proved by induction on $j\geq 1$ after invoking Proposition \ref{mainprop}. 
In particular, the tensors $\tilde{\rho}^{\frac{j}{2}}\nabla^{\tilde{g},\,j}u$, $j=1,2$, satisfy
\begin{equation}\label{newry}
\begin{split}
\Delta_{\tilde{g},\,X}\left(\tilde{\rho}^{\frac{j}{2}}\nabla^{\tilde{g},\,j}u\right)&=2\tilde{\rho}^{\frac{j}{2}}\nabla^{\tilde{g},\,j}G+\left(-2t -\frac{j^2}{2}|\nabla^{\tilde{g}}\log\tilde{\rho}|^2_{\tilde{g}}+o(1)+\left(\mathcal{L}_{\frac{X}{2}}\tilde{g}-\tilde{g}\right)
\ast_{\tilde{g}}+\Rm(\tilde{g})\ast_{\tilde{g}}\right)\tilde{\rho}^{\frac{j}{2}}\nabla^{\tilde{g},\,j}u\\
&\quad+j\nabla^{\tilde{g}}_{\nabla^{\tilde{g}}\log\tilde{\rho}}\left(\tilde{\rho}^{\frac{j}{2}}\nabla^{\tilde{g},\,j}u\right)
+\sum_{k\,=\,0}^{j-1}\tilde{\rho}^{\frac{j-k}{2}}\nabla^{\tilde{g},\,j-k}\Rm(\tilde{g})\ast_{\tilde{g}} \left(\tilde{\rho}^{\frac{k}{2}}\nabla^{\tilde{g},\,k}u\right)\\
&\quad+\sum_{k\,=\,0}^{j-1}\tilde{\rho}^{\frac{j-k}{2}}\nabla^{\tilde{g},\,j-k}\left(\mathcal{L}_{\frac{X}{2}}\tilde{g}-\tilde{g}\right)\ast_{\tilde{g}} \left(\tilde{\rho}^{\frac{k}{2}}\nabla^{\tilde{g},\,k}u\right),\\
\end{split}
\end{equation}
where the $o(1)$ term follows from $\tilde\rho=\tilde f$ on the end,
$\Delta_{\tilde g}\tilde f=O(1)$ and $\frac{X\cdot\tilde f}{\tilde f}\to2$.

Using \eqref{newry} and Kato's inequality, one obtains the $C^0$-bound on
$\tilde{\rho}^{\frac{\beta+j}{2}}|\nabla^{\tilde{g},\,j}u|_{\tilde{g}}$
as in the proof of Claim \ref{claim-sec-rough-growth}, first for $j=1$
and then for $j=2$, since $-\beta-2t>0$. Arguing as in the proof of
Claim \ref{claim-a-priori-rough-bd-hih-der}, one arrives at the desired
estimate on the $C^{2,\,2\alpha}_{X,\,\beta}$-norm of
$\tilde{\rho}^{\frac{j}{2}}\nabla^{\tilde{g},\,j}u$ thanks to
Proposition \ref{mainprop} and Lemma \ref{lemma-basic-equiv-ass}, both
of which have been used to handle the lower order terms involving
$\Rm(\tilde{g})$ and $\mathcal{L}_{\frac{X}{2}}\tilde{g}-\tilde{g}$. In order to obtain the estimate on the $C^{2,2\alpha}_{X,\,\beta}$-norm of $X\cdot u$, one observes that $X\cdot u=\Delta_{\tilde{g}}u+2tu-2G$ by \eqref{love-drift-lap-bis1} so that there exists $C>0$ such that
\begin{equation*}
\begin{split}
\|X\cdot u\|_{C^{2,\,2\alpha}_{X,\,\beta}}&\leq \|\Delta_{\tilde{g}}u\|_{C^{2,\,2\alpha}_{X,\,\beta}}+2t\|u\|_{C^{2,\,2\alpha}_{X,\,\beta}}+2\|G\|_{C^{2,\,2\alpha}_{X,\,\beta}}\\
&\leq C\|\tilde{\rho}\Delta_{\tilde{g}}u\|_{C^{2,\,2\alpha}_{X,\,\beta}}+t\|u\|_{C^{2,\,2\alpha}_{X,\,\beta}}+\|G\|_{C^{2,\,2\alpha}_{X,\,\beta}}\\
&\leq C\|G\|_{\mathcal{C}^{2,\,2\alpha}_{X,\,\beta}}.
\end{split}
\end{equation*}
Here we have used the previous estimates on the $C^{2,\,2\alpha}_{X,\,\beta}$-norm of $\tilde{\rho}^{\frac{j}{2}}\nabla^{\tilde{g},\,j}u$ for $j\in\{0,1,2\}$. This ends the proof of the claim.
\end{proof}

Combining Claims \ref{claim-c0-map}, \ref{claim-a-priori-rough-bd-hih-der} and \ref{claim-second-step-u-overline} leads to the desired continuity estimate of the inverse of the drift Laplacian between $\mathcal{D}^{4,\,2\alpha}_{X,\,\beta}(M)$ and $\mathcal{C}^{2,\,2\alpha}_{X,\,\beta}(M)$. This concludes the proof of Theorem \ref{iso-sch-Laplacian-pol}.
\end{proof}

\subsection{Small perturbations along the continuity path}\label{invert-poly}

In this section we show, using the implicit function theorem, that the
invertibility of the drift Laplacian given by Theorem \ref{iso-sch-Laplacian-pol}
allows for small perturbations in polynomially weighted function spaces
of solutions to the complex Monge-Amp\`ere equation that we wish to solve.
This forms the openness part of the continuity method as will be explained later in Section \ref{sec-proof-main-thm}.

We will prove:
\begin{theorem}\label{Imp-Def-Kah-Ste}
Let $t_0\in(0,1)$, $\alpha\in\left(0,\,\frac{1}{2}\right)$ and let $F\in \mathcal{C}^{2,\,2\alpha}_{X,\,-2t_0}(M)$. Let $\varphi_{0}\in\mathcal{M}^{\infty}_{X}(M)\cap\mathcal{D}^{4,\,2\alpha}_{X,\,-2t_{0}}(M)$ be a 
$JX$-invariant solution of the complex Monge-Amp\`ere equation
\begin{equation*}
\log\left(\frac{(\omega+i\partial\bar{\partial}\varphi_0)^n}{\omega^n}\right)-\frac{X}{2}\cdot\varphi_{0}+t_0\varphi_{0}-F=0,
\end{equation*}
and assume that $\rho_{\omega_{\varphi_0}}+\frac{1}{2}\mathcal
L_{X}\omega_{\varphi_0}>t_0\omega_{\varphi_0}$. Then for all $\beta\in(-2,-2t_0)$, there exists $\delta>0$ with $[t_0,t_0+\delta)\subset(0,\,1)$ and a neighbourhood $U_{\delta}\subset \mathcal{M}^{4,\,2\alpha}_{X,\,\beta}(M)$ of $\varphi_0$,
such that for all $t\in [t_0,t_0+\delta)$, there exists a unique function $\varphi_{t}\in U_{\delta}\subset \mathcal{M}^{4,\,2\alpha}_{X,\,\beta}(M)$ such that
\begin{equation*}
\log\left(\frac{(\omega+i\partial\bar{\partial}\varphi_t)^n}{\omega^n}\right)-\frac{X}{2}\cdot\varphi_{t}+t\varphi_{t}-F=0.
\end{equation*}
\end{theorem}

\begin{remark}
{Consideration of only finite regularity of the difference $\omega-\tilde{\omega}$
(which lowers the assumptions on the regularity of the coefficients of the drift Laplacian $\Delta_{\tilde{g},\,X}$)
and of the data $(\varphi_0,\,F)$ would lead to a more refined version of Theorem \ref{Imp-Def-Kah-Ste}.}
\end{remark}

\begin{lemma}\label{lemma-data-F-target-fct-spa}
The data $F$ defined in Proposition \ref{mainprop} lies in $\mathcal{C}^{2,\,2\alpha}_{X,\,0}(M)$. In particular, for $t\in[0,1)$,  $F\in \mathcal{C}^{2,\,2\alpha}_{X,\,-2t}(M)$.
\end{lemma}

\begin{proof}
Observe that since $\sup_M\rho^{\frac{i}{2}}|\nabla^{g,\,i}F|_g<\infty$ for each $i\geq 0$ by Proposition \ref{mainprop}, one gets for each $i\geq 0$,
\begin{equation*}
\sup_{x\in M}\sup_{P(x)}|\varphi_{\tau}^*\left(\rho(x)^{\frac{i}{2}}\nabla^{g,\,i}F\right)|_{g}<\infty.
\end{equation*}
Since for a given tensor $T$, 
\begin{equation*}
2(-\tau)\partial_{\tau}\varphi_{\tau}^*T=\varphi_{\tau}^*\left(\mathcal{L}_XT\right)=\varphi_{\tau}^*\left(\nabla^g_XT+T\ast\nabla^{g,\,2}f\right),
\end{equation*}
one also gets that 
\begin{equation*}
\sup_{x\in M}\sup_{P(x)}|\partial_{\tau}\varphi_{\tau}^*T|_g\leq C\sup_{x\in M}\left(|T|_g+\rho^{\frac{1}{2}}|\nabla^gT|_g\right)
\end{equation*}
for some uniform positive constant $C>0$, thanks to Proposition \ref{mainprop}.

In particular, 
$\left\|\left(\rho^{\frac{i}{2}}\nabla^{g,\,i}F\right)\right\|_{C^{2k,\,2\alpha}_{X,\,0}}<\infty$ for each $i,\,k\geq 0$ and $\alpha\in\left(0,\,\frac{1}{2}\right)$ so that $F\in \mathcal{C}^{2,\,2\alpha}_{X,\,0}(M)$ as required. Lemma \ref{lemma-basic-prop-fct-space} ensures that for each $t\in[0,1)$,  $F\in \mathcal{C}^{2,\,2\alpha}_{X,\,-2t}(M)$ too.
\end{proof}

\begin{proof}[Proof of Theorem \ref{Imp-Def-Kah-Ste}]
In order to apply the implicit function theorem for $C^1$-maps between Banach spaces,  we formally define a map for $\beta\in(-2,\,-2t_0)$,
\begin{equation*}
\begin{split}
\Phi:(\psi,t)\in \mathcal{M}_{X,\,\beta}^{4,\,2\alpha}(M)\times(0,1)&\mapsto\log\left(\frac{(\omega+i\partial\bar{\partial}\psi)^n}{\omega^n}\right)-\frac{X}{2}\cdot\psi+t\psi-F\in \mathcal{C}_{X,\,\beta}^{2,\,2\alpha}(M).
\end{split}
\end{equation*}

\begin{claim}\label{claim-2-def}
For $t_{0}$ and $\varphi_{0}$ as above, let $\beta\in (-2,-2t_0)$ so that $\mathcal{D}_{X,\,-2t_0}^{4,\,2\alpha}(M)\subset \mathcal{D}_{X,\,\beta}^{4,\,2\alpha}(M)$. Let $U_{\beta}\subset \mathcal{D}_{X,\,\beta}^{4,\,2\alpha}(M)$ be an open neighbourhood of $\varphi_0\in \mathcal{D}_{X,\,\beta}^{4,\,2\alpha}(M)$ provided by Lemma \ref{nice-cosy-lemma}. Then the map $\Phi:U_{\beta}\times(0,1)\to \mathcal{C}_{X,\,\beta}^{2,\,2\alpha}(M)$ is a well-defined $C^1$-map between Banach spaces.
\end{claim}

\begin{proof}[Proof of Claim \ref{claim-2-def}]
Applying the Taylor expansion \eqref{equ:taylor-exp} to $\tilde{\omega}=\omega$, we have that
\begin{equation}\label{eqn-suff-cond-well-def-Phi}
\Phi(\psi,t)=\Delta_{\omega}\psi-\frac{X}{2}\cdot\psi+t\psi-\int_0^1\int_0^{s'}|\partial\bar{\partial}\psi|^2_{g_{s\psi}}\,ds\,ds'-F.
\end{equation}
We first show that the map $\Phi$ is well-defined on $U_{\beta}\times(0,1)$. 

By Lemma \ref{lemma-basic-prop-fct-space}(i), $F\in \mathcal{C}_{X,\,\beta}^{2,\,2\alpha}(M)$. Therefore, by \eqref{eqn-suff-cond-well-def-Phi} and Claim \ref{claim-c0-map} in the proof of Theorem \ref{iso-sch-Laplacian-pol} (applied to $\tilde{\omega}:=\omega$), it suffices to prove the following: If $\psi\in \mathcal{M}^{4,\,2\alpha}_{X,\,\beta}(M)$, then 
\begin{equation*}
 \int_0^1(1-\tau)\arrowvert \partial\bar{\partial}\psi\arrowvert^2_{g_{\tau\psi}}\,d\tau\in \mathcal{C}^{2,\,2\alpha}_{X,\,\beta}(M).
\end{equation*}

The latter can be written schematically as
\begin{equation*}
\int_0^1\tilde{g}_{s\psi}^{-1}\ast\tilde{g}_{s\psi}^{-1}\ast \nabla^{\tilde{g},\,2}\psi\ast \nabla^{\tilde{g},\,2}\psi\,ds.
\end{equation*}
By definition of the function space $\psi$ lies in, the above expression grows at most like $\tilde{\rho}^{-\beta-2}$, which is $O(\tilde{\rho}^{-\frac{\beta}{2}})$ provided that $\beta\geq -4$, but $\beta>-2$ in any case. A similar reasoning applies to higher derivatives. This concludes the proof of the claim by repeated applications of Lemma \ref{lemma-basic-prop-fct-space}.
 This shows that $\Phi$ is well-defined. 

Let us show that $\Phi$ is $C^1$. Consider the differential of $\Phi$ at $(\varphi_0,t_0)\in U_{\beta}\times[t_0,1)$ which is given by 
\begin{equation*}
\begin{split}
D_{(\varphi_0,t_0)}\Phi(\psi,s)&=\Delta_{\omega_{\varphi_0},\,X}\psi+t_0\psi+s\varphi_{0},\quad (\psi,s)\in \mathcal{D}^{4,\,2\alpha}_{X,\,\beta}(M)\times\R.
\end{split}
\end{equation*}
Now, for $(\psi_1,t_1)\in U_{\beta}\times(0,\,1)$, and $(\psi,s)\in  \mathcal{D}^{4,\,2\alpha}_{X,\,\beta}(M)\times \R$, we then see that
\begin{equation*}
\begin{split}
\|&\left(D_{(\psi_1,t_1)}\Phi-D_{(\psi_0,t_0)}\Phi\right)(\psi,s)\|_{\mathcal{C}^{2,\,2\alpha}_{X,\,\beta}(M)}=\left\|\left(\Delta_{\tilde{\omega}_{\psi_1}}-\Delta_{\tilde{\omega}_{\psi_0}}\right)\psi+s(\psi_1-\psi_0)+(t_1-t_0)\psi\right\|_{\mathcal{C}^{2,\,2\alpha}_{X,\,\beta}(M)}\\
&\leq \left\|\left(\tilde{g}_{\psi_1}^{-1}-\tilde{g}_{\psi_0}^{-1}\right)\ast i\partial\bar{\partial}\psi\right\|_{\mathcal{C}^{2,\,2\alpha}_{X,\,\beta}(M)}+|s|\|\psi_1-\psi_0\|_{\mathcal{C}^{2,\,2\alpha}_{X,\,\beta}(M)}+|t_1-t_0|\|\psi\|_{\mathcal{C}^{2,\,2\alpha}_{X,\,\beta}(M)}\\
&\leq C\left(\|\psi_1-\psi_0\|_{\mathcal{D}^{4,\,2\alpha}_{X,\,\beta}(M)}+|t_1-t_0|\right)\left(|s|+\|\psi\|_{\mathcal{D}^{4,\,2\alpha}_{X,\,\beta}(M)}\right).
\end{split}
\end{equation*}
This proves the desired regularity property on $\Phi$ by definition of the operator norm on continuous linear maps $\mathcal{D}^{4,\,2\alpha}_{X,\,\beta}(M)\times\R\mapsto\mathcal{C}^{2,\,2\alpha}_{X,\,\beta}(M)$.

\end{proof}

We are in a position to conclude. Thanks to Claim \ref{claim-2-def}, the map $\Phi$ is a well-defined $C^1$-map on a neighbourhood of 
the pair $(\psi_0,t_0)=(\varphi_0,t_0)$. For a solution to $\Phi(\psi_0,\,t_0)=0$,
the differential of $\Phi$ with respect to the first entry at $(\psi_{0},t_0)$ is given by the operator $\psi\in \mathcal{D}_{X,\,\beta}^{4,\,2\alpha}(M)\rightarrow
\Delta_{\omega_{t_0},\,X}\psi+t_0\psi\in \mathcal{C}_{X,\,\beta}^{2,\,2\alpha}(M)$, where $\omega_{t_0}:=\omega+i\partial\bar{\partial}\psi_0$.
Since $\psi_0\in\mathcal{M}^{\infty}_{X}(M)$, Lemma
\ref{lemma-link-psi-kah-met}(i) implies that $\omega_{t_0}$
satisfies \eqref{hyp-basic-ass}. This operator is an isomorphism of Banach spaces for $t_{0}>0$, $\alpha\in\left(0,\frac{1}{2}\right)$ and $\beta\in(-2,-2t_0)$ by Theorem \ref{iso-sch-Laplacian-pol}. Consequently, the implicit function theorem applied to $\Phi$ in a neighbourhood
  of $(\psi_0,\,t_0)$ yields the anticipated result, i.e., for $\beta\in (-2,-2t_0)$, there exists $\delta=\delta(\beta)>0$ such that for any $t\in[t_0,\,t_0+\delta)\subset (0,1)$, there exists $\varphi_t\in \mathcal{D}_{X,\,\beta}^{4,\,2\alpha}(M)$ such that $\omega+i\partial\bar{\partial}\varphi_{t}>0$, meaning that $\varphi_t\in \mathcal{M}^{4,\,2\alpha}_{X,\,\beta}(M).$
  After decreasing $\delta$ if necessary, we may fix a neighbourhood $U_{\delta}$
of the solution $\psi_{0}=\varphi_{t_{0}}\in\mathcal{D}^{4,2\alpha}_{X,\beta}(M)$ such
that, for each $t$ in this interval, $\varphi_t$ is the unique solution in $U_{\delta}$.
\end{proof}

\section{Intrinsic geometry along the continuity path}\label{sec-int-path}

\subsection{The Aubin continuity path}\label{jimllfixit}

Proposition \ref{mainprop}(iv) implies that it suffices to solve equation \eqref{e:soliton} with data $F-c_{0}=O(r^{-2})$ with $g_{0}$-derivatives
for some constant $c_{0}\in\mathbb{R}$ satisfying
\begin{equation}\label{pot-Ric}
i\partial\bar{\partial}F=\rho_{\omega}+\frac{1}{2}\mathcal{L}_{X}\omega-\omega
\end{equation}
in order to construct a $T$-invariant shrinking gradient K\"ahler-Ricci soliton on $M$.
To solve this complex Monge-Amp\`ere equation, we implement the Aubin continuity path in the function spaces just introduced:
\begin{equation}\label{ast-t}
(\omega+i\partial\bar{\partial}\varphi_{t})^{n}=e^{F+\frac{X}{2}\cdot\varphi_{t}-t\varphi_{t}}\omega^{n},\qquad
\textrm{$\varphi_{t}\in\mathcal{M}^{\infty}_{X}(M)$},\qquad t\in[0,\,1].\tag{$\ast_{t}$}
\end{equation}

It is clear from the definition of our function spaces that as a result of \cite[Theorem C]{babu} (and Proposition \ref{miami} which removes the toric assumption), we have openness at $t=0$, i.e., there exists a solution 
$\varphi_{t}\in\mathcal{M}^{\infty}_{X}(M)$ for all $t\in(0,\,t_{0})$ for some $t_{0}>0$.

We can rewrite this path equivalently as the following one-parameter family of weighted complex Monge-Amp\`ere equations involving the weighted measures
in the following way:
\begin{equation*}
e^{-f_{t}}\omega_{t}^n=e^{F-t\varphi_t}e^{-f}\omega^n,\qquad
\textrm{$\varphi_{t}\in\mathcal{M}^{\infty}_{X}(M)$ },\qquad t\in[0,\,1),
\end{equation*}
where $\omega_{t}=\omega+i\partial\bar{\partial}\varphi_{t}$ and $f_{t}:=f+\frac{1}{2}X\cdot\varphi_t$ is the Hamiltonian potential of $JX$ with respect to the metric $g_{t}$
 induced by the K\"ahler form $\omega_{t}$. By applying the operator $i\partial\bar{\partial}\log$ to both sides of this equation and using \eqref{pot-Ric}, we arrive at the useful relation
\begin{equation}\label{bak-eme-cond}
\rho_{\omega_{t}}+\frac{1}{2}\mathcal{L}_{X}\omega_{t}=t\omega_{t}+(1-t)\omega,
\end{equation}
where $\rho_{\omega_{t}}$ denotes the Ricci form of $\omega_{t}$. In particular, this implies that the triple $(M,\omega_{t},X)$ satisfies the following strictly positive lower bound on its associated Bakry-\'Emery tensor, so long as $t>0$:
\begin{equation*}
\rho_{\omega_{t}}+\frac{1}{2}\mathcal{L}_{X}\omega_{t}\geq t\omega_{t}.
\end{equation*}

\subsection{Properties of the Hamiltonian potential}

The normalisation we imposed on $f$ in Proposition \ref{mainprop}(iv) induces the following normalisation of the Hamiltonian potential
$f_{t}$ of $JX$ with respect to $\omega_{t}$, in accordance with Definition \ref{moments}.
\begin{lemma}\label{lemma-drift-op-pot-fct}
$f_{t}:=f+\frac{X}{2}\cdot\varphi_{t}$ satisfies
\begin{equation*}
\Delta_{\omega_{t}}f_{t}-\frac{X}{2}\cdot f_{t}+f_{t}
=\frac{(1-t)}{2}X\cdot\varphi_{t}.
\end{equation*}
\end{lemma}

\begin{proof}
Recalling the equation
$$\log\left(\frac{\omega_{t}^{n}}{\omega^{n}}\right)=F+\frac{1}{2}X\cdot\varphi_{t}-t\varphi_{t},$$
contracting the left-hand side with $X$ yields
\begin{equation*}
\begin{split}
\frac{X}{2}\cdot\log\left(\frac{\omega_{t}^{n}}{\omega^{n}}\right)&=\frac{1}{2}\tr_{\omega_{t}}\mathcal{L}_{X}\omega_{t}
-\frac{1}{2}\tr_{\omega}\mathcal{L}_{X}\omega\\
&=\tr_{\omega_{t}}(i\partial\bar{\partial}f_{t})-\tr_{\omega}(i\partial\bar{\partial}f)\\
&=\Delta_{\omega_{t}}f_{t}-\Delta_{\omega}f.
\end{split}
\end{equation*}
Rewriting the right-hand side as
$$F+\frac{1}{2}X\cdot\varphi_{t}-t\varphi_{t}=F-f+f_{t}-t\varphi_{t},$$
we then have that
$$\frac{X}{2}\cdot\left(F+\frac{1}{2}X\cdot\varphi_{t}-t\varphi_{t}\right)=\frac{X}{2}\cdot F-\frac{X}{2}\cdot f+\frac{X}{2}\cdot f_{t}-t\left(\frac{X}{2}\cdot\varphi_{t}\right).$$
Hence
$$\Delta_{\omega_{t}}f_{t}-\Delta_{\omega}f=\frac{X}{2}\cdot F-\frac{X}{2}\cdot f+\frac{X}{2}\cdot f_{t}-t\left(\frac{X}{2}\cdot\varphi_{t}\right)$$
so that
$$\Delta_{\omega_{t}}f_{t}-\frac{X}{2}\cdot f_{t}
=\Delta_{\omega}f-\frac{X}{2}\cdot f+\frac{X}{2}\cdot F-t\left(\frac{X}{2}\cdot\varphi_{t}\right).$$
Consequently, we find that
$$\Delta_{\omega_{t}}f_{t}-\frac{X}{2}\cdot f_{t}+f_{t}
=\Delta_{\omega}f-\frac{X}{2}\cdot f+f+\frac{X}{2}\cdot F-t\left(\frac{X}{2}\cdot\varphi_{t}\right)+\frac{X}{2}\cdot\varphi_{t},$$
i.e.,
\begin{equation*}
\Delta_{\omega_{t}}f_{t}-\frac{X}{2}\cdot f_{t}+f_{t}
=\frac{(1-t)}{2}X\cdot\varphi_{t}
+\Biggl(\underbrace{\Delta_{\omega}f-\frac{X}{2}\cdot f+f+\frac{X}{2}\cdot F}_{=\,0\quad\textrm{by Proposition \ref{mainprop}(iv)}}\Biggr),
\end{equation*}
as required.
\end{proof}

From the normalisation given in Definition \ref{moments} and Proposition \ref{mainprop}(iv),
the Hamiltonian potential $u_{Y}^{(0)}$ of $Y\in\mathfrak{t}$ with respect to 
the initial metric $\omega$ satisfies $$\Delta_{\omega}u^{(0)}_{Y}+u^{(0)}_{Y}+\frac{1}{2}(JY)\cdot(f-F)=0.$$
From \eqref{bak-eme-cond} it follows that 
$$\rho_{\omega_{t}}+i\partial\bar{\partial}\left(f_{t}+(1-t)\varphi_{t}\right)=\omega_{t},$$
and accordingly, the normalisation from Definition \ref{moments} for the Hamiltonian potential $u^{(t)}_{Y}$ of $Y\in\mathfrak{t}$ with respect to $\omega_{t}$ yields
$$\Delta_{\omega_{t}}u_{Y}^{(t)}+u_{Y}^{(t)}+\frac{1}{2}(JY)\cdot(f_{t}+(1-t)\varphi_{t})=0.$$
Then since $\omega_{t}=\omega+i\partial\bar{\partial}\varphi_{t}$ and $\varphi_{t}$ is $T$-invariant, we find that
$$\frac{1}{2}(JY)\cdot\varphi_t=u_Y^{(0)}-u_Y^{(t)}.$$
This leads to the relation
\begin{equation*}
\Delta_{\omega_{t}}u_{Y}^{(t)}+\frac{1}{2}(JY)\cdot f_{t}+tu_{Y}^{(t)}=-(1-t)u_{Y}^{(0)},
\end{equation*}
which is consistent with Lemma \ref{lemma-drift-op-pot-fct} (when $Y=JX$).

\subsection{Intrinsic geometry along the continuity path}

We now establish soliton-like identities along the continuity path \eqref{ast-t}.
\begin{lemma}
Let $(\varphi_t)_{t\in[0,\,1)}$ be a solution to \eqref{ast-t}. Then
\begin{equation*}
\frac{1}{2}\RR_{g_{\varphi_t}}+\Delta_{\omega_{t}}(f_{t}+(1-t)\varphi_t)=n.
\end{equation*}
\end{lemma}

\begin{proof}
The result follows by tracing \eqref{bak-eme-cond}.
\end{proof}

We next recall the following fact that only uses the real holomorphicity of the vector field $X$.
\begin{lemma}[{\cite[Claim 7.13]{conlon33}}]\label{est-sec-der-vec-fiel}
Let $X^{1,\,0}=\frac{1}{2}(X-iJX)$ and let $g$ be the metric induced by the K\"ahler form $\omega$ and let $\psi\in C^{\infty}(M)$ be such that 
$\omega+i\partial\bar{\partial}\psi>0$. Then
$$X^{1,\,0}\cdot\left(\overline{X^{1,\,0}}\cdot \psi\right)=2i\partial\bar{\partial}\psi\left(\Re\left(X^{1,\,0}\right),\,J\Re\left(X^{1,\,0}\right)\right)
\geq -2\left|\Re\left(X^{1,\,0}\right)\right|_{g}^2.$$
In particular, if $\psi$ is $JX$-invariant,
$$2i\partial\bar{\partial}\psi(X,JX)=X\cdot X\cdot\psi\geq -2|X|^2_g.$$
\end{lemma}

The next lemma gives a non-sharp lower bound on the $X$-derivative of a K\"ahler potential lying in an adequate function space.
\begin{lemma}[{A first rough lower bound on $X\cdot\varphi$; cf.~\cite[Lemma 7.3]{conlon33}}]\label{lemma-inf-pot-fct} 
Let $\varphi\in\mathcal{M}^{2}_{X}(M)$. Then
$$\inf_M\left(f+\frac{X}{2}\cdot \varphi\right)=\min_{\{X\,=\,0\}}\left(f+\frac{X}{2}\cdot \varphi\right)=\min_Mf.$$
In particular, $\frac{X}{2}\cdot\varphi\geq -f+\min_Mf$ on $M$.
\end{lemma}

We continue by establishing a crucial upper bound on the soliton vector field measured with respect to the unknown metric $g_{t}$ induced by the K\"ahler metric $\omega_{t}$.
\begin{prop}\label{prop-upp-grad}
Let $(\varphi_t)_{t\in[0,\,1)}$ be a solution to \eqref{ast-t} such that $\varphi_t\in\mathcal{M}^{2}_{X}(M)$. There exist positive constants $C_1,\,C_2>0$ such that for all $t\in[0,\,1)$,
\begin{equation}\label{upp-grad-bd}
|X|^2_{g_{t}}\leq C_1f_{t}+C_2\qquad \text{on $M$}.
\end{equation}
In particular, there are positive constants $C_1$ and $C_2$ such that for all $t\in[0,\,1)$ and $p\in\{X=0\}$,
\begin{equation}
f_{t}(x)\leq C_1d^2_{g_{t}}(p,x)+C_2.\label{upp-pot-fct-bd-dist}
\end{equation}
Here, $d_{g_{t}}$ denotes the distance function with respect to $g_{t}$.
\end{prop}

\begin{remark}
This is reminiscent of properties shared by shrinking gradient Ricci solitons (which are not necessarily K\"ahler). There is also an analogy with Perelman's uniform bounds along the normalized K\"ahler-Ricci flow on a Fano manifold which starts from a K\"ahler metric in the first Chern class: see \cite[Proposition 2.5]{Ses-Tia}. Proposition \ref{prop-upp-grad} is the non-compact version of \cite[Lemma 6.1]{Wang-Zhu} in the compact case whose proof heavily relies on an a priori bound on the $X$-derivative of the K\"ahler potential $\varphi$.
\end{remark}

\begin{proof}[Proof of Proposition \ref{prop-upp-grad}]
By openness of the path parameter at $t=0$, it suffices to prove this proposition for any segment $[t_0,1)$ for $t_0>0$.

We begin by computing the drift Laplacian of $|X|^2_{g_{t}}$ with the help of the Bochner formula. Recall first the Bochner formula associated to the metric measure space $(M^{2n},g_{t},e^{-f_t}d\mu_{g_{t}})$ \cite[Chapter 14]{Vill-Book}: For $u\in C^{3}_{\operatorname{loc}}(M)$, it holds that
\begin{equation*}
\Delta_{g_{t},\,X}|\nabla^{g_t}u|^2_{g_{t}}=2|\nabla^{g_{t},2}u|^2_{g_{t}}
+2\left(\Ric(g_{t})+\frac{1}{2}\mathcal{L}_X(g_{t})\right)(\nabla^{g_t}u,\nabla^{g_t}u)+2\left\langle\nabla^{g_{t}}\Delta_{g_{t},\,X}u,\nabla^{g_{t}}u\right\rangle_{g_{t}}.
\end{equation*}
Applying this to $u:=f_{t}$ and using the fact that $X=\nabla^{g_{t}}f_{t}$, we therefore have that
\begin{equation*}
\begin{split}
\Delta_{g_{t},\,X}|X|^2_{g_{t}}&=2|\nabla^{g_{t},2}f_{t}|^2_{g_{t}}+2\left(\Ric(g_{t})+\frac{1}{2}\mathcal{L}_X(g_{t})\right)(X,X)+2\left\langle\nabla^{g_{t}}\Delta_{g_{t},\,X}f_{t},\nabla^{g_{t}}f_{t}\right\rangle_{g_{t}}\\
&=2|\nabla^{g_{t},2}f_{t}|^2_{g_{t}}+2g_{t}(X,X)-2(1-t)i\partial\bar{\partial}\varphi(X,JX)+2\left\langle\nabla^{g_{t}}\Delta_{g_{t},\,X}f_{t},\nabla^{g_{t}}f_{t}\right\rangle_{g_{t}}\\
&=2|\nabla^{g_{t},2}f_{t}|^2_{g_{t}}+2g_{t}(X,X)-(1-t)X\cdot X\cdot\varphi+2\left\langle\nabla^{g_{t}}\left((1-t)X\cdot\varphi-2f_{t}\right),\nabla^{g_{t}}f_{t}\right\rangle_{g_{t}}\\
&=2|\nabla^{g_{t},2}f_{t}|^2_{g_{t}}-2|X|^2_{g_{t}}+(1-t)X\cdot X\cdot\varphi.
\end{split}
\end{equation*}
Here we have made use of \eqref{bak-eme-cond} in the second line, Lemma \ref{lemma-drift-op-pot-fct} in the third line, and the fact that $2i\partial\bar{\partial}\varphi(X,JX)=X\cdot X\cdot\varphi$ by Lemma \ref{est-sec-der-vec-fiel} in the final line. By the Cauchy-Schwarz inequality, $|\nabla^{g_{t},2}f_{t}|^2_{g_{t}}\geq \frac{1}{2n}|\Delta_{g_{t}}f_{t}|^2$ pointwise on $M$, where $n:=\dim_{\C}M$. In particular, by inserting Lemma \ref{lemma-drift-op-pot-fct} into this inequality, one obtains
\begin{equation*}
\begin{split}
\Delta_{g_{t},\,X}|X|^2_{g_{t}}&\geq \frac{1}{n}\left||X|^2_{g_{t}}-2f_{t}+(1-t)X\cdot\varphi\right|^2-2|X|^2_{g_{t}}+(1-t)X\cdot X\cdot\varphi.
\end{split}
\end{equation*}

Consider the function $|X|^2_{g_{t}}-Cf_{t}$, where $C$ is a positive constant to be defined later. Then thanks to Lemma \ref{lemma-drift-op-pot-fct}, we have that
\begin{equation}
\begin{split}\label{max-ppe-tricky}
\Delta_{g_{t},\,X}\left(|X|^2_{g_{t}}-Cf_{t}\right)&\geq \frac{1}{n}\left||X|^2_{g_{t}}-2f_{t}+(1-t)X\cdot\varphi\right|^2-2\left(|X|^2_{g_{t}}-Cf_{t}\right)+(1-t)X\cdot X\cdot\varphi\\
&\qquad-C(1-t)X\cdot \varphi\\
&=\frac{1}{n}\left||X|^2_{g_{t}}-2f_{t}+(1-t)X\cdot\varphi\right|^2-2\left(|X|^2_{g_{t}}-2f_{t}+(1-t)X\cdot\varphi\right)\\
&\qquad +(C-2)(2f_{t}-(1-t)X\cdot\varphi)+(1-t)X\cdot X\cdot\varphi.
\end{split}
\end{equation}

Assume that $C>2$ so that the function $|X|^2_{g_{t}}-Cf_{t}$ tends to $-\infty$ at infinity. This is possible by virtue of the
fact that $\varphi_{t}\in\mathcal{M}^{2}_{X}(M)$. Then this function attains a maximum on $M$ at some point $x_0\in M$. Define two real numbers $a$ and $b$ by
\begin{equation*}
a:=\left[|X|^2_{g_{t}}-2f_{t}+(1-t)X\cdot\varphi\right](x_0),\qquad \frac{b}{n}:=\left[(C-2)(2f_{t}-(1-t)X\cdot\varphi)+(1-t)X\cdot X\cdot\varphi\right](x_0).
\end{equation*}
The maximum principle applied to \eqref{max-ppe-tricky} gives us that
\begin{equation}\label{alix2}
\begin{split}
0\geq |a|^2-2n a+b=(a-n)^2+b-n^2\geq b-n^2,
\end{split}
\end{equation}
i.e., $b\leq n^{2}$. Now, by the definition of $b$, Lemma \ref{est-sec-der-vec-fiel}, and the fact that $2f-|X|^2_g\geq -C(n)$ on $M$ thanks to Proposition \ref{mainprop}(iv), we see that
\begin{equation*}
\begin{split}
n\geq \frac{b}{n}&=\left[(C-2)\left(2f+tX\cdot\varphi\right)+(1-t)X\cdot X\cdot\varphi\right](x_0)\\
&\geq\left[(2(C-2)-4(1-t))f+t(C-2)X\cdot\varphi-C(n)\right](x_0).
\end{split}
\end{equation*}
In particular, if $C:=2+2(1-t)+\delta$ for some $\delta>0$, then $t\left(X\cdot\varphi\right)(x_0)$ is uniformly bounded from above for any $t\in[0,\,1)$ by a constant that only depends on $\delta$, as $f$ is bounded from below by Proposition \ref{mainprop}(iv).

We claim that $(1-t)\left(X\cdot\varphi\right)(x_{0})$ is uniformly bounded from below if $\delta>0$ is chosen appropriately. Indeed, by Lemma \ref{est-sec-der-vec-fiel} and the very definition of $b$, we have from our choice of $C$ that
\begin{equation}\label{alix}
\begin{split}
n\geq \frac{b}{n}&\geq \left[(C-2)\left(2f_{t}-(1-t)X\cdot\varphi\right)+(1-t)X\cdot X\cdot\varphi\right](x_{0})\\
&\geq\left[(C-2)\left(2f_{t}-(1-t)X\cdot\varphi\right)-4(1-t)f-C(n)\right](x_0)\\
&=\left[(C-2)\left(2f_{t}-(1-t)X\cdot\varphi\right)-4(1-t)f_{t}+4\left(\frac{1-t}{2}\right)X\cdot\varphi-C(n)\right](x_0)\\
&=\left[(2(C-2)-4(1-t))f_{t}-\left((C-2)-2\right)(1-t)X\cdot\varphi-C(n)\right](x_0)\\
&=\left[2\delta f_{t}-\left(\delta-2t\right)(1-t)X\cdot\varphi-C(n)\right](x_0).
\end{split}
\end{equation}
If $\delta>2$, then since $f_{t}$ is uniformly bounded from below by Lemma \ref{lemma-inf-pot-fct}, we see that $(1-t)\left(X\cdot\varphi\right)(x_{0})$ is uniformly bounded from below as well. With the uniform upper bound on $t\left(X\cdot\varphi\right)(x_{0})$ already achieved, we see in addition from \eqref{alix} that $b$ is uniformly bounded from below on any segment $[t_{0},\,1)$ with $t_0>0$. Finally, we also see from this that $f_{t}(x_0)$ is uniformly bounded from above on any segment $[t_{0},\,1)$ with $t_0>0$.
However, we will not use this fact.

In sum, we have demonstrated that for $\delta>2$ and $t_0>0$, there exists $C_{\delta,\,t_0}>0$ such that for all $t\in[t_0,\,1)$,
\begin{equation}
(1-t)\left(X\cdot\varphi\right)(x_0)\geq -C_{\delta,\,t_0},\qquad t\left(X\cdot\varphi\right)(x_0)\leq C_{\delta,\,t_0},\qquad |b|\leq C_{\delta,\,t_0}.\label{gimme-more-bds}
\end{equation}
We are now in a position to conclude by observing that for all $t\in[t_0,1)$,
\begin{equation*}
\begin{split}
\max_M\left(|X|^2_{g_{t}}-Cf_{t}\right)&=\left[|X|^2_{g_{t}}-Cf_{t}\right](x_0)\\
&=\left[a-(C-2)f_{t}-(1-t)X\cdot\varphi\right](x_0)\\
&\leq \left[n+\sqrt{n^2-b}-(C-2)f_{t}-(1-t)X\cdot\varphi\right](x_0)\\
&\leq \left[C_{\delta,\,t_0}-(C-2)f_{t}-(1-t)X\cdot\varphi\right](x_0)\\
&\leq C_{\delta,\,t_0},
\end{split}
\end{equation*}
where $C_{\delta,\,t_0}$ is a positive constant that may vary from line to line. Here we have used \eqref{alix2} in the third line,
\eqref{gimme-more-bds} in the fourth, and Lemma \ref{lemma-inf-pot-fct} in the last line.

The proof of \eqref{upp-pot-fct-bd-dist} is now almost immediate: Thanks to \eqref{upp-grad-bd}, the function $\sqrt{f_{t}+C_2}$ is $C_1$-Lipschitz with respect to the metric $g_{t}$ for some uniform positive constants $C_1,\,C_2>0$. In particular, $$\sqrt{f_{t}(x)+C_2}\leq \sqrt{f_{t}(y)+C_2}+C_1d_{g_{t}}(x,\,y)\qquad\textrm{for all $x,y\in M$}.$$
If $y$ is chosen to lie in $\{X=0\}$, then $f_{t}(y)=f(y)\leq C$ for some positive constant uniform in the parameter $t\in[0,\,1)$, as the set $\{X=0\}$ is compact by construction.
\end{proof}

\begin{prop}\label{prop-inf-low-bd-pot-fct}
Let $(\varphi_t)_{t\in[0,1)}$ be a solution to \eqref{ast-t} such that $\varphi_t\in\mathcal{M}^{2}_{X}(M)$.
There exists $C>0$ such that for all $t\in[0,\,1)$ and $p\in\{X=0\}$,
\begin{equation}
f_{t}(x)\geq Ct^2\left(d_{g_{\varphi_t}}(p,\,x)-C\right)_+^2-C,\qquad x\in M.\label{lovely-inf-bd-pot-fct}
\end{equation}
In particular, there exists $R_0>0$ such that if $t\in(0,1)$, then $\{X=0\}\subset B_{g_{\varphi_t}}\left(p,\,\frac{R_0}{t}\right)$.
\end{prop}

\begin{proof}
We proceed as in \cite{caoo} and \cite{Has-Mull}.

Let $p\in\{X=0\}$ and $x\in M$ be such that $d_{g_{t}}(p,x)>2$ (otherwise there is nothing to prove as $f_{t}$ is uniformly
bounded from below on $M$ thanks to Lemma \ref{lemma-inf-pot-fct}). Consider a minimising geodesic $\gamma$ between the points $p$ and $x$ defined on $[0,\,d_{g_{t}}(p,x)]$ and recall the second variation along $\gamma$:
\begin{equation*}
\int_0^{d_{g_{t}}(p,x)}\Ric(g_{t})(\dot{\gamma},\dot{\gamma})\phi^2\,ds\leq (2n-1)\int_0^{d_{g_{t}}(p,x)}\left(\frac{d\phi}{ds}\right)^2\,ds,
\end{equation*}
for any compactly supported Lipschitz function $\phi$ on $[0,d_{g_{t}}(p,x)]$.  Define the following test function:
\begin{equation*}
\phi(s):=\left\{
\begin{split}
&s,\quad s\in[0,1],\\
&1,\quad s\in[1,d_{g_{t}}(p,x)-1],\\
&d_{g_{t}}(p,x)-s,\quad s\in[d_{g_{t}}(p,x)-1,d_{g_{t}}(p,x)].
\end{split}
\right.
\end{equation*}
Now, by the property of the path \eqref{bak-eme-cond}, we know that $\Ric(g_{t})+\frac{1}{2}\mathcal{L}_Xg_{t}\geq tg_{t}$.
In particular, we have that
\begin{equation*}
\begin{split}
t \left(d_{g_{t}}(p,x)-\frac{4}{3}\right)&=t\int_0^{d_{g_{t}}(p,\,x)}g_{t}(\dot{\gamma},\,\dot{\gamma})\phi^{2}\,ds\\
&\leq\int_0^{d_{g_{t}}(p,\,x)}\left(\Ric(g_{t})+\frac{1}{2}\mathcal{L}_{X}g_{t}\right)(\dot{\gamma},\dot{\gamma})\phi^2\,ds\\
&\leq (2n-1)\int_0^{d_{g_{t}}(p,x)}\left(\frac{d\phi}{ds}\right)^2\,ds+\int_0^{d_{g_{t}}(p,x)}\frac{d^2 f_{t}(\gamma)}{ds^2}\phi^2\,ds\\
&\leq 4n-2+\sup_{s\in[0,1]}|\nabla^{g_{t}}f_{t}|_{g_{t}}(\gamma(s))+\sup_{s\in[d_{g_{t}}(p,x)-1,d_{g_{t}}(p,x)]}|\nabla^{g_{t}}f_{t}|_{g_{t}}(\gamma(s))\\
&\leq 4n-2+C\sup_{s\in[0,1]}\sqrt{f_{t}(\gamma(s))+C}+C\sup_{s\in[d_{g_{t}}(p,x)-1,d_{g_{t}}(p,x)]}\sqrt{f_{t}(\gamma(s))+C}\\
&\leq C\sqrt{f_{t}(p)+C}+C\sqrt{f_{t}(x)+C}+C\\
&\leq C\sqrt{f_{t}(x)+C}+C,
\end{split}
\end{equation*}
where $C$ is a positive constant that may vary from line to line.
Here we have used integration by parts in the fourth line and \eqref{upp-grad-bd} in the fifth line, together with the fact that $\sqrt{f_{t}+C}$ is $C$-Lipschitz thanks to
the uniform bound on $|\nabla^{g_{t}}\left(\sqrt{f_{t}+C}\right)|_{g_{t}}$ given by Proposition \ref{prop-upp-grad}. We use the fact that $p\in\{X=0\}$ in the last line.

In summary, we have shown that there exists $C>0$ such that for all $t\in[0,\,1)$ and for any point $x\in M$,
\begin{equation*}
C\sqrt{f_{t}(x)+C}\geq t d_{g_{t}}(p,\,x)-C.
\end{equation*}
This proves the expected result. Now that we have \eqref{lovely-inf-bd-pot-fct}, observe that if $p\in\{X=0\}$, then $f_{t}(p)=f(p)\leq C$ for some positive constant $C$ independent of the parameter $t\in[0,1)$, because $\{X=0\}$ is compact by assumption. The desired inclusion follows.
\end{proof}

\begin{lemma}[Bounds on volumes of balls]\label{unif-low-bds-lemma}
Let $(\varphi_t)_{t\in[0,1)}$ be a solution to \eqref{ast-t} such that $\varphi_t\in \mathcal{M}^{2}_{X}(M)$. Then for $R>1$ and $p\in\{X=0\}$, there exists a positive constant $v_R$ such that for all $t\in[0,1)$,
\begin{equation*}
\operatorname{vol}_{g_{t}}B_{g_{t}}(x,\delta)\geq v_R\delta^{2n},\quad \forall\,\delta\in(0,1],
\end{equation*}
for any ball $B_{g_{t}}(x,1)$ compactly contained in $B_{g_{t}}(p,R)$.
\end{lemma}

\begin{proof}
By openness of the path parameter at $t=0$, we can assume that $t\in[t_0,1)$ for some $t_0\in(0,1)$. The proof of this lemma follows along the lines of the non-collapsing property of shrinking gradient Ricci solitons with a lower bound on the entropy; see for instance \cite[Lemma $2.3$]{Has-Mull}. However, a key difference in our setting is that the scalar curvature is not locally uniformly bounded
in the corresponding part of their proof, an observation that prevents us from using Perelman's entropy.

If $R>1$ is fixed, $p\in\{X=0\}$, and $x\in M$ is such that $B_{g_{t}}(x,\,1)$ is compactly contained in $B_{g_{t}}(p,R)$, the volume comparison for the Bakry-\'Emery tensor \cite[Theorem 1.2]{Wei-Wylie} reduces the problem to proving the desired non-collapsing property at a fixed scale, say $1$. Indeed, this theorem states that for $\delta\in(0,1)$, we have the bound
\begin{equation*}
\delta^{-2n}\vol_{g_{t}}B_{g_{t}}(x,\delta)\geq e^{-a+\inf_{B_{g_{t}}(x,1)}f_t-\sup_{B_{g_{t}}(x,1)}f_t}\vol_{g_{t}}B_{g_{t}}(x,1),
\end{equation*}
where $a:=\sup_{B_{g_{t}}(x,1)}|\nabla^{g_{t}}f_t|_{g_{t}}$. Thus, thanks to the uniform bounds on $f_t$ and on its gradient in $B_{g_{t}}(p,R)$ already derived in Proposition \ref{prop-upp-grad}, we see that the non-collapsing at all scales follows from that for a fixed scale.

For the remainder of the proof, we add a constant to $f_t$ so that $\int_{M}e^{-f_t}d\mu_{g_t}=1$. By Lemma \ref{lemma-preserved-int}(i), this constant is independent of $t$. Now, since $(M^{2n},g_{t},e^{-f_t}d\mu_{g_{t}})$ satisfies $\Ric(g_{t})+\nabla^{g_{t},2}f_t\geq tg_{t}$, $(M^{2n},g_{t},e^{-f_t})$ defines a $\operatorname{CD}(t,\infty)$ space. As a result, Bakry-\'Emery's theorem (see for example \cite[Theorem 21.2]{Vill-Book}) gives us that
\begin{equation*}
\int_Mu^2\log(u^2)\,e^{-f_t}d\mu_{g_{t}}-\left(\int_M u^2\,e^{-f_t}d\mu_{g_{t}}\right)\log\left(\int_Mu^2\,e^{-f_t}d\mu_{g_{t}}\right)\leq \frac{2}{t}\int_M|\nabla^{g_{t}}u|_{g_{t}}^2\,e^{-f_t}d\mu_{g_{t}}
\end{equation*}
for all Lipschitz functions $u$ on $M$. In particular, set $u:=\varphi \,e^{\frac{f_t}{2}}$, where $\varphi$ is a Lipschitz function with compact support such that $u$ has unit $L^2$-norm with respect to the weighted measure $e^{-f_t}d\mu_{g_{t}}$. Then the middle term vanishes and we have that
 \begin{equation}
 \begin{split}\label{lovely-log-inequ}
\int_M\varphi^2\left(\log(\varphi^2)+f_t\right)\,d\mu_{g_{t}}&\leq \frac{2}{t} \int_M\left|\nabla^{g_{t}}\varphi +\frac{1}{2}\varphi\nabla^{g_{t}}f_t\right|_{g_{t}}^2\,d\mu_{g_{t}}\\
&\leq \frac{C}{t}\int_M\left(\left|\nabla^{g_{t}}\varphi\right|_{g_{t}}^2 +\varphi^2\left|\nabla^{g_{t}}f_t\right|_{g_{t}}^2\right)\,d\mu_{g_{t}},
\end{split}
\end{equation}
for some universal constant $C$. Here, the Cauchy-Schwarz inequality has been used in the last line.

Next let $\varphi_x(y):=c_x^{-1}\eta(d_{g_{t}}(x,y))$, where $\eta$ is a cutoff function with values in $[0,\,1]$ such that $\eta=1$ on $\left[0,\frac{1}{2}\right]$, $\eta=0$ on $[1,\infty)$,
the gradient of $\eta$ is bounded, and $c_x=c(t,x)$ is a positive constant ensuring that $\varphi_x$ has $L^2$-norm equal to $1$ with respect to the unweighted measure $d\mu_{g_t}$, i.e., $\int_M\varphi_x^2\,d\mu_{g_{t}}=1$. We first estimate $c_x$ in terms of $\vol_{g_{t}}B_{g_{t}}(x,1)$. We have
\begin{equation*}
\vol_{g_{t}}B_{g_{t}}\left(x,\,\frac{1}{2}\right)
\leq\underbrace{\int_M\eta^2(d_{g_{t}}(x,y))\,d\mu_{g_{t}}(y)}_{=\,c_x^2}\leq \vol_{g_{t}}B_{g_{t}}(x,\,1).
\end{equation*}
Now, the volume comparison for the Bakry-\'Emery tensor \cite[Theorem 1.2]{Wei-Wylie} gives us a constant $C=C(n,p,R)>0$ such that
\begin{equation*}
\vol_{g_{t}}B_{g_{t}}\left(x,\,\frac{1}{2}\right)\geq e^{-C}\vol_{g_{t}}B_{g_{t}}(x,\,1),
\end{equation*}
thanks to the uniform bounds on $f_t$ and its gradient on $B_{g_{t}}(p,\,R)$ given by Proposition \ref{prop-upp-grad}. Thus,
\begin{equation}\label{vol-c-link}
e^{-C}\vol_{g_{t}}B_{g_{t}}(x,1)
\leq c_x^2\leq \vol_{g_{t}}B_{g_{t}}(x,1).
\end{equation}

We wish to apply \eqref{lovely-log-inequ} to $\varphi_x$. With this in mind, we first estimate the right-hand side of this inequality as follows:
\begin{equation}
\begin{split}\label{first-log}
\frac{C}{t}\int_M\left(\left|\nabla^{g_{t}}\varphi_x\right|_{g_{t}}^2 +\varphi_x^2\left|\nabla^{g_{t}}f_t\right|_{g_{t}}^2\right)\,d\mu_{g_{t}}&\leq \frac{C}{t_0}\int_M\left|\nabla^{g_{t}}\varphi_x\right|_{g_{t}}^2\,d\mu_{g_{t}}+C\\
&\leq \frac{C}{t_0 c_{x}^{2}}\vol_{g_{t}}B_{g_{t}}(x,\,1)+C\\
&\leq C,
\end{split}
\end{equation}
where $C$ is a positive constant depending on $R$ but uniform on $x$ and $t$ that may vary from line to line.
Here we have used the uniform bound on the gradient of $f_t$ on $B_{g_{t}}(p,\,R)$ given by Proposition \ref{prop-upp-grad} and the fact that the $L^{2}$-norm of $\varphi_x$ is equal to $1$ in the first line, the boundedness of the gradient of $\eta$ in the second line, and \eqref{vol-c-link} in the last line.
A similar argument shows that
\begin{equation}\label{alix3}
\int_M\varphi^2_xf_t\,d\mu_{g_{t}}\geq -C
\end{equation}
for some $C>0$ (that can actually be chosen independent of $R$ because $f_t$ is uniformly bounded from below).

Finally, Jensen's inequality on $B_{g_t}(x,1)$ and the probability measure $\varphi_x^2\,d\mu_{g_t}$ with support in $B_{g_t}(x,1)$ give us that
\begin{equation}
\label{snd-log}
-\int_{B_{g_t}(x,1)}\varphi_x^2\log(\varphi_x^2)\,d\mu_{g_t}\leq \log\vol_{g_t}(B_{g_t}(x,1)).
\end{equation}
One now completes the proof of the lemma by inserting the bounds from \eqref{first-log}, \eqref{alix3}, and \eqref{snd-log} back into \eqref{lovely-log-inequ}.
\end{proof}

Thanks to Lemma \ref{unif-low-bds-lemma}, we now have the following uniform local Sobolev inequality. The proof is verbatim that of \cite[Lemma 3.2]{Has-Mull}.
\begin{prop}[Uniform local Sobolev inequalities]\label{prop-loc-sob-unif-inequ}
Let $(\varphi_t)_{t\in[0,\,1)}$ be a solution to \eqref{ast-t} such that $\varphi_t\in \mathcal{M}^{2}_{X}(M)$. Then for $R>1$ and $p\in\{X=0\}$, there exist positive constants $\delta_{R}\in(0,1)$ and $C_S(R)$ such that for all $t\in[0,\,1)$,
\begin{equation*}
\|\psi\|_{L^{\frac{2n}{n-1}}(d\mu_{g_{t}})}\leq C_S(R)\|\nabla^{g_{t}}\psi\|_{L^2(d\mu_{g_{t}})},\quad \forall\,\psi\in C_c^{\infty}(B_{g_{t}}(x,\delta)),\quad \delta\in(0,\delta_R],
\end{equation*}
for any ball $B_{g_{t}}(x,1)$ compactly contained in $B_{g_{t}}(p,R)$.
\end{prop}

\section{Functionals and their properties along the Aubin continuity path}\label{ding}

\subsection{Aubin-Tian-Zhu’s functionals}

We introduce two functionals that have been defined and used by
Aubin \cite{Aub-red-Cas-Pos}, Bando and Mabuchi \cite{Ban-Mab-Uni}, and Tian \cite[Chapter $6$]{Tian-Can-Met-Boo}
in the study of Fano manifolds, and by Tian and Zhu \cite{Tian-Zhu-I} in the study of shrinking gradient K\"ahler-Ricci solitons
on compact K\"ahler manifolds. First, a remark regarding notation: If $(M^n,\,\sigma,\,e^{-h})$ is a smooth $n$-dimensional K\"ahler manifold endowed with a function $h$ on $M$ such that $\int_{M}e^{-h}
\sigma^n<+\infty$,
for any integrable function $u$ on $M$, then we define $$\fint_Mu\,e^{-h}\sigma^n:=\frac{1}{\int_Me^{-h}\sigma^n}\int_Mu\,e^{-h}\sigma^n.$$
\noindent Now we can state:
\begin{definition}\label{dingwing}
Let $(\psi_s)_{0\,\leq\, s\,\leq\, 1}\subseteq\mathcal{M}^{2}_{X}(M)$ be a $C^1$-path in the sense of Definition \ref{defn-C1-path} of smooth functions from $\psi_{0}=0$ to $\psi_{1}=\psi$.
We define the following two generalised weighted energies:
\begin{equation*}
\begin{split}
I_{\omega,\,X}(\psi)&:=\fint_M\psi\left(e^{-f}\omega^n-e^{-f-\frac{X}{2}\cdot\psi}\omega_{\psi}^n\right),\\
J_{\omega,\,X}(\psi)&:=\int_0^1\fint_M\dot{\psi_s}\left(e^{-f}\omega^n-e^{-f-\frac{X}{2}\cdot\psi_s}\omega_{\psi_s}^n\right)\wedge ds.
\end{split}
\end{equation*}
\end{definition}
The fact that the above functionals are well-defined (i.e., finite) is by virtue of the definition of the function space $\mathcal{M}^{2}_{X}(M)$ on which they are defined.
As a consequence of Lemma \ref{lemma-preserved-int}, we have that

\begin{corollary}\label{coro-easy-first-int-id}
For $t\in[0,\,1)$, let $\varphi_t\in\mathcal{M}^{2}_{X}(M)$ be a solution to \eqref{ast-t}
such that $(\varphi_t)_{t\in[0,\,1)}\subset\mathcal{M}^{2}_{X}(M)$ forms a $C^{1}$-path in the sense of Definition \ref{defn-C1-path} of smooth functions. Then for all $t\in(0,\,1)$,
\begin{equation}\label{first-int-id}
\int_M\dot{\varphi}_t\,e^{-f_{t}}\omega_{t}^n=-\frac{1}{t}\int_M\varphi_t\,e^{-f_{t}}\omega_{t}^n.
\end{equation}
\end{corollary}

\begin{proof}
Applying Lemma \ref{lemma-preserved-int} to $G\equiv 1$, we see that
\begin{equation*}
\begin{split}
0&=\frac{d}{dt}\left(\int_M\,e^{-f_{t}}\omega_{t}^n\right)=\frac{d}{dt}\left(\int_M\,e^{F-t\varphi_t}\,e^{-f}\omega^n\right)=-\int_M\left(\varphi_t+t\dot{\varphi}_t\right)\,e^{-f_{t}}\omega_{t}^n,
\end{split}
\end{equation*}
where we have used the fact that $\varphi_t$ is a solution to \eqref{ast-t} in the third equality. This proves \eqref{first-int-id}.
Since the path is $C^{1}$, the dominated convergence theorem justifies switching the derivative and integral.
\end{proof}

The next result establishes bounds on two weighted averages of a solution to \eqref{ast-t} for $t\in(0,\,1)$.

\begin{lemma}\label{lemma-easy-int-bds}
For $t\in[0,\,1)$, let $\varphi_t\in\mathcal{M}^{2}_{X}(M)$ be a solution to \eqref{ast-t} with $F$ bounded on $M$. Then for $t>0$,
\begin{equation*}
\fint_M \varphi_t\,e^{-f}\omega^n\geq \frac{1}{t}\inf_MF\qquad\textrm{and}\qquad\fint_M \varphi_t\,e^{-f_{t}}\omega_{t}^n\leq\frac{1}{t} \sup_MF.
\end{equation*}
\end{lemma}

\begin{proof}
By the arithmetic-geometric inequality and the fact that $\varphi_t$, $t\in[0,\,1)$, is a smooth solution to \eqref{ast-t}, we know that
\begin{equation}\label{fantastic}
\left(\Delta_{\omega}-\frac{1}{2}X\cdot\right)\varphi_t+t\varphi_t\geq F\qquad\textrm{and}\qquad \left(\Delta_{\omega_{t}}-\frac{1}{2}X\cdot\right)\varphi_t+t\varphi_t\leq F\qquad\textrm{on $M$}.
\end{equation}
The lemma follows by integrating by parts the two previous differential inequalities.
\end{proof}

Recall the following fact proved by Tian and Zhu \cite{Tian-Zhu-I} in the compact case. Their proof extends with minor modifications to the non-compact case; see for
instance the proof of \cite[Theorem 7.5]{conlon33}.

\begin{theorem}\label{main-thm-I-J}
Let $t\in[0,\,1)$. The quantities $I_{\omega,\,X}(\psi)$ and $J_{\omega,\,X}(\psi)$ are well-defined for $\psi\in\mathcal{M}^{2}_{X}(M)$.
Moreover, $J_{\omega,\,X}(\psi)$ does not depend on the choice of $C^1$-path $(\psi_s)_{0\,\leq\, s\,\leq\, 1}$
from $\psi_{0}=0$ to $\psi_{1}=\psi$ in the sense of Definition \ref{defn-C1-path}, hence defines a functional on $\mathcal{M}^{2}_{X}(M)$.
Finally, the first variation of the difference $(I_{\omega,\,X}-J_{\omega,\,X})$ is given by
\begin{equation*}
\frac{d}{ds}\left(I_{\omega,\,X}-J_{\omega,\,X}\right)(\psi_s)=-\fint_M\psi_s\left(\Delta_{\omega_{s}}\dot{\psi}_{s}-\frac{X}{2}\cdot\dot{\psi}_{s}\right)\,e^{-f_{s}}\omega_{s}^n,
\end{equation*}
where $f_{s}:=f+\frac{X}{2}\cdot\psi_s$ is the potential function associated to $X$ with respect to $\omega_{s}:=\omega+i\partial\bar{\partial}\psi_{s}$ and where
$(\psi_s)_{0\,\leq\, s\,\leq\, 1}\subset \mathcal{M}^{2}_{X}(M)$ is any $C^{1}$-path of smooth functions from $\psi_{0}=0$
to $\psi_{1}=\psi$ in the sense of Definition \ref{defn-C1-path}.
\end{theorem}

\subsection{The Ding functional}

We define the so-called Ding functional on $\mathcal{M}^{2}_{X}(M)$.
\begin{definition}\label{dingg}
We define the Ding functional $\mathcal{D}_{\omega,\,X}$ on $\mathcal{M}^{2}_{X}(M)$ by
\begin{equation*}
\mathcal{D}_{\omega,\,X}(\psi):=J_{\omega,\,X}(\psi)-\fint_M\psi\,e^{-f}\omega^n-\log\left(\fint_Me^{F-\psi}\,e^{-f}\omega^n\right),
\end{equation*}
where $$i\partial\bar{\partial}F=\rho_{\omega}+\frac{1}{2}\mathcal{L}_{X}\omega-\omega.$$
\end{definition}

Note that since any $T$-invariant pluriharmonic function on $M$ is constant \cite[Lemma 2.4(ii)]{conlon33} and since the Ding functional 
is invariant under the addition of a constant, it really is a functional on K\"ahler metrics in our setting.
The critical points of $\mathcal{D}_{\omega,X}$ are precisely shrinking gradient K\"ahler-Ricci solitons with soliton vector field $X$.

\begin{corollary}\label{coro-ding-fct-bounded-from-above}
Let $(\varphi_t)_{t\in[0,\,1)}\subseteq\mathcal{M}^{2}_{X}(M)$ be a $C^1$-path in the sense of Definition \ref{defn-C1-path} of smooth functions such that for each $t\in[0,1)$, $\varphi_t$ is a solution to \eqref{ast-t} with data $F$ bounded on $M$.
Then the Ding functional along $(\varphi_t)_{t\in[0,\,1)}$ is bounded from above, i.e., there exists a positive constant $C$ such that for all $t\in[0,\,1)$, $\mathcal{D}_{\omega,\,X}(\varphi_t)\leq C$.
\end{corollary}

\begin{proof}
We follow and adapt \cite[Chapter $6$]{Tian-Can-Met-Boo}; see also \cite[Proposition 1.1]{ctz}.
It suffices to prove that the Ding functional is bounded from above along the path
$(\varphi_t)_{t\in[\delta,1)}$ for some fixed $\delta\in(0,\,1)$.

To this end, observe first that on differentiating \eqref{ast-t} along the parameter $t$, we find that
\begin{equation}\label{barbie}
\Delta_{\omega_{t},\,X}\dot{\varphi}_{t}:=\Delta_{\omega_{t}}\dot{\varphi}_{t}-\frac{X}{2}\cdot\dot{\varphi}_{t}=-\left(\varphi_t+t\dot{\varphi}_{t}\right),
\end{equation}
and so on one hand, using Theorem \ref{main-thm-I-J} and \eqref{ast-t}, we have that
\begin{equation*}
\begin{split}
\frac{d}{dt}\left(I_{\omega,\,X}-J_{\omega,\,X}\right)(\varphi_t)&=-\fint_M\varphi_t\left(\Delta_{\omega_{t}}\dot{\varphi}_{t}-\frac{X}{2}\cdot\dot{\varphi}_{t}\right)\,e^{-f_{t}}\omega_{t}^n\\
&=\fint_M\varphi_t\left(\varphi_t+t\dot{\varphi}_{t}\right)\,e^{-f_{t}}\omega_{t}^n\\
&=\fint_M\varphi_t\left(\varphi_t+t\dot{\varphi}_{t}\right)\,e^{F-t\varphi_t}\,e^{-f}\omega^n\\
&=\frac{d}{dt}\left(\fint_M(-\varphi_t) e^{F-t\varphi_t}\,e^{-f}\omega^n\right)+\fint_M\dot{\varphi}_{t}\,e^{F-t\varphi_t}\,e^{-f}\omega^n\\
&=\frac{d}{dt}\left(\fint_M(-\varphi_t)\,e^{-f_{t}}\omega_{t}^n\right)+\fint_M\dot{\varphi}_{t}\,e^{-f_{t}}\omega_{t}^n\\
&=\frac{d}{dt}\left(\fint_M(-\varphi_t)\,e^{-f_{t}}\omega_{t}^n\right)-\frac{1}{t}\fint_M\varphi_t\,e^{-f_{t}}\omega_{t}^n.
\end{split}
\end{equation*}
Here, we have used Corollary \ref{coro-easy-first-int-id} in the last line. In particular, using integration by parts, it follows that
\begin{equation}\label{identif-part-Ding-I-J}
t\left(J_{\omega,\,X}(\varphi_t)-\fint_M\varphi_t\,e^{-f}\omega^n\right)=-\int_0^t\left(I_{\omega,\,X}-J_{\omega,\,X}\right)(\varphi_s)\,ds.
\end{equation}

On the other hand, the function $t\in[0,\,1)\rightarrow \left(I_{\omega,\,X}-J_{\omega,\,X}\right)(\varphi_t)\in\R$ is non-decreasing.
Indeed, from \eqref{barbie} we see that $\Delta_{\omega_{t},\,X}\dot{\varphi}_{t}+t\dot{\varphi}_{t}=-\varphi_t$ for all $t\in[0,\,1)$. Theorem \ref{main-thm-I-J} then gives us that
\begin{equation}
\begin{split}\label{sec-serie-int-der-I-J}
\frac{d}{dt}\left(I_{\omega,\,X}-J_{\omega,\,X}\right)(\varphi_t)&=-\fint_M\varphi_t\left(\Delta_{\omega_{t}}\dot{\varphi}_{t}-\frac{X}{2}\cdot\dot{\varphi}_{t}\right)\,e^{-f_{t}}\omega_{t}^n\\
&=\fint_M\left(\Delta_{\omega_{t},\,X}\dot{\varphi}_{t}+t\dot{\varphi}_{t}\right)\Delta_{\omega_{t},\,X}\dot{\varphi}_{t}\,e^{-f_{t}}\omega_{t}^n.
\end{split}
\end{equation}
By Proposition \ref{prop-bd-below-spec}, we have a weighted $L^2$-decomposition of $\dot{\varphi}_{t}$ which takes the form
$\dot{\varphi}_{t}=\sum_{k\geq 0}c_k(\dot{\varphi}_{t})\Psi^t_k$ for $\Psi^t_0$ a (normalized) non-zero constant and $\Delta_{\omega_{t},\,X}\Psi^t_k=-\lambda_k^t\Psi^t_k$ for all $k\geq 0$ where $(\Psi^t_k)_{k\,\geq \,0}$ is a Hilbert basis of $L^2(e^{-f_t}\omega_t^n)$.
The integral on the right-hand side of \eqref{sec-serie-int-der-I-J} may therefore be written as
\begin{equation*}
\begin{split}
\frac{d}{dt}\left(I_{\omega,\,X}-J_{\omega,\,X}\right)(\varphi_t)&=\sum_{k\geq 1}|c_k(\dot{\varphi}_{t})|^2\lambda_k^t(\lambda_k^t-t)\geq 0,
\end{split}
\end{equation*}
where for the non-negativity we invoke Proposition \ref{prop-bd-below-spec} once more. This yields the desired monotonicity.
Combining \eqref{identif-part-Ding-I-J} together with the aforementioned monotonicity leads to the fact that
\begin{equation}\label{lovely-bd-1-st-part}
J_{\omega,\,X}(\varphi_t)-\fint_M\varphi_t\,e^{-f}\omega^n\leq -\left(I_{\omega,\,X}-J_{\omega,\,X}\right)(\varphi_0).
\end{equation}

Finally, since the logarithm is a concave function, in light of \eqref{ast-t}, one has for $t\in(0,\,1)$ the lower bound
\begin{equation*}
\begin{split}\label{lovely-bd-2-nd-part}
\log\left(\fint_Me^{F-\varphi_t}\,e^{-f}\omega^n\right)&=\log\left(\fint_Me^{-(1-t)\varphi_t}\,e^{-f_{t}}\omega_{t}^n\right)\\
&\geq-\fint_M(1-t)\varphi_t\,e^{-f_{t}}\omega_{t}^n\\
&\geq -\frac{(1-t)}{t} \sup_MF,
\end{split}
\end{equation*}
where we have used Jensen's inequality in the second line and Lemma \ref{lemma-easy-int-bds} to establish the lower bound in the last line. This estimate together with
\eqref{lovely-bd-1-st-part} and the boundedness of $F$ is enough to conclude the proof.
\end{proof}

\subsection{Properness of the Ding functional}\label{ding-setup}
In this section, we introduce the class of K\"ahler potentials on which we require
properness. First, we mention the following notational conventions. For a
smooth $JX$-invariant real-valued function $\psi$ satisfying
$\omega+i\partial\bar{\partial}\psi>0$, we write
\[
f_{\psi}:=f+\frac{1}{2}X\cdot\psi,
\qquad
\omega_{\psi}:=\omega+i\partial\bar{\partial}\psi,
\qquad\text{and}\qquad
\mu_{\psi}:=e^{-f_{\psi}}\omega_{\psi}^{n}.
\]
Then $f_{\psi}$ is a Hamiltonian potential for $JX$ with respect to
$\omega_{\psi}$.

Let $$\nu:=e^{F-f}\omega^n$$ be the fixed weighted volume form and let $G:=\operatorname{Aut}^{X}_{0}(M)$ denote the connected component of the identity of automorphisms 
of $M$ commuting with the flow of $X$, so that in particular, $\gamma_{*}X=X$ for all $\gamma\in G$.
This is a Lie group with respect to the compact-open topology. Indeed, since $X$ is a complete gradient vector field with a compact zero set and its potential is proper and bounded from below,
completeness of any vector field commuting with $X$ follows from the arguments in \cite[Lemma 2.34]{cds}.
After noting that such vector fields have linear growth with respect to the cone metric, hence with respect to $g$,
finite-dimensionality of the holomorphic vector fields commuting with $X$ then follows from the proof of \cite[Proposition 5.7]{cds}.
The Lie group property then follows from the explanation after \cite[Proposition 5.6]{cds}. 

Next, for $\gamma\in G$, define 
$$\psi_\gamma:=-\log\left(\frac{\gamma^*\nu}{\nu}\right),$$
a real-valued function on $M$, so that $\gamma^*\nu=e^{-\psi_\gamma}\nu$. Let $\varphi\in C^{\infty}(M)$ be any smooth real-valued
function such that $\omega_{\varphi}:=\omega+i\partial\bar{\partial}\varphi>0$, and define the ``translation operator'' 
$T_{\gamma}$ associated to $\gamma$ by
\begin{equation}\label{translatorr}
T_{\gamma}\varphi:=\psi_{\gamma}+\gamma^*\varphi. 
\end{equation}
Then one can check that 
$$\gamma^{*}\omega_{\varphi}-\omega=i\partial\bar{\partial}(T_{\gamma}\varphi).$$
Therefore, $T_{\gamma}\varphi$ is a K\"ahler potential of $\gamma^{*}\omega_{\varphi}$ with respect 
to $\omega$.

\begin{remark}
Let $Y$ be a real holomorphic Killing vector field commuting
with $X$, and let $u_Y$ denote its Hamiltonian potential, normalised as in Definition \ref{moments}.
Suppose that $\gamma_s:=\exp(-sJY/2)$ is defined for all
$s\in[0,1]$, and set $\gamma:=\gamma_1$. Then one can relate $\psi_{\gamma}$ to $u_{Y}$ via
$$\psi_\gamma=\int_0^1\gamma_s^*u_Y\,ds.$$
Indeed, since $\nabla^g u_Y=-JY$, we have that
$$\mathcal L_{-JY}\omega=2i\partial\bar\partial u_Y.$$
Recalling that $\nu=e^{F-f}\omega^n$, it then follows that
$$\mathcal{L}_{-JY}\nu
=2\left(
\Delta_\omega u_Y+\frac{1}{2}(JY)\cdot(f-F)
\right)\nu=-2u_Y\nu,$$
where the last equality uses the normalisation of $u_Y$.
As a consequence, we find that
$$\frac{d}{ds}\left(\gamma_s^*\nu\right)
=-\left(\gamma_s^*u_Y\right)\,\gamma_s^*\nu.$$
From the definition
$\psi_{\gamma_s}=-\log(\gamma_s^*\nu/\nu)$, we arrive at the fact that
$$\frac{d}{ds}\psi_{\gamma_s}=\gamma_s^*u_Y.$$
Integrating from $0$ to $1$ and using the fact that
$\psi_{\gamma_0}=\psi_{\mathrm{Id}}=0$ leads to the identity.
\end{remark}

We have the following properties of $G$.
\begin{prop}\label{imrn}
For all $\gamma,\,\gamma'\in G$,
\begin{equation}\label{first}
\psi_{\gamma\circ \gamma'}=\psi_{\gamma'}+(\gamma')^*\psi_{\gamma}\qquad\textrm{and}\qquad (\gamma^{-1})^*\psi_{\gamma}=-\psi_{\gamma^{-1}}.
\end{equation}
In particular, for all $\gamma\in G$,
\begin{equation}\label{second}
\gamma^*\omega=\omega+i\partial\bar\partial\psi_{\gamma}\quad\textrm{and}\qquad\omega_{T_{\gamma}\varphi}=\gamma^*\omega_{\varphi}.
\end{equation}
Moreover,
\begin{equation}\label{third}
 f_{\psi_{\gamma}}=\gamma^*f,\qquad f_{T_{\gamma}\varphi}=\gamma^*f_{\varphi},
\qquad\textrm{and}\qquad \mu_{T_{\gamma}\varphi}=\gamma^*\mu_\varphi.
\end{equation}
\end{prop}

\begin{proof}
We have that
\begin{equation*}
\begin{split}
(\gamma\circ\gamma')^*\nu&=(\gamma')^*(\gamma^*\nu)\\
&=e^{-(\gamma')^*\psi_\gamma}(\gamma')^*\nu\\
&=e^{-(\gamma')^*\psi_\gamma-\psi_{\gamma'}}\nu.
\end{split}
\end{equation*}
Since by definition $\gamma^*\nu=e^{-\psi_\gamma}\nu$, the first identity of \eqref{first} follows.
Setting $\gamma'=\gamma^{-1}$ yields the second identity of \eqref{first}.

Next, the defining equation for $F$ gives us that
\begin{equation*}
\begin{split}
-i\partial\bar{\partial}\log\left(\frac{\nu}{\omega^{n}}\right)=-i\partial\bar\partial F
+i\partial\bar\partial f=\omega-\rho_\omega.
\end{split}
\end{equation*}
Thus,
\begin{equation*}
\begin{split}
i\partial\bar{\partial}\psi_\gamma
&=-i\partial\bar{\partial}
  \log\left(\frac{\gamma^*\nu}{\nu}\right)=-i\partial\bar{\partial}
  \log\left(\frac{\gamma^*\nu}{\gamma^*(\omega^n)}\right)
  -i\partial\bar{\partial}
  \log\left(\frac{\gamma^*(\omega^n)}{\omega^n}\right)+i\partial\bar{\partial}
  \log\left(\frac{\nu}{\omega^n}\right)\\
&=\gamma^*(\omega-\rho_\omega)
  +\gamma^*\rho_\omega-\rho_\omega
  -(\omega-\rho_\omega)\\
&=\gamma^*\omega-\omega.
\end{split}
\end{equation*}
It follows that
$$\omega_{T_\gamma\varphi}=\omega+i\partial\bar\partial
   (\psi_\gamma+\gamma^*\varphi)=\gamma^*\omega+
   \gamma^*(i\partial\bar\partial\varphi)=\gamma^*\omega_\varphi.$$
This gives \eqref{second}.

Finally, we prove \eqref{third}. Since by construction $\nu$ is $JX$-invariant, 
$\psi_\gamma$ is $JX$-invariant, and so on contracting the first identity of \eqref{second} with $JX$, we find that
$$d(\gamma^{*}f)=\gamma^{*}(df)=-\gamma^{*}(\omega\lrcorner JX)=-(\gamma^{*}\omega)\lrcorner JX=d\left(f+\frac{X}{2}\cdot\psi_{\gamma}\right),$$
i.e.,
\begin{equation}\label{genius}
f+\frac{X}{2}\cdot\psi_\gamma-\gamma^*f=c_\gamma\qquad\textrm{for some constant $c_\gamma$}.
\end{equation}
As $f$ is proper and bounded from below, it attains a global minimum at some point $p$ lying in the zero set of $X$. At this point, we see that 
$f(p)-f(\gamma(p))=c_{\gamma}$. On the other hand, since $\gamma$ commutes with the flow of $X$, it in particular preserves the zero set of $X$, and so, after plugging
$\gamma^{-1}(p)$ into \eqref{genius}, we see that $f(\gamma^{-1}(p))-f(p)=c_{\gamma}$. $p$ being the global minimum of $f$ forces $c_{\gamma}=0$. This proves the first identity of \eqref{third}.
As for the second, just observe that from the first it follows that
$$f_{T_\gamma\varphi}=f+\frac{X}{2}\cdot\psi_\gamma
  +\frac{X}{2}\cdot(\gamma^*\varphi)=\gamma^*\left(f+\frac{X}{2}\cdot\varphi\right)
=\gamma^*f_\varphi.$$
Together with \eqref{second}, this gives us that
$$e^{-f_{T_\gamma\varphi}}\omega_{T_\gamma\varphi}^{\,n}
=\gamma^*\left(e^{-f_\varphi}\omega_\varphi^n\right),$$
and the third identity of \eqref{third} now follows.
\end{proof}

Next, let 
$$\mathcal H_0(M):=\mathcal M^2_{X}(M),$$
and let $\mathcal{H}_{G}(M)$ be the finite convex hull of $\mathcal{H}_{0}(M)$ under the action of $G$, i.e., 
\begin{equation}\label{domain}
\mathcal{H}_{G}(M):=
\operatorname{conv}_{\mathrm{fin}}
\{T_\gamma\varphi:\gamma\in G\quad\textrm{and}\quad\varphi\in\mathcal H_0(M)\},
\end{equation}
where $\varphi\in\mathcal{H}_G(M)$ if and only if $\varphi$ can be written as a finite sum
$$\varphi=\sum_{j=1}^{N}a_jT_{\gamma_j}\varphi_j\quad\textrm{for $\gamma_{j}\in G$, $\varphi_{j}\in\mathcal H_0(M)$, and for $a_j\ge0$ satisfying $\sum_{j=1}^{N} a_j=1$.}$$
This function space is clearly convex and invariant under the action of $G$. We have the first elementary property.
\begin{lemma}\label{samebaby}
For $\varphi\in\mathcal H_G(M)$, 
$$\int_{M}d\mu_{\varphi}=\int_{M}d\mu_{0}=\int_{M}e^{-f}\omega^{n}.$$
\end{lemma}

\begin{proof}
For $\varphi\in\mathcal{H}_{G}(M)$, write $\Delta_{\omega_{\varphi},\,X}:=\Delta_{\omega_\varphi}-\frac{X}{2}\cdot$. Then
\begin{equation}\label{utd}
\frac{d}{ds}\mu_{\varphi_s}=(\Delta_{\omega_{\varphi_{s}},\,X}\dot \varphi_s)\mu_{\varphi_s},
\end{equation}
and so along the line segment $\varphi_{s}=s\varphi$, we have that
$$\frac{d}{ds}\int_M d\mu_{s\varphi}=\int_{M}\left(\Delta_{\omega_{s\varphi},\,X}\varphi\right)\,d\mu_{s\varphi}=0,$$
where we use integration by parts in the last equality
and here and throughout, the asymptotics obtained in the proof of Proposition \ref{when-end} justify differentiating under the integral sign
and guarantee the convergence of the various integrals. This proves that 
$$\int_{M}d\mu_\varphi=\int_{M}d\mu_{0}=\int_{M}e^{-f}\omega^{n}.$$
\end{proof}

We next show that $I_{\omega,\,X},\,J_{\omega,\,X},$ and $\mathcal{D}_{\omega,\,X}$
are well-defined on $\mathcal{H}_{G}(M)$. This essentially follows from a change of variables formula using Proposition \ref{imrn}, but here we provide the details.
\begin{prop}\label{when-end}
The functionals $I_{\omega,\,X},\,J_{\omega,\,X},$ and $\mathcal{D}_{\omega,\,X}$ are well-defined on $\mathcal{H}_{G}(M)$.
\end{prop}

\begin{proof}
First note that $I_{\omega,\,X}$ and $J_{\omega,\,X}$ are well-defined functionals on $\mathcal{M}^{2}_{X}(M)$ 
by Theorem \ref{main-thm-I-J}. Moreover, it is clear that $\mathcal{D}_{\omega,\,X}$ is well-defined on the same space because of the asymptotics of the various quantities involved in its definition. We next verify that they are well-defined on the bigger space $\mathcal{H}_{G}(M)$. 

Let $\varphi\in\mathcal{H}_{G}(M)$. Then we can write
$$\varphi=\sum_{j=1}^{N}a_j\vartheta_{j},\quad\textrm{where $\vartheta_{j}:=T_{\gamma_j}\varphi_j$
for $\varphi_j\in\mathcal H_0(M)$ and $\gamma_{j}\in G$, and $a_j\ge0$ satisfies $\sum_{j=1}^{N} a_j=1$.}$$
From \eqref{third}, we have, via the change of variables $y=\gamma_j(x)$, the formula
\begin{equation}\label{change}
\int_M h(x)\,d\mu_{\vartheta_j}(x)=\int_M h(\gamma_j^{-1}(y))\,d\mu_{\varphi_j}(y)
\end{equation}
for every $h\in L^1(M,\mu_{\vartheta_j})$. We first demonstrate the convergence of the integrals in question.
For $\varphi_j\in\mathcal H_0(M) $, the definition of the function spaces $\mathcal M^2_{X}(M)$ tells us that $\omega_{\varphi_j}$ and $\omega$ are globally equivalent and that
$$f_{\varphi_j}=\frac{r^2}{2}-n+o(r^2).$$
Thus,
\begin{equation}\label{loveee}
\mu_{\varphi_{j}}=e^{-f_{\varphi_{j}}}\omega_{\varphi_{j}}^{n}\leq Ce^{-cr^{2}}\omega^n
\end{equation}
for some constants $c,\,C>0$.

Next, we consider the growth of the pulled-back potentials.
Recall that in conical coordinates $(r,\,x)\in\mathbb{R}_{+}\times L$, the flow $\Phi_{\tau}^{X}$ of the vector field $X$ for time $\tau\in\mathbb{R}$ is given by 
$\Phi_{\tau}^{X}(r,\,x)=(e^{\tau}r,\,x)$. Write $\gamma\in G$ as $\gamma(r,\,x)=(A_{\gamma}(r,\,x),\,B_{\gamma}(r,\,x))$, where $A_{\gamma}(r,\,x)>0$. Then the fact that 
$\gamma$ and $\Phi_{\tau}^{X}$ commute implies that $A_{\gamma}(r,\,x)=e^{-\tau}A_{\gamma}(e^{\tau}r,\,x)$ and $B_{\gamma}(r,\,x)=B_{\gamma}(e^{\tau}r,\,x)$. Setting $\tau=-\log(r)$, we
deduce that 
\begin{equation}\label{gamma}
\gamma(r,\,x)=(rA_{\gamma}(1,\,x),\,B_{\gamma}(1,\,x)).
\end{equation}
Consequently, we see that $\gamma^{*}r=rA_{\gamma}(1,\,x)$ and $\gamma^{*}g_{0}$ is equivalent to $g_{0}$. The result of this latter fact is that $\gamma^{*}g$ is equivalent to $g$. 
Recalling from \eqref{third} the fact that 
$$\frac{X}{2}\cdot\psi_\gamma=\gamma^*f-f,$$
the explicit expression for $f$ together with \eqref{gamma} allows us to write outside a compact subset of $M$ that
$$r\partial_{r}\psi_\gamma=(A_{\gamma}(1,\,x)^{2}-1)r^2.$$
Integrating then gives us that
$$\psi_\gamma
=\frac{1}{2}\left(A_\gamma(1,\,x)^2-1\right)r^2+b_\gamma(x).$$
After recalling that $\varphi_{j}\in\mathcal{H}_{0}(M)$, we therefore conclude that $\vartheta_j=\psi_{\gamma_j}+\gamma_j^*\varphi_j$ grows at most quadratically, 
has gradient with at most linear growth, and has bounded Hessian. Since $\gamma^{*}\omega$ is equivalent to $\omega$, it also follows that 
$\omega_{\vartheta_j}=\gamma_j^*\omega_{\varphi_j}$ is equivalent to $\omega$.

Since $\varphi$ is a finite convex combination of the functions $\vartheta_{j}$, it is clear that $\varphi=O(r^{2})$. Applying 
\eqref{change} now gives us that
\begin{equation}\label{mark}
\begin{split}
\int_M|\varphi(x)|\,d\mu_{\vartheta_j}(x)=\int_M|\varphi(\gamma_j^{-1}(y))|\,d\mu_{\varphi_j}(y)\leq C\int_M r(\gamma_j^{-1}(y))^{2}\,e^{-cr^{2}}\omega^n<\infty,
\end{split}
\end{equation}
where we have used \eqref{loveee} in the first inequality and the fact that $\gamma^{*}r=rA_{\gamma}(1,\,x)$ for all $\gamma\in G$ derived above.
We next have to pass from the individual measures $\mu_{\vartheta_j}$ to $\mu_{\varphi}$.

To this end, include $\vartheta_0=0$ so that $\omega_{\vartheta_{0}}=\omega$. Then by the equivalence of each $\omega_{\vartheta_{i}}$ to $\omega$, we can find a constant 
$K\geq1$ such that
$$\omega_{\vartheta_i}\leq K\omega_{\vartheta_j}\qquad\text{for all $0\leq i,\,j\leq N$}.$$
For \(0\leq t\leq1\), we have that
$$\omega_{t\varphi}=(1-t)\omega+t\sum_{j=1}^{N}a_j\omega_{\vartheta_j}\qquad\textrm{and}\qquad f_{t\varphi}=(1-t)f+t\sum_{j=1}^{N}a_{j}f_{\vartheta_{j}}.$$
Convexity of $e^{-x}$ gives us that
$$e^{-f_{t\varphi}}
\leq(1-t)e^{-f}+t\sum_{j=1}^{N}a_{j}e^{-f_{\vartheta_{j}}},$$
and from the expression for $\omega_{t\varphi}$, one can see that $\omega_{t\varphi}\leq K\omega_{\vartheta_j}$ for every $j=0,\ldots,N$. From these observations, we have the crucial inequality
$$\mu_{t\varphi}
\leq K^n\left(
(1-t)e^{-f}\omega^n+t\sum_j a_j\mu_{\vartheta_j}
\right).$$
It follows from \eqref{mark} that
$$\sup_{0\,\leq \,t\,\leq\,1}\int_M|\varphi|\,d\mu_{t\varphi}<\infty.$$
In particular, both $I_{\omega,X}(\varphi)$ and $J_{\omega,X}(\varphi)$ are absolutely convergent. 

To prove that $J_{\omega,\,X}(\varphi)$ is independent of the path in $\mathcal{H}_{G}(M)$ from $0$ to $\varphi$, set
$\Delta_{\omega_\phi,\,X}:=\Delta_{\omega_\phi}-\frac{X}{2}\cdot$ for $\phi\in\mathcal{H}_{G}(M)$, and 
let $\alpha(t),\,\beta(t):[0,\,1]\to\mathcal{H}_{G}(M)$ be two $C^{1}$-paths from $0$ when $t=0$ to $\varphi$ when $t=1$.
We interpolate between them by taking the convex combination
$$\phi(s,t)=(1-s)\alpha(t)+s\beta(t),\qquad 0\leq s,t\leq1.$$
These paths lie in $\mathcal H_G(M)$ because this set is convex, and every interpolated path has the same endpoints. Indeed, 
$\phi(s,\,0)=0$ and $\phi(s,\,1)=\varphi$ for all $s\in[0,\,1]$. Write $\mu_0=e^{-f}\omega^n$. Consider the integral along the interpolated path:
$$P(s)=\int_0^1\fint_M \partial_{t}\phi\left(d\mu_0-d\mu_{\phi(s,\,t)}\right)\,dt.$$
It suffices to show that $P'(s)=0$. Differentiating $P(s)$ gives us that
\begin{equation*}
\begin{split}
P'(s)&=\int_0^1\left(
\fint_M \partial_t(\partial_{s}\phi)\,(d\mu_0-d\mu_{\phi(s,\,t)})
-\fint_{M}\partial_{t}\phi\left(\Delta_{\omega_{\phi(s,\,t)},\,X}(\partial_{s}\phi)\right)\,d\mu_{\phi(s,\,t)}\right)dt\\
&=\int_0^1\left(
\fint_M \partial_{s}\phi\left(\Delta_{\omega_{\phi(s,\,t)},\,X}(\partial_{t}\phi)\right)\,d\mu_{\phi(s,\,t)}
-\fint_M \partial_{t}\phi\left(\Delta_{\omega_{\phi(s,\,t)},\,X}(\partial_{s}\phi)\right)\,d\mu_{\phi(s,\,t)}
\right)dt\\
&=0,
\end{split}
\end{equation*}
where we have used the fact that $\partial_{s}(\partial_{t}\phi)=\partial_{t}(\partial_{s}\phi)$ in the first line, integration by parts in the second line,
and the self-adjointness of the operator $\Delta_{\omega_{\phi(s,\,t)},\,X}$ in $L^{2}(\mu_{\phi(s,\,t)})$ (cf.~Section \ref{metricmeasure}) in the last line. 

Finally, to show that the Ding functional is well-defined, in light of the fact that $J_{\omega,\,X}(\varphi)$ is well-defined,
it suffices to show that the integral in the logarithmic term is absolutely convergent. To this end, 
after recalling that $\gamma_j^*\nu=e^{-\psi_{\gamma_j}}\nu$, we see that
\begin{equation*}
\begin{split}
\int_{M}e^{-\vartheta_j(x)}e^{F-f}\omega^{n}&=\int_{M}e^{-\vartheta_j(x)}\,d\nu(x)=\int_{M}e^{-\varphi_j(\gamma_j(x))}e^{-\psi_{\gamma_j}(x)}\,d\nu(x)=\int_Me^{-\varphi_j(\gamma_j(x))}\,(\gamma_j^*d\nu)(x)\\
&=\int_Me^{-\varphi_j(y)}\,d\nu(y).
\end{split}
\end{equation*}
H\"older’s inequality now gives us that
$$
0<\int_M e^{-\varphi}\,d\nu
=\int_M \prod_{j=1}^{N} e^{-a_j\vartheta_j}\,d\nu
\leq\prod_{j=1}^{N}\left(\int_M e^{-\vartheta_j}\,d\nu\right)^{a_j}
=\prod_{j=1}^{N}\left(\int_M e^{-\varphi_j}\,d\nu\right)^{a_j}
<\infty,$$
as required.
\end{proof}

Fix $0<\kappa<t_{0}$, where $t_{0}>0$ is as in Section \ref{jimllfixit}, and set
\begin{equation}\label{domaine}
 \mathcal{C}_\kappa=
 \{\varphi\in\mathcal{H}_G(M)\,:\,\rho_{\omega_{\varphi}}+i\partial\bar{\partial}f_{\varphi}\geq\kappa\,\omega_{\varphi}\}.
\end{equation}
This is the class of functions on which we will define properness. 
By Proposition \ref{imrn}, this set is closed under the action of $T_{\gamma}$ for $\gamma\in G$, although it may not be convex.
Along the Aubin continuity path, we know from \eqref{bak-eme-cond} that
\begin{equation*}
\rho_{\omega_{t}}+i\partial\bar{\partial}f_{t}=t\omega_{t}+(1-t)\omega\geq t_{0}\omega_{t}
\end{equation*}
for $t\in[t_{0},\,1)$. Thus, the corresponding solutions $\varphi_{t}$ lie in  $\mathcal{C}_\kappa$ for such values of $t$.

\begin{definition}[Properness of the Ding functional]\label{properness-ding}
The Ding functional $\mathcal{D}_{\omega,\,X}$ is \emph{proper} if there exist a non-decreasing function
$\Theta:[0,\infty)\to\R$ with $\Theta(s)\to+\infty$ as $s\to+\infty$, and a
constant $C_0\geq0$, such that
\begin{equation}\label{properly}
 \mathcal{D}_{\omega,\,X}(\varphi)\geq\Theta\left(\inf_{\gamma\in G}\left(I_{\omega,\,X}-J_{\omega,\,X}\right)\left(T_{\gamma}\varphi\right)\right)
 -C_{0}\quad\textrm{for all $\varphi\in\mathcal C_{\kappa}$}.
\end{equation}
\end{definition}

\subsection{The energy functional}
We next introduce the energy functional.

\begin{definition}[Energy]\label{redbull}
For $\varphi\in\mathcal{H}_{G}(M)$, we define the energy $\mathcal{E}_{\omega,\,X}(\varphi)$ by
\begin{equation*}
\mathcal{E}_{\omega,\,X}(\varphi):=\int_0^1\fint_M\varphi\,d\mu_{s\varphi}\,ds.\\
\end{equation*}
\end{definition}
Then we can express the energy functional in terms of the $J$-functional as 
\begin{equation*}
\mathcal{E}_{\omega,\,X}(\varphi)=\fint_{M} \varphi\,d\mu_0-J_{\omega,X}(\varphi),
\end{equation*}
and the Ding functional as 
\begin{equation}\label{austin}
\mathcal{D}_{\omega,\,X}(\varphi)=-\mathcal{E}_{\omega,\,X}(\varphi)-\log Z_{\omega,\,X}(\varphi),
\end{equation}
where
$$Z_{\omega,\,X}(\varphi)=\fint_{M}e^{-\varphi}\,d\nu\quad\textrm{for $\varphi\in\mathcal{H}_{G}(M)$.}$$
In particular, it is clear from Proposition \ref{when-end} that $\mathcal{E}_{\omega,\,X}$ and $Z_{\omega,\,X}$ are well-defined on 
$\mathcal{H}_{G}(M)$.

It is also concave.
\begin{prop}[Concavity of the energy]\label{vladimirr}
$\mathcal {E}_{\omega,X}$ is concave along affine segments in $\mathcal{H}_{G}(M)$. 
Moreover, for every $\varphi\in\mathcal H_G(M)$,
$$
(I_{\omega,X}-J_{\omega,X})(\varphi)
=\mathcal E_{\omega,X}(\varphi)-\fint_M \varphi\,d\mu_\varphi
\geq 0.
$$
Finally, the functionals $I_{\omega,\,X}-J_{\omega,\,X}$ and $\mathcal D_{\omega,\,X}$ are invariant under additions of constants (whenever the shifted function belongs to $\mathcal{H}_{G}(M)$).
\end{prop}

\begin{proof}
Since $J_{\omega,X}$ is independent of the path, we know that
$$\frac{d}{ds}J_{\omega,X}(\varphi_s)=\fint_M\dot\varphi_s(\mu_0-\mu_{\varphi_s}).$$
Thus,
\begin{equation}\label{uta}
\frac{d}{ds}\mathcal{E}_{\omega,\,X}(\varphi_s)=\fint_M\dot \varphi_s\,d\mu_{\varphi_s}.
\end{equation}
Using \eqref{utd}, it subsequently follows that along an affine segment of the form 
$\varphi_s=\varphi_0+s\phi$ 
where $\phi=\varphi_1-\varphi_0$ for $\varphi_0,\,\varphi_1\in\mathcal{H}_{G}(M)$ and $0\leq s\leq1$,
$$\frac{d^2}{ds^2}\mathcal{E}_{\omega,\,X}(\varphi_{s})=
\fint_M\phi\left(\Delta_{\omega_{\varphi_{s}},\,X}\phi\right)\,d\mu_{\varphi_s}=-\frac{1}{2}\fint_M|\nabla\phi|_{g_{\varphi_s}}^2\,d\mu_{\varphi_s}\leq0.$$
This proves that $\mathcal{E}_{\omega,\,X}(\varphi_{s})$ is concave. In particular, 
$$s\mapsto\frac{d}{ds}\mathcal{E}_{\omega,\,X}(s\varphi)$$ is non-increasing. 
Since $\mathcal{E}_{\omega,\,X}(0)=0$, we find that
$$\mathcal{E}_{\omega,\,X}(\varphi)=\int_0^1\frac{d}{ds}\mathcal{E}_{\omega,\,X}(s\varphi)\,ds
\geq\left.\frac{d}{ds}\mathcal{E}_{\omega,\,X}(s\varphi)\right|_{s=1}=\fint_{M}\varphi\,d\mu_{\varphi}.$$
The definitions of $I_{\omega,\,X}$ and $J_{\omega,\,X}$ now yield
$$\mathcal{E}_{\omega,\,X}(\varphi)-\fint_{M}\varphi\,d\mu_{\varphi}=(I_{\omega,\,X}-J_{\omega,\,X})(\varphi),$$
thereby proving non-negativity.

Finally, for all $c\in\mathbb{R}$ such that $\varphi+c\in\mathcal{H}_G(M)$, it is clear that $\mu_{\varphi+c}=\mu_{\varphi}$. Moreover, 
applying \eqref{uta} to the path $s\mapsto \varphi+sc$, we see that 
$$\mathcal{E}_{\omega,\,X}(\varphi+c)=\mathcal{E}_{\omega,\,X}(\varphi)+c.$$
It follows that
$$(I_{\omega,\,X}-J_{\omega,\,X})(\varphi+c)=\mathcal{E}_{\omega,\,X}(\varphi+c)-\fint_{M}(\varphi+c)\,d\mu_{\varphi}=\mathcal{E}_{\omega,\,X}(\varphi)-\fint_{M}\varphi\,d\mu_{\varphi}
=(I_{\omega,\,X}-J_{\omega,\,X})(\varphi)$$
Here, we have used the fact that $\int_{M}\mu_{\varphi}=\int_{M}\mu_{0}$ in taking the average over the integral.
Furthermore, it is clear from the definition that
$$Z_{\omega,\,X}(\varphi+c)=e^{-c}Z_{\omega,\,X}(\varphi).$$
From the relation \eqref{austin}, we now derive that $\mathcal{D}_{\omega,\,X}(\varphi+c)=\mathcal{D}_{\omega,\,X}(\varphi)$, as claimed.
\end{proof}

Since $T_{\gamma}\varphi\in\mathcal{H}_{G}(M)$, we find as a consequence that
\begin{corollary}\label{lowerbbb}
For all $\varphi\in\mathcal{H}_{G}(M)$,
$0\leq
\inf_{\gamma\in G}(I_{\omega,\,X}-J_{\omega,\,X})(T_\gamma\varphi)
\le (I_{\omega,\,X}-J_{\omega,\,X})(\varphi)<\infty$.
\end{corollary}

Both the Ding and energy functionals are invariant under the translation operator when the Ding 
functional is proper.
\begin{prop}\label{translate-inv}
For every $\gamma\in G$ and $\varphi\in\mathcal{H}_G(M)$,
$Z_{\omega,\,X}(T_\gamma \varphi)=Z_{\omega,\,X}(\varphi)$.
If, moreover, $\mathcal{C}_\kappa\neq\emptyset$ and
$\mathcal{D}_{\omega,\,X}$ is proper in the sense of Definition \ref{properness-ding}, then
for every $\gamma\in G$ and $\varphi\in\mathcal{H}_G(M)$,
$$\mathcal{E}_{\omega,\,X}(T_\gamma \varphi)
=\mathcal{E}_{\omega,\,X}(\varphi)
\qquad\text{and}\qquad
\mathcal{D}_{\omega,\,X}(T_\gamma \varphi)=\mathcal{D}_{\omega,\,X}(\varphi).$$
\end{prop}

\begin{proof}
By the definition of $T_\gamma$ and $\psi_\gamma$, we see that
$$e^{-T_\gamma\varphi}\nu
=e^{-\gamma^*\varphi}e^{-\psi_\gamma}\nu
=e^{-\gamma^*\varphi}\gamma^*\nu
=\gamma^*(e^{-\varphi}\nu).$$
Integrating and changing variables therefore gives us that
\begin{equation}\label{invar}
Z_{\omega,\,X}(T_\gamma\varphi)
=\fint_M\gamma^*(e^{-\varphi}\nu)
=\fint_Me^{-\varphi}\nu
=Z_{\omega,\,X}(\varphi).
\end{equation}
This yields the first assertion of the proposition.

As for the second, fix $\gamma\in G$ and $\varphi\in\mathcal{H}_{G}(M)$ and consider the paths
$$s\longmapsto s\varphi\qquad\textrm{and}\qquad s\longmapsto T_\gamma(s\varphi)=\psi_\gamma+s(\gamma^*\varphi)\qquad\textrm{for $0\le s\le1$}.$$
By convexity and $G$-invariance, both of these paths lie in $\mathcal{H}_{G}(M)$. By Proposition \ref{imrn} and \eqref{uta}, we derive that
$$\frac{d}{ds}\mathcal{E}_{\omega,X}(T_\gamma(s\varphi))=\fint_M(\gamma^*\varphi)\,d\mu_{T_\gamma(s\varphi)}=\fint_M(\gamma^*\varphi)\,\gamma^*\mu_{s\varphi}
=\fint_M\varphi\,d\mu_{s\varphi}=\frac{d}{ds}\mathcal{E}_{\omega,X}(s\varphi).$$
Integrating from $s=0$ to $s=1$, using the fact that $T_\gamma(0)=\psi_\gamma$ and $\mathcal{E}_{\omega,\,X}(0)=0$, now tells us that
\begin{equation}\label{fuckmee2}
\mathcal{E}_{\omega,\,X}(T_\gamma \varphi)
=\mathcal{E}_{\omega,\,X}(\varphi)+\mathcal{E}_{\omega,\,X}(\psi_\gamma).
\end{equation}
In particular, from \eqref{austin} and \eqref{invar}, this gives us that
\begin{equation}\label{fuckmee}
\mathcal{D}_{\omega,\,X}(T_\gamma \varphi)=\mathcal{D}_{\omega,\,X}(\varphi)-\mathcal{E}_{\omega,\,X}(\psi_\gamma).
\end{equation}

Assume that \(\mathcal C_\kappa\neq\emptyset\) and that \eqref{properly} holds. 
By Corollary \ref{lowerbbb}, the properness of the Ding functional implies that we have a lower bound, 
i.e., there exists $C>0$ such that
$$\mathcal{D}_{\omega,\,X}(\varphi)\geq-C
\qquad\text{for all $\varphi\in\mathcal C_\kappa$}.$$
Choose $\widetilde{\varphi}\in\mathcal C_\kappa$. Since 
$\mathcal C_\kappa$ is invariant under the action of $T_\gamma$ for every $\gamma\in G$, we see that
$$T_{\gamma^m}\widetilde{\varphi}\in\mathcal C_\kappa
\qquad\text{for all $m\in\mathbb{Z}$}.$$
Iteratively applying \eqref{fuckmee} therefore gives us that
$$-C\leq \mathcal{D}_{\omega,\,X}(T_{\gamma^m}\widetilde{\varphi})
=\mathcal{D}_{\omega,\,X}(\widetilde{\varphi})-m\mathcal{E}_{\omega,\,X}(\psi_\gamma)\qquad\textrm{for all $m\in\mathbb{Z}$}.$$
Thus, if $\mathcal{E}_{\omega,\,X}(\psi_\gamma)\neq0$, then letting $m\to\pm\infty$ demonstrates that the right-hand side of this inequality is unbounded from below, 
a contradiction. This implies that $\mathcal{E}_{\omega,\,X}(\psi_\gamma)=0$ and the result now follows from \eqref{fuckmee2} and \eqref{fuckmee}.
\end{proof}

\subsection{Properties along the continuity path}

We have the following elementary properties of $\mathcal{E}_{\omega,\,X}$. Along the continuity path  \eqref{ast-t}, it is non-negative.
\begin{lemma}\label{energygeq0}
$\mathcal{E}_{\omega,\,X}(\varphi_t)\geq0$.
\end{lemma}

\begin{proof}
To this end, since 
$\fint_M\mu_t=1$ by Lemma \ref{samebaby}, we see using 
\eqref{barbie} that upon differentiating, 
$$\int_M(\varphi_t+t\dot\varphi_t)\,d\mu_t=0.$$
From \eqref{uta}, we then see that
$$\frac{d}{dt}\left(t\mathcal{E}_{\omega,X}(\varphi_t)\right)=\mathcal{E}_{\omega,\,X}(\varphi_t)+t\fint_M\dot\varphi_t\,d\mu_t
=\mathcal{E}_{\omega,\,X}(\varphi_t)
  -\fint_M\varphi_t\,d\mu_t=(I_{\omega,\,X}-J_{\omega,\,X})(\varphi_t)\geq0,$$
where we have appealed to Corollary \ref{lowerbbb} for the last inequality.
Since $\mathcal{E}_{\omega,X}(\varphi_t)$ is continuous at $t=0$,
we have that $t\mathcal{E}_{\omega,X}(\varphi_t)\to0$ as $t\to0^{+}$.
It follows that $\mathcal{E}_{\omega,X}(\varphi_t)\geq0$ for $t>0$, as required.
\end{proof}

We henceforth assume that $G$ takes a particular form, namely that
there is a compact Lie subgroup $K\subseteq G$ with Lie algebra $\mathfrak{k}$ such that 
$$G=K\exp(J\mathfrak k)\qquad\textrm{and $k^{*}\nu=\nu$ for every $k\in K$}.$$
Notice that the fact that $K$ preserves $\nu$ implies that it lies in the holomorphic isometry group of 
the background K\"ahler metric $(M,\,g,\,J)$ (although not necessarily of $\omega_{\varphi_{t}}$). In particular, 
$K$ preserves the data $F$ and so, because $M$ is simply connected by assumption, every element of $\mathfrak{k}$ admits a Hamiltonian potential. We normalise these potentials as in
Definition \ref{moments}.

This added structure on $G$ allows for several additional properties along the continuity path which we now present.
We begin with the invariance of the average value of solutions under the action of $K$.

\begin{lemma}\label{lemma-vanishing-int-u-Y}
Suppose that $G=K\exp(J\mathfrak k)$, where $K\subseteq G$ is a compact Lie subgroup of $G$ with Lie algebra 
$\mathfrak{k}$ satisfying $k^{*}\nu=\nu$ for every $k\in K$. Let $Y\in \mathfrak{k}$, let $u_Y$ denote its Hamiltonian potential with respect to $g$ normalised as in Definition \ref{moments}, and
let $(\varphi_t)_{t\in[0,1)}\subset \mathcal{M}^{2}_{X}(M)$ be a solution to \eqref{ast-t}. 
If $ \mathcal{D}_{\omega,\,X}$ is proper in the sense of Definition \ref{properness-ding}, then
\begin{equation*}
\int_M\left((-JY)\cdot \varphi_t\right)\,d\mu_t=0=\int_Mu_Y\,d\mu_t.
\end{equation*}
In particular, $\int_Mu_Y^{(t)}\,d\mu_t=0$, where $u_Y^{(t)}:=u_Y+\left(\frac{-JY}{2}\right)\cdot \varphi_t$.
\end{lemma}

\begin{proof}
Recall from Definition \ref{moments} that $u_{Y}$ is normalised so that 
$$\Delta_\omega u_Y+u_Y+\frac{1}{2}(JY)\cdot(f-F)=0.$$
Integrating and using the fact that 
$\mu_t=e^{F-f-t\varphi_t}\omega^n$, we therefore find that
\begin{equation*}
\begin{split} 
\int_M\Delta_\omega u_Y\,d\mu_t&=-\frac{1}{2}\int_M\left\langle\nabla^{g}u_Y,\,\nabla^{g}(F-f-t\varphi_t)\right\rangle_g\,d\mu_t=-\frac{1}{2}\int_M(JY)\cdot(f-F)\,d\mu_t
+\frac{t}{2}\int_M(-JY)\cdot\varphi_t\,d\mu_t\\
&=\int_M\left(
\Delta_\omega u_Y+u_Y+\frac t2(-JY)\varphi_t
\right)\mu_t.
\end{split}
\end{equation*}
i.e.,
\begin{equation*}
\int_M\left(u_Y+\frac{t}{2}(-JY)\cdot \varphi_t\right)\,d\mu_t=0.
\end{equation*}
Invoking the invariance of $\mathcal{E}_{\omega,\,X}$ under the action of $G$ via translations 
established in Proposition \ref{translate-inv}, i.e., $\mathcal{E}_{\omega,\,X}(T_{\gamma_s}\varphi_t)=\mathcal{E}_{\omega,\,X}(\varphi_t)$ for all $s\in [0,\,1]$,
where $\gamma_s$ denotes the flow of $-JY$ such that $\gamma_0=\operatorname{Id}_{M}$, differentiating at $s=0$ using \eqref{uta} yields
\begin{equation*}
0=\left.\frac{1}{2}\frac{d}{ds}\right|_{s=0}
\mathcal{E}_{\omega,X}(T_{\gamma_s}\varphi_t)=\fint_M\left(u_Y+\frac{(-JY)}{2}\cdot\varphi_t\right)\,d\mu_t=0.
\end{equation*}
Subtracting the two previous integral identities leads to the desired conclusion.
\end{proof}

We can also identify the minimum of the difference between the $I$ and $J$ functionals in $G$ along the continuity path.
\begin{lemma}\label{lemma-inf-sol-t}
Suppose that $G=K\exp(J\mathfrak k)$, where $K\subseteq G$ is a compact Lie subgroup of $G$ with Lie algebra 
$\mathfrak{k}$ satisfying $k^{*}\nu=\nu$ for every $k\in K$. Let $(\varphi_t)_{t\in[0,1)}\subset \mathcal{M}^{2}_{X}(M)$ be a solution to \eqref{ast-t}.
If $\mathcal{D}_{\omega,\,X}$ is proper
in the sense of Definition \ref{properness-ding}, then for $t\in[0,1)$, $\inf_{\gamma\in G}\left(I_{\omega,\,X}-J_{\omega,\,X}\right)(T_{\gamma}\varphi_t)=\left(I_{\omega,\,X}-J_{\omega,\,X}\right)(\varphi_t).$
\end{lemma}

\begin{proof}
If $\gamma\in G$, then
\begin{equation*}
\begin{split}
(I_{\omega,X}-J_{\omega,X})(T_\gamma\varphi_t)
&=\mathcal{E}_{\omega,X}(T_\gamma\varphi_t)
-\fint_M(T_\gamma\varphi_t)\,d\mu_{T_\gamma\varphi_t}\\
&=\mathcal{E}_{\omega,X}(\varphi_t)
-\fint_M(\psi_\gamma+\gamma^*\varphi_t)\,\gamma^*\mu_{\varphi_t}\\
&=\mathcal{E}_{\omega,X}(\varphi_t)
-\fint_M\varphi_t\,d\mu_{\varphi_t}
-\fint_M(\gamma^{-1})^*\psi_\gamma\,d\mu_t\\
&=(I_{\omega,X}-J_{\omega,X})(\varphi_t)
+\fint_M\psi_{\gamma^{-1}}\,d\mu_t,
\end{split}
\end{equation*}
where we have used Propositions \ref{translate-inv} and \ref{imrn} in the second
line, and \eqref{first} in the last line. We are left to prove that $\int_M\psi_{\gamma^{-1}}\,d\mu_t\geq 0$.

To this end, write $\gamma^{-1}=k\circ\gamma_{1}$, where $\gamma_1=\exp(-JY)$
for some $k\in K$ and $Y\in\mathfrak{k}$. Then by \eqref{first} we have that
$$\psi_{\gamma^{-1}}
=\psi_{\gamma_1}+\gamma_1^*\psi_k,$$
but since $k^{*}\nu=\nu$, we know that $\psi_k=0$, and so we find that 
$$\psi_{\gamma^{-1}}=\psi_{\gamma_{1}}.$$
Let $u_Y$ denote the Hamiltonian potential with respect to $g$,
normalised as in Definition \ref{moments}. Let $(\gamma_s)_{s\in[0,1]}$ be the flow of $-JY$ such that $\gamma_0=\Id_M$ and $\gamma_1=\exp(-JY)$.
Consider the function $U(s):=\psi_{\gamma_s}$ for $s\in[0,1]$. Observe from the definition of $\psi_{\gamma_s}$ that 
$U'(s)=2\gamma_s^*u_Y$ and $U''(s)=2\gamma_s^*|Y|^2_g\geq 0$ for $s\in(0,1)$. 
Therefore, as $U(0)=\psi_{\Id}=0$, $U(s)\geq U(0)+sU'(0)=2su_Y$ for $s\in[0,1]$, 
i.e., $\psi_{\gamma_s}\geq 2su_Y$ for $s\in[0,1]$. Setting $s=1$ and integrating with respect to $\mu_t$, one sees that
\begin{equation*}
\int_M\psi_{\gamma^{-1}}\,d\mu_t=\int_{M}\psi_{\gamma_{1}}\,d\mu_{t}\geq 2\int_Mu_Y\,d\mu_t=0
\end{equation*}
thanks to Lemma \ref{lemma-vanishing-int-u-Y}, as required.
\end{proof}

Properness of the Ding functional also bounds the difference between the $I$ and $J$ functionals uniformly from above along the continuity path.
Recall that the entropy is defined by 
$$\operatorname{Ent}(\mu_t,\nu)
:=\int_M\log\left(\frac{\mu_t}{\nu}\right)\,d\mu_t.$$

\begin{corollary}[Bounds on energy]\label{coro-bds-ene}
Suppose that $G=K\exp(J\mathfrak k)$, where $K\subseteq G$ is a compact Lie subgroup of $G$ with Lie algebra 
$\mathfrak{k}$ satisfying $k^{*}\nu=\nu$ for every $k\in K$. Let $(\varphi_t)_{t\in[0,1)}\subset \mathcal{M}^{2}_{X}(M)$ be a solution to \eqref{ast-t}.
If $\mathcal{D}_{\omega,\,X}$ is proper in the sense of \eqref{properly}, then there exists $C>0$ such that for all $t\in [0,1)$,
 $\left(I_{\omega,\,X}-J_{\omega,\,X}\right)(\varphi_t)\leq C$. In particular, there exists $C>0$ such that for all $t\in[0,1)$,
\begin{equation*}
\begin{split}
 \int_M\varphi_t^-\,d\mu_t\leq C,
\end{split}
\end{equation*}
hence the entropy $\operatorname{Ent}(\mu_t,\nu)$ is uniformly bounded for $t\in[0,1)$.
\end{corollary}

\begin{proof}
It suffices to prove the corollary for $[t_{0},1)$ for any $t_{0}\in (0,1)$. Corollary \ref{coro-ding-fct-bounded-from-above}
ensures there exists a positive constant $C>0$ such that for all $t\in [0,1)$, $\mathcal{D}_{\omega,\,X}(\varphi_t)\leq C$. 
Properness of $\mathcal{D}_{\omega,\,X}$ together with Lemma \ref{lemma-inf-sol-t} therefore implies that there exists a positive constant $C>0$
such that for all $t\in [t_{0},\,1)$, $(I_{\omega,\,X}-J_{\omega,\,X})(\varphi_t)\leq C$. Moreover, from Lemma \ref{energygeq0}, we know that
$\mathcal{E}_{\omega,X}(\varphi_t)\geq0$. Since
$(I_{\omega,\,X}-J_{\omega\,X})(\varphi_t)=\mathcal{E}_{\omega,\,X}(\varphi_t)-\fint_M\varphi_t\,d\mu_t$ by definition, 
we arrive at the following uniform bound: there exists $C>0$ such that for all $t\in[t_{0},1)$, 
\begin{equation*}
\int_M(-\varphi_t)\,d\mu_t\leq C.
\end{equation*}
Furthermore, as $\varphi_{t}$ is a solution to \eqref{ast-t}, there exists $C>0$ such that for $t\in (0,1)$,
\begin{equation*}
\int_M\varphi_t^+\,d\mu_t=\int_{\{\varphi_t\,\geq\, 0\}}\varphi_t\,e^{-t\varphi_t+F}e^{-f}\omega^n\leq \frac{C}{t}.
\end{equation*}
Here, we have used the elementary fact that $\sup_{x\geq 0}xe^{-x}<\infty$. In particular, as $\varphi_t=\varphi_t^+-\varphi_t^{-}$, the last two inequalities
yield the desired conclusion, i.e., there exists $C>0$ such that for $t\in [t_{0},\,1)$,
\begin{equation*}
\int_M\varphi_t^-\,d\mu_t\leq C+\int_{\{\varphi_t\,\geq\, 0\}}\varphi_t\,e^{-t\varphi_t+F}e^{-f}\omega^n\leq C+\frac{C}{t}\leq C+\frac{C}{t_{0}}.
\end{equation*}
Finally, the asserted bound on the entropy follows from the fact that
$$\operatorname{Ent}(\mu_t,\nu)=
\int_M\log\left(\frac{\mu_t}{\nu}\right)\,d\mu_t=-t\int_M\varphi_t\,d\mu_t\le t\int_M\varphi_t^-\,d\mu_t\leq C,$$
where we have used that $\mu_t=e^{-t\varphi_t}\nu$ along the continuity path.
\end{proof}

The following consequence of a uniform bound on the entropy of $\mu_t$ from Corollary \ref{coro-bds-ene} yields a quantitative uniform absolute continuity of the measures $\mu_t$ with respect to $\nu$.
\begin{corollary}\label{coro-abs-cont}
Suppose that $G=K\exp(J\mathfrak k)$, where $K\subseteq G$ is a compact Lie subgroup of $G$ with Lie algebra 
$\mathfrak{k}$ satisfying $k^{*}\nu=\nu$ for every $k\in K$. Let $(\varphi_t)_{t\in[0,1)}\subset \mathcal{M}^{2}_{X}(M)$ be a solution to \eqref{ast-t}. Suppose that
$\mathcal{D}_{\omega,\,X}$ is proper in the sense of \eqref{properly}. Then there exists a positive constant $C>0$ such that for all $t\in [0,1)$ 
and $U\subset M$ a measurable set satisfying $\nu(U)\in (0,1)$,
\begin{equation*}
\mu_t(U)\leq \frac{C}{-\log(\nu(U))}.
\end{equation*}
\end{corollary}

\begin{proof}
For a bounded function $H$ on $M$, Jensen's inequality gives us that
\begin{equation*}
\fint_MH\,d\mu_t-\fint_M\log \left(\frac{\mu_t}{\nu}\right)\,d\mu_t\leq \log\left(\fint_Me^H\,d\nu\right).
\end{equation*}
Testing this inequality with $H:=(-\log\nu(U))\chi_U$, where $U$ is a measurable set satisfying $\nu(U)\in (0,1)$ and $\chi_{U}$ is the indicator function of $U$, one arrives at the fact that
\begin{equation*}
\mu_t(U)\leq \frac{C}{-\log\nu(U)}.
\end{equation*}
Here we have used Corollary \ref{coro-bds-ene} to bound $\int_M\log \left(\frac{\mu_t}{\nu}\right)\,d\mu_t$ uniformly from above.
\end{proof}

\section{The $C^{0}$-bound and intrinsic bound on the Hamiltonian potential $f$}\label{japanese}
\subsection{An a priori $C^{0}$-bound on the K\"ahler potential}\label{C0-poo}
Under the assumption of properness, we derive a weighted $C^{0}$-estimate along the continuity path \eqref{ast-t}. Set $$c_f:=1+|\min_Mf|,$$ so that in the growth bounds of Sections \ref{japanese}--\ref{imfat}, $f_t+c_f$ and $f+c_f$ are bounded from below by $1$ for all $t\in[0,1)$ thanks to Lemma \ref{lemma-inf-pot-fct}.

\begin{theorem}[Weighted $C^0$-estimate]\label{fuckmeee}
Let $(\varphi_t)_{t\in[0,1)}\subset \mathcal{M}^{2}_{X}(M)$ be a solution to \eqref{ast-t}. Assume $\varphi_t\in C^3_{loc}(M)$ for each $t\in[0,1)$ and 
suppose that $G=K\exp(J\mathfrak k)$, where $K\subseteq G$ is a compact Lie subgroup of $G$ with Lie algebra 
$\mathfrak{k}$ satisfying $k^{*}\nu=\nu$ for every $k\in K$. If the Ding functional $\mathcal{D}_{\omega,\,X}$ is proper in the sense of Definition \ref{properness-ding}, then there exist constants $C$ and $C'$ independent of $t$ such that for all $t\in[t_{0},\,1)$,
\begin{equation*}
 |\varphi_t|\leq C(f+c_f)\leq C'(f_t+c_f).
\end{equation*}
\end{theorem}

We split the proof into several steps.
We first establish the upper and lower bounds for the K\"ahler potential. We then compare the background potential $f$ with $f_t$, thereby completing the proof of Theorem \ref{fuckmeee}.

\subsubsection{Extrinsic upper bound on $\varphi_t$}
We first localise the maximum of $\varphi_t$.
\begin{prop}[A priori sup bound outside a compact set]\label{prop-sup-bd-pot-wei}
Let $(\varphi_t)_{t\in[0,1)}\subset \mathcal{M}^{2}_{X}(M)$ be a solution to \eqref{ast-t}. 
Then there exist positive constants $R$ and $C$ such that for all $t\in[0,1)$,
\begin{equation*}
\varphi_t\leq C(f+c_f)\max\left\{1,\,\max_{\{f\,\leq \,R\}}\varphi_t\right\}.\label{sup-bd-pot-wei}
\end{equation*}
\end{prop}

\begin{proof}
Since $\varphi_t$ is in $\mathcal{M}^{2}_{X}(M)$ by assumption, $\frac{\varphi_t}{f+n-1}\to0$ as $f\rightarrow +\infty$. 
Choose $R>0$ such that $f+n\geq 2$ say on $\{f\,\geq\,R\}$. If $\sup_{f\,\geq \,R} \varphi_t/(f+n-1)>0$ (otherwise there is nothing to prove) then define $M:=\max_{f\,\geq\, R}\varphi_t/(f+n-1)$. If there exists a point $x_0$ in $\{f\,>\, R\}$ such that $\varphi_t/(f+n-1)\big|_{x_0}=M$ then $\varphi_t-M(f+n-1)$ attains its maximum at $x_0$ on $\{f\,\geq\, R\}$. In particular, at $x_0$, 
\begin{equation*}
\varphi_t=M(f+n-1),\qquad X\cdot \varphi_t=MX\cdot f=2M(f+n),\qquad i\partial\bar{\partial}\varphi_t\leq M\omega_0\leq CM\omega,
\end{equation*}
for some uniform positive constant $C$. Here we have used Proposition \ref{mainprop}(iv), provided $R$ is chosen large enough.
Therefore, since $\varphi_t$ satisfies \eqref{ast-t}, at $x_0$,
\begin{equation*}
n\log (1+CM)\geq -\|F\|_{C^0}+M(f+n)-tM(f+n-1)=M\left(1+(1-t)(f+n-1)\right)-\|F\|_{C^0}\geq  M-\|F\|_{C^0}.
\end{equation*}
This bounds $M$ from above uniformly, as required.
\end{proof}

Under the assumption of properness of the Ding functional, we have a uniform upper bound on the growth of $\varphi_{t}$.
\begin{prop}\label{ireland}
Suppose that $G=K\exp(J\mathfrak k)$, where $K\subseteq G$ is a compact Lie subgroup of $G$ with Lie algebra 
$\mathfrak{k}$ satisfying $k^{*}\nu=\nu$ for every $k\in K$, and let $(\varphi_t)_{t\in[0,1)}$ be a solution to \eqref{ast-t} such that $\varphi_t\in  \mathcal{M}^{2}_{X}(M)$.
If the Ding functional $\mathcal{D}_{\omega,\,X}$ is proper in the sense of Definition \ref{properness-ding}, 
then there exist positive constants $C>0$ such that for all $t\in[0,\,1)$ and $x\in M$,
\begin{equation*}
\varphi_{t}(x)\leq C(f(x)+c_f).
\end{equation*}
\end{prop}

\begin{proof}
By Proposition \ref{prop-sup-bd-pot-wei}, it suffices to bound $\max_{\{f\,\leq\, R\}}\varphi_t$ for $R>0$ sufficiently large. It suffices to do this for $t\in[\delta,1)$ for fixed $\delta\in(0,1)$.

Corollary \ref{coro-bds-ene} gives us the bounds
\begin{equation}\label{eq:aubin}
I_{\omega,X}(\varphi_t)-J_{\omega,X}(\varphi_t)\le C\qquad\textrm{and}\qquad
\int_M\varphi_t^-\,d\mu_t\le C.
\end{equation}
Recall that
$$
\mu_t=e^{-t\varphi_t}\nu,\qquad
\nu=e^{F-f}\,\omega^n,\qquad
\nu(M)<\infty,
$$
and write $\mu_t(M):=V_0>0$, which is independent of $t$ by Lemma \ref{samebaby}.
All gradients and norms below are taken with respect to the fixed background
metric $g$ from Proposition \ref{mainprop}.

From the proof of equation (7.9) in \cite[Proposition 7.9]{ccd2}, the energy variation formula and integration
by parts along the affine path $(s\varphi_t)_{0\,\leq\,s\,\leq\,1}$ give us that
\begin{equation}\label{eq:cifarelli}
\begin{aligned}
I_{\omega,X}(\varphi_t)-J_{\omega,X}(\varphi_t)\geq c\int_M|\nabla\varphi_t|_g^2
\left(
\int_0^1s(1-s)^{n-1}e^{-sX\varphi_t/2}\,ds
\right)e^{-f}\,\omega^n
\end{aligned}
\end{equation}
for some $c>0$.
Specifically, one retains the $(1-s)^{n-1}\omega^{n-1}$ term in the positive
expansion of
$$
\omega_{s\varphi_t}^{\,n-1}
=\bigl((1-s)\omega+s\omega_{\varphi_t}\bigr)^{n-1}
$$
and uses the calculation in the aforementioned proof. For every $q\in\mathbb{R}$,
$$
\int_0^1s(1-s)^{n-1}e^{-sq}\,ds
\ge \frac{c_n}{(1+q_+)^2},
$$
where we write $\alpha_{+}=\max\{0,\,\alpha\}$ for any $\alpha\in\mathbb{R}$.
Indeed, restrict the integral to
$$
0\le s\le \frac{1}{2(1+q_+)},
$$
where $1-s\ge\frac12$ and $e^{-sq}\ge e^{-\frac{1}{2}}$. Consequently,
equations \eqref{eq:aubin} and \eqref{eq:cifarelli} imply that
\begin{equation}\label{eq:conlon}
\int_M
\frac{|\nabla\varphi_t|_g^2}
     {(1+(\frac{X}{2}\cdot\varphi_t)_+)^2}
e^{-f}\,\omega^n\le C.
\end{equation}

By Corollary \ref{coro-abs-cont}, we can choose $R>0$ sufficiently large such that, for $K_R=\{f\le R\}$,
$
\mu_t(K_R)\ge \frac{V_0}{2}
$
uniformly in $t$. For $L>0$, \eqref{eq:aubin} and the equation for $\mu_t$
give us that
$$
\mu_t(\{\varphi_t<-L\})\le \frac CL\qquad\textrm{and}\qquad
\mu_t(\{\varphi_t>L\})
\le e^{-\delta L}\nu(M).
$$
Choose $L$ sufficiently large that the sum of these bounds is at most $\frac{V_0}{4}$.
Then the $\mu_{t}$ measure of 
$
E_t:=K_R\cap\{|\varphi_t|\le L\}
$
is bounded below by
$
\mu_t(E_t)\ge \frac{V_0}{4}.
$
Since the ratio
$
\frac{\mu_t}{\omega^n}=e^{-t\varphi_t+F-f}
$
is uniformly bounded from above on $E_t$, there exists $a>0$ independent of $t$
such that
\begin{equation}\label{eq:babu}
\int_{E_t}\omega^n\ge a.
\end{equation}
Choose fixed, connected, relatively compact smooth domains
$$
K_R\Subset\Omega\Subset\Omega'\Subset M.
$$
Fix $t$, and set
$$
\varphi:=\varphi_t,\qquad
A:=1+\int_\Omega \varphi_+\,\omega^n.
$$
We claim that $A$ is uniformly bounded.

To this end, notice that since $\omega_\varphi>0$, we have the lower bound $\Delta_\omega\varphi\geq-n$ so that
$\Delta_\omega \varphi_+\ge-n$ in the weak sense. The standard local mean-value inequality then yields
\begin{equation}\label{eq:moser}
\max_{K_R}\varphi_+
\le C\left(1+\int_\Omega \varphi_+\,\omega^n\right)
=CA;
\end{equation}
cf.~the proof of \cite[Proposition 7.11]{ccd2}, here applied to the fixed background Laplacian. Proposition \ref{prop-sup-bd-pot-wei} now tells us that
\begin{equation}\label{eq:deruelle}
0\le \varphi_+\le CA\qquad\textrm{on $\Omega'$},
\end{equation}
where $C\ge1$ is independent of $t$. 

On $\{\varphi<0\}$, we have that $\mu_t\ge\nu$. Since $\nu$ and $\omega^n$ are
uniformly comparable on $\Omega'$, \eqref{eq:aubin} gives us that
$$
\int_{\Omega'}\varphi^-\,\omega^n
\le C\int_M\varphi^-\,d\nu
\le C\int_M\varphi^-\,d\mu_t
\le C.
$$
Together with \eqref{eq:deruelle}, this leads to the upper bound
$$
\int_{\Omega'}|\varphi|\,\omega^n\le CA.
$$
Choose a smooth function $0\le\chi\le1$, compactly supported in $\Omega'$,
with $\chi=1$ on $\Omega$. Using the integration by parts argument after equation (2.6) in the proof of
\cite[Proposition 2.4]{ccd2}, we obtain the upper bound
\begin{equation}\label{eq:calabi}
\int_\Omega\operatorname{tr}_{\omega}\omega_\varphi\,\omega^n\le
\int_{\Omega'}\chi\,\operatorname{tr}_{\omega}\omega_\varphi\,\omega^n=
n\int_{\Omega'}\chi\,\omega^n+\int_{\Omega'}\varphi\,\Delta_\omega\chi\,\omega^n\le CA.
\end{equation}

Now, the arithmetic-geometric mean inequality tells us that
$$
\left(\frac{\omega_\varphi^n}{\omega^n}\right)^{\frac{1}{n}}\le \frac1n\operatorname{tr}_\omega\omega_\varphi.
$$
Applying the inequality $(\log x)_+^2\le Cx$ to $x=\left(\frac{\omega_\varphi^n}{\omega^n}\right)^{\frac{1}{n}}$, we deduce from \eqref{eq:calabi}
that
\begin{equation}\label{eq:yau}
\int_\Omega\left(\log \frac{\omega_\varphi^n}{\omega^n}\right)_+^2\,\omega^n\le CA.
\end{equation}

Since $0\le t\le1$, we know that
$$
\left(\frac{X}{2}\cdot\varphi\right)_+\le \varphi_++\left(\log \frac{\omega_{\varphi}^n}{\omega^n}\right)_++|F|.
$$
Hence,
$$
\frac{1+\left(\frac{X}{2}\cdot\varphi\right)_+}{\varphi_++\sqrt A}
\le
1+\frac{1+|F|+\left(\log \frac{\omega_{\varphi}^n}{\omega^n}\right)_+}{\sqrt A}.
$$
By \eqref{eq:yau}, the boundedness of $F$ on $\Omega$, and the fact that $A\ge1$, it follows that
$$
\int_\Omega
\frac{(1+\left(\frac{X}{2}\cdot\varphi\right)_+)^2}{(\varphi_++\sqrt A)^2}\,\omega^n\le C.
$$
Since the weight $e^{-f}$ is bounded below by a positive constant on $\Omega$,
the Cauchy-Schwarz inequality and \eqref{eq:conlon} therefore give us that
\begin{equation*}
\int_\Omega\left|\nabla \left(\log\left(1+\frac{\varphi_+}{\sqrt A}\right)\right)\right|_g\,\omega^n\leq
\left(
\int_\Omega
\frac{|\nabla\varphi|_g^2}{(1+\left(\frac{X}{2}\cdot\varphi\right)_+)^2}\,\omega^n
\right)^{\frac{1}{2}}
\left(
\int_\Omega
\frac{(1+\left(\frac{X}{2}\cdot\varphi\right)_+)^2}{(\varphi_++\sqrt A)^2}\,\omega^n
\right)^{\frac{1}{2}}\leq C.
\end{equation*}
Applying the ordinary local $L^1$-Poincar\'e inequality on the fixed connected
domain $\Omega$ as in the proof of \cite[Proposition 4.1]{babu} now yields the inequality
\begin{equation*}
\int_\Omega\left|\log\left(1+\frac{\varphi_+}{\sqrt A}\right)-\overline{\log\left(1+\frac{\varphi_+}{\sqrt A}\right)}\right|\,\omega^n\leq C\quad\textrm{where}
\qquad\overline{\log\left(1+\frac{\varphi_+}{\sqrt A}\right)}:=\frac{1}{\int_\Omega \omega^n}\int_\Omega \log\left(1+\frac{\varphi_+}{\sqrt A}\right)\,\omega^n.
\end{equation*}
On $E_t$, we have the inequality $\varphi_+\leq L$, and so  
$0\le \log\left(1+\frac{\varphi_+}{\sqrt A}\right)\le\log(1+L)$ on $E_{t}$. Using this, we find that
\begin{equation*}
\begin{split}
\left(\int_{E_t}\omega^n\right)\overline{\log\left(1+\frac{\varphi_+}{\sqrt A}\right)}&\leq
\int_{E_t}\left|\log\left(1+\frac{\varphi_+}{\sqrt A}\right)-\overline{\log\left(1+\frac{\varphi_+}{\sqrt A}\right)}\right|\,\omega^n+\int_{E_t}\log\left(1+\frac{\varphi_+}{\sqrt A}\right)\,\omega^n\\
&\leq
C+\left(\int_{E_t}\omega^n\right)\log(1+L).
\end{split}
\end{equation*}
From \eqref{eq:babu}, we deduce that $\overline{\log\left(1+\frac{\varphi_+}{\sqrt A}\right)} \leq C$, and correspondingly that
\begin{equation}\label{eq:jensen}
\int_\Omega\log\left(1+\frac{\varphi_+}{\sqrt A}\right)\,\omega^n\le C.
\end{equation}

Finally, the function
$$
s\longmapsto\log\left(1+\frac{s}{\sqrt A}\right)
$$
is concave and vanishes at $s=0$. Since $0\le \varphi_+\le CA$ on $\Omega$, 
$$
\log\left(1+\frac{\varphi_+}{\sqrt A}\right)
\ge
\frac{\varphi_+}{CA}\log(1+C\sqrt A).
$$
Next, integrating over $\Omega$, using \eqref{eq:jensen} and the fact that
$\int_\Omega \varphi_+\,\omega^n=A-1,$
we obtain the bound
$$
C\ge
\frac{A-1}{CA}\log(1+C\sqrt A).
$$
If $A\ge2$, then the right-hand side is at least
$
\frac1{2C}\log(1+C\sqrt A),
$
from which we see that $A$ is uniformly bounded, as claimed.

Equation \eqref{eq:moser} gives us that
$\max_{\{f\le R\}}\varphi_t\le C_R$
uniformly for $t\in[\delta,1)$. An application of Proposition \ref{prop-sup-bd-pot-wei} now leads to the desired result.
\end{proof}

\subsubsection{Intrinsic lower bound on $\varphi_{t}$}

We next localise the minimum of $\varphi_t$.
\begin{prop}[A priori inf bound outside a compact set]\label{prop-inf-bd-pot-wei}
Let $(\varphi_t)_{t\in[0,1)}$ be a solution to \eqref{ast-t} such that $\varphi_t\in \mathcal{M}^{2}_{X}(M)$. Suppose that $\varphi_t\in C^3_{\textrm{loc}}(M)$ for each $t\in[0,1)$.
Then for all $\delta\in(0,\,1)$, there exists a positive constant $R_{\delta}>0$ such that for all $t\in[\delta,1)$ and $p\in\{X=0\}$,
\begin{equation*}
\frac{\varphi_t-t^{-1}\|F\|_{C^0}}{f_t}\geq \min\left\{0,\min_{\partial B_{g_{t}}(p,R_{\delta})}\frac{\varphi_t-t^{-1}\|F\|_{C^0}}{f_t}\right\}\label{inf-bd-pot-wei}
\end{equation*}
on $M\setminus B_{g_{t}}(p,R_{\delta})$.
\end{prop}

\begin{proof}
It suffices to prove this result for $t\in[\delta,1)$ for fixed $\delta\in(0,1)$.

We begin by recalling that $\varphi_t$ satisfies the differential inequality $\Delta_{g_{t},\,X}\varphi_t+2t\varphi_t\leq 2F$. In particular, since $F$ is bounded, 
$\tilde{\varphi_t}:=\varphi_t-t^{-1}\|F\|_{C^0}$, $t\in(0,1)$, satisfies
\begin{equation*}
\Delta_{g_{t},\,X}\tilde{\varphi_t}+2t\tilde{\varphi_t}\leq2\left(F-\|F\|_{C^0}\right)\leq 0.
\end{equation*}
Now, thanks to Proposition \ref{prop-inf-low-bd-pot-fct}, we can assume $f_t\geq 1$ outside $B_{g_{t}}(p,R_0)$ for some positive constant $R_0$ independent of $t\in[\delta,1)$.
Observe that $2f+X\cdot{\tilde{\varphi_t}}=2f+X\cdot\varphi_t$. In particular, Lemma \ref{lemma-drift-op-pot-fct} holds true with $\tilde{\varphi_t}$ in place of $\varphi_t$. 
For the sake of clarity, we omit the tilde on $\varphi_t$ in what follows.

Thanks to Lemma \ref{lemma-drift-op-pot-fct}, on $M\setminus B_{g_{t}}(p,R_0)$, we have that
\begin{equation*}
\begin{split}
\Delta_{g_{t},\,X}\left(\frac{\varphi_t}{f_t}\right)&=\frac{\Delta_{g_{t},\,X}\varphi_t}{f_t}+2\left\langle\nabla^{g_{t}}\varphi_t,\nabla^{g_{t}}f_t^{-1}\right\rangle_{g_{t}}+\varphi_t\Delta_{g_{t},\,X}f_t^{-1}\\
&=\frac{\Delta_{g_{t},\,X}\varphi_t}{f_t}-2\left\langle\nabla^{g_{t}}\left(\frac{\varphi_t}{f_t}\right),\nabla^{g_{t}}\ln f_t\right\rangle_{g_{t}}-2\frac{|X|^2_{g_{t}}}{f_t^2}\left(\frac{\varphi_t}{f_t}\right)-\frac{\Delta_{g_{t},\,X}f_t}{f_t^2}\varphi_t+2\left(\frac{|X|^2_{g_{t}}}{f_t^3}\right)\varphi_t\\
&= \frac{\Delta_{g_{t},\,X}\varphi_t}{f_t}-2\left\langle\nabla^{g_{t}}\left(\frac{\varphi_t}{f_t}\right),\nabla^{g_{t}}\ln f_t\right\rangle_{g_{t}}+2\frac{\varphi_t}{f_t}-(1-t)\frac{X\cdot\varphi_t}{f_t}
\frac{\varphi_t}{f_t}\\
&\leq (1-t)\left(2-\frac{X\cdot\varphi_t}{f_t}\right)\frac{\varphi_t}{f_t}-2\left\langle\nabla^{g_{t}}\left(\frac{\varphi_t}{f_t}\right),\nabla^{g_{t}}\ln f_t\right\rangle_{g_{t}}.
\end{split}
\end{equation*}
Since $t<1$, if $\frac{\varphi_t}{f_t}$ assumes its minimum at a point $x_0 \in M\setminus B_{g_{t}}(p,R_0)$, then the minimum principle implies that at that point $x_0$,
\begin{equation*}
0\leq (1-t)\left(2-\frac{X\cdot\varphi_t}{f_t}\right)\frac{\varphi_t}{f_t}\bigg|_{x_0}.
\end{equation*}
At $x_0$, the gradient vanishes, and so $$0=X\cdot \left(\frac{\varphi_t}{f_t}\right)\bigg|_{x_0}=\frac{X\cdot\varphi_t}{f_t}-\frac{|X|^2_{g_{t}}}{f_t^2}\varphi_t\bigg|_{x_0}.$$
Thus,
\begin{equation*}
0\leq \left(2-\frac{|X|^2_{g_{t}}}{f_t}\frac{\varphi_t}{f_t}\right)\frac{\varphi_t}{f_t}\bigg|_{x_0},
\end{equation*}
which implies in particular that $\varphi_t(x_0)\geq 0$. This leads to the desired estimate.
\end{proof}

Contrary to the upper bound, we use the localisation to obtain an initial intrinsic lower bound on the growth of $\varphi_{t}$.
\begin{prop}\label{rough-unif-low-bd}
Let $(\varphi_t)_{t\in[0,1)}$ be a solution to \eqref{ast-t} such that $\varphi_t\in \mathcal{M}^{2}_{X}(M)$. Suppose that
$\varphi_t\in C^3_{\mathrm{loc}}(M)$ for each $t\in[0,1)$, that $G=K\exp(J\mathfrak{k})$, where $K\subseteq G$ is a compact Lie
subgroup with Lie algebra $\mathfrak{k}$ and $k^*\nu=\nu$ for every $k\in K$, and that
$\mathcal{D}_{\omega,\,X}$ is proper in the sense of \eqref{properly}. Then there exists a positive constant $C>0$ such that for all $t\in[0,\,1)$ and $x\in M$,
\begin{equation*}
\varphi_{t}(x)\geq -C(f_{t}(x)+c_f).
\end{equation*}
\end{prop}

\begin{proof}
It suffices to prove the corresponding estimate on any interval of the form $(t_0,1)$ with $t_0\in(0,1)$. 

By Corollary \ref{coro-bds-ene}, there exists $C>0$ such that for all $t\in[0,1)$,
$$\int_{M}\varphi_t^-\,e^{-f_t}\omega_t^{n}\leq C.$$
By Proposition \ref{prop-loc-sob-unif-inequ}, local Sobolev inequalities hold inside $B_{g_{t}}(x,\,\delta_R)$ compactly contained in $B_{g_{t}}(p,\,R)$
for $R>1$ and some $\delta_{R}\in(0,\,1)$. Multiplying the differential inequality $\Delta_{\omega_t,\,X}\varphi_t+t\varphi_t\leq F$ by powers
of $(\varphi_t)^-:=\max\{-\varphi_t,0\}$, a Nash-Moser iteration eventually leads to the bound
\begin{equation*}
\sup_{B_{g_{t}}\left(x,\,\frac{\delta_R}{2}\right)}(\varphi_t)^{-}\leq C\left(1+\int_{B_{g_{t}}\left(x,\,\delta_R\right)}(\varphi_t)^{-}\,\omega_{t}^n\right)
\end{equation*}
for some uniform positive constant $C$. Next, by \eqref{eq:aubin}, observe that the right-hand side of the previous inequality satisfies
\begin{equation*}
\begin{split}
\int_{B_{g_{t}}\left(x,\,\delta_R\right)}(\varphi_t)^{-}\omega_{t}^n&\leq e^{\sup_{B_{g_{t}}\left(x,\,\delta_R\right)}f_{t}}\int_{B_{g_{t}}\left(x,\,\delta_R\right)}(\varphi_t)^{-}\,e^{-f_{t}}\omega_t^n\\
&\leq e^{\sup_{B_{g_{t}}\left(x,\,\delta_R\right)}f_{t}}\int_{\{\varphi_t\leq 0\}}(-\varphi_t)\,e^{-f_{t}}\omega_{t}^n\\
&\leq Ce^{\sup_{B_{g_{t}}\left(x,\,\delta_R\right)}f_{t}}\leq Ce^{\sup_{B_{g_{t}}\left(p,\,R\right)}f_{t}}.
\end{split}
\end{equation*}
Invoking Proposition \ref{prop-inf-bd-pot-wei}, we then deduce that $\varphi_t\geq -C(1+f_{t})$ for all $t\in(t_0,\,1)$, as required.
\end{proof}

\subsubsection{Extrinsic lower bound on $\varphi_t$}

Both estimates give a uniform extrinsic lower bound on $\varphi_{t}$ in the following way.
\begin{prop}\label{uk}
Let $(\varphi_t)_{t\in[0,1)}$ be a solution to \eqref{ast-t} such that $\varphi_t\in \mathcal{M}^{2}_{X}(M)$. Suppose that
$\varphi_t\in C^3_{\mathrm{loc}}(M)$ for each $t\in[0,1)$, that $G=K\exp(J\mathfrak{k})$, where $K\subseteq G$ is a compact Lie
subgroup with Lie algebra $\mathfrak{k}$ and $k^*\nu=\nu$ for every $k\in K$, and that
$\mathcal{D}_{\omega,\,X}$ is proper in the sense of \eqref{properly}. Then there exists a positive constant $C>0$ such that for all $t\in[0,1)$,
\begin{equation*}
\varphi_t\geq -C(f+c_f).
\end{equation*}
\end{prop}

\begin{proof}
Set $m_0:=\min_M f=\min_M f_t$ by Lemma \ref{lemma-inf-pot-fct}, fix $R>1$, and take $r_0$ so large that $f=\frac{r^2}{2}-n$ for $r\ge r_0$.
 If $r\ge r_0$ and
$f_t(r,\,x)\le R$, then $f_t(s,\,x)\le R$ for
$r_0\le s\le r$ because $X\cdot f_t\ge0$. Integrating
$s\partial_s\varphi_t=2(f_t+n)-s^2$ and applying
Propositions \ref{ireland} and \ref{rough-unif-low-bd}
at $r_0$ and $r$ respectively, we find that
$\frac{r^2}{2}\le2(R+n)\log r+C_R$. Thus, $r\le C_R$ and the
latter proposition bounds $\varphi_t^-$ on $\{f_t\le R\}$, and so we obtain
\begin{equation}
\begin{split}\label{upp-bd-phi-f}
\sup_{\{f_t\le R\}}\left(\varphi_t^-+(f+c_f)\right)\leq C_R',
\end{split}
\end{equation}
where $C_R'>0$ denotes a uniform positive constant. 

In order to show the desired result on a lower bound of $\varphi_t$ in terms of $f$, consider
 the function $\frac{\varphi_t}{f+c}$ on $M$, where $f+c>0$ on $M$ by choice of $c$. This function converges to $0$ at infinity by virtue of the growth
 of $\varphi_t=o(f)$. If $\inf_{M}\frac{\varphi_t}{f+c}<0$, then it attains its minimum $m$ at a point in $M$. At such a point $x_0$, 
 $X\cdot \varphi_t=mX\cdot f$ so that 
 $m_0\le f_t(x_0)=f(x_0)+\frac{m}{2}X\cdot f(x_0)\le f(x_0)$,
as $m<0$ and $X\cdot f\ge0$. If $x_0\in K$, where $K:=\{f\,\leq \, R_0\} $ for some $R_0>0$ is a compact subset sufficiently large so that $X\cdot f=2(f+n)$ on $M\setminus K$, 
then $f_t(x_0)\leq C(R_0)$ so that \eqref{upp-bd-phi-f} gives the expected lower bound on $\varphi_t$ at $x_0$. 
If $x_0\in M\setminus K$, then $m_0\leq (m+1)f(x_0)$ so that $m\geq -1-|m_0| R_0^{-1}$ which results in the desired lower bound on $\varphi_t$.
\end{proof}

\begin{corollary}\label{coro-f-t-f}
Let $(\varphi_t)_{t\in[0,1)}$ be a solution to \eqref{ast-t} such that $\varphi_t\in \mathcal{M}^{2}_{X}(M)$. Assume that $\varphi_t\in C^3_{\textrm{loc}}(M)$ for each $t\in[0,1)$,
that $G=K\exp(J\mathfrak{k})$, where $K\subseteq G$ is a
compact Lie subgroup with Lie algebra $\mathfrak{k}$ and $k^*\nu=\nu$
for every $k\in K$, and that $\mathcal{D}_{\omega,\,X}$ is proper in the sense of \eqref{properly}. Then there exists a positive constant $C>0$ such that for all $t\in[0,1)$,
\begin{equation*}
f_t\leq C(f+c_f)\quad\textrm{and}\quad f\leq C(f_t+c_f)\quad\text{on $M$}.
\end{equation*}
\end{corollary}

\begin{proof}
Regarding the first estimate, let $(\gamma_s)_{s\in \R}$ be the flow of $X$. Then $\gamma_s^*f_t$ is non-decreasing with respect to the variable $s$. Therefore, if $x\in M$,
then
\begin{equation*}
\begin{split}
f_t(x)&\leq \int_0^1\gamma_s^*f_t(x)\,ds\\
&=\int_0^1\left(\gamma_s^*f(x)+\frac{1}{2}\frac{d}{ds}\left(\gamma_s^*\varphi_t(x)\right)\right)\,ds\\
&\leq C(f(x)+1)+\frac{1}{2}\left(\gamma_1^*\varphi_t(x)-\varphi_t(x)\right)\\
&\leq C(f(x)+1)+C(\gamma_1^*f(x)+1)+C(f(x)+1),
\end{split}
\end{equation*}
where we have used Propositions \ref{ireland} and \ref{uk}. 

As for the second bound, because of \eqref{upp-bd-phi-f}, it suffices to prove that there exists a constant $C>0$
such that for all $t\in[0,1)$, $f\leq C(f_t+1)$ on $\{f_t\,\geq\,R\}$ for $R >0$ sufficiently large. 
Now, consider the quotient $Q:=\frac{f+n}{f_t}$ on the super-level set $\{f_t\,\geq\,R\}$. By assumption on the growth 
of $\varphi_t$, it converges to $1$ as $f$ tends to $+\infty$. Suppose that it attains its maximum $Q_0$ on $\{f_t\,\geq\,R\}$ at an interior point $x_0$. If $Q_0>0$, then at $x_0$ we have
that 
\begin{equation*}
\begin{split}
2(f+n)&=Q_0X\cdot f_t,\\
Q_0\Delta_{\omega_t,\,X}f_t&\geq Q_0\Delta_{\omega_t,\,X}f_t+f_t\Delta_{\omega_t,\,X}Q\\
&=  \Delta_{\omega_t,\,X}(Q\cdot f_t)=\Delta_{\omega_t,\,X}f\\
&=\tr_{\omega_t}\omega_0-(f+n)\geq -(f+n),
\end{split}
\end{equation*}
where we have used the previously established bound $f_t\leq C(f+1)$ to guarantee that on $\{f_t\,\geq\,R\}$, $i\partial\bar{\partial}f=\omega_0$ and $X\cdot f=2(f+n)$ by
 Proposition \ref{mainprop}(iv). Since $\Delta_{\omega_t,\,X}f_t=-tf_t-(1-t)f$, we conclude that
\begin{equation*}
(1-t)Q_0(-f_t+f)\leq 0,
\end{equation*}
i.e., $f\leq f_t$ at $x_0$ since $Q_0>0$, so that $Q_0\leq 1+n\cdot R^{-1}$, as required.
\end{proof}

\subsection{A priori estimates on the $X$-derivative}
The following proposition gives an a priori intrinsic bound on the volume ratio or equivalently, an a priori bound on the $X$-derivative of any solution $\varphi_{t}$ to \eqref{ast-t}.

\begin{prop}[Intrinsic bounds on the volume ratio]\label{prop-bds-vol-ratio}
Let $(\varphi_t)_{t\in[0,1)}$ be a solution to \eqref{ast-t} such that $\varphi_t\in \mathcal{M}^{2}_{X}(M)$. Assume $\varphi_t\in C^3_{loc}(M)$ for each $t\in[0,1)$ and that $\varphi_t\geq -c(f_t+1)$ for some uniform positive constant $c$. Then there exists positive constants $\lambda$, $\mu$ and $C$ such that for all $t\in[0,\,1)$,
\begin{equation*}
-\lambda \varphi_t-\mu f_{t}-C\leq \log\left(\frac{\omega_{t}^n}{\omega^n}\right)\leq \mu f_{t}+C\qquad\text{on $M$.}
\end{equation*}
Equivalently,
\begin{equation*}
-\lambda \varphi_t-\mu f_{t}-C\leq\left(X\cdot\varphi_t-2t\varphi_t\right)\leq \mu f_{t}+C\qquad \text{on $M$.}
\end{equation*}
\end{prop}

\begin{remark}
The assumption on $\varphi_t$ in Proposition \ref{prop-bds-vol-ratio} holds true by Proposition \ref{rough-unif-low-bd}.
\end{remark}

\begin{proof}
It suffices to prove the statement for an interval of the form $[t_0,1)$ with $t_0\in(0,1)$. The upper bound is a simple observation that:
\begin{equation*}
\begin{split}
\log\left(\frac{\omega_{t}^n}{\omega^n}\right)&=\left(\frac{X}{2}\cdot\varphi_t-t\varphi_t+F \right)\\
&=\left(f_{t}-f-t\varphi_t+F \right)\\
&\leq \left(f_{t}+C\right)-t\varphi_t\\
&\leq C\left(f_{t}+1\right),
\end{split}
\end{equation*}
where $C$ is a positive constant that can vary from line to line.
Here we have used the fact that $f$ is bounded from below and the fact that $F$ is bounded (from above) in the second line together with the assumption on $\varphi_{t}$ in the last inequality.\\

It remains to prove the lower bound on $X\cdot\varphi_t-2t\varphi_t$.\\

Using Lemma \ref{lemma-drift-op-pot-fct} and the fact that both $\frac{X}{2}\cdot f-f$ and $|i\partial\bar{\partial}f|_{g}$ are uniformly bounded on $M$ by Proposition \ref{mainprop}(iv), we compute that
\begin{equation*}
\begin{split}
\Delta_{\omega_{t}}\left(\frac{X}{2}\cdot\varphi_t-t\varphi_t\right)-\frac{X}{2}\cdot \left(\frac{X}{2}\cdot\varphi_t-t\varphi_t\right)&=\frac{X}{2}\cdot f-f-\Delta_{\omega_{t}}f-t\Delta_{\omega_{t}}\varphi_t\\
&\leq C-\tr_{\omega_{t}}(i\partial\bar{\partial}f)+t\tr_{\omega_{t}}\omega\\
&\leq C+C\tr_{\omega_{t}}\omega.
\end{split}
\end{equation*}
For $\lambda>0$ fixed, we therefore find that
\begin{equation*}
\begin{split}
\Delta_{\omega_{t}}\left(\frac{X}{2}\cdot\varphi_t-t\varphi_t+\lambda\varphi_t\right)&-\frac{X}{2}\cdot \left(\frac{X}{2}\cdot\varphi_t-t\varphi_t+\lambda\varphi_t\right)\leq C+(C-\lambda)\tr_{\omega_{t}}\omega+n\lambda-\lambda\left(\frac{X}{2}\cdot\varphi_t\right)\\
&= C+(C-\lambda)\tr_{\omega_{t}}\omega+n\lambda-\lambda\left(\frac{X}{2}\cdot\varphi_t-t\varphi_t\right)-\lambda t\varphi_t\\
&\leq C+(C-\lambda)\tr_{\omega_{t}}\omega+n\lambda-\lambda\left(\frac{X}{2}\cdot\varphi_t-t\varphi_t\right)+\lambda C(f_{t}+1),
\end{split}
\end{equation*}
where we have used the lower bound on $\varphi_{t}$ in the last line which holds true by assumption. For $\mu>0$, Lemma \ref{lemma-drift-op-pot-fct} now gives us that
\begin{equation*}
\begin{split}
&\Delta_{\omega_{t}}\left(\frac{X}{2}\cdot\varphi_t-t\varphi_t+\lambda\varphi_t+\mu f_{t}\right)-\frac{X}{2}\cdot \left(\frac{X}{2}\cdot\varphi_t-t\varphi_t+\lambda\varphi_t+\mu f_{t}\right)\\
&\leq C+(C-\lambda)\tr_{\omega_{t}}\omega+n\lambda-\lambda\left(\frac{X}{2}\cdot\varphi_t-t\varphi_t\right)+\lambda C(f_{t}+1)-\mu f_{t}+\mu(1-t)\left(\frac{X}{2}\cdot\varphi_t\right)\\
&\leq C+(C-\lambda)\tr_{\omega_{t}}\omega+n\lambda-\lambda\left(\frac{X}{2}\cdot\varphi_t-t\varphi_t\right)+\lambda  C(f_{t}+1)-\mu f_{t}+\mu(1-t) (f_{t}+C)\\
&=(C-\lambda)\tr_{\omega_{t}}\omega-\lambda\left(\frac{X}{2}\cdot\varphi_t-t\varphi_t\right)+(\lambda C-t\mu)f_{t}+C(n,\lambda,\mu).
\end{split}
\end{equation*}
Here, $C(n,\lambda,\mu)$ is a uniform positive constant depending on $n$, $\lambda$ and $\mu$ only,
and we have used the fact that $f$ is bounded from below by Proposition \ref{mainprop}(iv) in the second inequality.

We next set $\lambda:=2C$ and choose $\mu>t_0^{-1}\lambda C$ such that $\lambda\varphi_t+\mu f_t$ is uniformly bounded from below, a fact we can ensure by assumption
on $\varphi_{t}$. Using the uniform lower bound on $f_{t}$ given by Lemma \ref{lemma-inf-pot-fct}, these choices then imply that
\begin{equation}
\begin{split}\label{final-min-ppe-drift}
\Delta_{\omega_{t}}\left(\frac{X}{2}\cdot\varphi_t-t\varphi_t+\lambda\varphi_t+\mu f_{t}\right)&-\frac{X}{2}\cdot \left(\frac{X}{2}\cdot\varphi_t-t\varphi_t+\lambda\varphi_t+\mu f_{t}\right)\\
&\leq-C\tr_{\omega_{t}}\omega+2C\left(t\varphi_t-\frac{X}{2}\cdot\varphi_t\right)+C(n,\lambda,\mu)\\
&\leq -nC\left(\frac{\omega^n}{\omega_{t}^n}\right)^{\frac{1}{n}}+2C\left(t\varphi_t-\frac{X}{2}\cdot\varphi_t\right)+C(n,\lambda,\mu)\\
&=-nCe^{\frac{t\varphi_t-\frac{X}{2}\cdot\varphi_t-F}{n}}+2C\left(t\varphi_t-\frac{X}{2}\cdot\varphi_t\right)+C(n,\lambda,\mu).
\end{split}
\end{equation}
Now, by assumption on the growth of $\varphi_t$ for each $t\in[0,1)$ together with its first derivatives, the function $\frac{X}{2}\cdot\varphi_t-t\varphi_t+\lambda\varphi_t+\mu f_{t}$ is proper and bounded from below. In particular, it attains a minimum at some point in $M$. At such a point, the minimum principle applied to \eqref{final-min-ppe-drift} gives us that
\begin{equation*}
\begin{split}
nCe^{\frac{t\varphi_t-\frac{X}{2}\cdot\varphi_t-F}{n}}\leq 2C\left(t\varphi_t-\frac{X}{2}\cdot\varphi_t-F\right)+C(n,\lambda,\mu).
\end{split}
\end{equation*}
Now, we recall that for any $\varepsilon>0$, $x\leq \varepsilon e^x-(1+\log\varepsilon)$ for $x\in\mathbb{R}$. Let us apply this elementary inequality to $x:=(t\varphi_t-\frac{X}{2}\cdot\varphi_t-F)/n$ and $\varepsilon:=1/4$ to get
 in turn that
 \begin{equation*}
 e^{t\varphi_t-\frac{X}{2}\cdot\varphi_t}\leq C(n,\lambda,\mu),
 \end{equation*} at that point. Here $C(n,\lambda,\mu)$ can vary from line to line.
Finally, since $\lambda\varphi_t+\mu f_{t}$ is bounded from below by the very choice of $\lambda$ and $\mu$
we obtain the expected lower bound on the logarithm of the volume ratio $\frac{\omega_{t}^n}{\omega^n}:$
\begin{equation*}
\left(\frac{X}{2}\cdot\varphi_t-t\varphi_t\right)+\lambda\varphi_t+\mu f_{t}\geq -\log C(n,\lambda,\mu)-C\geq -C',
\end{equation*}
for some uniform positive constant $C'$.
\end{proof}

\subsection{Bounds on moments}
We next bound the moments of $\varphi_{t}$.
\begin{lemma}\label{bds-moments-pot}
Let $(\varphi_t)_{t\in[0,1)}$ be a solution to \eqref{ast-t} such that $\varphi_t\in \mathcal{M}^{2}_{X}(M)$. Assume $\varphi_t\geq -c(f_t+1)$ for some uniform positive constant $c$. Then for any $p\geq 1$, there exists $C(p)>0$ such that for all $t\in[0,\,1)$,
\begin{equation*}
\int_M|t\varphi_t|^p\,e^{-f_{t}}\omega_{t}^n\leq C(p).
\end{equation*}
\end{lemma}

\begin{proof}
On one hand, since $\varphi_t$ is a solution to \eqref{ast-t}, we have that
\begin{equation*}
\begin{split}
\int_{\{\varphi_t> 0\}}|t\varphi_t|^p\,e^{-f_{t}}\omega_{t}^n&=\int_{\{\varphi_t> 0\}}(t\varphi_t)^p\,e^{-t\varphi_t+F}e^{-f}\omega^n\\
&\leq C(p)\int_Me^F\,e^{-f}\omega^n\leq C(p),
\end{split}
\end{equation*}
where we have used the fact that $x^pe^{-x}\leq C(p)$ for all $x\geq 0$.

On the other hand, by the assumption on an inf bound on $\varphi_t$, we have that
\begin{equation*}
\begin{split}
\int_{\{\varphi_t\leq0\}}|t\varphi_t|^p\,e^{-f_{t}}\omega_{t}^n&\leq t^p\int_{\{\varphi_t\leq0\}}(Cf_{t}+C)^p\,e^{-f_{t}}\omega_{t}^n\\
&\leq (Ct)^p\int_{\{\varphi_t\leq0\}}(f_{t}+1+|\min_Mf|)^p\,e^{-f_{t}}\omega_{t}^n\\
&\leq C,
\end{split}
\end{equation*}
where $C$ is a positive constant independent of $t\in[0,\,1)$ that may vary from line to line, and we have invoked Lemma \ref{lemma-preserved-int} with $G(x):=(x+1+|\min_Mf|)^p$
in the last line. From these two observations, the lemma follows.
\end{proof}

What follows next is a bound on the moments of $f$ and $X\cdot\varphi_t$, which one derives from those on $\varphi_{t}$.
\begin{corollary}\label{lovelyy}
Let $(\varphi_t)_{t\in[0,1)}$ be a solution to \eqref{ast-t} such that $\varphi_t\in \mathcal{M}^{2}_{X}(M)$. Assume $\varphi_t\in C^3_{loc}(M)$ for each $t\in[0,1)$ and that $\varphi_t\geq -c(f_t+c_f)$ for some uniform positive constant $c$. Then for any $p\geq 1$, there exists $C(p)>0$ such that for all $t\in[0,\,1)$,
\begin{equation*}
\int_M\left(|f|^p+|X\cdot\varphi_t|^p\right)\,e^{-f_{t}}\omega_{t}^n\leq C(p).
\end{equation*}
\end{corollary}

\begin{proof}
By Propositions \ref{rough-unif-low-bd} and \ref{prop-bds-vol-ratio}, we have that
\begin{equation}
\begin{split}\label{bd-moment-rad-der}
\int_M|X\cdot\varphi_t|^p\,e^{-f_{t}}\omega_{t}^n&\leq C(p,\lambda,\mu)\int_M\left(|\varphi_t|^p+|f_{t}|^p\right)\,e^{-f_{t}}\omega_{t}^n\\
&= C(p,\lambda,\mu)\frac{1}{t^{p}}\int_M\left(|t\varphi_t|^p+|tf_{t}|^p\right)\,e^{-f_{t}}\omega_{t}^n\\
&\leq C(p,\lambda,\mu,\,\delta)\left(1+\int_M|f_{t}|^p\,e^{-f_{t}}\omega_{t}^n\right)\\
&\leq C,
\end{split}
\end{equation}
where we have used Lemma \ref{bds-moments-pot} in the penultimate line, together with Lemma \ref{lemma-preserved-int} with $G(x):=x^p$ in the last line.
Since $|f|\leq |X\cdot\varphi_t|+|f_{t}|$ pointwise on $M$ by the triangle inequality, \eqref{bd-moment-rad-der} together with Lemma \ref{lemma-preserved-int} applied once more to $G(x):=x^p$ gives the desired uniform bound on $\int_M|f|^p\,e^{-f_{t}}\omega_{t}^n$.
\end{proof}

\section{Higher order a priori estimates}\label{section-higher-order}

We now proceed with the higher order estimates.
\subsection{A priori $C^2$ estimates}
The next lemma is an appropriate version of Yau's Schwarz lemma \cite{Calabiconj}. It can be viewed as a parabolic version of it, given the drift term comprising the real holomorphic vector field $X$.

\begin{lemma}[Schwarz lemma]\label{gal-Schwarz-lemma}
Let $s:(M,\omega_{t})\rightarrow (N,\eta)$ be a holomorphic map between two K\"ahler manifolds with associated Riemannian metrics $g_{t}$ and $h$ respectively, such that $|\partial s|$ never vanishes on $M$. Assume that for some real holomorphic vector field $X$ on $M$ and a parameter $t\in[0,\,1)$, $$\Ric(g_{t})+\frac{1}{2}\mathcal{L}_Xg_{t}\geq tg_{t}+(1-t)s^*h.$$  Then
\begin{equation*}
\begin{split}
\Delta_{\omega_{t},\,X}\log \tr_{\omega_{t}}s^*\eta&\geq t+(1-t)\frac{(s^*\eta,s^*\eta)_{\omega_{t}}}{\tr_{\omega_{t}}s^*\eta}-\frac{1}{2}\frac{\tr_{\omega_{t}}\left(\mathcal{L}_{X}s^*\eta\right)}{\tr_{\omega_{t}}s^*\eta}-\frac{\omega_{t}\otimes_{\tr}\Rm(h)(\partial s,\bar{\partial}s,\partial s,\bar{\partial}s)}{\tr_{\omega_{t}}s^*\eta},
\end{split}
\end{equation*}
where
\begin{equation*}
\begin{split}
\omega_{t}\otimes_{\tr}\Rm(h)(\partial s,\bar{\partial}s,\partial s,\bar{\partial}s)&:=g_t^{i\bar{j}}g_t^{k\bar{l}}\Rm(h)_{\alpha\bar{\beta}\gamma\bar{\delta}}\,\partial_i s^{\alpha} \,\overline{\partial_{j} s^{\beta}}\,\partial_ks^{\gamma}\,\overline{\partial_{l} s^{\delta}}
\end{split}
\end{equation*}
and
\begin{equation*}
\begin{split}
(s^*\eta,s^*\eta)_{\omega_{t}}&=(\tr_{\omega_{t}}s^*\eta)^2-n(n-1)\left(\frac{s^*\eta\wedge s^*\eta\wedge\omega_{t}^{n-2}}{\omega_{t}^{n}}\right).
\end{split}
\end{equation*}
\end{lemma}

\begin{proof}
This is essentially taken from \cite[Theorem $3.2.6$]{Bou-Eys-Gue} and \cite[Section $7$]{Jef-Maz-Rub}. Here we use the identity
\begin{equation*}
X\cdot  \tr_{\omega_{t}}s^*\eta=\tr_{\omega_{t}}\left(\mathcal{L}_{X}s^*\eta\right)-\left(\mathcal{L}_{X}\omega_t,s^*\eta\right)_{\omega_t}.
\end{equation*}
\end{proof}

The main result of this section is the following $C^2$ a priori estimate.
\begin{prop}[Intrinsic $C^2$-bounds]\label{prop-bds-C2}
Let $(\varphi_t)_{t\in[0,1)}$ be a solution to \eqref{ast-t} such that $\varphi_t\in \mathcal{M}^{2}_{X}(M)$. Assume $\varphi_t\in C^4_{loc}(M)$ for each $t\in[0,1)$ and that $\varphi_t\geq -c(f_t+1)$ for some uniform positive constant $c$. Then there exists positive constants $\lambda,\,\mu,$ and $C$ such that for all $t\in[0,1)$,
\begin{equation*}
\log\tr_{\omega_{t}}\omega\leq \lambda \varphi_t+\mu f_{t}+C\qquad \textrm{on $M$.}
\end{equation*}
\end{prop}

\begin{proof}
Applying Lemma \ref{gal-Schwarz-lemma} to $(N,\,\eta)=(M,\omega)$ with $s:=\Id$, we obtain
\begin{equation*}
\Delta_{\omega_{t},\,X}\log\tr_{\omega_{t}}\omega\geq -C\tr_{\omega_{t}}\omega-C.
\end{equation*}
Thus, using \eqref{ast-t}, we find that for $\lambda>0$,
\begin{equation*}
\begin{split}
\Delta_{\omega_{t},\,X}\left(\log\tr_{\omega_{t}}\omega-\lambda\varphi_t\right)&\geq -\lambda\Delta_{\omega_{t}}\varphi_t+\lambda\left(\frac{X}{2}\cdot\varphi_t\right)-C\tr_{\omega_{t}}\omega-C\\
&=(\lambda-C)\tr_{\omega_{t}}\omega-\lambda n-C+\lambda\left(\frac{X}{2}\cdot\varphi_t\right)\\
&\geq(\lambda-C)\tr_{\omega_{t}}\omega+\lambda\log\left(\frac{\omega_{t}^n}{\omega^n}\right)+t\lambda\varphi_t-\lambda n-C.
\end{split}
\end{equation*}
In particular, for $\mu>0$, Lemma \ref{lemma-drift-op-pot-fct} gives us that
\begin{equation*}
\begin{split}
\Delta_{\omega_{t},\,X}\left(\log\tr_{\omega_{t}}\omega-\lambda\varphi_t-\mu f_{t}\right)&\geq (\lambda-C)\tr_{\omega_{t}}\omega+\lambda\log\left(\frac{\omega_{t}^n}{\omega^n}\right)+t\lambda\varphi_t-\lambda n-C\\
&\qquad+\mu\left(f_{t}-(1-t)\left(\frac{X}{2}\cdot\varphi_t\right)\right)\\
&=(\lambda-C)\tr_{\omega_{t}}\omega+\lambda\log\left(\frac{\omega_{t}^n}{\omega^n}\right)+t\left(\lambda\varphi_t+\mu f_{t}\right)\\
&\qquad-\lambda n-C+(1-t)\mu\left(f_{t}-\frac{X}{2}\cdot\varphi_t\right)\\
&=(\lambda-C)\tr_{\omega_{t}}\omega+\lambda\log\left(\frac{\omega_{t}^n}{\omega^n}\right)+t\left(\lambda\varphi_t+\mu f_{t}\right)-\lambda n-C+(1-t)\mu f\\
&\geq(\lambda-C)\tr_{\omega_{t}}\omega+\lambda\log\left(\frac{\omega_{t}^n}{\omega^n}\right)+t\left(\lambda\varphi_t+\mu f_{t}\right)-C(n,\lambda).
\end{split}
\end{equation*}
Here, we have used the lower bound on $f$ given by Proposition \ref{mainprop}(iv) in the last line.

Now, we fix $\lambda$ such that $\lambda\geq2C$ and choose $\mu>0$ such that $\lambda\varphi_t+\mu f_{t}$ is proper and bounded from below uniformly in $t$, something that we can do as a result of our
assumptions. Such choices lead to the following estimate on $M$:
\begin{equation*}
\begin{split}
\Delta_{\omega_{t},\,X}\left(\log\tr_{\omega_{t}}\omega-\lambda\varphi_t-\mu f_{t}\right)&\geq\frac{\lambda}{2}\tr_{\omega_{t}}\omega+\lambda\log\left(\frac{\omega_{t}^n}{\omega^n}\right)-C(n,\lambda).
\end{split}
\end{equation*}
Finally, we apply the arithmetic-geometric inequality $\displaystyle\left(\frac{\omega^n}{\omega_{t}^n}\right)^{\frac{1}{n}}\leq\frac{\tr_{\omega_{t}}\omega}{n}$ to deduce that
 \begin{equation*}
\begin{split}
\Delta_{\omega_{t},\,X}\left(\log\tr_{\omega_{t}}\omega-\lambda\varphi_t-\mu f_{t}\right)&\geq\frac{\lambda}{2}\tr_{\omega_{t}}\omega-n\lambda\log\left(\frac{\tr_{\omega_{t}}\omega}{n}\right)-C(n,\lambda).
\end{split}
\end{equation*}

At a maximum point of $\log\tr_{\omega_{t}}\omega-\lambda\varphi_t-\mu f_{t}$ on $M$, which exists thanks to the aforementioned choices of $\lambda$ and $\mu$
and the fact that $\varphi_t\in\mathcal{M}^{2}_{X}(M)$, the previous estimate implies that $\tr_{\omega_{t}}\omega$ is uniformly bounded from above at that point. Since $\lambda\varphi_t+\mu f_{t}$ is uniformly bounded from below on $M$, the result follows.
\end{proof}

An immediate consequence of Propositions \ref{prop-bds-vol-ratio} and \ref{prop-bds-C2} is the following two-sided intrinsic bound on $\omega$ with respect to $\omega_{t}$ which can be derived using the elementary inequality $\displaystyle\tr_{\omega}\omega_{t}\leq\left(\frac{\omega_{t}^n}{\omega^n}\right)(\tr_{\omega_{t}}\omega)^{n-1}$.

\begin{corollary}[Local uniform equivalence of $g$ and $g_{t}$]\label{coro-C2-est}
Let $(\varphi_t)_{t\in[0,1)}$ be a solution to \eqref{ast-t} such that $\varphi_t\in \mathcal{M}^{2}_{X}(M)$. Assume $\varphi_t\in C^4_{loc}(M)$ for each $t\in[0,1)$ and that $\varphi_t\geq -c(f_t+1)$ for some uniform positive constant $c$. Then there exist positive constants $\lambda$, $\mu,$ and $C>0$ such that for all $t\in[0,1)$,
\begin{equation*}
C^{-1}e^{-\lambda \varphi_t-\mu f_{t}}\omega\leq\omega_t\leq Ce^{\lambda \varphi_t+\mu f_{t}}\omega\qquad\textrm{on $M$.}
\end{equation*}
In particular, if $|\varphi_t|\leq c(1+f_t)$ on $M$ for some positive uniform constant $c>0$, then there exists a positive constant $C>0$ such that for all $t\in[0,1)$,
\begin{equation*}
e^{-Cf_t}\omega_t\leq\omega\leq e^{Cf_t}\omega_{t}\qquad\textrm{on $M$,}
\end{equation*}
or if $|\varphi_t|+f_t\leq c(1+f)$ on $M$ for some positive uniform constant $c$, then there exists a positive constant $C>0$ such that for all $t\in[0,1)$,
\begin{equation*}
e^{-Cf}\omega\leq\omega_t\leq e^{Cf}\omega\qquad\textrm{on $M$.}
\end{equation*}

\end{corollary}

\subsection{A priori $C^{3}$-estimates}

The next proposition establishes an a priori $C^3$-local bound on the K\"ahler potential $\varphi_t$ satisfying \eqref{ast-t}. The method of proof follows along the lines of \cite[Proposition 6.9]{con-der}, which itself is based on \cite{Pho-Ses-Stu}. However, there is a substantial new difficulty here in that the metrics are no longer globally uniformly equivalent, only locally so.
As a result, we need to localise our desired bounds. In addition, this localisation needs to be done with respect to the intrinsic geometry induced by the metrics $g_t$.

\begin{prop}[Intrinsic $C^3$-bounds]\label{prop-bds-C3}
Let $(\varphi_t)_{t\in[0,1)}$ be a solution to \eqref{ast-t} such that $\varphi_t\in C^5_{loc}(M)$ for each $t\in[0,1)$. Assume there exists $C>0$ such that on $M$,
\begin{equation}\label{prop-bds-C3-basic}
|\varphi_t|\leq C(f_t+c_f),\quad|X|^2_{g_{t}}\leq C(f_{t}+c_f),\quad e^{-Cf_t}\omega_t\leq\omega\leq e^{Cf_t}\omega_t.
\end{equation}
 Then there exists a positive constant $R_{0}>0$ such that if $R\geq R_{0}$, there exists a positive constant $C(R)>0$ such that for all $t\in[0,1)$,
\begin{equation*}
|\nabla^gg_{t}|_g\leq C(R),\quad \text{on $B_{g_{t}}(p,R)$.}
\end{equation*}
Moreover, if there exists $C>0$ such that $C^{-1}g\leq g_{t}\leq Cg$ on $M$, then there exists a positive constant $C'$ such that $|\nabla^gg_{t}|_g\leq C'$ on $M$.
\end{prop}
\begin{remark}
Observe that part of the assumptions \eqref{prop-bds-C3-basic} of Proposition \ref{prop-bds-C3} are satisfied as soon as $\varphi_t\in\mathcal{M}^2_X(M)$ for each $t\in(0,1)$ and $|\varphi_t|\leq C(f_t+1)$ for some uniform positive constant $C$. Indeed, this is due to the combination of Lemma \ref{lemma-inf-pot-fct}, Corollary \ref{coro-C2-est} and Proposition \ref{prop-upp-grad}.
\end{remark}
Before proving Proposition \ref{prop-bds-C3}, we need a lemma dictating the evolution equation of the norm squared of the covariant derivative of the difference $g_{t}-g$.
To this end, set
\begin{equation}\label{def-S}
S:=S(g_{t},\,g):=\arrowvert\nabla^{g}g_{t}\arrowvert^2_{g_{t}}.
\end{equation}
Then from the definition of $S$, we see that
\begin{equation*}
\begin{split}
S=&g_{t}^{i\bar{\jmath}}g_{t}^{k\bar{l}}g_{t}^{p\bar{q}}\nabla^{g}_i(g_{t})_{k\bar{q}}\overline{\nabla^{g}_{j}(g_{t})_{l\bar{p}}}=|\Psi|_{g_{t}}^2,
\end{split}
\end{equation*}
where
\begin{equation}
\begin{split}\label{def-Psi}
\Psi_{ij}^k=\Psi_{ij}^k(g_{t},\,g)&:=\Gamma(g_{t})_{ij}^k-\Gamma(g)_{ij}^k=g_{t}^{k\bar{l}}\nabla^{g}_i(g_{t})_{j\bar{l}}.
\end{split}
\end{equation}
Define as well the ``half'' Laplacian with respect to the K\"ahler metric $\omega_t$ as follows:
\begin{equation*}
\Delta_{\omega_{t},\,1/2}:=g_{t}^{i\bar{\jmath}}\nabla^{g_{t}}_i\nabla^{g_{t}}_{\bar{\jmath}},
\end{equation*}

\begin{lemma}\label{lemma-S}
The tensor $\Psi$ satisfies schematically:
\begin{equation*}
\begin{split}
\left(\Delta_{\omega_{t},\,1/2}-\frac{1}{2}\nabla^{g_t}_X\right)\Psi_{ip}^k&=\left(\frac{3}{2}-t\right)\Psi_{ip}^k+T_{ip}^k,\\
T&:=\Psi\ast \left(\Ric(g_t)+(1-t)(g_t-g)+\Rm(g)\right)+\nabla^g\Rm(g)+\nabla^g\nabla^g\overline{\nabla}^g F.
\end{split}
\end{equation*}
Here the dependence of contractions with respect to $g_t$ is omitted. Moreover, the function $S$ satisfies
\begin{equation*}
\begin{split}
\Delta_{\omega_{t},\,X}S
&\geq |\nabla^{g_{t}} \Psi|^2_{g_{t}}+|\overline{\nabla}^{g_{t}}\Psi|_{g_{t}}^2+(3-2t)S-
C(n,\tr_{g}g_{t},\tr_{g_{t}}g)\left(|\Rm(g)|_g+(1-t)|g_{t}-g|_g\right)S\\
&\qquad-C(n,\tr_{g}g_{t},\tr_{g_{t}}g)\left(|\nabla^{g}\Rm(g)|_{g}+|\nabla^g\nabla^g\overline{\nabla}^gF|_{g}\right)\sqrt{S}.
\end{split}
\end{equation*}
Here, $C(\cdot,\,\cdot\,,\,\cdot)$ denotes a function that is increasing in each of its arguments
and $\overline{\nabla}^g=\nabla^{0,\,1}$. In particular, $\sqrt{S}$ weakly satisfies
\begin{equation*}
\begin{split}
\Delta_{\omega_{t},\,X}\sqrt{S}&\geq \left(\frac{3}{2}-t\right)\sqrt{S}
-C(n,\tr_{g}g_{t},\tr_{g_{t}}g)\left(|\Rm(g)|_g+(1-t)|g_{t}-g|_g\right)\sqrt{S}\\
&\qquad-C(n,\tr_{g}g_{t},\tr_{g_{t}}g))\left(|\nabla^{g}\Rm(g)|_{g}+|\nabla^g\nabla^g\overline{\nabla}^gF|_{g}\right).
\end{split}
\end{equation*}
\end{lemma}

\begin{proof}
We closely follow the proof of \cite[Proposition 6.9]{con-der}, which itself is based on \cite{Pho-Ses-Stu}.

Since $\varphi_t$ solves \eqref{ast-t}, $(M,\,g_{t},\,X)$
is an ``approximate'' shrinking gradient K\"ahler-Ricci soliton in the following precise sense:
if $g_{t}(\tau):=(-\tau)(\varphi^{X}_{\tau})^*g_{t}$ and $g(\tau):=(-\tau)(\varphi^{X}_{\tau})^*g$,
where $(\varphi^{X}_{\tau})_{\tau<0}$ is the
one-parameter family of diffeomorphisms generated by $\frac{X}{2(-\tau)}$ such that $\varphi^{X}_{\tau}\big|_{\tau\,=\,-1}=\Id_M$,
then $(g_{t}(\tau))_{\tau<-1}$
is a solution of the following perturbed K\"ahler-Ricci flow with ``initial condition'' $g_{t}$:
\begin{equation*}
\begin{split}
\partial_{\tau}g_{t}(\tau)\big|_{\tau\,=\,-1}&=-g_{t}+\mathcal{L}_{\frac{X}{2}}g_{t}\\
&=-\Ric(g_{t})+(1-t)(g-g_{t}),\qquad g_{t}(\tau)\big|_{\tau\,=\,-1}=g_{t}.
 \end{split}
\end{equation*}
Similarly, by definition of the data $F$ introduced in Proposition \ref{mainprop}(iv), we have that
\begin{equation*}
\begin{split}
\partial_{\tau}g(\tau)\big|_{\tau\,=\,-1}&=-g+\mathcal{L}_{\frac{X}{2}}g\\
&=-\Ric(g)+\nabla^{g}\overline{\nabla}^{g}F,\qquad g(\tau)\big|_{\tau\,=\,-1}=g.
 \end{split}
\end{equation*}

Define $S(\tau):=S(g_{t}(\tau),\,g(\tau))$, and correspondingly set $\Psi(\tau):=\Psi(g_{t}(\tau),\,g(\tau))$. We adapt \cite[Proposition 3.2.8]{Bou-Eys-Gue} to our setting. By a
brute force computation, we have that
\begin{equation}
\begin{split}\label{brute-force-S}
\Delta_{\omega_{t}}S&=2\Re\left(g_{t}^{i\bar{\jmath}}g_{t}^{p\bar{q}}(g_{t})_{k\bar{l}}\left(\Delta_{\omega_{t},\,1/2}\Psi_{ip}^k\right)
\overline{\Psi_{jq}^l}\right)+|\nabla^{g_{t}} \Psi|^2_{g_{t}}+|\overline{\nabla}^{g_{t}}\Psi|_{g_{t}}^2\\
&\qquad+\Ric(g_{t})^{i\bar{\jmath}}g_{t}^{p\bar{q}}(g_{t})_{k\bar{l}}\Psi_{ip}^k\overline{\Psi_{jq}^l}
+g_{t}^{i\bar{\jmath}}\Ric(g_{t})^{p\bar{q}}(g_{t})_{k\bar{l}}\Psi_{ip}^k\overline{\Psi_{jq}^l}-g_{t}^{i\bar{\jmath}}g_{t}^{p\bar{q}}\Ric(g_{t})_{k\bar{l}}\Psi_{ip}^k\overline{\Psi_{jq}^l},
\end{split}
\end{equation}
where
\begin{equation*}
\begin{split}
&T^{i\bar{\jmath}}:=g_{t}^{i\bar{k}}g_{t}^{l\bar{\jmath}}T_{l\bar{k}},
\end{split}
\end{equation*}
for $T_{k\bar{l}}\in\Lambda^{1,\,0}M\otimes\Lambda^{0,\,1}M$. We also have that
\begin{equation}
\begin{split}\label{time-der-Psi-I}
\partial_{\tau}\Psi(\tau)_{ip}^k|_{\tau\,=\,-1}&=\partial_{\tau}|_{\tau\,=\,-1}(\Gamma(g_{t}(\tau))-\Gamma(g(\tau)))_{ip}^k\\
&=\nabla^{g_{t}}_i(-\Ric(g_{t})_p^k+(1-t)(g-g_{t})_p^k)-\nabla^{g}_i(-\Ric(g)_p^k+\nabla^g\overline{\nabla}^gF_p^k)\\
&=-\nabla^{g_{t}}_i\Ric(g_{t})_p^k+(1-t)\nabla^{g_{t}}_i g_p^k+\nabla^{g}_i(\Ric(g)_p^k-\nabla^g\overline{\nabla}^gF_p^k)\\
&=-\nabla^{g_{t}}_i\Ric(g_{t})_p^k-(1-t)\Psi_{ip}^k+(1-t)\left(\nabla^{g_{t}}_i g_p^k+\nabla^{g}_i (g_{t})_p^k\right)+\nabla^{g}_i(\Ric(g)_p^k-\nabla^g\overline{\nabla}^gF_p^k).
\end{split}
\end{equation}
Here we have used the definition of $\Psi$ from \eqref{def-Psi} in the last line. Since $g_{t}$ (respectively $g$) is parallel with respect to the Levi-Civita connection $\nabla^{g_{t}}$ (resp.~$\nabla^g$), observe that
\begin{equation*}
g_t^{k\bar{l}}\nabla^{g_{t}}_i g_{p\bar{l}}+g_t^{k\bar{l}}\nabla^{g}_i (g_{t})_{p\bar{l}}=g_{t}^{k\bar{l}}\left(\nabla^{g}_i-\nabla^{g_{t}}_i\right)(g_{t}-g)_{p\bar{l}},
\end{equation*}
so that schematically,
\begin{equation}\label{scheme}
\begin{split}
|\nabla^{g_{t}}g+\nabla^{g} (g_{t})|_{g_{t}}&\leq C(n,\tr_{g}g_{t},\tr_{g_{t}}g)|g_{t}-g|_{g}| \Psi|_{g_{t}}\\
&\leq C(n,\tr_{g}g_{t},\tr_{g_{t}}g)|g_{t}-g|_{g}\sqrt{S}.
\end{split}
\end{equation}
Moreover, by the very definition of $\Psi$ and its scaling properties:
\begin{equation}
\begin{split}\label{time-der-Psi-II}
\partial_{\tau}\Psi(\tau)_{ip}^k|_{\tau\,=\,-1}&=\partial_{\tau}(\varphi^{X}_{\tau})^*\Psi_{ip}^k|_{\tau\,=\,-1}=\frac{1}{2}\mathcal{L}_{X}\Psi_{ip}^k\\
&=\frac{1}{2}\nabla^{g_t}_X\Psi_{ip}^k+\frac{1}{2}\Psi_{ip}^k+\Psi\ast \left(\frac{1}{2}\mathcal{L}_{X}g_t-g_t\right)_{ip}^k\\
&=\frac{1}{2}\nabla^{g_t}_X\Psi_{ip}^k+\frac{1}{2}\Psi_{ip}^k+\Psi\ast \left(-\Ric(g_t)-(1-t)(g_t-g)\right)_{ip}^k,
\end{split}
\end{equation}
where we have used \eqref{bak-eme-cond} in the last line.

Finally, using the second Bianchi identity (the traced version to be precise), we compute that
\begin{equation*}
\Delta_{\omega_{t},\,1/2}\Psi_{ip}^k=g_{t}^{a\bar{b}}\nabla_a^{g_{t}}\Rm(g)_{i\bar{b}p}^k-\nabla^{g_{t}}_i\Ric(g_{t})_p^k.
\end{equation*}
This in turn implies that $\Psi$ satisfies the following schematic evolution equation by combining \eqref{time-der-Psi-I} and \eqref{time-der-Psi-II}:
\begin{equation*}
\begin{split}
\left(\Delta_{\omega_{t},\,1/2}-\frac{1}{2}\nabla^{g_t}_X\right)\Psi_{ip}^k&=\left(\frac{3}{2}-t\right)\Psi_{ip}^k+T_{ip}^k,\\
T&:=\Psi\ast \left(\Ric(g_t)+(1-t)(g_t-g)+\Rm(g)\right)+\nabla^g\Rm(g)+\nabla^g\nabla^g\overline{\nabla}^gF.
\end{split}
\end{equation*}
Here we have used that $\nabla^{g_{t}}\Rm(g)=\nabla^{g}\Rm(g)+\Rm(g)\ast \Psi$ in the last line and we have omitted contractions with respect to $g_t$.

Notice the simplification here regarding the ``bad'' term $-\nabla^{g_{t}}\Ric(g_{t})$.
Since this flow is evolving only by diffeomorphism and scalings, we also know that
\begin{equation}
\begin{split}\label{time-der-S-I}
S(\tau)&=(-\tau)^{-1}(\varphi^{X}_{\tau})^*S(g_{t},\,g),\\
\partial_{\tau}S|_{\tau\,=\,-1}&=S+\frac{X}{2}\cdot S.
\end{split}
\end{equation}
Moreover, by definition of $S$ in terms of the tensor $\Psi$,
\begin{equation}
\begin{split}\label{time-der-S-II}
\partial_{\tau}S|_{\tau\,=\,-1}&=-\left(\frac{1}{2}\mathcal{L}_{X}g_t-g_t\right)^{i\bar{\jmath}}g_{t}^{p\bar{q}}(g_{t})_{k\bar{l}}\Psi_{ip}^k\overline{\Psi_{jq}^l}
-g_{t}^{i\bar{\jmath}}\left(\frac{1}{2}\mathcal{L}_{X}g_t-g_t\right)^{p\bar{q}}(g_{t})_{k\bar{l}}\Psi_{ip}^k\overline{\Psi_{jq}^l}\\
&\quad+g_{t}^{i\bar{\jmath}}g_{t}^{p\bar{q}}\left(\frac{1}{2}\mathcal{L}_{X}g_t-g_t\right)_{k\bar{l}}\Psi_{ip}^k\overline{\Psi_{jq}^l}+g_{t}^{i\bar{\jmath}}g_{t}^{p\bar{q}}(g_{t})_{k\bar{l}}\partial_{\tau}\Psi(\tau)_{ip}^k|_{\tau\,=\,-1}\overline{\Psi(\tau)_{jq}^l}\\
&\quad+g_{t}^{i\bar{\jmath}}g_{t}^{p\bar{q}}(g_{t})_{k\bar{l}}\Psi(\tau)_{ip}^k\overline{\partial_{\tau}\Psi(\tau)_{jq}^l}|_{\tau\,=\,-1}
\end{split}
\end{equation}
By combining \eqref{time-der-S-I}, \eqref{time-der-S-II} and \eqref{bak-eme-cond}, we get the second desired estimate, namely
\begin{equation}\label{dream-come-true}
\begin{split}
\Delta_{\omega_{t}}S-\frac{X}{2}\cdot S&\geq |\nabla^{g_{t}} \Psi|^2_{g_{t}}+|\overline{\nabla}^{g_{t}}\Psi|_{g_{t}}^2+(3-2t)S-C(n,\tr_{g}g_{t},\tr_{g_{t}}g)\left(|\Rm(g)|_g+(1-t)|g_{t}-g|_g\right)S\\
&\qquad-C(n,\tr_{g}g_{t},\tr_{g_{t}}g))\left(|\nabla^{g}\Rm(g)|_{g}+|\nabla^g\nabla^g\overline{\nabla}^gF|_{g}\right)\sqrt{S}\\
\end{split}
\end{equation}
for some positive uniform constant $C>0$. Notice that the last three terms of the right-hand side of \eqref{brute-force-S} cancel with those of the first three terms of the right-hand side of \eqref{time-der-S-II} up to terms of the form $(1-t)(g_t-g)\ast \Psi\ast\Psi$ thanks to \eqref{bak-eme-cond}.

The third estimate is a straightforward consequence of the Kato inequality and \eqref{dream-come-true}.
\end{proof}

We also recall Yau's estimate whose proof can be found for instance in \cite{Bou-Eys-Gue}.

\begin{lemma}\label{lemma-Yau-C2}
Let $(\varphi_t)_{t\in[0,\,1)}$ be a solution to \eqref{ast-t} such that $\varphi_t\in C^4_{loc}(M)$ for each $t\in[0,1)$. Set $C_0=(\tr_{\omega_t}\omega)^{-1}$. Then there exists a positive
constant $C_1=C_1(n)$ such that
\begin{equation*}
\begin{split}
\Delta_{\omega_{t},\,X}\left(\tr_{\omega}\omega_{t}\right)&\geq C_0S+(1-t)\left(\tr_{\omega}\omega_{t}-n\right)-C_1\left|\mathcal{L}_{\frac{X}{2}}\omega-\omega\right|_{\omega}\tr_{\omega}\omega_{t}-|\Delta_{\omega}F|\\
&\qquad-C_1|\Rm(g)|_g\left(\tr_{\omega}\omega_t\right)
              \left(\tr_{\omega_t}\omega\right)-\tr_{\omega}\left(\mathcal{L}_{\frac{X}{2}}\omega-\omega\right).
\end{split}
\end{equation*}
\end{lemma}

\begin{proof}
Applying Yau's computation \cite[Chapter 3]{Bou-Eys-Gue} to the equation $$\log\left(\frac{\omega_{t}^n}{\omega^n}\right)=\frac{X}{2}\cdot\varphi_t-t\varphi_t+F=:\tilde{F}_t,$$ we obtain
\begin{equation*}
\Delta_{\omega_{t}}\left(\tr_{\omega}\omega_{t}\right)\geq\hat{S}+\Delta_{\omega}\tilde{F}_t-C|\Rm(g)|_g\left(\tr_{\omega}\omega_{t}\right)\left(\tr_{\omega_{t}}\omega\right),
\end{equation*}
where $C=C(n)>0$ and $\hat{S}:=g^{i\bar{\jmath}}g_{t}^{k\bar{l}}g_{t}^{p\bar{q}}\nabla^{g}_i(g_{t})_{k\bar{q}}\overline{\nabla^{g}_{j}(g_{t})_{l\bar{p}}}$. 
Comparing the first inverse metric in $\hat{S}$ and in \eqref{def-S}
gives $\hat{S}\geq\frac{S}{\tr_{\omega_t}\omega}=:C_0S$. Furthermore, we have that
\begin{equation*}
\begin{split}
\Delta_{\omega}\tilde{F}_t&=\Delta_{\omega}F+\tr_{\omega}\left[i\partial\bar{\partial}\left(\frac{X}{2}\cdot \varphi_{t}-t\varphi_{t}\right)\right]\\
&=\Delta_{\omega}F+\underbrace{\tr_{\omega}\left(\mathcal{L}_{\frac{X}{2}}\omega_{t}\right)}_{=\,\frac{X}{2}\cdot\tr_{\omega}\omega_{t}
+\left(\mathcal{L}_{\frac{X}{2}}\omega,\,\omega_{t}\right)_{\omega}}-\tr_{\omega}\left(\mathcal{L}_{\frac{X}{2}}\omega\right)+t(n-\tr_{\omega}\omega_{t})\\
&=\Delta_{\omega}F+\frac{X}{2}\cdot\tr_{\omega}\omega_{t}+\left(\mathcal{L}_{\frac{X}{2}}\omega,\omega_{t}\right)_{\omega}-(1-t)n-t\tr_{\omega}\omega_{t}-\tr_{\omega}\left(\mathcal{L}_{\frac{X}{2}}\omega-\omega\right)\\
&\geq -|\Delta_{\omega}F|+\frac{X}{2}\cdot\tr_{\omega}\omega_{t}+(1-t)\left(\tr_{\omega}\omega_{t}-n\right)
-\left|\mathcal{L}_{\frac{X}{2}}\omega-\omega\right|_{\omega}\tr_{\omega}\omega_{t}-\tr_{\omega}\left(\mathcal{L}_{\frac{X}{2}}\omega-\omega\right).
\end{split}
\end{equation*}
Combining these observations, we obtain the desired result.
\end{proof}

We are now in a position to prove Proposition \ref{prop-bds-C3}.

\begin{proof}[Proof of Proposition \ref{prop-bds-C3}]
By \eqref{prop-bds-C3-basic}, there exists a positive constant $c$ independent of $t$ such that
$f_t+c\geq 0$ on $M$. Fix $p\in \{X=0\}$ and $R_{0}>1$ and choose $C>0$ sufficiently large such that
$B_{g_{t}}(p,\,R_{0})\subseteq\{f_t+c\leq C_1R_{0}^2+C_2+c\}\subseteq\{f_t+c\leq CR_0^2\}$, where $C_1$, $C_2$, and hence $C>0$, are determined by
Proposition \ref{prop-upp-grad}.

Consider $R>R_{0}$. Throughout, $C_{R}>0$ will denote a positive constant depending only on $R$ (and independent of $t$ ) that may change from line to line.
By  \eqref{prop-bds-C3-basic}, namely by the local uniform equivalence of the metrics $g$ and $g_{t}$,
together with Lemma \ref{lemma-Yau-C2}, the barrier function $\tr_{\omega}\omega_{t}$ satisfies
\begin{equation}\label{tr-est-bis}
\Delta_{\omega_{t},\,X}\tr_{\omega}\omega_{t}\geq C_{R}^{-1}S-C_{R}
\end{equation}
on $\{f_t+c\leq CR^2\}$. Lemma \ref{lemma-S} also ensures that
\begin{equation}\label{evo-S-1}
\begin{split}
&\Delta_{\omega_{t},\,X}S
\geq |\nabla^{g_{t}} \Psi|^2_{g_{t}}+|\overline{\nabla}^{g_{t}}\Psi|_{g_{t}}^2-
C_{R}(S+1).
\end{split}
\end{equation}
Here we have used the boundedness of the (covariant derivatives of the) curvature of the background metric $g$ together with those of the data $F$.

In the setting of a closed manifold $M$, it is sufficient to apply the maximum principle to $\varepsilon S+\tr_{\omega}\omega_{t}$ for some sufficiently small $\varepsilon>0$ to obtain the result. However, in the setting of a non-compact manifold (as is ours), these estimates must be localised. In fact, it turns out that a multiplicative version
of the argument in the closed manifold case suffices for our purposes.
To this end, we consider the function $(\tr_{\omega}\omega_{t}+a)S$, where $a$ is a positive constant to be determined later. We then compute, using \eqref{tr-est-bis} and \eqref{evo-S-1}, after noting that
\begin{equation*}
|\nabla^{g_{t}}\tr_{\omega}\omega_{t}|_{g_{t}}\leq C_{R}S^{\frac{1}{2}}\qquad\textrm{and}\qquad|\nabla^{g_{t}}S|_{g_{t}}\leq C_{R}S^{\frac{1}{2}}\left(|\nabla^{g_{t}}\Psi|_{g_{t}}+|\overline{\nabla}^{g_{t}}\Psi|_{g_{t}}\right),\\
\end{equation*}
that
\begin{equation*}
\begin{split}
\Delta_{\omega_{t},\,X}((\tr_{\omega}\omega_{t}+a)S)&\geq C_{R}^{-1}S^2-C_{R}S-C_{R}S(|\nabla^{g_{t}} \Psi|_{g_{t}}+|\overline{\nabla}^{g_{t}}\Psi|_{g_{t}})+(\tr_{\omega}\omega_{t}+a)\left(|\nabla^{g_{t}} \Psi|^2_{g_{t}}+|\overline{\nabla}^{g_{t}}\Psi|_{g_{t}}^2\right)\\
&\qquad-C_{R}(S+1)(\tr_{\omega}\omega_{t}+a)\\
&\geq C_{R}^{-1}S^{2}+(\tr_{\omega}\omega_{t}+a-C_{R})\left(|\nabla^{g_{t}} \Psi|^2_{g_{t}}+|\overline{\nabla}^{g_{t}}\Psi|_{g_{t}}^2\right)
-C_{R}-C_{R}(\tr_{\omega}\omega_{t}+a)^2,\\
\end{split}
\end{equation*}
where we have used Young's inequality in the second inequality. Thus, in light of the assumptions \eqref{prop-bds-C3-basic},
we may choose $a=C_R$ sufficiently large depending on $R$ and independent of $t$ such that
\begin{equation}\label{lost3}
\Delta_{\omega_{t},\,X}((\tr_{\omega}\omega_{t}+a)S)\geq C_{R}^{-1}S^2-C_{R}.
\end{equation}
Next, choose a non-increasing cut-off function $\eta$ defined on $\R_+$ such that $\eta\equiv 1$ on $[0,\,1]$, $\eta\equiv 0$ on $[2,+\infty)$, and $(\eta')^2\leq C\eta$ for some positive constant $C$ independent of $R$ and $t$. Then consider the cut-off function $\varphi_R(x):=\eta\left(2\frac{f_{t}(x)+c}{CR^2}\right)$, where $c$
 is chosen such that $f_{t}+c\geq 0$ as above. Notice that there exists $C>0$ (that may vary from line to line) such that
 \begin{equation}\label{properties-cut-off-grad}
 |\nabla^{g_{t}}\varphi_R|_{g_{t}}\leq CR^{-1}\sqrt{\varphi_R}\leq CR^{-1}\qquad\text{on $M$},
 \end{equation}
 thanks to  \eqref{prop-bds-C3-basic} and the choice of $\eta$. Moreover, $\Delta_{\omega_{t},\,X}\varphi_R\geq \Delta_{\omega_{t}}\varphi_R$ as $\eta$ is non-increasing and from  \eqref{prop-bds-C3-basic} together with Lemma \ref{lemma-drift-op-pot-fct}, we know that
\begin{equation}\label{lost}
\Delta_{\omega_{t}}\varphi_R(x)=R^{-2}\eta'\left(\frac{f_{t}(x)+c}{R^2}\right)\Delta_{\omega_{t}}f_t +R^{-4}\eta''\left(\frac{f_{t}(x)+c}{R^2}\right)|X|^2_{g_{t}}\geq-C
\end{equation}
for some uniform constant $C>0$ independent of $R$ and $t$. At a point at which the function $\varphi_R\cdot (\tr_{\omega}\omega_{t}+a)S$ attains its maximum, we therefore have that
\begin{equation}\label{lost2}
\varphi_{R}\cdot\nabla^{g_{t}}\left((\tr_{\omega}\omega_{t}+a)S\right)=-(\left(\tr_{\omega}\omega_{t}+a)S\right)\cdot\nabla^{g_{t}}\varphi_{R},
\end{equation}
and so we deduce that
\begin{equation*}
\begin{split}
0&\geq \varphi_R\cdot\Delta_{\omega_{t},\,X}\left(\varphi_R\cdot (\tr_{\omega}\omega_{t}+a)S\right)\\
&=\varphi_{R}\left(\left(\Delta_{\omega_{t},\,X}\varphi_R\right)\cdot ((\tr_{\omega}\omega_{t}+a)S)
+\langle\nabla\varphi_{R},\,\nabla(\left(\tr_{\omega}\omega_{t}+a)S\right)\rangle+
\varphi_R\cdot \Delta_{\omega_{t},\,X}\left((\tr_{\omega}\omega_{t}+a)S\right)\right)\\
&=\varphi_{R}\left(\Delta_{\omega_{t},\,X}\varphi_R\right)\cdot ((\tr_{\omega}\omega_{t}+a)S)
+\langle\nabla\varphi_{R},\,\varphi_{R}\nabla(\left(\tr_{\omega}\omega_{t}+a)S\right)\rangle+
\varphi^{2}_R\cdot \Delta_{\omega_{t},\,X}\left((\tr_{\omega}\omega_{t}+a)S\right)\\
&\geq-C_{R}\varphi_R(\tr_{\omega}\omega_{t}+a)S-(\left(\tr_{\omega}\omega_{t}+a)S\right)|\nabla^{g_{t}}\varphi_{R}|^{2}_{g_{t}}+C_{R}^{-1}\varphi^{2}_RS^2-C_{R}\varphi^{2}_R\\
&=C_{R}^{-1}(\varphi_RS)^2-C_{R}(\tr_{\omega}\omega_{t}+a)(\varphi_RS)-(\left(\tr_{\omega}\omega_{t}+a)S\right)|\nabla^{g_{t}}\varphi_{R}|^{2}_{g_{t}}-C_{R}\varphi^{2}_R\\
&\geq C_{R}^{-1}(\varphi_RS)^2-C_{R}(\tr_{\omega}\omega_{t}+a)(\varphi_RS)-C_{R}\\
&\geq C_{R}^{-1}(\varphi_RS)^2-C_{R},
\end{split}
\end{equation*}
where we have used \eqref{lost3}, \eqref{lost}, and \eqref{lost2} in the first inequality,
\eqref{properties-cut-off-grad} and the fact that $R\geq R_0>1$ and $0\leq\varphi_{R}\leq1$ in the penultimate inequality,
and Young's inequality together with \eqref{prop-bds-C3-basic} in the last inequality.
This yields a uniform bound on $\varphi_RS$ at such a point.

In conclusion, we arrive at the estimate $$\max_{\{f_t+c\,\leq\,CR^2/2\}}S\leq a^{-1}\cdot\max_{M}\left(\varphi_R\cdot (\tr_{\omega}\omega_{t}+a)S\right)\leq C(R),$$ as $\tr_{\omega}\omega_{t}$ is uniformly bounded on $\{f_t+c\leq CR^2\}$ according to \eqref{prop-bds-C3-basic}. This yields the first desired estimate thanks to \eqref{scheme}.
As for the second estimate, if the metrics $g$ and $g_{t}$ are equivalent on $M$, then the estimates \eqref{tr-est-bis} and \eqref{evo-S-1}
both hold globally on $M$, a fact that allows us to conclude the proof thanks to the previous estimate on $S$ and \eqref{lost}.
\end{proof}

Finally, we state the following a priori bounds on the higher intrinsic covariant derivatives of $\varphi_{t}$. The proof is
similar to the proof of Proposition \ref{prop-bds-C3}, but more tedious.

\begin{prop}[Intrinsic $C^k$-bounds]\label{prop-bds-Ck}
Let $(\varphi_t)_{t\in[0,\,1)}$ be a solution to \eqref{ast-t} such that $\varphi_t\in \mathcal{M}^{\infty}_{X}(M)$.
If there exist uniform positive constants $c$ and $C$ such that $\varphi_t$ satisfies $|\varphi_t|\leq c(f_{t}+1)\leq C(f+1)$ for $t\in[0,1)$
then there exists a positive constant $R_{0}$ such that for all $R\geq R_{0}$ and $k\geq 2$, there exists a positive constant $C(k,R)$ such that for all $t\in[0,1)$,
\begin{equation*}
|\nabla^{g,\,k}\varphi_t|_{g}\leq C(k,\,R)\qquad\textrm{on $B_{g}(p,\,R)$.}
\end{equation*}
\end{prop}

\begin{proof}
From Corollary \ref{coro-C2-est} and Proposition \ref{prop-bds-C3}, such bounds hold for $k=0,1,2$ by Schauder estimates since $|\nabla^{g}\tr_{\omega}\omega_t|_g$ is locally uniformly bounded: we even have that $\varphi_t\in C^{2,\,\beta}_{\operatorname{loc}}(M)$ locally uniformly for every $\beta\in (0,1)$. Then as $\varphi_t$ is a solution to \eqref{ast-t}, one can apply standard Schauder elliptic estimates for elliptic equations as explained for instance in \cite[Section $14.3.2$]{Gue-Zer-Boo} as $F$ is smooth thanks to Proposition \ref{mainprop}(iv).
\end{proof}

\section{Weighted estimates}\label{imfat}

In this section, we assume that we have a smooth solution
$\varphi_{t}$ of \eqref{ast-t} for $0<t<1$ and we show that it belongs to the function space $\mathcal{M}_{X}^{\infty}(M)$.
Precisely, we will prove:
\begin{theorem}\label{mcdonalds}
For $t\in(0,\,1)$, let $\varphi_{t}\in C^{\infty}(M)$ be a solution of \eqref{ast-t} such that smoothly locally,
$\varphi_{t}=\lim_{s\to t}\varphi_{s}$ along a sequence, where $\varphi_{s}\in\mathcal{M}_{X}^{\infty}(M)$
solves $(\ast_{s})$ and satisfies the a priori estimates of Sections \ref{japanese} and \ref{section-higher-order} uniformly in $s$. Then $\varphi_{t}\in\mathcal{M}_{X}^{\infty}(M)$.
\end{theorem}

As a limit of smooth solutions of $(\ast_{s})$, several estimates from the previous sections hold true for $\varphi_{t}$, namely the a priori upper gradient intrinsic bound for the intrinsic Hamiltonian potential $f_t$ (Proposition \ref{prop-upp-grad}), the pointwise bound of the K\"ahler potential in terms of $f$ and $f_t$ (Theorem \ref{fuckmeee}),  the pointwise bound of the volume ratio in terms of the Hamiltonian potential $f_t$ (Proposition \ref{prop-bds-vol-ratio}) and the K\"ahler potential $\varphi_t$ together with a priori integral bounds on the K\"ahler potential $\varphi_t$ (Lemma \ref{bds-moments-pot}). Finally, we also have an intrinsic growth bound on the
log of $\tr_{\omega_t}\omega$ in terms of $f_t$ and the K\"ahler potential $\varphi_t$ (Proposition \ref{prop-bds-C2}).
As $t\to1$, the constants in these estimates could degenerate, hence our restriction on $t$.
Throughout this section, all compact subsets $K\subset M$ and those that depend on $t$, $K_{t}\subset M$, are assumed to contain the exceptional set $E$ of the resolution $\pi:M\to C_{0}$.
Since $f_s=f+\frac{1}{2}X\cdot\varphi_s$ and $\varphi_s\to\varphi_t$
locally smoothly, $f_s$ also converges locally smoothly to $f_t$.
The estimates of Theorem \ref{fuckmeee} and Corollary \ref{coro-f-t-f}
are uniform along the sequence. Passing to the limit at each point
outside the fixed compact set, we therefore obtain the bounds
\begin{equation}\label{basic-est-f-ft-X}
f_t\leq C_t (f+1),\qquad f\leq C_t (f_t+1),\qquad
|\varphi_t|+|X\cdot\varphi_t|\leq C_t (f+1).
\end{equation}

\subsection{Uniform $C^2$-bounds}
\begin{lemma}\label{bds-fct-exponent}
For all $t\in(0,\,1)$ and $\alpha>0$, there exists a compact set $K_t$ and a constant $C(\alpha,\,t)>0$ such that 
\begin{equation*}
\begin{split}
\Delta_{\omega_{t},\,X}f_{t}^{\alpha+1}&\leq-t(\alpha+1)f_{t}^{\alpha+1}+C(\alpha,t)f_{t}^{\alpha}\leq 0\qquad\text{on $M\setminus K_t$.}
\end{split}
\end{equation*}
\end{lemma}

\begin{proof}
This is a direct computation based on Lemma \ref{lemma-drift-op-pot-fct} and Proposition \ref{prop-upp-grad}, together with the fact that
$X\cdot\varphi_{t}=2(f_{t}-f)\leq 2f_{t}-C$ thanks to Lemma \ref{lemma-inf-pot-fct}. Indeed, the result follows from the fact that
\begin{equation*}
\begin{split}
\Delta_{\omega_{t},\,X}\left(f_{t}^{1+\alpha}\right)&=-(\alpha+1)f_{t}^{\alpha+1}+(\alpha+1)f_{t}^{\alpha}\left[\left(\frac{1-t}{2}\right)X\cdot\varphi_{t}+\left(\frac{\alpha}{2}\right) f_{t}^{-1}|X|^{2}_{g_{t}}\right]\\
&\leq-t(\alpha+1)f_{t}^{\alpha+1}+C(\alpha,\,t)f_{t}^{\alpha}.
\end{split}
\end{equation*}
\end{proof}

We state an $L^2$-maximum principle that will prove useful in the following a priori estimates of the corresponding geometric quantities
to follow.
\begin{lemma}[$L^2$-maximum principle]\label{l2-ppe-max}
There exists $R$ such that for any smooth function $U$ defined on $\{f_{t}\geq R\}$ and satisfying
\begin{equation*}
\Delta_{g_{t}}U-\nabla^{g_{t}}(f_{t}+\beta \log f_{t}+\gamma f_{t}^{-\delta})\cdot U\geq  V\cdot U
\end{equation*}
for some smooth positive (potential) function $V>0$ and constants $\beta$, $\gamma\in\mathbb{R}$ and $\delta\geq0$,
if $U\in L^2(e^{-f_{t}-\beta\log f_{t}-\gamma f_{t}^{-\delta}}d\mu_{g_{t}})$, then $U$ is bounded from above. In other words, there exists a constant $C$ such that $U\leq C$ on $\{f_{t}\geq R\}$.
\end{lemma}

\begin{proof}
First observe that for any constant $C>0$, the function $U-C$ satisfies the same differential inequality as $U$ because $V$ is positive. Let $R$ be a radius so large that the level set $\{f_t= R\}$ is a compact hypersurface in $M$, and let $C$ be a constant such that $\max_{\{f_t\,=\,R\}}U\leq C$. Define $u:=(U-C)_+$, a function which is locally Lipschitz
and lies in $L^2(e^{-f_{t}-\beta\log f_{t}-\gamma f_{t}^{-\delta}}d\mu_{g_{t}})$. Then an integration by parts on the region $\{f_t\geq R\}$ gives us that
\begin{equation*}
\begin{split}
0&=-\int_{\{f_t= R\}}u\nabla_{\textbf{n}}u\,e^{-f_t-\beta\log f_t-\gamma f_t^{-\delta}}d\sigma_{g_{t}}\geq\int_{\{f_t\geq R\}}Vu^2\,e^{-f_t-\beta\log f_t-\gamma f_t^{-\delta}}d\mu_{g_{t}}\geq 0,
\end{split}
\end{equation*}
where $\textbf{n}$ denotes the unit outward pointing normal to the level set $\{f_t= R\}$ and $d\sigma_{g_{t}}$ denotes the $(n-1)$-Hausdorff measure induced by the Riemannian metric $g_{t}$ on $\{f_t= R\}$. From this, the result follows.
\end{proof}

We next present a uniform lower bound on the volume ratio.
\begin{prop}\label{prop-weight-low-bd-vol-ratio}
For each $t\in(0,\,1)$, there exists a positive constant $C_t$ and a compact set $K_t\subset M$ such that
\begin{equation*}
\log\left(\frac{\omega_{t}^n}{\omega^n}\right)=F+\frac{X}{2}\cdot\varphi_t-t\varphi_t\geq -C_t\qquad\textrm{on $M\setminus K_t$.}
\end{equation*}
In particular,
$$-C_tf^t\leq \varphi_t\leq C_tf_{t},\qquad X\cdot \varphi_t\geq -C_tf^{t},\qquad\textrm{and}\qquad f_{t}\geq f-C_tf^t\qquad\textrm{on $M\setminus K_t$.}$$
\end{prop}

\begin{proof}
We begin by recalling the equation satisfied by the logarithm of the volume ratio (cf.~the proof of Proposition \ref{prop-bds-vol-ratio}):
\begin{equation*}
\begin{split}
\Delta_{\omega_{t},\,X}\left(\frac{X}{2}\cdot\varphi_{t}-t\varphi_{t}\right)&=\frac{X}{2}\cdot f-f-\Delta_{\omega_{t}}f-t\Delta_{\omega_{t}}\varphi_{t}\\
&=n+O(f^{-1})-\tr_{\omega_{t}}(i\partial\bar{\partial}f)-t\Delta_{\omega_{t}}\varphi_{t}\\
&=(1-t)\Delta_{\omega_{t}}\varphi_{t}-\tr_{\omega_{t}}\left(i\partial\bar{\partial}f-\omega\right)+O(f^{-1})\\
&\leq (1-t)\Delta_{\omega_{t}}\varphi_{t}+\frac{C}{f}\tr_{\omega_{t}}\omega+\frac{C}{f},
\end{split}
\end{equation*}
where we have used Proposition \ref{mainprop}(iv) in the second line and the fact that $|i\partial\bar{\partial}f-\omega|_{\omega}=O(f^{-1})$ by \eqref{pot-Ric} in the last line.
Now, thanks to Corollary \ref{coro-f-t-f} and the second inequality of \eqref{fantastic},
outside a compact set $K_t$ of $M$ we have that
\begin{equation}
\begin{split}\label{hello-beauty}
\Delta_{\omega_{t},\,X}\left(\frac{X}{2}\cdot\varphi_{t}-t\varphi_{t}\right)&\leq (1-t)\Delta_{\omega_{t}}\varphi_{t}+\frac{C}{f_t}\tr_{\omega_{t}}\omega+\frac{C}{f_t}\\
&\leq \left(1-t-\frac{C}{f_t}\right)\Delta_{\omega_{t}}\varphi_{t}+\frac{C}{f_t}\\
&\leq \left(1-t-\frac{C}{f_t}\right)\left(\frac{X}{2}\cdot\varphi_{t}-t\varphi_{t}+c_0\right)+\frac{C}{f_t},
\end{split}
\end{equation}
where $C$ is a positive constant independent of $t$ that may vary from line to line and where $c_0$ is real constant such that $F-c_0=O(f^{-1})$.
Thus, on a region of the form $M\setminus K_{t}:=\{f_t> C(1-t)^{-1}\}$, we find that there exists a positive constant $C_t$ such that
\begin{equation*}
\begin{split}
\Delta_{\omega_{t},\,X}\left(\frac{X}{2}\cdot\varphi_{t}-t\varphi_{t}+C_t\right)&\leq \left(1-t-\frac{C}{f_t}\right)\left(\frac{X}{2}\cdot\varphi_{t}-t\varphi_{t}+C_t\right)\qquad\text{on $M\setminus K_t$.}
\end{split}
\end{equation*}

Let $V:=\left(1-t-\frac{C}{f_t}\right)>0$ and $-U:=\frac{X}{2}\cdot\varphi_{t}-t\varphi_{t}+C_t$, both defined on $M\setminus K_{t}$. Then the function $U$ lies in $L^2(e^{-f_t}\omega_{t}^n)$ by virtue of Lemma \ref{bds-moments-pot} and Proposition \ref{prop-bds-vol-ratio}. This allows us to apply the $L^{2}$-minimum principle from Lemma \ref{l2-ppe-max} to $U$ and $V$ (with $\beta=\gamma=0$) to conclude that $\frac{X}{2}\cdot\varphi_{t}-t\varphi_{t}+C_t$, and hence $\frac{X}{2}\cdot\varphi_{t}-t\varphi_{t}$, is bounded from below on $M$.
The lower bounds on $\varphi_{t}$ follows by integrating the differential inequality $X\cdot\varphi_{t}-2t\varphi_{t}\geq -C_t$ along the flow lines of $X$. The lower bound on $X\cdot\varphi_{t}$ and $f_t$ now follow immediately.
\end{proof}

We next establish an upper bound for $\tr_{\omega_{t}}\omega$.

\begin{prop}\label{prop-unif-C2-bd}
For each $t\in(0,\,1)$, there exists a positive constant $C_t$ and a compact subset $K_t\subset M$ such that
\begin{equation*}
\tr_{\omega_{t}}\omega\leq C_t\qquad \text{on $M\setminus K_t$.}
\end{equation*}
In particular, there exists a positive constant $C_t$ such that $\omega\leq C_t\,\omega_{t}$ on $M$.
\end{prop}

\begin{proof}
As in the proof of Proposition \ref{prop-bds-C2}, applying Lemma \ref{gal-Schwarz-lemma} to $(N,\eta)=(M,\omega)$ and $\pi:=\Id$ gives us that
\begin{equation}
\begin{split}\label{first-inequ-C2}
\Delta_{\omega_{t},\,X}\log\tr_{\omega_{t}}\omega&\geq t+(1-t)\frac{|\omega|^2_{\omega_{t}}}{\tr_{\omega_{t}}\omega}-\frac{1}{2}\frac{\tr_{\omega_{t}}\left(\mathcal{L}_{X}\omega\right)}{\tr_{\omega_{t}}\omega}-\frac{C}{f}\tr_{\omega_{t}}\omega\\
&\geq t+(1-t)\frac{\tr_{\omega_{t}}\omega}{n}-\frac{\tr_{\omega_{t}}\left[\left(1+O_{\omega}(f^{-1})\right)\cdot\omega\right]}{\tr_{\omega_{t}}\omega}-\frac{C}{f}\tr_{\omega_{t}}\omega\\
&\geq (1-t)\left(\frac{\tr_{\omega_{t}}\omega}{n}-1\right)-\frac{C}{f}(\tr_{\omega_{t}}\omega+1)
\end{split}
\end{equation}
outside a compact set of $M$. Here we have used the Cauchy-Schwarz inequality and \eqref{pot-Ric} in the second line, together with the quadratic curvature decay of the background metric $\omega$ in the first and second lines. Note that we use the notation $O_{\omega}(\,\cdot\,)$ to indicate that the norm is measured with respect to the background metric $\omega$.

Let $\varepsilon>0$ and consider the function $\log\tr_{\omega_{t}}\omega-\varepsilon f_t^{1+\alpha}$ for $\alpha\in(0,\,1)$. Then \eqref{first-inequ-C2} and
the fact that $\Delta_{\omega_{t},\,X}f_t^{1+\alpha}\leq0$ by Lemma \ref{bds-fct-exponent} lead to the lower bound
\begin{equation}
\begin{split}\label{pain-ass-C2}
\Delta_{\omega_{t},\,X}\left(\log\tr_{\omega_{t}}\omega-\varepsilon f_t^{1+\alpha}\right)&\geq(1-t)\left(\frac{\tr_{\omega_{t}}\omega}{n}-1\right)-\frac{C_t}{f_t}(\tr_{\omega_{t}}\omega+1)\\
&\geq\frac{(1-t)}{2}\frac{\tr_{\omega_{t}}\omega}{n}-C_t
\end{split}
\end{equation}
on the complement of some sufficiently large compact subset $K_t\subset M$. The fact that $t<1$ is crucial here, ensuring the strict positiveness of the first term on the right-hand side of the
inequality. We also make use of the upper bound on $f_t$ in terms of $f$ given by Corollary \ref{coro-f-t-f}. Now, the function $\log\tr_{\omega_{t}}\omega-\varepsilon f_t^{1+\alpha}$ is proper and bounded from above by virtue of Proposition \ref{prop-bds-C2} and the upper bound on $\varphi_t$ derived in Proposition \ref{prop-weight-low-bd-vol-ratio}, hence this function attains a maximum on $M$. If the maximum is attained on $M\setminus K_t$, then the maximum principle applied to \eqref{pain-ass-C2} yields an upper bound on $\tr_{\omega_{t}}\omega$ which is uniform in $\varepsilon$. By letting $\varepsilon$ tend to $0$, this fact alone allows us to conclude that $\tr_{\omega_{t}}\omega$ is bounded on $M$.
\end{proof}

We conclude this section by deriving an upper bound for $\tr_{\omega}\omega_{t}$.

\begin{prop}\label{prop-C2-Yau-bded}
For all $t\in(0,\,1)$, there exists a positive constant $C_t$ and a compact set $K_t\subset M$ such that
\begin{equation*}
\tr_{\omega}\omega_{t}\leq C_t\qquad\textrm{on $M\setminus K_t$.}
\end{equation*}
In particular, there exists a positive constant $C_t$ such that $\omega_{t}\leq C_t\omega$ on $M$.
\end{prop}

\begin{proof}
Applying Yau's computation \cite[equations (3.67) and (3.75)]{Bou-Eys-Gue} to the equation $\log\left(\frac{\omega_{t}^n}{\omega^n}\right)=\frac{X}{2}\cdot\varphi_t-t\varphi_t+F=:\tilde{F}_t$, we see that outside a sufficiently large compact set of $M$,
\begin{equation*}
\Delta_{\omega_{t}}\tr_{\omega}\omega_{t}\geq \frac{|\nabla^{g_{t}}\tr_{\omega}\omega_{t}|^2_{g_{t}}}{\tr_{\omega}\omega_{t}}+\Delta_{\omega}\tilde{F}_t-\frac{C}{f}\left(\tr_{\omega}\omega_{t}\right)\left(\tr_{\omega_{t}}\omega\right),
\end{equation*}
where we have used the quadratic curvature decay of the curvature of $\omega$. Now we have, using \eqref{pot-Ric}, that
\begin{equation*}
\begin{split}
\Delta_{\omega}\tilde{F}_t&=\Delta_{\omega}F+\tr_{\omega}i\partial\bar{\partial}\left(\frac{X}{2}\cdot \varphi_{t}-t\varphi_{t}\right)\\
&=\Delta_{\omega}F+\tr_{\omega}\left(\mathcal{L}_{\frac{X}{2}}\omega_{t}\right)-\tr_{\omega}\left(\mathcal{L}_{\frac{X}{2}}\omega\right)+t(n-\tr_{\omega}\omega_{t})\\
&=\Delta_{\omega}F+\frac{X}{2}\cdot\tr_{\omega}\omega_{t}+\left\langle\mathcal{L}_{\frac{X}{2}}\omega,\omega_{t}\right\rangle_{\omega}-(1-t)n-t\tr_{\omega}\omega_{t}
-\Delta_{\omega}F+R_{\omega}\\
&=R_{\omega}+\frac{X}{2}\cdot\tr_{\omega}\omega_{t}+\langle\underbrace{\mathcal{L}_{\frac{X}{2}}\omega-\omega}_{=\,i\partial\bar{\partial}F-\rho_{\omega}\,=\,O_{\omega}(f^{-1})},\omega_{t}\rangle_{\omega}
+\left\langle\omega,\omega_{t}\right\rangle_{\omega}-(1-t)n-t\tr_{\omega}\omega_{t}\\
&\geq -\frac{C}{f}+\frac{X}{2}\cdot\tr_{\omega}\omega_{t}+(1-t)\left(\tr_{\omega}\omega_{t}-n\right)-\frac{C}{f}\tr_{\omega}\omega_{t},
\end{split}
\end{equation*}
outside a sufficiently large compact set of $M$. Here, $R_{\omega}$ denotes the scalar curvature of $\omega$ and
we have used in the last line the fact that by construction (cf.~Proposition \ref{mainprop}), $\rho_{\omega}=O_{\omega}(f^{-1})$ and $i\partial\bar{\partial}F=O_{\omega}(f^{-1})$.
Combining the previous two inequalities thus leads to the lower bound
\begin{equation}
\begin{split}\label{diff-ineq-c2}
\Delta_{\omega_{t},\,X}\tr_{\omega}\omega_{t}&=\Delta_{\omega_{t}}\tr_{\omega}\omega_{t}-\frac{X}{2}\cdot\tr_{\omega}\omega_{t}\\
&\geq \frac{|\nabla^{g_{t}}\tr_{\omega}\omega_{t}|^2_{g_{t}}}{\tr_{\omega}\omega_{t}}-\frac{C}{f}+(1-t)\left(\tr_{\omega}\omega_{t}-n\right)-\frac{C}{f}\tr_{\omega}\omega_{t}
-\frac{C}{f}\tr_{\omega}\omega_{t}\tr_{\omega_{t}}\omega\\
&\geq \frac{|\nabla^{g_{t}}\tr_{\omega}\omega_{t}|^2_{g_{t}}}{\tr_{\omega}\omega_{t}}-\frac{C_t}{f_t}+\left(1-t-\frac{C_t}{f_t}\right)\left(\tr_{\omega}\omega_{t}-n\right),
\end{split}
\end{equation}
where we have used the upper bound on $\tr_{\omega_{t}}\omega$ given by Proposition \ref{prop-unif-C2-bd},
together with the bound $f_{t}\leq C_tf$ given by Corollary \ref{coro-f-t-f}. In particular, on a super-level set of $f_t$ and for $C_{t}'>0$ a constant, we find that
\begin{equation*}
\begin{split}
\Delta_{\omega_{t},\,X}\log\left(\frac{\tr_{\omega}\omega_{t}}{n}\right)&=\frac{1}{\tr_{\omega}\omega_{t}}
\left(\Delta_{\omega_{t},\,X}\tr_{\omega}\omega_{t}-\frac{\left|\nabla^{g_{t}}\left(\tr_{\omega}\omega_{t}\right)\right|_{g_{t}}^{2}}{\tr_{\omega}\omega_{t}}\right)\\
&\geq-\frac{C_t}{\left(\tr_{\omega}\omega_{t}\right)f_t}+\frac{\left(1-t-\frac{C_t}{f_t}\right)}{\tr_{\omega}\omega_{t}}\left(\tr_{\omega}\omega_{t}-n\right)\\
&\geq -\frac{C_t}{(\tr_{\omega}\omega_{t})f_t}+n\frac{\left(1-t-\frac{C_t}{f_t}\right)}{\tr_{\omega}\omega_{t}}\log\left(\frac{\tr_{\omega}\omega_{t}}{n}\right)\\
&=n\frac{\left(1-t-\frac{C_t}{f_t}\right)}{\tr_{\omega}\omega_{t}}\left(\log\left(\frac{\tr_{\omega}\omega_{t}}{n}\right)-C'_t\right)+\frac{1}{\tr_{\omega}\omega_{t}}\left(C'_tn\left(1-t-\frac{C_t}{f_t}\right)-\frac{C_t}{f_t}\right),\\
\end{split}
\end{equation*}
where, in the third line, we have used the fact that $\log x\leq x-1$ for $x>0$. Choosing $C'_t>0$ sufficiently large therefore, outside a sufficiently large compact set
we end up with the lower bound
\begin{equation*}
\begin{split}
\Delta_{\omega_{t},\,X}\log\left(\frac{\tr_{\omega}\omega_{t}}{n}\right)&\geq n\frac{\left(1-t-\frac{C_t}{f_t}\right)}{\tr_{\omega}\omega_{t}}\left(\log\left(\frac{\tr_{\omega}\omega_{t}}{n}\right)-C'_t\right).
\end{split}
\end{equation*}

We are now in a good position to either use the same trick from the proof of Proposition \ref{prop-unif-C2-bd} or to invoke Lemma \ref{l2-ppe-max} with $V:=n\frac{\left(1-t-\frac{C_t}{f_t}\right)}{\tr_{\omega}\omega_{t}}$ and $U:=\log\left(\frac{\tr_{\omega}\omega_{t}}{n}\right)-C'_t$.
Indeed, observe first that $\tr_{\omega}\omega_{t}$ is bounded from below thanks to the arithmetic-geometric inequality and Proposition \ref{prop-weight-low-bd-vol-ratio}. Now,  the elementary inequality $\tr_{\omega}\omega_{t}\leq \left(\frac{\omega_{t}^n}{\omega^n}\right)\left(\tr_{\omega_{t}}\omega\right)^{n-1}$ together with the aforementioned lower bound on $\tr_{\omega}\omega_{t}$ and Proposition \ref{prop-unif-C2-bd} implies that $|U|\leq C_t\left(1+\left|\log\left(\frac{\omega_{t}^n}{\omega^n}\right)\right|\right)$ for some large constant $C_t>0$. Then Proposition \ref{prop-bds-vol-ratio} implies that $|U|\leq C_{t}\varphi_{t}+C'_t(f_t+1)$, which leads to the bound $|U|\leq C_t f_t$ for some large positive constant $C_t$ thanks to Proposition \ref{prop-weight-low-bd-vol-ratio}. This implies that $U\in L^{2}(e^{-f_{t}}\omega_{t}^{n})$ by Lemma \ref{lemma-preserved-int}. In any case, this bound suffices to conclude the proof.
\end{proof}

As an immediate consequence of Propositions \ref{prop-weight-low-bd-vol-ratio} and \ref{prop-C2-Yau-bded}, we have
\begin{corollary}\label{coro-bds-X-der}
For each $t\in(0,1)$, there exists a positive constant $C_t$ and a compact set $K_t$ such that
\begin{equation*}
|X\cdot\varphi_t|\leq C_tf^t\qquad \textrm{on $M\setminus K_t$.}
\end{equation*}
In particular, there exists a positive constant $C_t$ such that $|X\cdot\varphi_t|\leq C_tf_{t}^t$ on $M\setminus K_t$.
\end{corollary}

\begin{proof}
According to Propositions \ref{prop-weight-low-bd-vol-ratio} and \ref{prop-C2-Yau-bded}, we know that $\log(\omega_t^n/\omega^n)$ is bounded on $M$ and we also know that $X\cdot\varphi_t$ is bounded from below by $-C_t(f^t+1)$ on $M$. Since $\varphi_t$ is a solution to \eqref{ast-t}, we have that $X\cdot\varphi_t-2t\varphi_t$ is bounded on $M$. By integrating the differential inequality $X\cdot \varphi_t-2t\varphi_t\leq C_t$ along the flow lines of $X$, the upper bound on $\varphi_{t}$ of the form $\varphi_t\leq C_t(f^t+1)$ follows. The expected upper bound on $X\cdot \varphi_t$ is then obtained through the combination of the previous upper bound on $\varphi_t$ together with the upper bound on $X\cdot \varphi_t-2t\varphi_t$. Now, since $f\leq C_tf_t$ by \eqref{basic-est-f-ft-X}, we can infer that $X\cdot\varphi_t\leq C_t(f_t^t+1)$ on $M$ as expected.
\end{proof}

\subsection{Weighted $C^2$-estimates}

We next state and prove a lemma that ensures some decay at infinity depending on the parameter $t\in(0,\,1)$ for subsolutions with respect to the drift Laplacian with controlled growth at infinity.
\begin{lemma}\label{lemma-fund-barrier}
For $t\in(0,1)$, suppose that $u\in C^2_{\operatorname{loc}}(M\setminus K_t)$ for some compact set $K_t\subset M$ satisfies $u=O(e^{\delta f_{t}})$ for some $\delta\in\left[0,\,\frac{1}{2}\right)$,
and
\begin{equation}\label{hello-inequ-fund}
\begin{split}
\Delta_{\omega_{t},\,X}u&\geq \left(\alpha-t-Cf_t^{-\beta}\right)u-\frac{C_t}{f_{t}^{\alpha}}\qquad\textrm{on $M\setminus K_t$}
\end{split}
\end{equation}
for some non-negative constant $C_t$, $\alpha\geq 1$ and $\beta>0$. Then there exists a positive constant $C'_t$ such that
\begin{equation*}
u\leq C'_tf_t^{-(\alpha-t)}\qquad\textrm{on $M\setminus K_t$.}
\end{equation*}
\end{lemma}

\begin{proof}
Using \eqref{hello-inequ-fund} and Lemma \ref{lemma-drift-op-pot-fct}, we compute, in terms of the Riemannian drift Laplacian $\Delta_{g_{t},\,X}$, on $M\setminus K_t$ that
\begin{equation*}
\begin{split}
\Delta_{g_{t},\,X}\left(f_t^{\alpha-t}u\right)&=f_{t}^{\alpha-t}\,\Delta_{g_{t},\,X}u+2\left\langle\nabla^{g_{t}}u,\,\nabla^{g_{t}}\left(f^{\alpha-t}_{t}\right)\right\rangle_{g_{t}}+u\,\Delta_{g_{t},\,X}f_{t}^{\alpha-t}\\
&\geq 2\left(\alpha-t-Cf_t^{-\beta}\right)\left(f_t^{\alpha-t}u\right)-\frac{C_t}{f_t^t}+2(\alpha-t)f_t^{\alpha-1-t}X\cdot u+u\,\Delta_{g_{t},\,X}f_t^{\alpha-t}\\
&=2\left(\alpha-t-Cf_t^{-\beta}\right)\left(f_t^{\alpha-t}u\right)-\frac{C_t}{f_t^t}+\underbrace{2(\alpha-t)f_t^{\alpha-1-t}X\cdot u}_{\substack{=\,2\left(\nabla^{g_{t}}\log f_{t}^{\alpha-t}\right)\cdot\left(f_{t}^{\alpha-t}u\right) \\ -2\left(f_{t}^{\alpha-t}u\right)|\nabla^{g_{t}}\log f_t^{\alpha-t}|_{g_{t}}^2}}\\
&\qquad -(\alpha-t)f_t^{\alpha-1-t}u\,\left(2f_t-(1-t)X\cdot\varphi_{t}+(t-\alpha+1)\frac{|X|^2_{g_{t}}}{f_t}\right)\\
&=-\frac{C_t}{f_t^t}+2\left(\nabla^{g_{t}}\log f_t^{\alpha-t}\right)\cdot\left(f_t^{\alpha-t}u\right)-2|\nabla^{g_{t}}\log f_t^{\alpha-t}|_{g_{t}}^2 \left(f_t^{\alpha-t}u\right)\\
&\qquad+(\alpha-t)\left(f_t^{\alpha-t}u\right)\left((1-t)\left(f_t^{-1}X\cdot\varphi_{t}\right)-(t-\alpha+1)\frac{|X|^2_{g_{t}}}{f_t^{2}}-2C(\alpha-t)^{-1}f_t^{-\beta}\right)\\
&=-\frac{C_t}{f_t^t}+2\left(\nabla^{g_{t}}\log f_t^{\alpha-t}\right)\cdot\left(f_t^{\alpha-t}u\right)+V(f_t^{\alpha-t}u),
\end{split}
\end{equation*}
where
$$V:=(\alpha-t)\left((1-t)f_t^{-1}\left(X\cdot\varphi_{t}\right)+(t-\alpha-1)f_t^{-2}|X|^2_{g_{t}}\right)-2Cf_t^{-\beta}=O(f_t^{-\min\{1-t,\,\beta\}})=O(f_t^{-\beta_t}),$$
where $\beta_t:=\min\{1-t,\,\beta\}$ and $C_t$ is a suitable positive constant (depending on $t$) that may vary from line to line. Here we have made use of the bound $|X|^2_{g_{t}}\leq C f_t$ from Proposition \ref{prop-upp-grad}
and Corollary \ref{coro-bds-X-der} to obtain the bound on $V$. In sum, we have just proved that if $v:=f_t^{\alpha-t}u$ and $\widetilde{X}:=(1+2(\alpha-t)f_t^{-1})X$, then
$$\Delta_{g_{t},\,\widetilde{X}}v\geq V v-C_tf_t^{-t}\qquad\textrm{on $M\setminus K_t$.}$$

Next, let $\tilde{v}:=v+Af_t^{-t}$ for $A>0$ a constant to be determined later. Then by Lemma \ref{lemma-drift-op-pot-fct}, Proposition \ref{prop-upp-grad}, and Corollary \ref{coro-bds-X-der}, we derive that
\begin{equation*}
\begin{split}
\Delta_{g_{t},\widetilde{X}}\tilde{v}&\geq Vv-C_tf_t^{-t}+A(2t-C_tf_t^{-1+t})f_t^{-t}\\
&=V\tilde{v} +A(2t-C_tf_t^{-1+t}-V)f_t^{-t}-C_tf_t^{-t}\\
&\geq V\tilde{v}
\end{split}
\end{equation*}
for $t>0$ and for $A>0$ chosen sufficiently large. To be able to choose $A$ as such is because $V=o(1)$.

We next apply the trick we employed in the proof of Claim \ref{claim-sec-rough-growth}: with $B>0$ and $t<1$, we obtain
\begin{equation*}
\begin{split}
\Delta_{g_{t},\widetilde{X}}e^{Bf_t^{-\beta_t}}&\geq B\left(\Delta_{g_{t},\widetilde{X}}f_t^{-\beta_t}\right)e^{Bf_t^{-\beta_t}}\\
&=B(2\beta_t+O(f_t^{-\beta_t}))f_t^{-\beta_t}e^{Bf_t^{-\beta_t}}\geq B\beta_tf_t^{-\beta_t}e^{Bf_t^{-\beta_t}}
\end{split}
\end{equation*}
outside a sufficiently large compact set (depending on $t$). On the set $\{\tilde{v}>0\}$ (which is all that is needed in the proof of
Lemma \ref{l2-ppe-max}), this computation then leads to the lower bound
\begin{equation*}
\begin{split}
\Delta_{g_{t},\widetilde{X}}\left(e^{Bf_t^{-\beta_t}}\tilde{v}\right)&\geq B\beta_tf_t^{-\beta_t}e^{Bf_t^{-\beta_t}}\, \tilde{v}+2g_{t}(\nabla^{g_{t}}e^{Bf_t^{-\beta_t}},\nabla^{g_{t}}\tilde{v})+Ve^{Bf_t^{-\beta_t}}\,\tilde{v}\\
&=\left(B\beta_tf_t^{-\beta_t}-2B^2|\nabla^{g_{t}}f_t^{-\beta_t}|^2_{g_{t}}+V\right)\left(e^{Bf_t^{-\beta_t}}\,\tilde{v}\right)
+2Bg_{t}\left(\nabla^{g_{t}}f_t^{-\beta_t},\nabla^{g_{t}}\left(e^{Bf_t^{-\beta_t}}\, \tilde{v}\right)\right)\\
&=:\widetilde{V}\left(e^{Bf_t^{-\beta_t}}\,\tilde{v}\right)+2Bg_{t}\left(\nabla^{g_{t}}f_t^{-\beta_t},\nabla^{g_{t}}\left(e^{Bf_t^{-\beta_t}}\, \tilde{v}\right)\right),
\end{split}
\end{equation*}
where
$$\widetilde{V}:=B\beta_tf_t^{-\beta_t}-2B^2|\nabla^{g_{t}}f_t^{-\beta_t}|^2_{g_{t}}+V\geq \frac{B}{2}\beta_tf_t^{-\beta_t}>0,$$
all outside a sufficiently large compact set depending now on $B$ and $t$. Here we have used that
$V=O(f_t^{-\beta_t})$ to obtain the strict positivity of $\widetilde{V}$.

In sum, for the vector field $\widehat{X}:=\widetilde{X}+2B\nabla^{g_{t}}f_t^{-\beta_t}$, we have shown that outside a sufficiently large compact set depending on $B$ and $t$,
\begin{equation*}
\Delta_{g_{t},\widehat{X}}\left(e^{Bf_t^{-\beta_t}}\tilde{v}\right)\geq \widetilde{V}\left(e^{Bf_t^{-\beta_t}}\,\tilde{v}\right).
\end{equation*}
Observe that $\widehat{X}=\nabla^{g_t}(f_t+\alpha_t \log f_t+\gamma f_{t}^{-\delta'})$, where $\alpha_t:=2(\alpha-t)$, $\gamma:=2B$, and $\delta':=\beta_t$. We are therefore in a position to apply Lemma \ref{l2-ppe-max}. Indeed, by assumption we have that $e^{Bf_t^{-\beta_t}}\tilde{v}=O(f_t^{\alpha-t}e^{\delta f_t})$. This implies that $e^{Bf_t^{-\beta_t}}\tilde{v}\in L^2(e^{-f_t-2(\alpha-t)\log f_t}\omega_t^n)$ by Lemma \ref{lemma-preserved-int}(i), since $\delta\in\left[0,\,\frac{1}{2}\right)$.
\end{proof}

\begin{prop}\label{prop-weight-2-low-bd-vol-ratio}
For all $t\in(0,\,1)$, there exists a positive constant $C_t$ and a compact set $K_t\subseteq M$ such that
\begin{equation*}
\log\left(\frac{\omega_{t}^n}{\omega^n}\right)=\frac{X}{2}\cdot\varphi_t-t\varphi_t+F\geq -C_tf^{-(1-t)}\qquad\textrm{on $M\setminus K_t$.}
\end{equation*}
\end{prop}

\begin{proof}
Applying the lower bound from Proposition \ref{prop-weight-low-bd-vol-ratio} to \eqref{hello-beauty}, we know that for some positive constant $c_0$,
\begin{equation*}
\begin{split}
\Delta_{\omega_{t},\,X}\left(\frac{X}{2}\cdot\varphi-t\varphi+c_0\right)&\leq \left(1-t\right)\left(\frac{X}{2}\cdot\varphi-t\varphi+c_0\right)+\frac{C_{t}}{f_t}\qquad\textrm{on $M\setminus K_t$.}
\end{split}
\end{equation*}
Lemma \ref{lemma-fund-barrier} can therefore be applied to the function $u:=-\left(\frac{X}{2}\cdot\varphi-t\varphi+c_0\right)$ to obtain the desired lower bound on the logarithm of the ratio of the volume forms, since $F-c_0=O(f^{-1})$ by Proposition \ref{mainprop}(iv).
\end{proof}

\begin{prop}[Weighted $C^{2}$-bound]\label{prop-C2-wei-est}
For all $t\in(0,\,1)$, there exists a positive constant $C_t$ and a compact set $K_t\subseteq M$ such that
\begin{equation*}
\tr_{\omega}\omega_{t}\leq n+C_tf^{-(1-t)}\qquad\textrm{on $M\setminus K_t$.}
\end{equation*}
In particular, $|\omega_{t}-\omega|_{\omega}\leq C'_tf^{-\frac{1-t}{2}}$ on $M\setminus K_t$.
\end{prop}

\begin{proof}
By \eqref{diff-ineq-c2}, we know that
\begin{equation*}
\begin{split}
\Delta_{\omega_{t},\,X}(\tr_{\omega}\omega_{t}-n)&\geq \frac{|\nabla^{g_{t}}\tr_{\omega}\omega_{t}|^2_{g_{t}}}{\tr_{\omega}\omega_{t}}-\frac{C_t}{f_t}+\left(1-t-\frac{C_t}{f_t}\right)\left(\tr_{\omega}\omega_{t}-n\right)\qquad\textrm{on $M\setminus K_t$.}
\end{split}
\end{equation*}
The bound on $\tr_{\omega}\omega_{t}$ already established in Proposition \ref{prop-C2-Yau-bded} therefore allows us to apply Lemma \ref{lemma-fund-barrier} to the function $u:=\tr_{\omega}\omega_{t}-n$ which gives the expected decay. 

In order to prove the (non-sharp) bound on $|\omega_{t}-\omega|_{\omega}$, one invokes  the previous bound together with Proposition \ref{prop-weight-2-low-bd-vol-ratio} together with the following basic algebraic fact whose proof can be found for instance in \cite[Lemma 5.18]{Tos-Kawa}: if $A$ is an $n\times n$ positive definite Hermitian matrix satisfying $\det A\geq 1-\varepsilon$ and $\tr A\leq n+\varepsilon$ for some $\varepsilon\in (0,1)$, then $\|A-\Id\|\leq C\sqrt{\varepsilon}$ for some positive constant $C=C(n)$.
\end{proof}

\subsection{Weighted $C^3$-estimates}

\begin{prop}[Weighted $C^3$-bound]\label{prop-wei-bds-C3}
For all $t\in(0,\,1)$, there exists a positive constant $C_t$ and a compact set $K_t\subseteq M$ such that
\begin{equation*}
|\nabla^gg_{t}|_g\leq C_tf_t^{t-3/2}\qquad \textrm{on $M\setminus K_t$.}
\end{equation*}
\end{prop}

\begin{proof}
By Propositions \ref{prop-unif-C2-bd} and \ref{prop-C2-Yau-bded}, the metrics $g$ and $g_{t}$ are equivalent on $M$, and so
Lemma \ref{lemma-S} implies that $\sqrt{S}$ satisfies the following on $M$ in the weak sense:
\begin{equation*}
\begin{split}
\Delta_{\omega_{t},\,X}\sqrt{S}
&\geq\left(\frac{3}{2}-t\right)\sqrt{S}-C_{t}\left(|\Rm(g)|_g+(1-t)|g_{t}-g|_g\right)\sqrt{S}-C_{t}\left(|\nabla^{g}\Rm(g)|_{g}+|\nabla^g\nabla^g\overline{\nabla}^gF|_{g}\right)\\
&\geq\left(\frac{3}{2}-t\right)\sqrt{S}-C_{t}\left(f^{-1}+(1-t)|g_{t}-g|_g\right)\sqrt{S}-C_{t}f^{-3/2}\\
&\geq\left(\frac{3}{2}-t-C_{t}f^{-\frac{1-t}{2}}\right)\sqrt{S}-C_{t}f^{-3/2}.
\end{split}
\end{equation*}
Here we have made use of the decay of the covariant derivatives of the curvature $\Rm(g)$ together with those of the data $F$ ensured by Proposition \ref{mainprop}(iv).
We use Proposition \ref{prop-C2-wei-est} in the last line. Now, the equivalence of the metrics
$g$ and $g_{t}$ on $M$ ensures that $|\nabla^g g_{t}|_{g_{t}}$ is bounded on $M$ thanks to Proposition \ref{prop-bds-C3}. Lemma \ref{lemma-fund-barrier}
can therefore be invoked to prove the anticipated decay on $\sqrt{S}$.
\end{proof}

Finally, we state the following \textit{weighted} bounds on the higher intrinsic covariant derivatives of $g$. These can be interpreted as the weighted version of Proposition \ref{prop-bds-Ck} with one difference here: the bounds are not \textit{a priori} as explained at the beginning of this section.

\begin{prop}[Weighted $C^k$-bounds]\label{prop-bds-Ck-weight}
For each $t\in(0,1)$, there exists a compact set $K_t\subseteq M$ such that for each $k\geq 0$, there exists a positive constant $C_{k,t}$ such that
\begin{equation}\label{first-prop-bds-Ck-weight}
f_{t}^{1+\frac{k}{2}}|\nabla^{g_t,\,k}\Rm(g_t)|_{g_{t}}+f^{1-t+\frac{k}{2}}|\nabla^{g,\,k}(g_t-g)|_{g_{t}}\leq C_{k,t}\qquad\textrm{on $M\setminus K_t$.}
\end{equation}
\end{prop}

We first state and prove an elliptic equation satisfied by the curvature tensor $\Rm(g_t)$:
\begin{lemma}\label{lemma-Rm-bd}
One has:
\begin{equation*}
\begin{split}
\frac{1}{2}\left(\Delta_{\R}-\nabla^{g_t}_{X}\right)\Rm(g_t)&=\Rm(g_t)+\Rm(g_t)\ast \Rm(g_t)+Q(g_t,g),\\
Q(g_t,g)&=(1-t)\left(\Rm(g_t)-\Rm(g)\right)+(1-t)\left(\Rm(g_t)\ast(g_t-g)+\Psi\ast \Psi\right).
\end{split}
\end{equation*}
Here we omit the dependence of the contractions on $g$ and $g_t$.
In particular,
\begin{equation*}
\begin{split}
&\left|\frac{1}{2}\left(\Delta_{\R}-\nabla^{g_t}_{X}\right)\Rm(g_t)-\Rm(g_t)\right|\\
&\leq C(n,\tr_{g_{t}}g,\tr_gg_{t})\left((1-t)\left(|\Rm(g_t)-\Rm(g)|_g+|\Rm(g_t)|_{g_t}|g_t-g|_{g}+S\right)+|\Rm(g_t)|^2_{g_t}\right),
\end{split}
\end{equation*}
where $C(\cdot,\,\cdot\,,\,\cdot)$ denotes a function that is increasing in each of its arguments and $S$ is defined as in \eqref{def-S}.
\end{lemma}

\begin{proof}[Proof of Lemma \ref{lemma-Rm-bd}]
We follow closely and adapt the proof of \cite[Lemma $3.2.10$]{Bou-Eys-Gue}. As in the proof of Lemma \ref{lemma-S}, we consider the extra one-parameter family $g_t(\tau):=(-\tau)(\varphi^{X}_{\tau})^*g_{t}$ and $g(\tau):=(-\tau)(\varphi^{X}_{\tau})^*g$,
where $(\varphi^{X}_{\tau})_{\tau<0}$ is the
one-parameter family of diffeomorphisms generated by $\frac{X}{2(-\tau)}$ such that $\varphi^{X}_{\tau}\big|_{\tau\,=\,-1}=\Id_M$.

On one hand,
\begin{equation}
\begin{split}\label{one-hand-Rm}
\frac{\partial}{\partial \tau}\bigg\vert_{\tau=-1} \Rm(g_t(\tau))&=\frac{\partial}{\partial \tau}\bigg\vert_{\tau=-1} (-\tau)(\varphi^{X}_{\tau})^{\ast}\Rm(g_t)\\
&=-\Rm(g_t)+\mathcal{L}_{\frac{X}{2}}\Rm(g_t)\\
&=\nabla^{g_t}_{\frac{X}{2}}\Rm(g_t)+\Rm(g_t)+\Rm(g_t)\ast \Ric(g_t)+(1-t)\Rm(g_t)\ast (g_t-g).
\end{split}
\end{equation}
Here we have used the fact that for a $(0,4)$ tensor $T$,
\begin{equation*}
\begin{split}
\mathcal{L}_XT(\cdot,\cdot,\cdot,\cdot)=\nabla^{g_t}_XT(\cdot,\cdot,\cdot,\cdot)+T(\nabla^{g_t}_{\cdot}X,\cdot,\cdot,\cdot)+T(\cdot,\nabla^{g_t}_{\cdot}X,\cdot,\cdot)+T(\cdot,\cdot,\nabla^{g_t}_{\cdot}X,\cdot)+T(\cdot,\cdot,\cdot,\nabla^{g_t}_{\cdot}X),
\end{split}
\end{equation*}
and the fact that $\nabla^{g_t}X=\frac{1}{2}\mathcal{L}_{X}g_t=g_t-\Ric(g_t)-(1-t)(g_t-g)$ thanks to \eqref{bak-eme-cond}.

On the other hand, by the properties of the curvature
tensor of a K\"ahler metric ($g_t$ here),
\begin{equation}
\begin{split}\label{snd-hand-Rm}
\frac{\partial}{\partial \tau}\bigg\vert_{\tau=-1} \Rm(g_t(\tau))_{i\bar{j}k\bar{l}}&=-\frac{\partial}{\partial \tau}\bigg\vert_{\tau=-1}g_t(\tau)_{p\bar{j}}\partial_{\bar{l}}\Gamma(g_t)_{ik}^p-(g_t)_{p\bar{j}}\partial_{\bar{l}}\left(\frac{\partial}{\partial \tau}\bigg\vert_{\tau=-1}\Gamma(g_t(\tau))_{ik}^p\right)\\
&=-(\Ric(g_t)+(1-t)(g_t-g))_{p\bar{j}} \Rm(g_t)_{i\bar{l}k}^p\\
&\quad+\nabla^{g_t}_{\bar{l}}\nabla^{g_t}_i(\Ric(g_t)+(1-t)(g_t-g))_{k\bar{j}}.
\end{split}
\end{equation}
Now, by choosing normal holomorphic coordinates at a given point with respect to $g$, we see that:
\begin{equation}
\begin{split}\label{thd-hand-Rm}
\nabla^{g_t}_{\bar{l}}\nabla^{g_t}_ig_{k\bar{j}}&=\partial_{\bar{l}}\partial_{i}g_{k\bar{j}}-\partial_{\bar{l}}\Gamma(g_t)_{ik}^pg_{p\bar{j}}+\Gamma(g_t)_{\bar{l}\bar{j}}^{\bar{q}}\Gamma(g_t)_{i\bar{l}}^{p}g_{p\bar{q}}\\
&=-\Rm(g)_{i\bar{l}k\bar{j}}-\partial_{\bar{l}}\Gamma(g_t)_{ik}^p(g-g_t)_{p\bar{j}}+\Rm(g_t)_{i\bar{l}k\bar{j}}+\Psi_{\bar{l}\bar{j}}^{\bar{q}}\Psi_{i\bar{l}}^{p}g_{p\bar{q}}\\
&=\Rm(g_t)_{i\bar{j}k\bar{l}}-\Rm(g)_{i\bar{j}k\bar{l}}+\Rm(g_t)_{i\bar{l}k}^p(g-g_t)_{p\bar{j}}+\Psi_{\bar{l}\bar{j}}^{\bar{q}}\Psi_{i\bar{l}}^{p}g_{p\bar{q}},
\end{split}
\end{equation}
where we have used the Bianchi identity for the curvature tensor of a K\"ahler manifold in the last line \cite[Proposition 3.1.2]{Bou-Eys-Gue}.

In order to conclude, denote $\frac{1}{2}\Delta_{\R}:=\Delta_{\omega_t}+\overline{\Delta_{\omega_t}}$ acting on tensors and invoke a computation made in the proof of \cite[Lemma $3.2.10$]{Bou-Eys-Gue}:
\begin{equation}\label{fth-hand-Rm}
\frac{1}{2}\Delta_{\R}\Rm(g_t)_{i\bar{j}k\bar{l}}=\nabla^{g_t}_{\bar{l}}\nabla^{g_t}_k\Ric(g_t)_{i\bar{j}}+\Rm(g_t)\ast \Rm(g_t)_{i\bar{j}k\bar{l}}=\nabla^{g_t}_{\bar{l}}\nabla^{g_t}_i\Ric(g_t)_{k\bar{j}}+\Rm(g_t)\ast \Rm(g_t)_{i\bar{j}k\bar{l}},
\end{equation}
where we have used the Bianchi identity in the last equality. Combining \eqref{one-hand-Rm}--\eqref{fth-hand-Rm} gives the expected claim.
\end{proof}

\begin{proof}[Proof of Proposition \ref{prop-bds-Ck-weight}]
We proceed in a series of claims on the regularity of the curvature of $g_{t}$.
\begin{claim}\label{claim-prop-integra}
One has the following integrability property:
$|\Rm(g_t)|_{g_t}\in L^2(e^{-f_t}\omega_t^n).$
\end{claim}
\begin{proof}[Proof of Claim \ref{claim-prop-integra}]
We begin by invoking Lemma \ref{lemma-S} which gives here that
\begin{equation*}
\begin{split}
\Delta_{g_{t},\,X}S
&\geq 2|\overline{\nabla}^{g_{t}}\Psi|_{g_{t}}^2+2|\nabla^{g_{t}}\Psi|_{g_{t}}^2-C_t,
\end{split}
\end{equation*}
for some positive constant $C_t>0$. Here we have used Propositions \ref{prop-unif-C2-bd}, \ref{prop-C2-Yau-bded}, \ref{prop-wei-bds-C3} together with Proposition \ref{mainprop}. 
Now, $|\overline{\nabla}^{g_{t}}\Psi|_{g_{t}}^2=|\Rm(g_t)-\Rm(g)|^2_{g_t}\geq C_t^{-1}|\Rm(g_t)|^2_{g_t}-C_t$ by the triangle inequality, the bound on $|\Rm(g)|_g$ (cf.~Proposition \ref{mainprop}(iii)) and the $C^2$-bounds (Propositions \ref{prop-unif-C2-bd} and \ref{prop-C2-Yau-bded}). Therefore, on $M$,
\begin{equation*}
\begin{split}
\Delta_{g_{t},\,X}S
&\geq C_t^{-1}|\Rm(g_t)|_{g_{t}}^2-C_t.
\end{split}
\end{equation*}
This suffices for the claim by invoking that $S$ is bounded on $M$ by Proposition \ref{prop-wei-bds-C3}: see \cite{{conlon321}} for a proof.
\end{proof}

\begin{claim}\label{claim-prop-rm-bd}
One has the following uniform bound on $|\Rm(g_t)|_{g_t}$:
$\sup_M|\Rm(g_t)|_{g_t}<\infty.$
\end{claim}
\begin{proof}[Proof of Claim \ref{claim-prop-rm-bd}]
From Lemma \ref{lemma-Rm-bd}, one infers that for $\varepsilon\in(0,1]$, the function $\sqrt{|\Rm(g_t)|^2_{g_t}+\varepsilon^2}$ satisfies pointwise:
\begin{equation}\label{weak-sub-diff-rm}
\Delta_{g_t,\,X}\sqrt{|\Rm(g_t)|^2_{g_t}+\varepsilon^2}\geq -C_t\left(1+|\Rm(g_t)|^2_{g_t}\right).
\end{equation}
Here we have used Propositions \ref{prop-unif-C2-bd}, \ref{prop-C2-Yau-bded}, \ref{prop-wei-bds-C3} together with Proposition \ref{mainprop}.
In particular,  the combination of Lemma \ref{lemma-S} and \eqref{weak-sub-diff-rm} guarantees that there exist positive constants $A_t$, $C_t$ and $C'_t$ such that for $\varepsilon\in(0,1]$, on $M$:
\begin{equation*}
\begin{split}
\Delta_{g_t,\,X}\left(A_tS+\sqrt{|\Rm(g_t)|^2_{g_t}+\varepsilon^2}\right)&\geq C_t^{-1}|\Rm(g_t)|_{g_t}^2-C_t\\
&\geq C_{t}^{-1}\left(A_tS+\sqrt{|\Rm(g_t)|^2_{g_t}+\varepsilon^2}\right)-C'_t.
\end{split}
\end{equation*}
An application of Lemma \ref{l2-ppe-max} leads to the desired boundedness of $A_tS+\sqrt{|\Rm(g_t)|^2_{g_t}+\varepsilon^2}$ and hence that of $|\Rm(g_t)|_{g_t}$, as promised.
\end{proof}

\begin{claim}\label{claim-prop-rm-dec}
One has the following quadratic curvature decay:
$\sup_Mf_t|\Rm(g_t)|_{g_t}<\infty.$
\end{claim}
\begin{proof}[Proof of Claim \ref{claim-prop-rm-dec}]
Similar to the proof of Claim \ref{claim-prop-rm-bd},  for $t\in(0,1)$, there exist positive constants $A_t,\,C_t,\,C'_t>0$ such that on $M\setminus K_t$ with $K_t$ a sufficiently large compact set of $M$:
\begin{equation*}
\begin{split}
\frac{1}{2}\Delta_{g_t,\,X}\left(A_tS+|\Rm(g_t)|^2_{g_t}\right)&\geq (3-2t-C_tf^{-\alpha_t})A_tS+\frac{A_t}{2}|\Rm(g_t)|^2_{g_t}-C_tf^{-1}\\
&\geq (1-t)\left(A_tS+|\Rm(g_t)|^2_{g_t}\right)-C'_tf^{-1}.
\end{split}
\end{equation*}
Here we have used Claim \ref{claim-prop-rm-bd} to handle the cubic curvature terms as follows $|\Rm(g_t)|_{g_t}^3\leq C_t|\Rm(g_t)|^2_{g_t}$ which get absorbed by $A_t|\overline{\nabla}^{g_t}\Psi|_{g_t}^2$ with $A_t$ large enough. In addition to Propositions \ref{prop-wei-bds-C3}, \ref{prop-unif-C2-bd}, \ref{prop-C2-Yau-bded}, and \ref{mainprop}, we have used Proposition \ref{prop-C2-wei-est} to handle the term $|g_t-g|_{g}$. Lemma \ref{lemma-fund-barrier} then ensures that $|\Rm(g_t)|^2_{g_t}=O(f^{-(1-t)})$. This is an intermediate non-sharp curvature decay for $t\in(0,1)$.

Taking into account this decay and invoking Lemma \ref{lemma-Rm-bd} again, there is $\alpha_t>0$ such that
\begin{equation*}
\begin{split}
\frac{1}{2}\Delta_{g_t,\,X}|\Rm(g_t)|^2_{g_t}&\geq \left(2(2-t)-O(f_t^{-\alpha_t})\right)|\Rm(g_t)|^2_{g_t}-C_t|\Rm(g_t)|_{g_t}f_t^{-1}\\
&\geq \left(2(2-t-\varepsilon)-O(f^{-\alpha_t})\right)|\Rm(g_t)|^2_{g_t}-C_t\varepsilon^{-1}f_t^{-2},
\end{split}
\end{equation*}
where $\varepsilon>0$ is small enough so that $2(2-t-\varepsilon)-O(f^{-\alpha_t})>2$ on $M\setminus K_t$ for $K_t$ a sufficiently large compact subset of $M$. Considering a function of the form $|\Rm(g_t)|^2_{g_t}-A f_t^{-2}$ where $A>0$ then gives
 \begin{equation}
\begin{split}\label{last-diff-inequ-rm}
\frac{1}{2}\Delta_{g_t,\,X}\left(|\Rm(g_t)|^2_{g_t}-A f_t^{-2}\right)&\geq \left(2(2-t-\varepsilon)-O(f^{-\alpha_t})\right)\left(|\Rm(g_t)|^2_{g_t}-A f_t^{-2}\right)\\
&\quad+\left(2(2-t-\varepsilon)-2-O(f^{-\min\{\alpha_t,1\}})\right)Af_t^{-2}-C_t\varepsilon^{-1}f_t^{-2}\\
&\geq \left(2(2-t-\varepsilon)-O(f^{-\alpha_t})\right)\left(|\Rm(g_t)|^2_{g_t}-A f_t^{-2}\right).
\end{split}
\end{equation}
Here we have used a similar computation to that of the proof of Lemma \ref{bds-fct-exponent} with the help of Corollary \ref{coro-bds-X-der} to ensure that 
$|X\cdot\varphi_t|=O(f_{t}^t)$.  
This suffices to apply the maximum principle to \eqref{last-diff-inequ-rm} on $M\setminus K_t$ to derive that 
$$\sup_{M\setminus K_t}\left(|\Rm(g_t)|^2_{g_t}-A f_t^{-2}\right)=\max\left\{0,\,\max_{\partial K_t}\left(|\Rm(g_t)|^2_{g_t}-A f_t^{-2}\right)\right\}.$$
Let us choose $A>0$ such that $\max_{\partial K_t}\left(|\Rm(g_t)|^2_{g_t}-A f_t^{-2}\right)\leq 0$. This results in the decay $|\Rm(g_t)|^2_{g_t}\leq Af_t^{-2}$ on $M\setminus K_t$, i.e., $\Rm(g_t)$ decays quadratically, as required.
\end{proof}

\begin{claim}\label{claim-prop-gt-g-bd}
One has the following decay property:
$|g_t-g|_{g}=O(f^{-1+t}).$
\end{claim}
\begin{proof}[Proof of Claim \ref{claim-prop-gt-g-bd}]
By the path equation $\Ric(g_t)+\frac{1}{2}\mathcal{L}_Xg_t=tg_t+(1-t)g$ for $t\in(0,1)$, one gets $\frac{1}{2}\mathcal{L}_X(g_t-g)=t(g_t-g)+(g-\frac{1}{2}\mathcal{L}_Xg)-\Ric(g_t)$. Since $|\frac{1}{2}\mathcal{L}_X(g_t-g)-\frac{1}{2}\nabla^g_X(g_t-g)-(g_t-g)|_g\leq Cf^{-1}|g_t-g|_g$ outside a compact set of $M$, by Proposition \ref{mainprop}, one ends up with $$\left|\frac{1}{2}\nabla^g_X(g_t-g)+(1-t)(g_t-g)\right|_g\leq Cf^{-1}$$ outside a compact set of $M$, thanks to the previous Claim \ref{claim-prop-rm-dec}. By integrating along the flow lines of $X$ the previous first order differential inequality, one gets the expected decay, i.e. $|g_t-g|_g=O(f^{-(1-t)})$.
\end{proof}

Regarding higher covariant derivatives bounds on $\Rm(g_t)$ and $g_t-g$, one can couple equations satisfied by $\Psi$ and $\Rm(g_t)$ from Lemma \ref{lemma-S} and Lemma \ref{lemma-Rm-bd} to prove by induction the required bounds.
\end{proof}

\begin{corollary}\label{coro-reg-inf-varphi}
For $t\in(0,1)$, there exists a constant $c_t\in \R$ such that for $k\geq 0$,
\begin{equation}\label{sec-prop-bds-Ck-weight}
f^{\frac{k}{2}}\left|\nabla^{g,\,k}\left(\varphi_t/f^t\right)\right|_{g}+f^{1+\frac{k}{2}}\left|\nabla^{g,\,k}\left(X\cdot ((\varphi_t+c_t)/f^t)\right)\right|_{g}\leq C_{k,t}\qquad\textrm{on $M\setminus K_t$.}
\end{equation}
In particular, $\varphi_t\in\mathcal{M}^{\infty}_X(M).$
\end{corollary}
\begin{proof}
We explain how \eqref{first-prop-bds-Ck-weight} from Proposition \ref{prop-bds-Ck-weight} implies estimates \eqref{sec-prop-bds-Ck-weight}. By linearising \eqref{ast-t} at $\omega$, recall that $\varphi_t$ satisfies:
\begin{equation}\label{lin-eqn-MA}
\Delta_{\omega,\,X}\varphi_t+t\varphi_t=F+\int_0^1(1-\tau)|g_{\varphi_t}-g|^2_{g_{\tau\varphi_t}}\,d\tau.
\end{equation}
Differentiating the above equation an arbitrary number of times, commuting derivatives as we did in the proof of Claim \ref{claim-second-step-u-overline} leads to a computation of $\Delta_{\omega,\,X}\left(f^{k}|\nabla^{g,\,k}\varphi_t|_g^2\right)$ in terms of lower order derivatives of $\varphi_t$ and covariant derivatives of the right-hand side of \eqref{lin-eqn-MA}. The latter is estimated by \eqref{first-prop-bds-Ck-weight} and is negligible as it is schematically quadratic in the difference $g_{\varphi_t}-g$ up to tensorial contractions. Therefore a maximum principle type argument lets us conclude \eqref{sec-prop-bds-Ck-weight}. Here, it makes no difference whether the potential $f_{t}$ or the extrinsic potential $f$ is being used.

Finally, since $\varphi_t$ satisfies \eqref{ast-t} and since $F-c_0=O(f^{-1})$ with derivatives by Proposition \ref{mainprop}, the function $\frac{(\varphi_t+c_t)}{f^t}$ with $c_t:=-t^{-1}c_0$  satisfies:
\begin{equation}
\begin{split}\label{rescaled-MA}
\frac{1}{2}X\cdot \left(\frac{\varphi_t+c_t}{f^t}\right)&=t\frac{\varphi_t+c_t}{f^t}\left(1-\frac{X}{2}\cdot\log f\right)+f^{-t}\log\left(\frac{\omega_{t}^n}{\omega^n}\right)-f^{-t}(F-c_0).
\end{split}
\end{equation}
Now, $f^{k/2}|\nabla^{g,k}\left(f-\frac{X}{2}\cdot f\right)|_g$  and hence $f^{1+k/2}|\nabla^{g,k}\left(1-\frac{1}{2}X\cdot \log f\right)|_g$ is bounded thanks to Proposition \ref{mainprop}(iv). Notice here that such an estimate does not hold a priori if one replaces $f$ with $f_{t}$ because of the extra term $(1-t)X\cdot\varphi_t$ in Lemma \ref{lemma-drift-op-pot-fct} that grows like $f^{t}$. It therefore implies that
\begin{equation}\label{rescaled-MA-I}
f^{1+\frac{k}{2}}\left|\nabla^{g,k}\left(t\frac{\varphi_t+c_t}{f^t}\left(1-\frac{1}{2}X\cdot\log f\right)\right)\right|_g\leq C_{k,t},
\end{equation}
thanks to the bounds $f^{\frac{i}{2}}\left|\nabla^{g,\,i}\left(\varphi_t/f^t\right)\right|_{g}\leq C_{i,t}$ for all $i\geq 0$ and the Leibniz rule.

By the very construction of $F$ described in Proposition \ref{mainprop}(iv), $F-c_0$ decays quadratically together with derivatives so that trivially one obtains that
\begin{equation}\label{rescaled-MA-II}
f^{1+\frac{k}{2}}\left|\nabla^{g,\,k}\left(f^{-t}(F-c_0)\right)\right|_g\leq C_{k,t}.
\end{equation}
By linearising $\log\left(\frac{\omega_t^n}{\omega^n}\right)$ as explained in \eqref{equ:taylor-exp} and using the bounds $f^{\frac{i}{2}}\left|\nabla^{g,\,i}\left(\frac{\varphi_t}{f^t}\right)\right|_{g}\leq C_{i,t}$ we just derived, one also gets that:
\begin{equation}\label{rescaled-MA-III}
f^{1+\frac{k}{2}}\left|\nabla^{g,\,k}\left(\log\left(\frac{\omega_t^n}{\omega^n}\right)f^{-t}\right)\right|_{g}\leq C_{k,t}.
\end{equation}
Estimates \eqref{rescaled-MA-I}, \eqref{rescaled-MA-II} and \eqref{rescaled-MA-III} applied to \eqref{rescaled-MA} now give the desired decay on the $X$-derivative of $\frac{(\varphi_t+c_t)}{f^t}$.
\end{proof}

\subsection{Proof of Theorem \ref{mcdonalds}}

Theorem \ref{mcdonalds} now follows from Corollary \ref{coro-reg-inf-varphi} and the very definition of the function space $\mathcal{M}_{X}^{\infty}(M)$ introduced in Section \ref{fuckionspaces}.

\section{Theorem \ref{mainthm}: Completion of the proof}\label{sec-proof-main-thm}

We finally prove Theorem \ref{mainthm}. Set
\begin{equation*}
\begin{split}
S&:=\left\{t\in[0,\,1)\,|\,\textrm{there exists $\varphi_t\in\mathcal{M}_{X}^{\infty}(M)$
satisfying \eqref{ast-t} with $t\,\mathcal{E}_{\omega,\,X}(\varphi_t)\geq0$}\right\}.
\end{split}
\end{equation*}
Observe that for any solution $\varphi_t\in\mathcal{M}^{2}_{X}(M)$ of \eqref{ast-t}
with $t>0$ and $\mathcal{E}_{\omega,\,X}(\varphi_t)\geq0$, in particular for
$t\in S\setminus\{0\}$, since $\fint_Me^{-t\varphi_t}\,d\nu=1$, H\"older's
inequality and \eqref{austin} give us that
$\mathcal{D}_{\omega,\,X}(\varphi_t)\leq-\mathcal{E}_{\omega,\,X}(\varphi_t)\leq0$.
In particular, the proof of Corollary \ref{coro-bds-ene}, and hence the a priori
estimates of Sections \ref{japanese} and \ref{section-higher-order}, apply to
such $\varphi_t$.
\begin{enumerate}
\item The set $S$ is open to the right in $(0,\,1)$.

Let $t_0\in S\cap(0,\,1)$ and let $\varphi_{0}\in\mathcal{M}^{\infty}_{X}(M)$ be a
corresponding solution of the complex Monge-Amp\`ere equation
\begin{equation*}
\log\left(\frac{(\omega+i\partial\bar{\partial}\varphi_0)^n}{\omega^n}\right)-\frac{X}{2}\cdot\varphi_{0}+t_0\varphi_{0}-F=0.
\end{equation*}
By \eqref{sec-prop-bds-Ck-weight} at $t=t_0$, we know that $\varphi_{0}\in\mathcal{D}^{4,\,2\alpha}_{X,\,-2t_0}(M)$ (cf.~the proof of Lemma \ref{lemma-data-F-target-fct-spa}).
Then if $\alpha\in\left(0,\,\frac{1}{2}\right)$, Theorem \ref{Imp-Def-Kah-Ste} ensures that 
for each $\beta\in(-2,-2t_0)$, there exists $\delta>0$ with $[t_0,t_0+\delta)\subset(0,\,1)$
such that for all $t\in [t_0,t_0+\delta)$, there exists a function $\varphi_{t}\in\mathcal{M}^{4,\,2\alpha}_{X,\,\beta}(M)$ such that
\begin{equation*}
\log\left(\frac{(\omega+i\partial\bar{\partial}\varphi_t)^n}{\omega^n}\right)-\frac{X}{2}\cdot\varphi_{t}+t\varphi_{t}-F=0.
\end{equation*}
By the proof of Lemma \ref{energygeq0}, the function
$t\mapsto t\,\mathcal{E}_{\omega,\,X}(\varphi_t)$ is non-decreasing on
$[t_0,\,t_0+\delta)$, hence is non-negative. Since
$\varphi_t\in\mathcal{M}^{2}_{X}(M)$ by Lemma \ref{lemma-link-psi-kah-met}(ii),
the estimates of the previous sections therefore hold true for $\varphi_t$, and
so the proof of Corollary \ref{coro-reg-inf-varphi} gives us that
$\varphi_t\in\mathcal{M}^{\infty}_X(M)$, a fact that implies in particular that
the K\"ahler form $\omega+i\partial\bar{\partial}\varphi_t$ satisfies \eqref{hyp-basic-ass} thanks to Lemma \ref{lemma-link-psi-kah-met}. 
Openness now follows.
\item The set $S$ is non-empty.

This follows from \cite[Theorem B]{babu} once we establish the lower bound in \cite[Proposition 6.20]{babu}
without the need for toricity. This we do in Proposition \ref{miami} below by
following the Alexandrov-Bakelman-Pucci maximum principle as applied in \cite[Section 3]{gaborr}. Notation is explained in \cite[Section 6.3]{babu}.

Recall from \cite{babu} that the equation we wish to solve there is:
\begin{equation}\label{starstar-s}
\log\left(\frac{(\omega_{s}+i\partial\bar{\partial}\vartheta_{s})^{n}}{\omega_{s}^{n}}\right)-\frac{X}{2}\cdot\vartheta_{s}=G_{s},
\quad\vartheta_{s}\in C^{\infty}_{X}(M)\quad\textrm{$JX$-invariant},\quad\omega_{s}+i\partial\bar{\partial}\vartheta_{s}>0,\, s\in[0,\,1],
\tag{$\star\star_{s}$}
\end{equation}
for smooth uniformly bounded data $G_s$, where $(\omega_{s})_{s\in[0,\,1]}$ is a one-parameter family of background K\"ahler forms 
uniformly equivalent to $\omega$ in $s$ and the solution $\vartheta_{s}$ lies in the function spaces $C^{\infty}_{X}(M)$ defined in \cite[Section 5.2]{babu}.
We set $\sigma_s:=\omega_s+i\p\bp\vartheta_s>0, s\in[0,\,1]$. Then by virtue of \eqref{starstar-s}, we see that
$$\sigma_s^n=e^{G_s+\frac12X\cdot\vartheta_s}\omega_s^n.$$  
By definition of the function spaces $C^{\infty}_{X}(M)$, each $\vartheta_s$ is smooth and bounded, with a bound that may a priori depend on $s$.
The solution $\psi_{s}$ to the original continuity path $(\star_{s})$ in \cite{babu} is related to $\vartheta_{s}$ via 
$\psi_s=\vartheta_s+\Phi_s$, and satisfies 
$$\int_M\psi_s\,e^{-f}\omega^n=0,$$
where $\Phi_s$ is proportional to $\log(r)$ and
$f=\frac{r^2}{2}-n$, both outside a compact set. Here, $r$ is the radial function of the cone metric $g_{0}$ with K\"ahler form $\omega_{0}$,
and $\omega_s-\omega_0=O(r^{-2})$ with $g_{0}$-derivatives, uniformly in $s$.

In what follows, we will make use of the following estimates from
\cite[Lemma 6.7 \& Proposition 6.10]{babu}: there exist a compact
subset $K\subset M$ and positive constants $C_{0},\,C_p>0$ independent
of $s$, such that
\begin{equation}\label{inf-inputs}
\inf_M\vartheta_s\geq\min_K\vartheta_s-C_{0}\qquad\textrm{and}\qquad
\sup_{s\in[0,\,1]}\int_M|\vartheta_s|^p\,e^{-f}\omega^n\leq C_p,
\qquad p\in(1,\,2).
\end{equation}
Since $\int_Me^{-f}\omega^n<\infty$, H\"older's inequality gives us that
\begin{equation}\label{inf-l1}
\int_M|\vartheta_s|\,e^{-f}\omega^n
\leq C
\end{equation}
for some constant $C>0$.

\begin{prop}[{cf.~\cite[Proposition 6.20]{babu}}]\label{miami}
Let $(\vartheta_s)_{0\,\leq\, s\,\leq\, 1}$ be a path of solutions in $C^{\infty}_{X}(M)$ to \eqref{starstar-s}. Then there exists a uniform constant $C>0$ such that
\begin{equation*}
\inf_{0\,\leq\, s\,\leq\, 1}\inf_{M}\vartheta_s\geq-C.
\end{equation*}
\end{prop}

\begin{proof}
Let $\rho:=f+B$, where $B>0$ is chosen sufficiently large so that $\rho\geq1$. 
Then since $i\partial\bar{\partial}\rho=\omega_{0}$ outside a compact subset of $M$, there exists a positive constant $C>0$
such that $i\partial\bar{\partial}\rho\leq C\omega_s$ on $M$. Let $A:=2(C_0+1)$
and for $R>0$, define $\eta_{R}:M\to\mathbb{R}$ by 
$$\eta_R:=\frac{AR}{R+\rho}.$$ Computing then gives us that 
\begin{equation*}
\begin{split}
i\partial\bar{\partial}\eta_R
&=-\frac{AR}{(R+\rho)^2}i\p\bar{\partial}\rho
  +\frac{2AR}{(R+\rho)^3}i\p\rho\wedge\bar{\partial}\rho\geq-\frac{AC}{R}\omega_s,
\end{split}
\end{equation*}
so that after choosing $R$ sufficiently large independently of $s$, we can guarantee that $K\subseteq\{\rho\leq R\}$,
\begin{equation}\label{inf-background-positive}
\omega_s+i\p\bp\eta_R\geq\frac12\omega_s
\quad\textrm{on $M$, and}
\qquad
\eta_R\geq A-\frac{1}{2}\quad\textrm{on $K$}.
\end{equation}
Here we have used the fact that $\rho$ is bounded on $K$.

We begin with the following claim that localises the infimum of the difference $\vartheta_{s}-\eta_{R}$. 
\begin{claim}\label{inf-claim-minimum}
Let $v_{s}:=\vartheta_{s}-\eta_{R}$. Then there exists a fixed compact set $K'\subseteq M$ such that 
for all $s\in[0,\,1]$, $\inf_{M}v_{s}=\min_{K'}v_{s}$.
\end{claim}

\begin{proof}[Proof of Claim \ref{inf-claim-minimum}]
Set $a_s:=\min_K\vartheta_s$. Then by
\eqref{inf-background-positive}, we have that
\begin{equation*}
\min_{K}v_s\leq\min_{K}\vartheta_{s}-\min_{K}\eta_{R}\leq a_s-A+\frac{1}{2}.
\end{equation*}
On the other hand, since $\eta_R\leq\frac{A}{2}$ on $\{\rho\geq R\}$, 
the first estimate in \eqref{inf-inputs} implies that on this set,
\begin{equation*}
v_s\geq a_s-C_0-\frac A2=a_s-A+1.
\end{equation*}
Since $K':=\{\rho\leq R\}$ contains $K$, this means that $v_{s}$ attains a global minimum in $K'$, a set that is compact because $\rho$ is proper.
\end{proof}

For each $s\in[0,\,1]$, choose a minimum point $q_s\in K'$ of $v_s$ and write
$m_s:=v_s(q_s)$. Cover $K'$ with a finite number of holomorphic coordinate balls $2B_{i}$, so that the balls $B_{i}$ of half the
radius still cover $K'$. After translating and rescaling the coordinates,
we may assume that each $q_{s}$ is centred at the origin of a unit coordinate ball $B_{1}\subset\mathbb{C}^{n}$.
By \eqref{inf-background-positive} and the uniform
positive lower bound for $\omega_s$ in each holomorphic coordinate chart, 
we may choose 
$\epsilon>0$ sufficiently small and independent of $s$ so that
\begin{equation}\label{inf-beta}
\beta_s:=\omega_s+i\p\bp\eta_R-\epsilon i\p\bp|z|^2\geq0
\qquad\textrm{on $B_{1}$.}
\end{equation}
We next need:

\begin{claim}\label{inf-claim-volume}
There exists $c>0$ such that for all $s\in[0,\,1]$, there exists 
a measurable set $P_s\subset B_{1}$ with $|P_s|\geq c$ such that
\begin{equation*}
\vartheta_s\leq m_s+\frac\epsilon2+A\qquad\textrm{on $P_s$}.
\end{equation*}
Here, $|\cdot|$ denotes the Euclidean volume.
\end{claim}

\begin{proof}[Proof of Claim \ref{inf-claim-volume}]
Let $w_s:=v_s+\epsilon|z|^2$. Then $w_s(0)=m_s$ and
$w_s\geq m_s+\epsilon$ on $\partial B_1$ because $m_{s}$ is the global minimum of $v_{s}$ by Claim \ref{inf-claim-minimum}. Consider the set
\begin{equation*}
\begin{split}
P_s:=\left\{z\in B_1\,:\,|Dw_s(z)|\leq\frac{\epsilon}{2}\quad\textrm{and}\quad w_s(y)\geq w_s(z)+Dw_s(z)\cdot(y-z)\quad\textrm{for all $y\in B_1$}\right\},
\end{split}
\end{equation*}
where $D$ denotes differentiation with respect to the underlying real
coordinates in $B_{1}$. This comprises those points $z\in B_{1}$
where the graph of $w_s$ over $B_{1}$ lies on or above its tangent plane at $(z,w_s(z))$, intersected with those 
points where the modulus of the slope of the tangent plane is at most $\frac{\epsilon}{2}$.
By definition of $P_s$, we have that
\begin{equation}\label{inf-contact}
D^2w_s(z)\geq0
\qquad\textrm{and}\qquad
w_s(z)\leq m_s+\frac\epsilon2
\qquad\textrm{for all $z\in P_s$}.
\end{equation}
Indeed, the first assertion follows from the
fact that for all $z\in P_{s}$, the function
$F(y):=w_s(y)-w_s(z)-Dw_s(z)\cdot(y-z)$ is non-negative and attains its minimum at $y=z$. The second follows by setting $y=0$ in the second inequality of $P_{s}$
and applying the bounds $|Dw_s|\leq\frac{\epsilon}{2}$ and $|z|<1$ through an application of the Cauchy-Schwarz inequality.
Since $$w_{s}(0)+\epsilon=m_{s}+\epsilon\leq v_{s}(z)+\epsilon=w_{s}(z)\quad\textrm{for $|z|=1$},$$ 
we see that $w_{s}(0)+\epsilon\leq\inf_{\partial B_{1}} w_{s}$. We may therefore apply
\cite[Proposition 10]{gaborr} to deduce that
\begin{equation}\label{inf-area}
c_n\epsilon^{2n}\leq\int_{P_s}\operatorname{det}_\mathbb{R}\left(D^2w_s\right)(z)\,dz,
\end{equation}
where $c_n>0$ is a constant depending only on $n$.

It remains to bound the determinant on the right-hand side of
\eqref{inf-area}. To this end, observe that 
\begin{equation*}
D\vartheta_s=Dw_s+D\eta_R-2\epsilon z,
\end{equation*}
so that $|D\vartheta_s|$ is uniformly bounded on $P_{s}$. Since the
coordinate coefficients of $X$ are bounded on the fixed compact set
containing our coordinate balls, this gives us that
$|X\cdot\vartheta_s|\leq C$ on $P_s$ for some positive
constant $C>0$ uniform in $s$. Write $\omega_{s}$ and $\sigma_{s}$ in local coordinates, so that
\begin{equation*}
\omega_s=i\omega_{s,j\bar k}\,dz^j\wedge d\bar z^k,
\qquad
\sigma_s=i\sigma_{s,j\bar k}\,dz^j\wedge d\bar z^k.
\end{equation*}
Then \eqref{starstar-s} becomes
\begin{equation*}
\operatorname{det}_{\C}\left(\sigma_{s,j\bar{k}}\right)
=e^{G_s+\frac12X\cdot\vartheta_s}\operatorname{det}_{\C}\left(\omega_{s,j\bar{k}}\right),
\end{equation*}
the right-hand side of which, thanks to the boundedness of $G_{s}$, is bounded from above on $P_{s}$.
Moreover, 
\begin{equation*}
0\leq i\p\bp w_s=\sigma_s-\beta_s\leq\sigma_s
\qquad\textrm{on $P_s$}.
\end{equation*}
because $\beta_{s}\geq0$ by
\eqref{inf-beta} and $D^2w_s(z)\geq0$ on $P_{s}$ by \eqref{inf-contact}.
Consequently, we find that
\begin{equation}\label{inf-real-det}
\operatorname{det}_{\R}\left(D^2w_s\right)
\leq4^n\left(\operatorname{det}_{\C}\left(w_{s,j\bar k}\right)\right)^2
\leq4^n\left(\operatorname{det}_{\C}\left(\sigma_{s,j\bar{k}}\right)\right)^2
\leq C\qquad\textrm{on $P_s$}.
\end{equation}
Indeed, the first inequality follows as in \cite{blocks} because $D^2w_s\geq0$, the second inequality follows from the monotonicity of the determinant, whereas the last inequality 
follows from the previously attained upper bound on $\operatorname{det}_{\C}\left(\sigma_{s,j\bar{k}}\right)$.
Combining \eqref{inf-area} and \eqref{inf-real-det}, we now have a uniform strictly positive lower bound 
$|P_s|\geq c$. Finally, since
$0<\eta_R\leq A$, the upper bound on $w_{s}$ given in 
\eqref{inf-contact} gives us that
\begin{equation*}
\vartheta_s=w_s-\epsilon|z|^2+\eta_R
\leq m_s+\frac\epsilon2+A\qquad\textrm{on $P_s$},
\end{equation*}
as required.
\end{proof}

From Claim \ref{inf-claim-volume}, we see that 
$$|\vartheta_{s}(z)|\geq\max\left\{0,\,-m_s-\frac{\epsilon}{2}-A\right\}\quad\textrm{for all $z\in P_{s}$}.$$
Thus, from Claim \ref{inf-claim-volume} again, we have the lower bound 
$$c\cdot\max\left\{0,\,-m_s-\frac{\epsilon}{2}-A\right\}\leq|P_{s}|\cdot\max\left\{0,\,-m_s-\frac{\epsilon}{2}-A\right\}\leq\int_{P_s}|\vartheta_{s}(z)|\,dz.$$
On the other hand, we have a uniform upper bound on the right hand side from 
\eqref{inf-l1}. It follows that $m_s\geq-C$ for a uniform positive constant $C>0$ independent of $s$. Since
$\eta_R>0$ and $m_{s}$ is a global minimum of $v_{s}$, we arrive at the bound
\begin{equation*}
\vartheta_s=v_s+\eta_R\geq m_s\geq-C
\qquad\textrm{on $M$},
\end{equation*}
as claimed.
\end{proof} 

In fact, by \cite[Theorem C]{babu} and Lemma \ref{energygeq0}, we know that $[0,\,\varepsilon)\subset S$ for some $\varepsilon>0$.
To complete the proof of the theorem, it therefore suffices to show that for all $\delta>0$,
$S$ is closed in $[\delta,\,1)$.

\item The set $S$ is relatively closed in $[0,1)$. 

Indeed, let $(t_k)_k$ be a sequence of $S$ converging to $t_{\infty}\in (0,1)$ and let $\varphi_k:=\varphi_{t_k}$. The combination of Proposition \ref{ireland}, Proposition \ref{rough-unif-low-bd} and Corollary \ref{coro-f-t-f} lets us invoke the locally uniform smooth a priori bounds on $\varphi_k$ thanks to Proposition \ref{prop-bds-Ck}. This lets us extract a subsequence that converges smoothly locally to a smooth function $\varphi_{\infty}$ on $M$ which necessarily satisfies \eqref{ast-t}. Since $\omega+i\partial\bar{\partial}\varphi_{\infty}$ induces a non-negative $(1,1)$-form, the equation \eqref{ast-t} guarantees that $\varphi_{\infty}$ is a K\"ahler potential. 
If $t_{\infty}\in (0,1)$, Corollary \ref{coro-reg-inf-varphi} gives us that $\varphi_{\infty}\in\mathcal{M}^{\infty}_X(M)$. 
Moreover, the concavity of $\mathcal{E}_{\omega,\,X}$
(Proposition \ref{vladimirr}) gives us that
$$\mathcal{E}_{\omega,\,X}(\varphi_k)\leq\mathcal{E}_{\omega,\,X}(\varphi_\infty)
+\fint_M(\varphi_k-\varphi_\infty)\,d\mu_{\varphi_\infty},$$
where the last term tends to zero by the dominated convergence theorem thanks to
Propositions \ref{ireland} and \ref{uk}. Thus,
$\mathcal{E}_{\omega,\,X}(\varphi_\infty)\geq0$. This shows the desired result.

\item Let $(t_k)_k$ be a sequence of $S$ converging to $t_{\infty}=1$ and let $\varphi_k:=\varphi_{t_k}$. Then the preceding reasoning shows that a subsequence of the K\"ahler potentials $(\varphi_k)_{k\geq 0}$ converges smoothly locally to a smooth function $\varphi_{\infty}$ on $M$ which necessarily satisfies \eqref{ast-t} at $t=1$, i.e. $(M,\omega+i\partial\bar{\partial}\varphi_{\infty},X)$ is a shrinking gradient K\"ahler-Ricci soliton with soliton vector field $X$. 
Now, the K\"ahler form $\omega+i\partial\bar{\partial}\varphi_{\infty}$ induces a \textbf{complete} K\"ahler metric $g_{1}$ on $M$. Indeed, by Corollary \ref{coro-f-t-f}, a sub-level set of the potential function $f_1$ is contained in a sufficiently large sub-level set of the proper map $f$, a fact that implies that $f_1$ is proper. Since $C^{-1}\sqrt{f_1+C}$ for some uniform $C$ is $1$-Lipschitz by Proposition \ref{prop-upp-grad}, it follows that $g_1$ is a complete Riemannian metric.

Thanks to \cite[Theorem A]{conlon321}, we see that the soliton $(M,\omega+i\partial\bar{\partial}\varphi_{\infty},X)$ has quadratic curvature decay, hence is asymptotically conical.
\end{enumerate}

\section{Theorem \ref{mainthm2}: An example}\label{examplees}

\subsection{The set-up}
Consider the affine cone
$$
C_0=\{(z_1,\,z_2,\,z_3,\,w)\in\mathbb{C}^4:
z_1^2+z_2^2+z_3^2+w^3=0\}
$$
and let $\pi:M\to C_0$ denote the blowup of its singular point.
We denote by $E$ the exceptional set of this resolution. This is singular and is biholomorphic to the weighted projective surface $\mathbb{P}(1,\,1,\,2)$.
The blowup $M$ of $C_{0}$ is clearly smooth and quasiprojective.
Because $C_{0}$ has trivial canonical bundle, adjunction tells us that $K_M=\mathcal{O}_M(E)$, so that 
$-K_M=\mathcal{O}_M(-E)$ is moreover $\pi$-ample. Then since $E$ has real codimension two in $M$, there is a surjection 
$\pi_1(M\setminus E)\to\pi_1(M)$. The link of $C_{0}$ being simply connected \cite[Theorem 5.2]{milnor2}
implies that $M\setminus E$ is simply connected and the previous surjection implies the simple connectedness of $M$ also \cite[Fact 1.2]{nori}. 

\subsection{The automorphism group and the maximal torus}

Write $z:=(z_1,\,z_2,\,z_3)$ in what follows. The $\mathbb{C}^{*}$-action defined by
$$
(z,\,w)\longmapsto(\tau^3z,\,\tau^2w),\qquad \tau\in\mathbb{C}^*,
$$
preserves $C_0$ and fixes its singular point, hence lifts to a $\mathbb{C}^{*}$-action on $M$.
Let
$X_0$ denote the Euler vector field on $C_{0}$ generated by this $\mathbb{C}^{*}$-action, explicitly defined by
$$
\exp(tX_0)(z,\,w)=(e^{3t}z,\,e^{2t}w).
$$
This lifts to a holomorphic vector field on $M$ that we still denote by $X_{0}$.

We first identify the group $\operatorname{Aut}_{X_0}(M)$ of 
automorphisms of $M$ commuting with $X_0$.

\begin{claim}
$\operatorname{Aut}_{X_0}(M)\cong SO(3,\mathbb{C})\times\mathbb{C}^{*}$.
\end{claim}

\begin{proof}
Every automorphism of $M$ preserves $E$ \cite[Lemma 2.6]{cds}, hence descends to an automorphism of 
$C_0$ fixing the apex, and vice versa; every automorphism of $C_0$ that fixes the apex lifts to an automorphism of $M$.
It therefore suffices to work directly on $C_{0}$. 

Since the coordinate weights are $(3,3,3,2)$ respectively, every automorphism of $C_{0}$ commuting with the $\mathbb{C}^{*}$-action generated by $X_{0}$ has the form
$$(z,w)\longmapsto(Bz,\,cw).$$ Indeed, one takes the Taylor expansion of the automorphism in holomorphic coordinates at the origin and notes that no non-linear monomial has weight $2$ or $3$. 
Preserving the defining equation of the cone then implies that
$B^TB=c^3I.$ Choose \(\tau\) with \(\tau^2=c\), and set \(A=\tau^{-3}B\). Then \(A^TA=I\) and there is a unique choice of sign for $\tau$ such that $\det(A)=1$.
Consequently, every such automorphism has the form
$$(z,w)\longmapsto(\tau^3Az,\tau^2w),
\qquad A\in SO(3,\mathbb C),\quad \tau\in\mathbb C^*.$$
Conversely, every such pair defines an automorphism commuting with the action, and composition corresponds to $(A,\tau)(A',\tau')=(AA',\tau\tau')$,
i.e.,
$$\operatorname{Aut}_{X_0}(M)\cong SO(3,\mathbb C)\times\mathbb C^*,$$
as claimed.
\end{proof}

For the remainder of this section, we introduce the following change of coordinates:
\begin{equation}\label{yoyo}
u:=z_1+iz_2,\qquad v:=z_1-iz_2.
\end{equation}
The cone then takes the form $C_0=\{uv+z_3^2+w^3=0\}$. Consider the torus
$T=S^1\times S^1$ acting holomorphically on $C_{0}$ by
$$
(\sigma,\,\tau)\cdot(u,\,v,\,z_3,\,w)
=\bigl(\sigma\tau^3u,\,\sigma^{-1}\tau^3v,\,
\tau^3z_3,\,\tau^2w\bigr).
$$
Define the real holomorphic vector field $H$ on $C_{0}$ by
$$\exp(tH)(u,\,v,\,z_3,\,w)=(e^tu,\,e^{-t}v,\,z_3,\,w)\qquad\textrm{for all $t\in\mathbb{R}$}.$$
Then the Lie algebra $\mathfrak{t}$ of $T$ is given by
$\mathfrak{t}=\operatorname{span}_{\mathbb{R}}\{JX_0,JH\}.$
Moreover, $T$ is maximal in the full automorphism group of $M$.
Indeed, any torus containing $T$ commutes with $JX_0$, hence with $X_0$, and so lies in $\operatorname{Aut}_{X_0}(M)$. 
Since the maximal compact tori in $\operatorname{Aut}_{X_0}(M)$ (being contained, up to conjugacy, in $SO(3,\mathbb R)\times S^1$)
have real dimension two, the maximality of $T$ follows.

\subsection{The soliton vector field}

We first identify the domain of the weighted volume functional $\Lambda$.
Since any element 
$\zeta_{a,b}:=aJX_0+bJH$ of $\mathfrak{t}$ has 
weights $(3a+b, 3a-b, 3a, 2a)$ in the ambient coordinates, after identifying $\mathfrak{t}$ with $\mathbb{R}^2$ using the basis
$\{JX_0,JH\}$, we see from the characterisation \cite[Theorem A.10]{cds} of $\Lambda$ that
$$
\Lambda=\{(a,\,b)\in\mathbb{R}^2:a>0,\ |b|<3a\}.
$$
The action of $T$ on $M$ has three fixed points in the exceptional set $E$ of the resolution, 
namely at $[1:0:0:0],\,[0:1:0:0],$ and  $[0:0:0:1]$ in the homogeneous coordinates $[U:V:Z_{3}:W]$
on the exceptional set $E$ of the blowup induced by $(u,\,v,\,z_{3},\,w)$, and by the Duistermaat-Heckman formula \cite[Appendix A.1]{cds}, the weighted volume functional only depends on the weights of the action of $T$ at these fixed points which at $(a,\,b)\in\Lambda$, are $(3a+b,\,-b,\,-a-b)$, $(3a-b,\ b,\ b-a)$ and $(a+b,\,a-b,\,a)$ respectively. 
Working with the background K\"ahler metric $\omega$ given by Proposition \ref{mainprop}(iii), 
the Duistermaat-Heckman formula gives us that
$$F:\Lambda\to\mathbb{R}_{+},\qquad F(a,b)=\frac{e^{3a}}{a(a^2-b^2)}
+\frac{e^{2a-b}}{b(a+b)(3a+b)}-\frac{e^{2a+b}}{b(a-b)(3a-b)}.$$
This functional is proper and bounded from below on $\Lambda$ by Proposition \ref{fat-proper} and is strictly convex, and so it achieves a unique minimum. 
As $F$ exhibits the symmetry $F(a,\,b)=F(a,\,-b)$, this minimum occurs when $b=0$, i.e., the candidate soliton vector field $X$ is a positive multiple of the 
vector field $X_{0}$. Write $X=\lambda X_{0}$ for $\lambda>0$. Then $\lambda$, as a minimiser of $F$, is the unique positive solution of the equation
\begin{equation*}
27(\lambda-1)e^\lambda=12\lambda^2+4\lambda-24
\end{equation*}
which gives us $$\lambda\approx0.751898150068678.$$
In particular,
\begin{equation*}
\frac{3}{4}<\lambda<1.
\end{equation*}
Thus, for this example we find that
$$G:=\operatorname{Aut}_{X}(M)=SO(3,\mathbb{C})\times\mathbb{C}^*.$$
Its maximal compact subgroup is given by $K:=SO(3,\,\mathbb{R})\times S^1$ acting in coordinates $(z,\,w)=(z_{1},\,z_{2},\,z_{3},\,w)\in\mathbb{C}^{4}$ as above
by
$$
(A,\,e^{i\theta})\cdot(z,\,w)
=(e^{3i\theta}Az,\,e^{2i\theta}w),
$$
and the torus $T$ is simply $SO(2,\,\mathbb{R})\times S^1\subset K$.
By the polar decomposition \cite[p.18]{meinrenken},
$$SO(3,\C)=SO(3,\R)\exp\left(i\mathfrak{so}(3,\R)\right).$$
Together with the decomposition $\C^*=S^1\exp(\R)$, this gives
$G=K\exp(J\mathfrak{k})$, where
$\mathfrak{k}=\operatorname{Lie}(K)$.

\subsection{Properness of the Ding functional}
Since $K$ is a compact Lie group whose Lie algebra $\mathfrak{k}$ contains $JX$, by averaging over 
the action of $K$, we can assume that the cone metric $g_{0}$ and background metric $\omega$ are invariant under the action of $K$ with $X$ preserved in the process.
It then follows that $f$ is $K$-invariant and the data $F$, determined by the fact that
$$i\partial\bar{\partial}F=\rho_\omega+\frac12\mathcal{L}_X\omega-\omega,$$
 is also $K$-invariant. Indeed, $K$ preserves the right-hand side of this equation and so for any $k\in K$, $k^*F-F$ is pluriharmonic and tends to zero at infinity
by the asymptotics of $F$. The maximum principle thus forces
$k^*F=F$. Since the initial data is $K$-invariant, uniqueness of the initial solution $\varphi_{0}$ at $t=0$ implies that it too is $K$-invariant. 
If a solution $\varphi_{t}$ of \eqref{ast-t} for any $t\in(0,\,1)$ is $K$-invariant, then
the neighbourhood of $\varphi_{t}$ given by Theorem \ref{Imp-Def-Kah-Ste} on which the implicit function theorem gives uniqueness 
may also be chosen to be $K$-invariant because the action of $K$, acting isometrically on $\omega$ and preserving $f$, preserves the norm 
of the function space $\mathcal{M}^{4,\,2\alpha}_{X,\,-1-t}(M)$ (any $\beta\in (-2,-2t)$ instead of the weight $-1-t$ would do here) containing $\varphi_{t}$. Therefore, $\varphi_{s}$ for $s\geq t$ close to $t$ must also be $K$-invariant by the uniqueness part of Theorem \ref{Imp-Def-Kah-Ste}.

Recall the definition of $\mathcal{H}_{G}(M)$ from \eqref{domain}
and $\mathcal{C}_{\kappa}$ from \eqref{domaine}. We introduce the following set of potentials.
For $\kappa>0$, set
$$
\mathcal S_\kappa:=
\{\varphi\in\mathcal C_\kappa\cap C^\infty(M):
k^*\varphi=\varphi \text{ for all } k\in K\}.$$
Clearly, from what we have said above and openness at $t=0$, there exists $\kappa>0$ and $t_{0}\in(0,\,1)$ such that $\mathcal{S}_{\kappa}$ contains the Aubin continuity path of solutions $\varphi_{t}$ of \eqref{ast-t} for $t\in[t_{0},\,1)$. Then we have:
\begin{prop}[Properness of the Ding functional on $\mathcal{S}_\kappa$ modulo $\mathbb{C}^{*}$]\label{yoyoma}
There exist positive constants $a_\kappa,\,C_{\kappa}>0$ such that for all $\varphi\in\mathcal{S}_{\kappa}$,
$$\mathcal D_{\omega,\,X}(\varphi)\geq
 a_\kappa\inf_{\gamma\in\Gamma}(I_{\omega,\,X}-J_{\omega,\,X})(\gamma\cdot\varphi)-C_\kappa,
$$
where $\Gamma:=\{\operatorname{Id}\}\times\mathbb C^*\subset G$ is the central subgroup acting by $\gamma_\tau\cdot(z,\,w)=(\tau^3z,\tau^2w)$ for
$\gamma_\tau=(\mathrm{Id},\tau)\in\Gamma$.
\end{prop}

\begin{proof}
Fix $\varphi\in\mathcal{S}_\kappa$. It suffices to find a representative
$\widehat\varphi=\gamma_0\cdot\varphi+b$, with $\gamma_0\in\Gamma$ and
$b\in\mathbb{R}$, and a number $\mathcal L\geq0$, such that
\begin{equation}\label{utdallas}
\mathcal{D}_{\omega,\,X}(\varphi)=\mathcal{D}_{\omega,\,X}(\widehat\varphi)\geq\frac{\mathcal L}{2}-C
\qquad\text{and}\qquad
(I_{\omega,\,X}-J_{\omega,\,X})(\widehat\varphi)\leq 
C_\kappa(1+\mathcal L).
\end{equation}
Indeed, since adding a constant to the potential leaves $I_{\omega,\,X}-J_{\omega,\,X}$ unchanged,
we find from the second bound of \eqref{utdallas} that
$$
\inf_{\gamma\in\Gamma}(I_{\omega,\,X}-J_{\omega,\,X})(\gamma\cdot\varphi)
\leq (I_{\omega,\,X}-J_{\omega,\,X})(\gamma_0\cdot\varphi)
=(I_{\omega,\,X}-J_{\omega,\,X})(\widehat\varphi)
\leq C_\kappa(1+\mathcal L).
$$
Rearranging this inequality and using the first bound of \eqref{utdallas},
we arrive at
$$ \mathcal D_{\omega,X}(\varphi)
 \geq \frac{\mathcal L}{2}-C
 \geq \frac{1}{2C_\kappa}
       \inf_{\gamma\in\Gamma}(I_{\omega,\,X}-J_{\omega,\,X})(\gamma\cdot\varphi)
       -\frac{1}{2}-C.$$
It therefore remains to construct $\widehat\varphi$ and $\mathcal L$ satisfying \eqref{utdallas}. For this we pass to orbit coordinates.

To this end, let $\Omega_{0}$ denote the holomorphic volume form on
$C_{0}$ and pull it back to $M\setminus E$ via $\pi$. Let 
$V_{\Omega_{0}}=i^9\Omega_{0}\wedge\bar{\Omega}_{0}$ denote the corresponding volume form. Although $\Omega_{0}$ is not invariant under $K$, $V_{\Omega_{0}}$ is.
Set
\begin{equation}\label{defnn}
\Phi_0=-\log\left(\frac{\nu}{V_{\Omega_{0}}}\right),
\qquad
\Phi=\Phi_0+\varphi,
\qquad
N(z,w):=|z|^2+|w|^2.
\end{equation}
Then $i\partial\bar\partial\Phi=\omega_\varphi$ on $M\setminus E$. Moreover,
$\Phi-\log N$ extends smoothly across $E$.
Indeed, let $[Z_{1}:Z_{2}:Z_{3}:W]$ be homogeneous coordinates on the $\mathbb{P}^{3}$-factor of the blowup
induced by $(z_{1},\,z_{2},\,z_{3},\,w)$.
Then on the set $\{W\neq0\}$, we have coordinates
$\zeta_k=\frac{Z_k}{W},\,k=1,\,2,\,3,$ in the corresponding affine chart of $\mathbb{P}^{3}$, and a point $(\zeta_{1},\,\zeta_{2},\,\zeta_{3},\,w)\in M$ is determined by 
$([\zeta_{1}:\zeta_{2}:\zeta_{3}:1],\,w\cdot(\zeta_{1},\,\zeta_{2},\,\zeta_{3},\,1))\in\mathbb{P}^{3}\times\mathbb{C}^{4}\supseteq M$ for $w\in \mathbb{C}$.
The defining equation of $C_{0}$ gives us that $w^{2}(\zeta_{1}^{2}+\zeta_{2}^{2}+\zeta_{3}^{2}+w)=0$ for $w\neq0$, which forces
$\zeta_{1}^{2}+\zeta_{2}^{2}+\zeta_{3}^{2}=-w$. Thus, on this chart, one can write when $w\neq0$,
$$w=-\sum_{j=1}^3\zeta_j^2,
\qquad
\Omega_{0}=w\,d\zeta_1\wedge d\zeta_2\wedge d\zeta_3,
\qquad
N=|w|^2(1+|\zeta|^2),$$
where $\zeta:=(\zeta_{1},\,\zeta_{2},\,\zeta_{3})$, and so 
\begin{equation*}
\begin{split}
\Phi-\log N
&=\varphi-\log\left(\frac{\nu}{|w|^2V_\zeta}\right)
-\log\left(|w|^2(1+|\zeta|^2)\right)\\
&=\varphi-\log\left(\frac{\nu}{V_\zeta}\right)
-\log(1+|\zeta|^2),
\end{split}
\end{equation*}
with
$$V_\zeta
:=i^9(d\zeta_1\wedge d\zeta_2\wedge d\zeta_3)
\wedge
(d\bar{\zeta}_1\wedge d\bar{\zeta}_2\wedge d\bar{\zeta}_3).$$
Since $\frac{\nu}{V_{\zeta}}$ is smooth and strictly positive in this chart, the right-hand side extends smoothly across $w=0$ in this chart, i.e., across $E$.
A similar computation holds in each of the other charts of $M$.

The orbit of the point $(z,\,w)\in C_{0}$ with $w\neq0$ under the $K$-action 
has a representative of the form
\begin{equation}\label{crap}
w=e^{\frac{y}{2}},
\qquad
z=e^{\frac{3y}{4}}
\begin{pmatrix}
\sinh\left(\frac{s}{2}\right)\\
i\cosh\left(\frac{s}{2}\right)\\
0
\end{pmatrix},
\qquad s\geq0.
\end{equation}
Indeed, using the $S^{1}$-action, we can always rotate the $w$-coordinate 
to be strictly positive. This means we can write $w=e^{\frac{y}{2}}$
for some $y\in\mathbb{R}$. Next, write $z=U+iV$ for $U,\,V\in\mathbb{R}^{3}$.
The defining equation of $C_{0}$ then implies that
$U\perp V$ and $|V|^2=|U|^2+e^{\frac{3y}{2}}>0$.
Since $U\perp V$, after applying an element of $SO(3,\mathbb{R})$
we may assume that $U=|U|e_1$ and $V=|V|e_2$, where $e_1$ and $e_2$ denote
the first two standard basis vectors of $\mathbb{R}^3$. When $U=0$, only
the second condition needs to be imposed. Writing
$|U|=e^{\frac{3y}{4}}\sinh\left(\frac{s}{2}\right)$ for some $s\geq0$, we deduce from
$|V|^2-|U|^2=e^{\frac{3y}{2}}$ that
$|V|=e^{\frac{3y}{4}}\cosh\left(\frac{s}{2}\right)$. This gives the required representative.

Set $x=s+\frac{3y}{2}$. Then the orbits of the $K$-action where $w\neq0$ are parametrised by the closed chamber
$$\overline{\mathcal C}=\left\{(x,\,y)\in\mathbb R^2:x\ge\frac32y\right\},$$
the interior $\mathcal{C}$ of which corresponds to $s>0$.
In these coordinates, we can write
\begin{equation}\label{nevergiveup}
\begin{split}
N=\frac{1}{2}\left(e^x+e^{3y-x}\right)+e^y,\qquad X=2\lambda\left(3\partial_x+2\partial_y\right).\\
\end{split}
\end{equation}
Notice that on $\overline{\mathcal C}$,
\begin{equation}\label{funt}
\frac{1}{2}e^{\max(x,\,y)}\leq N\leq e^x+e^y.
\end{equation}
Next, recall that 
$V_{\Omega_0}$ is $K$-invariant. We can therefore express it as
\begin{equation*}
V_{\Omega_0}=j(x,y)\,dx\,dy\,d\mu_K,
\end{equation*}
where $d\mu_{K}$ is the normalised Haar measure on $K$.
To determine $j(x,\,y)$, it suffices to write  
$V_{\Omega_0}$ in a neighbourhood of the representative
\eqref{crap}, which, in terms of $(x,\,y)$, is given by
\begin{equation}\label{song}
(z,w)=\left(e^{\frac{3y}{4}}\begin{pmatrix}\sinh\left(\frac{x}{2}-\frac{3y}{4}\right)\\ i\cosh\left(\frac{x}{2}-\frac{3y}{4}\right)\\ 0\end{pmatrix},e^{\frac{y}{2}}\right),\qquad x>\frac{3y}{2}.
\end{equation}
Let $A_i\in\mathfrak{so}(3)$ denote the infinitesimal generator
of rotation about the $i$-th coordinate axis in $\mathbb R^3$.
Then 
$A_{1},\,A_{2},\,A_{3}$ form a basis of $\mathfrak{so}(3)$ and we can define coordinates near our representative point by
$$(x,y,t_1,t_2,t_3,\psi)\longmapsto(z,\,w)=\left(e^{\frac{3y}{4}+3i\psi}e^{t_1A_1}e^{t_2A_2}e^{t_3A_3}\begin{pmatrix}\sinh\left(\frac{x}{2}-\frac{3y}{4}\right)\\ i\cosh
\left(\frac{x}{2}-\frac{3y}{4}\right)\\ 0\end{pmatrix},e^{\frac{y}{2}+2i\psi}\right).$$
Since $\zeta_j=\frac{z_j}{w}$ for $j=1,2,3,$ in terms of 
$\zeta=(\zeta_{1},\,\zeta_{2},\,\zeta_{3})$, this map becomes
$$(x,y,t_1,t_2,t_3,\psi)\longmapsto\zeta=e^{\frac{y}{4}+i\psi}e^{t_1A_1}e^{t_2A_2}e^{t_3A_3}\begin{pmatrix}\sinh\left(\frac{x}{2}-\frac{3y}{4}\right)\\ i\cosh\left(\frac{x}{2}-\frac{3y}{4}\right)\\ 0\end{pmatrix}.$$
Computing the real Jacobian of this six-variable map at
$(t_1,t_2,t_3,\psi)=(0,0,0,0)$, and recalling the definition of
$V_{\Omega_0}$, we derive that
\begin{equation}\label{ivin2}
j(x,y)=32c_{K}e^y\left|\operatorname{det}_{\mathbb R}\left(D\zeta(x,y,0,0,0,0)\right)\right|=
2c_{K}e^{\frac{5y}{2}}\sinh\left(x-\frac{3y}{2}\right)
=c_{K}\left(e^{x+y}-e^{4y-x}\right)
\end{equation}
for some $c_{K}>0$. Observe that 
\begin{equation}\label{grass}
0<j(x,y)<c_{K}e^{x+y}\qquad\text{on $\mathcal{C}$}.
\end{equation}
This will be useful later.

Since everything is invariant under the action of $K$, the function $\Phi$ descends to a function on 
$\mathcal{C}$. In what follows, subscripts on $\Phi$ denote partial derivatives
in the orbit coordinates $(x,y)$. In particular, we write $\Phi_x:=\frac{\partial\Phi}{\partial x}$ for the partial derivative of $\Phi$
with respect to $x$, and $\operatorname{Hess}_{(x,y)}\Phi$ for the
matrix of its second partial derivatives in these coordinates.  

We next discuss some properties of $\Phi(x,\,y)$ which was defined in \eqref{defnn}.

\begin{claim}\label{phone}
$\Phi_{x}>0$ and $\operatorname{Hess}_{(x,\,y)}\Phi>0$. 
\end{claim}

\begin{proof}[Proof of Claim \ref{phone}]
Using the coordinates $(u,\,v)$ from \eqref{yoyo}, the defining
equation of $C_0$ takes the form
$$
uv+z_3^2+w^3=0.
$$
Since $v=e^{\frac{x}{2}}$ and $w=e^{\frac{y}{2}}$ at our orbital representative \eqref{song}, both are non-zero
and so, after choosing a branch of the logarithm, we can choose local
holomorphic coordinates $(\xi,\,\eta,\,z_{3})$ defined by
$$
\xi=\log v,\qquad \eta=\log w,\qquad z_3,
$$
in a neighbourhood thereof in which $u=-\frac{(z_3^2+w^3)}{v}\neq0$. A computation shows that
\begin{equation}\label{single}
|z|^2=\frac{1}{2}\left(|v|^2+\frac{|w^3+z_3^2|^2}{|v|^2}\right)+|z_3|^2.
\end{equation}
Recall that $y=\log|w|^2=\eta+\bar{\eta}$. On the slice $z_3=0$ near
our representative, we have $|v|^2>e^{\frac{3y}{2}}$. Comparing
\eqref{single} with $|z|^2=e^{\frac{3y}{2}}\cosh s$, where
$s=x-\frac{3y}{2}>0$, we therefore obtain
$x=\log|v|^2=\xi+\bar{\xi}$ on this slice. Differentiating \eqref{single} and then setting $z_3=0$, we find that
$(|z|^2)_{z_3}=0$ and $(|z|^2)_{z_3\bar{z}_3}=1$. Since $y$ is
independent of $z_3$, differentiating $|z|^2=e^{\frac{3y}{2}}\cosh s$
now gives
$$
x_{z_3}=0,\qquad
x_{z_3\bar{z}_3}=\frac{e^{-\frac{3y}{2}}}{\sinh s}.
$$
Moreover, $x_{z_3}$ vanishes identically along $z_3=0$, so
$x_{z_3\bar{\xi}}=x_{z_3\bar{\eta}}=0$ there as well. The chain rule
therefore gives
\begin{equation}\label{sexxy}
\left(\Phi_{\alpha\bar{\beta}}\right)
=
\begin{pmatrix}
\Phi_{xx} & \Phi_{xy} & 0\\
\Phi_{xy} & \Phi_{yy} & 0\\
0 & 0 & \frac{\Phi_x}{e^{\frac{3y}{2}}\sinh s}
\end{pmatrix}.
\end{equation}
Since $i\partial\bar{\partial}\Phi=\omega_\varphi>0$, this matrix is
positive-definite. Its upper-left block is
$\operatorname{Hess}_{(x,y)}\Phi$, and $e^{\frac{3y}{2}}\sinh s>0$ because $s>0$ on $\mathcal{C}$.
It follows that
$$
\operatorname{Hess}_{(x,y)}\Phi>0
\qquad\text{and}\qquad
\Phi_x>0
$$
on $\mathcal{C}$, as claimed.
\end{proof}

From the strict convexity of $\Phi$, we now have coordinates on the principal orbit
space of $M$.
\begin{claim}\label{gradientimage}
Let $P=\left\{(p,q)\in\mathbb{R}^2:p>0,\ q>0,\ p+q>1\right\}.$
Then
$$
\nabla\Phi:\mathcal{C}\longrightarrow P,
\qquad
(x,\,y)\longmapsto(\Phi_x,\Phi_y),
$$
is a diffeomorphism.
\end{claim}

\begin{proof}[Proof of Claim \ref{gradientimage}]
By Claim \ref{phone}, we know that $\operatorname{Hess}_{(x,\,y)}\Phi>0$ on the
convex set $\mathcal{C}$, so that $\Phi$ is strictly convex. This means that 
$\nabla\Phi$ is a diffeomorphism 
onto its image, which we now identify.

We first show that $(\nabla\Phi)(\mathcal{C})\subseteq P$.
We already know from Claim \ref{phone} that $\Phi_x>0$ on $\mathcal{C}$. 
Fix $\mathbf r_0\in\mathcal{C}$ and write $(p,q)=\nabla\Phi(\mathbf r_0)$.
By convexity,
$$
\Phi(x,y)-px-qy\geq\Phi(\mathbf r_0)-(p,q)\cdot\mathbf r_0
\qquad\text{for all }(x,y)\in\mathcal{C}.
$$
Since $\pi$ is proper and $\Phi-\log N$ extends smoothly across $E$,
the function $\Phi-\log N$ is bounded on each sublevel set of $N$.
Now the rays $(0,-t)$ and $(-t,-t)$ lie in $\mathcal{C}$ for $t>0$,
and the formula \eqref{nevergiveup} for $N$ gives
$$
N(0,-t)\longrightarrow\frac{1}{2},\qquad
e^tN(-t,-t)\longrightarrow\frac{3}{2}
\qquad\text{as }t\to\infty.
$$
It follows that along these two rays, $\Phi(x,y)-px-qy$ is equal to
$qt+O(1)$ and $(p+q-1)t+O(1)$, respectively. Since this function is
bounded from below, we must have $q\geq0$ and $p+q\geq1$. These inequalities hold throughout $\nabla\Phi(\mathcal{C})$. Since
the Hessian of $\Phi$ is positive definite, $\nabla\Phi$ is a local
diffeomorphism and its image is open. Both inequalities are therefore
strict. Together with $p=\Phi_x(\mathbf r_0)>0$, this yields the
required inclusion.

We next prove surjectivity. We set this up as the existence of the minimum of a certain function.
Recall that $r$ denotes the radial coordinate of the fixed
cone $(C_0,\,g_0)$. We first claim that
\begin{equation}\label{gradientgrowth}
\Phi-\log N\geq c_\varphi N^{\frac{1}{3\lambda}}
-C_\varphi.
\end{equation}
By the proof of Proposition \ref{when-end},
$g_\varphi$ is uniformly equivalent to $g_0$ on
the end. Since $X=\nabla^{g_\varphi}f_\varphi$
and $X=r\partial_r$ there, we have
$$r\partial_r f_\varphi=g_\varphi(X,\,X)
\geq c_\varphi r^2.$$
Integrating from a fixed level set of $r$, we find that
$f_\varphi\geq c'_\varphi r^2-C_\varphi$.
Moreover, $JX\cdot\Phi=0$, and so
\begin{equation}\label{math}
d\left(f_\varphi-\frac{X}{2}\cdot\Phi\right)=0.
\end{equation}
A second integration then gives that
$\Phi\geq c''_\varphi r^2-C'_\varphi$ for all
sufficiently large $r$. Then since 
$$r\partial_r z_j=3\lambda z_j,
\qquad r\partial_r w=2\lambda w,$$
by definition of $X$, after integrating we obtain that
$$
N=|z|^2+|w|^2\leq C_\varphi r^{6\lambda}
\qquad\text{for $r\geq1$}.
$$
After choosing $c_\varphi$ sufficiently small, we arrive at
\eqref{gradientgrowth} for $r$ sufficiently large. Since $\Phi-\log N$
extends smoothly across $E$, we may increase $C_\varphi$ so that
\eqref{gradientgrowth} holds everywhere on $M$.

Next, fix $(p,\,q)\in P$ and set
$$
F_{p,\,q}(x,y)=\Phi(x,y)-px-qy.
$$
Write
$$
m=\max(x,y),\qquad d=|x-y|.
$$
Using the lower bound on $N$ from \eqref{funt}, we have from \eqref{gradientgrowth} the lower bound
$$\Phi\geq m+c'_\varphi e^{\frac{m}{3\lambda}}-C'_\varphi$$
on $\Phi$ for new positive constants $c'_{\varphi},\,C'_{\varphi}>0$.
Since $m-x,m-y\geq0$ and $(m-x)+(m-y)=d$, this results in the following lower bound on $F_{p,\,q}$:
\begin{equation}\label{bollooox}
\begin{split}
F_{p,\,q}(x,y)
&\geq c'_\varphi e^{\frac{m}{3\lambda}}-(p+q-1)m+p(m-x)+q(m-y)-C'_\varphi\\
&\geq c'_\varphi e^{\frac{m}{3\lambda}}-(p+q-1)m+\min(p,q)d-C'_\varphi.
\end{split}
\end{equation}
Since $p>0$, $q>0$, and $p+q-1>0$, the right-hand side
of \eqref{bollooox} tends to infinity as $|(x,y)|\to\infty$
in $\overline{\mathcal C}$. Moreover, smoothness of $\Phi$
along our representatives implies that $F_{p,\,q}$ extends
continuously to $\overline{\mathcal C}$. Thus, $F_{p,\,q}$ is
coercive on $\overline{\mathcal C}$ and so attains a global minimum there.

We claim that a global minimum cannot lie on $\partial\mathcal{C}$, defined by $x=\frac{3y}{2}$.
Indeed, replacing $s$ by $-s$ in our representative \eqref{crap} corresponds to
applying the rotation
$\operatorname{diag}(-1,1,-1)\in SO(3,\,\mathbb{R})$ to $z$. Smoothness and
$K$-invariance therefore imply that
$$
s\longmapsto\Phi\left(s+\frac{3y}{2},y\right)
$$
is smooth and even. Differentiating at $s=0$ with $y$ fixed gives
$\Phi_x\left(\frac{3y}{2},y\right)=0$. This implies that 
the inward $x$-derivative of $F_{p,\,q}$ along $\partial\mathcal{C}$ is
$$
\partial_xF_{p,\,q}=-p<0.
$$
Thus, a global minimum lies in $\mathcal{C}$. Being convex because $\Phi$ is, the global minimum of $F_{p,\,q}$
is unique and we have that
$$
\nabla\Phi(x,y)=(p,q),
$$
i.e.,  $\nabla\Phi$ is surjective onto $P$, as required.
\end{proof}

Now that we have a diffeomorphism
$$
\nabla\Phi:\mathcal{C}\longrightarrow P,
\qquad
(x,\,y)\longmapsto(\Phi_x,\Phi_y)=(p,\,q),
$$
from Claim \ref{gradientimage}, write $\mathbf{p}=(p,q)\in P$ and $\mathbf{r}=(x,y)\in\mathcal{C}$.
We next look at the image of the various measures under this map. 

\begin{claim}\label{nonsensee}
Let $(p,\,q)=\nabla\Phi(x,y)$. Then 
$
f_\varphi=\lambda(3p+2q-5)
$
and 
$$
\int_{M}e^{-f_\varphi}\omega_\varphi^3=\int_M e^{-f}\omega^3.
$$
Moreover, if $d\sigma_\varphi$ denotes the probability measure on
$\mathcal{C}$ induced by
$
e^{-f_\varphi}\omega_\varphi^3,
$
then
$$
d\beta:=(\nabla\Phi)_*d\sigma_\varphi=cp\,e^{-\lambda(3p+2q)}\,dp\,dq
$$
for some constant $c>0$.
\end{claim}

\begin{proof}[Proof of Claim \ref{nonsensee}]
The definitions of $f_\varphi$ and $\Phi$ lead us to
$$
f_\varphi-\frac{X}{2}\cdot\Phi=
f-\frac{X}{2}\cdot\Phi_0,
$$
where the right-hand side is constant by \eqref{math}. To determine this constant, we
use the fact that outside a compact set of $M$,
$$
f=\frac{r^2}{2}-3,
\qquad
\Phi_0
=
f-F-\log\left(\frac{\omega^3}{V_{\Omega_0}}\right)
+\text{const.}
$$
Also recall that $X\cdot F=o(1)$ by Proposition \ref{mainprop}.
It is clear that $\mathcal{L}_{X}\omega_{0}^{3}=6\,\omega_{0}^{3}$
and since $\Omega_0=w\,d\zeta_1\wedge d\zeta_2\wedge d\zeta_3$ with
the $X$-weights of $w$ and $\zeta_j$ being $2\lambda$
and $\lambda$, respectively, it is also clear that 
$\mathcal{L}_{X}V_{\Omega_0}=10\lambda V_{\Omega_0}$.
Consequently, from the asymptotics of $\omega$, we find that
$$X\cdot\log\left(\frac{\omega^3}{V_{\Omega_0}}\right)
=X\cdot\log\left(\frac{\omega^3}{\omega_0^3}\right)
+X\cdot\log\left(\frac{\omega_0^3}{V_{\Omega_0}}\right)
=6-10\lambda+o(1)$$
so that
$$
X\cdot\Phi_0=r^2-6+10\lambda+o(1).
$$
Thus, we arrive at
$$
f-\frac{X}{2}\cdot\Phi_0=-5\lambda+o(1).
$$
Since this is constant, it must be identically equal to
$-5\lambda$. Using that $X=2\lambda(3\partial_x+2\partial_y)$, we therefore arrive at
the fact that
$$
f_\varphi
=
\frac{X}{2}\cdot\Phi-5\lambda
=
\lambda(3p+2q-5)
$$
in the $(p,\,q)$-coordinates. 
The invariance of the integral is immediate from Lemma \ref{samebaby}.

In the coordinates $(\xi,\eta,z_3)$, the density of $\omega_\varphi^3$
with respect to Euclidean measure is a fixed positive multiple of
$\det(\Phi_{\alpha\bar{\beta}})$. At the representative \eqref{song}, write $s=x-\frac{3y}{2}$.
Since the Euclidean volume elements in the $(\xi,\eta,z_3)$-
and $\zeta$-coordinates differ by a constant factor,
\eqref{ivin2} and \eqref{sexxy} show that the density in orbit
coordinates is a fixed positive multiple of
\[
\begin{aligned}
\left|\det_{\mathbb R}D\zeta(x,y,0,0,0,0)\right|
\det(\Phi_{\alpha\bar\beta})
&=\frac{e^{\frac{3y}{2}}\sinh s}{16}\cdot
  \frac{\Phi_x\det(\operatorname{Hess}_{(x,y)}\Phi)}
       {e^{\frac{3y}{2}}\sinh s}\\
&=\frac{1}{16}\Phi_x\det(\operatorname{Hess}_{(x,y)}\Phi).
\end{aligned}
\]

Since
$(p,q)=\nabla\Phi$, we have $p=\Phi_x$ and
$dp\,dq=\det(\operatorname{Hess}_{(x,y)}\Phi)\,dx\,dy$. Hence
$$
\omega_\varphi^3=Cp\,dp\,dq\,d\mu_K
$$
for some fixed $C>0$. Using $f_\varphi=\lambda(3p+2q-5)$ and
integrating $V^{-1}e^{-f_\varphi}\omega_\varphi^3$ over $K$, where $V:=\int_Md\sigma_{\varphi}=\int_Md\sigma$, we obtain
the asserted probability density
$$
c\,p\,e^{-\lambda(3p+2q)}\,dp\,dq,
$$
where the factor $e^{5\lambda}$ is absorbed into the normalising
constant $c$.
\end{proof}

Let
$$
u(\mathbf{p})
:=L(\Phi)(\mathbf{p})=\sup_{\mathbf{r}\,\in\,\mathcal{C}}
\left\{\mathbf{p}\cdot\mathbf{r}-\Phi(\mathbf{r})\right\},
\qquad
u_0:=L(\Phi_{0}),
$$
be the Legendre transforms of $\Phi$ and $\Phi_{0}$, respectively. By properties of the Legendre transform,
the supremum defining $u$ is attained at $\mathbf{r}=(\nabla\Phi)^{-1}(\mathbf{p})$, and $
\nabla u=(\nabla\Phi)^{-1}.$ We have the following growth rate on $u$ which guarantees its integrability over $P$ with respect to $d\beta$.

\begin{claim}\label{legendregrowth}
There is a constant $C_\varphi>0$ such that for all $(p,q)\in P$,
$$p-\Phi(1,0)\leq u(p,q)
\leq C_\varphi\left(1+(p+q)^2\right).$$
The same estimate also holds for $u_{0}$.
\end{claim}

\begin{proof}[Proof of Claim \ref{legendregrowth}]
Evaluating the supremum defining $u$ at $(1,0)\in\mathcal{C}$ gives
$u(p,q)\geq p-\Phi(1,0)$. As for the upper bound, set $S:=p+q>1$,
$m:=\max\{x,y\}$ and $m_+:=\max\{m,0\}$. By \eqref{bollooox} and
the inequality $e^{\frac{m}{3\lambda}}\geq c_\lambda m_+^2$, we have
$$
px+qy-\Phi(x,y)
\leq (S-1)m_+-c_\varphi m_+^2+C_\varphi
\leq \frac{(S-1)^2}{4c_\varphi}+C_\varphi,
$$
where the last inequality follows by completing the square in $m_+$.
Taking the supremum over $(x,y)\in\mathcal{C}$ now gives
$u(p,q)\leq C'_\varphi(1+S^2)$. The same argument also applies to $u_0$.
\end{proof}

We also need the following preliminary claim, the results of which will be used later. 
\begin{claim}\label{betamoments}
Recall that $d\beta:=(\nabla\Phi)_*d\sigma_\varphi$. Then 
$$
\int_P(3p+2q-5)\,d\beta=0
$$
and
$$
c:=\int_P(p-1)\,d\beta>0.
$$
\end{claim}

\begin{proof}[Proof of Claim \ref{betamoments}]
Since $JX$ minimises the weighted volume functional, we know that $t=1$ is a global minimum of the function
$$h(t):=\int_M e^{-tf_\varphi}\omega_\varphi^3\qquad t>0.$$
Differentiating, we obtain
$$0=h'(1)=-\int_M f_\varphi e^{-f_\varphi}\omega_\varphi^3.$$
Writing everything in the orbit coordinates $(p,\,q)$ using Claim \ref{nonsensee} leads to
$$\lambda\int_P(3p+2q-5)\,d\beta
=
\frac1V\int_M f_\varphi e^{-f_\varphi}\omega_\varphi^3
=0.$$
Since \(\lambda>0\), we arrive at the first integral.

For the second assertion, write $d\beta=b\,dp\,dq$, where
$b(p,q):=C_\lambda p e^{-\lambda(3p+2q)}$, and set $W:=(p,-q)$.
A direct computation gives
$$
\operatorname{div}(bW)=\bigl(1-\lambda(3p-2q)\bigr)b.
$$
We apply the divergence theorem on $P\cap\{p+q<R\}$ and let
$R\to\infty$. Since $W$ is tangent to the coordinate axes and $b$
decays exponentially, only the segment $p+q=1$ contributes in the
limit. Parametrising this segment by $(p,1-p)$ for $0\leq p\leq1$,
the outward unit normal times arclength is $(-1,-1)\,dp$. Hence
$$
\int_P\bigl(1-\lambda(3p-2q)\bigr)\,d\beta
=C_\lambda e^{-2\lambda}\int_0^1(1-2p)p e^{-\lambda p}\,dp<0.
$$
Indeed, since $\lambda<1$, the function $p\mapsto p e^{-\lambda p}$
is strictly increasing on $[0,1]$. Thus, for $0<p<\frac{1}{2}$,
the values of the integrand at $p$ and $1-p$ have negative sum.

As $\beta$ is a probability measure, it follows that
$\int_P(3p-2q)\,d\beta>\frac{1}{\lambda}$. Adding this inequality
to the identity $\int_P(3p+2q)\,d\beta=5$, we obtain
$6\int_P p\,d\beta>5+\frac{1}{\lambda}$. Consequently,
$$
c=\int_P p\,d\beta-1
>\frac{1}{6}\left(\frac{1}{\lambda}-1\right)>0.
$$
\end{proof}

We next have the following expressions for the various functionals involved in the $(p,\,q)$-coordinates.

\begin{claim}\label{legendrefunctionals}
Let
$$
\mathcal{I}(\Phi)
:=
\int_{\mathcal{C}}e^{-\Phi}j(x,y)\,dx\,dy.
$$
Then
$$
\mathcal{D}_{\omega,\,X}(\varphi)
=
\int_P(u-u_0)\,d\beta
-
\log\left(\frac{\mathcal{I}(\Phi)}{\mathcal{I}(\Phi_0)}\right)
$$
and
$$
\infty>(I_{\omega,\,X}-J_{\omega,\,X})(\varphi)
=
\int_P
\left[
u_0(\mathbf{p})
+\Phi_0(\nabla u(\mathbf{p}))
-\mathbf{p}\cdot\nabla u(\mathbf{p})
\right]d\beta(\mathbf{p})
\geq0.
$$
\end{claim}

Note that Claim \ref{legendregrowth} and the exponential decay of $d\beta$ imply that
$$\int_P|u-u_0|\,d\beta<\infty.$$

\begin{proof}[Proof of Claim \ref{legendrefunctionals}]
Consider the affine path
$$
\Phi_t=\Phi_0+t\varphi,
\qquad
u_t=L(\Phi_t),
\qquad
0\leq t\leq1.
$$
Fix $\mathbf p=(p,q)\in P$. By the proof of Claim \ref{gradientimage},
both $\Phi_0(\mathbf r)-\mathbf p\cdot\mathbf r$ and
$\Phi(\mathbf r)-\mathbf p\cdot\mathbf r$ are coercive on
$\overline{\mathcal{C}}$. Their convex combination
$\Phi_t(\mathbf r)-\mathbf p\cdot\mathbf r$ is therefore coercive
and attains its minimum there. Since $\partial_x\Phi_t=0$ on the
wall $x=\frac{3y}{2}$, the inward $x$-derivative of this function
is $-p<0$, hence the minimum is attained in $\mathcal{C}$ and is
unique by strict convexity. Write $\mathbf r_t$ for the minimiser. Then
$\nabla\Phi_t(\mathbf r_t)=\mathbf p$ and by the properties of the Legendre transform,
$\mathbf r_t=\nabla u_t(\mathbf p)$. Since the Hessian of $\Phi_t$
at $\mathbf r_t$ is positive definite, the implicit function theorem
applied to the first identity shows that $\mathbf r_t$ depends
smoothly on $t$.

Differentiating the identity
$$
u_t(\mathbf{p})
=
\mathbf{p}\cdot\mathbf{r}_t-\Phi_t(\mathbf{r}_t)
$$
and using that $\nabla\Phi_t(\mathbf{r}_t)=\mathbf{p}$, we find that
\begin{equation}\label{jimmy}
\dot u_t(\mathbf{p})=
\mathbf{p}\cdot\dot{\mathbf{r}}_t
-\nabla\Phi_t(\mathbf{r}_t)\cdot\dot{\mathbf{r}}_t
-\varphi(\mathbf{r}_t)\\
=-\varphi(\nabla u_t(\mathbf{p})).
\end{equation}
Fix $\mathbf p=(p,q)\in P$. Since $u_t(\mathbf p)$ is the supremum
of affine functions of $t$, it is convex in $t$. Evaluating the
defining supremum at $(1,0)\in\mathcal{C}$ gives the lower bound
below, while convexity gives the upper bound:
$$
p-\max\{\Phi_0(1,0),\Phi(1,0)\}
\leq u_t(\mathbf p)
\leq \max\{u_0(\mathbf p),u(\mathbf p)\}.
$$
Let $t_*\in[0,1]$ be a point at which $u_t(\mathbf p)$ attains its
minimum. By convexity, $u_t(\mathbf p)$ is non-increasing on
$[0,t_*]$ and non-decreasing on $[t_*,1]$. Thus the preceding bounds
and Claim \ref{legendregrowth} give
$$
\int_0^1|\dot u_t(\mathbf p)|\,dt
=u_0(\mathbf p)+u(\mathbf p)-2u_{t_*}(\mathbf p)
\leq C_\varphi\bigl(1+(p+q)^2\bigr).
$$
Since $d\beta$ has exponential decay, it follows that
\begin{equation}\label{salt}
\int_P\int_0^1|\dot u_t(\mathbf p)|\,dt\,d\beta(\mathbf p)<\infty.
\end{equation}

Next, recall from Definition \ref{redbull} that the energy is defined by
$$
\mathcal{E}_{\omega,\,X}(\varphi)
=
\int_0^1\int_{\mathcal{C}}
\varphi\,d\sigma_{t\varphi}\,dt.
$$
By Claim \ref{nonsensee}, we can write
$$\mathcal{E}_{\omega,\,X}(\varphi)
=
\int_0^1\int_P
\varphi(\nabla u_t(\mathbf{p}))\,d\beta(\mathbf{p})\,dt=-\int_P\int_0^1\dot u_t\,dt\,d\beta=-\int_P(u-u_0)\,d\beta,
$$
where we have used \eqref{jimmy} and Fubini's theorem, justified by \eqref{salt}, in the second equality.
Since
$$
\mathcal{D}_{\omega,\,X}(\varphi)
=
-\mathcal{E}_{\omega,\,X}(\varphi)
-\log\left(\frac{\mathcal{I}(\Phi)}{\mathcal{I}(\Phi_0)}\right),
$$
the formula for $\mathcal{D}_{\omega,\,X}$ follows.

Finally, from the definitions of $I_{\omega,\,X}$ and $J_{\omega,\,X}$ given in Definition \ref{dingwing}, we know that
\begin{equation*}
I_{\omega,\,X}(\varphi)
=
\int_{\mathcal{C}}\varphi\,d\sigma_0
-
\int_{\mathcal{C}}\varphi\,d\sigma_\varphi,\qquad J_{\omega,\,X}(\varphi)=
\int_{\mathcal{C}}\varphi\,d\sigma_0-\mathcal{E}_{\omega,\,X}(\varphi).
\end{equation*}
Subtracting these identities and changing variables, we see that
\begin{equation*}
\begin{split}
(I_{\omega,\,X}-J_{\omega,\,X})(\varphi)&=\mathcal E_{\omega,\,X}(\varphi)
-\int_{\mathcal C}\varphi\,d\sigma_\varphi\\
&=\int_P\left[
u_0(\mathbf p)-u(\mathbf p)
-\varphi(\nabla u(\mathbf p))
\right]\,d\beta(\mathbf p)\\
&=\int_P\left[
u_0(\mathbf p)-u(\mathbf p)
-\Phi(\nabla u(\mathbf p))
+\Phi_0(\nabla u(\mathbf p))
\right]\,d\beta(\mathbf p)\\
&=\int_P\left[
u_0(\mathbf p)+\Phi_0(\nabla u(\mathbf p))
-\mathbf p\cdot\nabla u(\mathbf p)
\right]\,d\beta(\mathbf p)\\
&\geq 0.
\end{split}
\end{equation*}
The last inequality follows from the fact that
$u_0(\mathbf p)+\Phi_0(\mathbf r)\geq\mathbf p\cdot\mathbf r$
at $\mathbf r=\nabla u(\mathbf p)$. 
By the proof of Proposition \ref{when-end}, we know that
$\int_M|\varphi|\,d\mu_\varphi<\infty$. Since $\varphi$ is
$K$-invariant, passing to orbit coordinates yields the bound
$\int_{\mathcal{C}}|\varphi|\,d\sigma_\varphi<\infty$.
\end{proof}

We now complete the properness argument. To this end, fix $\kappa>0$
and assume that
$$
\operatorname{Ric}(g_\varphi)
+\nabla^{g_\varphi,\,2}f_\varphi
\geq\kappa g_\varphi.
$$

We denote by $d\sigma_\varphi$ the probability measure
$e^{-f_\varphi}\omega_\varphi^3$ on $M$ and its pushforward to $\mathcal{C}$.
Let $\Gamma$ denote the central $\mathbb{C}^*$-subgroup of $G$, set
$\mathbf{p}_*=(1,1)$, and define
$$
\mathcal{L}(u)=\int_Pu\,d\beta-u(\mathbf{p}_*).
$$
Any choice of $\mathbf p_*$ on the line $3p+2q=5$ in $P$ 
would do here as it leaves $\mathcal{L}(u)$ unchanged under the action of dilations in $\Gamma$.
We take $\mathbf p_*=(1,1)$ 
because we have the extra property $\int_P(p-1)\,d\beta>0$
by Claim \ref{betamoments} which is needed in what follows.

\begin{claim}\label{centralnormalization}
The functional $\mathcal{L}$ and the Ding functional $\mathcal{D}_{\omega,\,X}$ are
invariant under the action of $\Gamma$ and the addition of constants.
Moreover, after acting by $\Gamma$ and adding a constant,
we may arrange that
$$
u(\mathbf{p}_*)=0,
\qquad
\nabla u(\mathbf{p}_*)=(d,0),
\qquad d\geq0.
$$
For this choice of representative, it holds that $u\geq-d$ on $P$ and
$d\leq\frac{\mathcal{L}(u)}{c}$, where $c:=\int_P(p-1)\,d\beta>0$. Moreover,
given any compact set $K'\Subset P$, it holds that $\sup_{K'}u\leq C_{K'}\mathcal{L}(u)$
for some constant $C_{K'}$ depending only on $K'$.
\end{claim}

\begin{proof}[Proof of Claim \ref{centralnormalization}]
For $\ell\in\mathbb{R}$, consider the central dilation
$$\gamma_\ell(z,w)=\bigl(e^{\frac{3\ell}{2}}z,e^\ell w\bigr).$$
Recall from \eqref{crap}  our orbit representatives.
The dilation $\gamma_\ell$ therefore sends $y$ to $y+2\ell$
and preserves $s$, hence sends $x=s+\frac{3y}{2}$ to $x+3\ell$.
Thus, in the coordinates $\mathbf r=(x,y)$, it acts by
$$T_\ell(\mathbf r):=\mathbf r+\ell(3,2).$$
Set $\Phi_\ell:=\Phi\circ T_\ell-5\ell$ and write $u_\ell:=L(\Phi_\ell)$.
Since $T_\ell$ preserves $\mathcal{C}$ and $j\circ T_\ell=e^{5\ell}j$,
changing variables in the definitions of $\mathcal{I}$ and $u_\ell$ gives
$$
\mathcal{I}(\Phi_\ell)=\mathcal{I}(\Phi),\qquad
u_\ell(p,q)=u(p,q)-\ell(3p+2q-5).
$$
The affine term vanishes at $\mathbf p_*$ and has zero integral with
respect to $d\beta$ by Claim \ref{betamoments}. Thus $\mathcal{L}(u)$ is unchanged,
and the formula in Claim \ref{legendrefunctionals} gives the same
conclusion for $\mathcal{D}_{\omega,\,X}$. The circle $S^1$ acts trivially since the
potentials are $K$-invariant. Moreover, adding a constant $b$ to $\Phi$
replaces $u$ by $u-b$ and $\mathcal{I}(\Phi)$ by
$e^{-b}\mathcal{I}(\Phi)$. Since $\beta(P)=1$, this also leaves both
functionals unchanged.

Now write $\nabla u(\mathbf p_*)=(x_*,y_*)\in\mathcal{C}$. Taking
$\ell=\frac{y_*}{2}$, we obtain
$$
\nabla u_\ell(\mathbf p_*)=(x_*,y_*)-\ell(3,2)=(d,0),
\qquad d:=x_*-\frac{3y_*}{2}>0.
$$
Subtracting $u_\ell(\mathbf p_*)$ from $u_\ell$ and denoting the
result again by $u$, we have $u(\mathbf p_*)=0$. The supporting
plane at $\mathbf p_*=(1,1)$ therefore gives
$u(p,q)\geq d(p-1)\geq-d$ on $P$. Integrating, we find that
$$
\mathcal{L}(u)=\int_Pu\,d\beta\geq d\int_P(p-1)\,d\beta=cd,\qquad
\int_P(u+d)\,d\beta=\mathcal{L}(u)+d\leq\left(1+\frac{1}{c}\right)\mathcal{L}(u).
$$

Finally, fix a compact set $K'\Subset P$ and choose $\rho>0$ so that
the closed $\rho$-neighbourhood of $K'$ lies in $P$. According to Claim \ref{nonsensee}, the density of
$\beta$ is bounded below by a positive constant on this neighbourhood.
Since $u+d$ is nonnegative and convex, Jensen's inequality for Euclidean
measure on $B_\rho(\mathbf p)$ gives, for each $\mathbf p\in K'$,
$$
u(\mathbf p)+d
\leq \frac{1}{|B_\rho|}\int_{B_\rho(\mathbf p)}
          \bigl(u(\mathbf p')+d\bigr)\,d\mathbf p'
\leq C_{K'}\int_P(u+d)\,d\beta.
$$
The preceding estimate now gives $\sup_{K'}u\leq C_{K'}\mathcal{L}(u)$, as required.
\end{proof}

Recall that $\gamma_\ell$ induces the translation
$T_\ell(x,y)=(x+3\ell,y+2\ell)$ on $\mathcal C$.
Since $\nu=e^{-\Phi_0}V_{\Omega_0}$ and
$j\circ T_\ell=e^{5\ell}j$, the definition of $T_\gamma$ from \eqref{translatorr} in orbit coordinates gives
$$T_{\gamma_\ell}\varphi
=\gamma_\ell^*\varphi-\log\left(\frac{\gamma_\ell^*\nu}{\nu}\right)
=(\varphi+\Phi_0)\circ T_\ell-\Phi_0-5\ell
=\Phi_\ell-\Phi_0
=\varphi_\ell.$$
Thus, $g_{\varphi_\ell}=\gamma_\ell^*g_\varphi$ and
$f_{\varphi_\ell}=\gamma_\ell^*f_\varphi$ so that $g_{\varphi_\ell}$ is complete and the curvature lower bound
is preserved with the same constant $\kappa$. Since $\gamma_\ell$ commutes with $K$ and both $\varphi$ and $\nu$
are $K$-invariant, \eqref{translatorr} asserts that
$k^*\varphi_\ell=\varphi_\ell$ for every $k\in K$. Together with the
preceding pullback identities, this shows that
$\varphi_\ell\in\mathcal{S}_\kappa$. Finally, adding a constant to $\varphi_\ell$ changes neither
$g_{\varphi_\ell}$ nor $f_{\varphi_\ell}$. We henceforth work with
this normalised representative.

\begin{claim}\label{convexpropernessestimates}
For the normalised representative of Claim \ref{centralnormalization}, we have
$$
\mathcal{D}_{\omega,\,X}(\varphi)\geq\frac{\mathcal{L}(u)}{2}-C,\qquad
\inf_{\gamma\in\Gamma}(I_{\omega,\,X}-J_{\omega,\,X})(\gamma\cdot\varphi)\leq C_\kappa ( \mathcal{L}(u)+1).
$$
\end{claim}

\begin{proof}
Let us first prove the desired lower bound on $\mathcal{D}_{\omega,\,X}(\varphi)$ in terms of $\mathcal L(u)$.

By Claim \ref{centralnormalization}, we have $u\leq C\mathcal{L}(u)$ on a fixed
ball $B_{r_0}(\mathbf p_*)\Subset P$ centred at $\mathbf p_*=(1,1)$,
where we may take $C\geq1$. Since $u$ is convex and $u(\mathbf p_*)=0$,
we have $u\leq\frac{\mathcal{L}(u)}{2}$ on $B_\eta(\mathbf p_*)$, where
$\eta:=\frac{r_0}{2C}$. Restricting the supremum defining $\Phi$ to
this smaller ball gives
$$
\Phi(\mathbf r)\geq
\sup_{\mathbf p\in B_\eta(\mathbf p_*)}
\left(\mathbf p\cdot\mathbf r-\frac{\mathcal{L}(u)}{2}\right)
=x+y+\eta|\mathbf r|-\frac{\mathcal{L}(u)}{2}.
$$
Since $j(x,y)\leq Ce^{x+y}$ by \eqref{grass}, it follows that
$$
\mathcal{I}(\Phi)\leq Ce^{\frac{\mathcal L(u)}{2}}
\int_{\mathbb{R}^2}e^{-\eta|\mathbf r|}\,d\mathbf r
\leq C'e^{\frac{\mathcal L (u)}{2}}.
$$
Using $\mathcal{L}(u)=\int_Pu\,d\beta$ in the formula for $\mathcal{D}_{\omega,\,X}$ in
Claim \ref{legendrefunctionals}, we obtain the first estimate.

For the second estimate, we will show that there exists $\ell\geq 0$ such that if $\widehat{\varphi}:=T_{\gamma_\ell}{\varphi}$,
we have
$$
\inf_{\gamma\in\Gamma}(I_{\omega,\,X}-J_{\omega,\,X})(\gamma\cdot\varphi)\leq (I_{\omega,\,X}-J_{\omega,\,X})(\widehat{\varphi})\leq C_\kappa ( \mathcal{L}(u)+1).
$$

Write $d\sigma_\varphi=e^{-W}\,dx\,dy$
on $\mathcal{C}$. We first show that $W-\kappa\Phi$ is convex.
To see this, set
$$
U:=f_\varphi-\log\left(\frac{\omega_\varphi^3}{V_{\Omega_0}}\right)
\qquad\text{on }M\setminus E.
$$
The curvature lower bound gives
$$
i\partial\bar{\partial}(U-\kappa\Phi)
=\rho_{\omega_\varphi}+i\partial\bar{\partial}f_\varphi
-\kappa\omega_\varphi\geq0.
$$
On the slice $z_3=0$ near each representative, we have
$x=\xi+\bar{\xi}$ and $y=\eta+\bar{\eta}$. Restricting the preceding
inequality to this slice gives
$\operatorname{Hess}_{(x,y)}(U-\kappa\Phi)\geq0$ on $\mathcal{C}$.
Now $W=U-\log j+\mathrm{const}$, and
$$
\log j=x+y+\log\left(1-e^{-2x+3y}\right)+\mathrm{const}
$$
is concave on $\mathcal{C}$, since $2x-3y>0$ there and
$s\mapsto\log(1-e^{-s})$ is concave for $s>0$. Thus $W-\kappa\Phi$
is convex. In particular, $W$ is convex as well.

Choose an exhaustion of $\mathcal{C}$ by bounded convex polygons
$D\Subset\mathcal{C}$. For each such $D$, write
$$
\langle h\rangle_D:=\frac{1}{\sigma_\varphi(D)}
\int_D h\,d\sigma_\varphi,\qquad
a_D:=\langle\nabla\Phi\rangle_D,\qquad
w_D:=\min_{\overline D}W.
$$
Fix $\mathbf z\in D$. Integration by parts gives
$$
\bigl\langle\nabla W(\mathbf r)\cdot(\mathbf z-\mathbf r)\bigr\rangle_D
=-2-\frac{1}{\sigma_\varphi(D)}
\int_{\partial D}e^{-W}(\mathbf z-\mathbf r)\cdot n\,dS
\geq-2,
$$
where $n$ is the outward unit normal and the last inequality follows
from the convexity of $D$. Averaging the supporting plane inequality
for $W-\kappa\Phi$ at $\mathbf r$, evaluated at $\mathbf z$, and using
$\mathbf r\cdot\nabla\Phi-\Phi=u(\nabla\Phi)\geq-d$, we obtain
\begin{equation}\label{bd-W-Phi}
\begin{split}
\kappa\bigl(\Phi(\mathbf z)-a_D\cdot\mathbf z\bigr)
&\leq W(\mathbf z)-\langle W\rangle_D+2
      -\kappa\langle u\circ\nabla\Phi\rangle_D\\
&\leq W(\mathbf z)-w_D+2+\kappa d.
\end{split}
\end{equation}

By definition, $d\beta=(\nabla\Phi)_*d\sigma_\varphi$.
From Claim \ref{nonsensee} we see that $\int_P(p+q)\,d\beta<\infty$, and so the dominated convergence theorem implies that
$$
a_D\longrightarrow\int_P\mathbf p\,d\beta
\qquad\text{as }D\uparrow\mathcal{C}.
$$
This limit lies in $P$, since each of $p$, $q$ and $p+q-1$ has
strictly positive $\beta$-mean. Translating the limit by
$\frac{2}{\kappa}e_1$, where $e_1=(1,0)$, also gives a point of $P$.
Thus there exist $\delta>0$ and a compact set $K'\Subset P$,
depending only on $P$, $\beta$ and $\kappa$, such that
$$
B_\delta(a_D)\cup B_\delta\left(a_D+\frac{2}{\kappa}e_1\right)
\subseteq K'
$$
for all sufficiently large $D$. By Claim \ref{centralnormalization},
$u\leq C_\kappa \mathcal L(u)$ on $K'$. Testing the Legendre supremum on each of
these two balls and taking the larger of the resulting lower bounds
gives, for $\mathbf z=(x,y)$ and $x_+:=\max\{x,0\}$,
\begin{equation*}
\Phi(\mathbf z)-a_D\cdot\mathbf z
\geq\delta|\mathbf z|+\frac{2}{\kappa}x_+-C_\kappa \mathcal L(u).
\end{equation*}
Combining this with the upper bound \eqref{bd-W-Phi} above and using $d\leq\frac{\mathcal L(u)}{c}$,
we deduce that
\begin{equation*}
2x_++\kappa\delta|\mathbf z|
\leq W(\mathbf z)-w_D+2+C_\kappa \mathcal L(u)
\qquad\text{on $D$}.
\end{equation*}

Choose $\mathbf z_0\in\overline D$ such that $W(\mathbf z_0)=w_D$.
By convexity,
$$
2W\left(\frac{\mathbf z+\mathbf z_0}{2}\right)
\leq W(\mathbf z)+w_D.
$$
The map $\mathbf z\mapsto\frac{\mathbf z+\mathbf z_0}{2}$ sends $D$
into itself and has Jacobian $\frac{1}{4}$. A change of variables
therefore gives
\begin{equation*}
\int_D e^{-\frac{W}{2}}\,d\mathbf z
\leq e^{\frac{w_D}{2}}\int_D
e^{-W((\mathbf z+\mathbf z_0)/2)}\,d\mathbf z
\leq4e^{\frac{w_D}{2}}\sigma_\varphi(D).
\end{equation*}
Exponentiating half the preceding bound for
$2x_++\kappa\delta|\mathbf z|$ and integrating against
$d\sigma_\varphi=e^{-W}\,d\mathbf z$, we now obtain
$$
\int_D\exp\left(x_++\frac{\kappa\delta}{2}|\mathbf z|\right)
\,d\sigma_\varphi
\leq e^{1+C_\kappa \mathcal L(u)-\frac{w_D}{2}}
\int_D e^{-\frac{W}{2}}\,d\mathbf z
\leq4e^{1+C_\kappa \mathcal L(u)}\sigma_\varphi(D).
$$
Letting $D$ exhaust $\mathcal{C}$ and using
$\sigma_\varphi(\mathcal{C})=1$, we conclude that
\begin{equation}\label{int-Q-final}
\int_{\mathcal{C}}
\exp\left(x_++\frac{\kappa\delta}{2}|\mathbf r|\right)
\,d\sigma_\varphi
\leq C_\kappa e^{C_\kappa \mathcal L(u)}.
\end{equation}

We are in a good position to bound $\Phi_0$ from above. We first note that
\begin{equation}\label{bd-Phi-0-above}
\Phi_0\leq C(1+N).
\end{equation}
 Indeed, $\Phi_0-\log N$ extends smoothly across
$E$, so $\Phi_0$ is bounded above on the compact part. On the conical
end, $\Phi_0=O(r^2)$, while the weights of the coordinates and the
positive minimum of $N$ on the unit link give
$N\geq c_0r^{4\lambda}$ for $r\geq1$. Since $4\lambda>2$, the
asserted bound follows. 

Set
$$
m:=\int_{\mathcal{C}}N\,d\sigma_{\varphi},
\qquad
\ell:=\frac{1}{2}\log(1+m).
$$
Since $N\leq 3e^{x_+}$, \eqref{int-Q-final} gives
$m\leq C_\kappa e^{C_\kappa \mathcal L(u)}$, and hence 
\begin{equation}\label{bd-ell}
\ell\leq C_\kappa(1+\mathcal L(u)).
\end{equation}
Applying Jensen's inequality to the probability measure $d\sigma_{\varphi}$
and using $x_+\geq0$, we also obtain from \eqref{int-Q-final} that
$$
\frac{\kappa\delta}{2}\int_{\mathcal{C}}|\mathbf{r}|\,d\sigma_{\varphi}
\leq \log\left(\int_{\mathcal{C}}
e^{x_++\frac{\kappa\delta}{2}|\mathbf{r}|}\,d\sigma_{\varphi}\right)
\leq \log C_\kappa+C_\kappa \mathcal L(u).
$$
In particular, 
\begin{equation}\label{moment-r}
\int_{\mathcal{C}}|\mathbf{r}|\,d\sigma_{\varphi}
\leq C_\kappa(1+\mathcal L(u)).
\end{equation}

Take $\widehat\varphi:=T_{\gamma_\ell}{\varphi}$. Write $\Phi_\ell$ for its
potential in orbit coordinates and $u_\ell$ for the Legendre transform
of $\Phi_\ell$. 
Recall that Claim \ref{legendrefunctionals}
gives
$$
(I_{\omega,\,X}-J_{\omega,\,X})(\widehat\varphi)
= \int_P (u_0-u_\ell)\,d\beta
+ \int_{\mathcal C}(\Phi_0-\Phi_\ell)\,d\sigma_{\widehat\varphi}.$$

By Claim \ref{centralnormalization},
$\Phi_\ell=\Phi\circ T_\ell-5\ell$, where
$T_\ell(x,y)=(x+3\ell,y+2\ell)$. Pulling back the weighted measure by
$\gamma_\ell$ gives $d\sigma_{\widehat\varphi}=(T_{-\ell})_*d\sigma_{\varphi}$
in these coordinates. Since $\ell\geq0$, we have
$$
N\circ T_{-\ell}
=e^{-3\ell}|z|^2+e^{-2\ell}|w|^2
\leq e^{-2\ell}N.
$$
Using the bound $\Phi_0\leq C(1+N)$ established just before in \eqref{bd-Phi-0-above}
 and the choice of $\ell$, we obtain

\begin{equation}\label{bd-int-phi-0}
\begin{split}
\int_{\mathcal{C}}\Phi_0\,d\sigma_{\widehat\varphi}
&=\int_{\mathcal{C}}\Phi_0\circ T_{-\ell}\,d\sigma_\varphi\\
&\leq C(1+e^{-2\ell}m)
=C\left(1+\frac{m}{1+m}\right)\leq 2C.
\end{split}
\end{equation}

Since $u(1,1)=0$, evaluating the Legendre supremum at $(1,1)$ gives
$\Phi(x,y)\geq x+y\geq-\sqrt{2}|\mathbf{r}|$. Together with the identity
$\Phi_\ell\circ T_{-\ell}=\Phi-5\ell$, the combination of \eqref{bd-int-phi-0}, \eqref{moment-r} and \eqref{bd-ell}
 gives
$$
\begin{aligned}
\int_{\mathcal{C}}(\Phi_0-\Phi_\ell)\,d\sigma_{\widehat\varphi}
&=\int_{\mathcal{C}}\Phi_0\,d\sigma_{\widehat\varphi}-\int_{\mathcal{C}}\Phi\,d\sigma_\varphi+5\ell\\
&\leq 2C+\sqrt{2}\int_{\mathcal{C}}|\mathbf{r}|\,d\sigma_\varphi+5\ell
\leq C_\kappa(1+\mathcal L(u)).
\end{aligned}
$$
By Claims \ref{betamoments} and \ref{centralnormalization},
$$
\int_Pu_\ell\,d\beta
=\int_Pu\,d\beta-\ell\int_P(3p+2q-5)\,d\beta
=\mathcal L(u).
$$
Thus $\int_P(u_0-u_\ell)\,d\beta=\int_Pu_0\,d\beta-\mathcal{L}(u)$ is bounded
above by the fixed number $\int_Pu_0\,d\beta$, since $\mathcal L(u)\geq0$.
Substituting these bounds into the formula of Claim \ref{legendrefunctionals},
we conclude that
$$
\inf_{\gamma\in\Gamma}(I_{\omega,\,X}-J_{\omega,\,X})(\gamma\cdot\varphi)\leq (I_{\omega,X}-J_{\omega,X})(\widehat\varphi)\leq C_\kappa(1+\mathcal L(u)).
$$
\end{proof}
Finally, the invariance in Claim \ref{centralnormalization} and the first
estimate in Claim \ref{convexpropernessestimates} give
$$
\mathcal{D}_{\omega,X}(\varphi)
=\mathcal{D}_{\omega,X}(\widehat\varphi)
\geq\frac{\mathcal L(u)}{2}-C.
$$
Since $\widehat\varphi$ differs by a constant from a $\Gamma$-translate
of $\varphi$, the two bounds in \eqref{utdallas} now hold for this
representative. This completes the proof.
\end{proof}

Each solution $\varphi_t$ on the Aubin path \eqref{ast-t} with $t_0\leq t<1$ lies in
$\mathcal S_\kappa$. By Claim \ref{centralnormalization},  $\mathcal D$ is invariant under $\Gamma$. Applying the
one-parameter subgroup argument in the proof of Lemma \ref{lemma-inf-sol-t}
to the real dilations in $\Gamma$, and recalling that its $S^{1}$-factor
fixes $\varphi_t$, we obtain
$$
(I_{\omega,\,X}-J_{\omega,\,X})(\varphi_t)=\inf_{\gamma\in\Gamma}(I_{\omega,\,X}-J_{\omega,\,X})(\gamma\cdot\varphi_t).
$$
Proposition \ref{yoyoma} and the uniform upper bound for
$\mathcal D_{\omega,\,X}(\varphi_t)$ therefore yield a uniform bound for
\linebreak$(I_{\omega,\,X}-J_{\omega,\,X})(\varphi_t)$. The continuation argument in the proof of
Theorem \ref{mainthm} now yields the desired shrinking soliton.

\section{Theorem \ref{mainthm3}: The underlying manifold of a 3D AC shrinking K\"ahler-Ricci soliton}\label{excellent}

Theorem \ref{mainthm3} is a consequence of the following proposition. 
\begin{prop}\label{classss}
Let $(M,g,X)$ be a complete shrinking gradient K\"ahler-Ricci soliton
of complex dimension three. If $\pi:M\to C_{0}$ is a resolution of a K\"ahler
cone $C_{0}$ with exceptional set $E$, then $M$ is biholomorphic to one of the following:
$$
\renewcommand{\arraystretch}{1.18}
\begin{array}{@{}l@{\qquad\qquad}l@{}}
\textnormal{Threefold} & \textnormal{Exceptional set }E\\[2pt]
\mathbb{C}^3 & \emptyset\\
\mathcal{O}_{\mathbb{P}^2}(-1)\to\mathbb{P}^{2}
  & \mathbb{P}^2\\
\mathcal{O}_{\mathbb{P}^2}(-2)\to\mathbb{P}^{2}
  & \mathbb{P}^2\\
\mathcal{O}_{\mathbb{P}^1\times\mathbb{P}^1}(-1,-1)\to\mathbb{P}^{1}\times\mathbb{P}^{1}
  & \mathbb{P}^1\times\mathbb{P}^1\\
\operatorname{Bl}_{\ell}\bigl(\operatorname{Bl}_0\mathbb{C}^3\bigr)
  & \mathbb{P}^2\cup_{\ell}\mathbb{F}_2\\
\operatorname{Bl}_0 V & Q_{\mathrm{sing}}
\end{array}
$$
Here, $\mathbb{F}_{2}$ is the second Hirzebruch surface,
$\ell$ is a line in the exceptional plane of
$\operatorname{Bl}_0\mathbb{C}^3$, and
$$
\begin{aligned}
V&=\{(z_1,z_2,z_3,w)\in\mathbb{C}^4:
           z_1^2+z_2^2+z_3^2+w^3=0\},\\
Q_{\mathrm{sing}}&=\{[z_1:z_2:z_3:w]\in\mathbb{P}^3:
           z_1^2+z_2^2+z_3^2=0\}.
\end{aligned}
$$
\end{prop}

\begin{proof}
Write $\pi\colon M\to C_0$ for the resolution and $o$ for the apex of
$C_0$. By \cite[Proposition 3.1 and Corollary C(c)]{conlon321}, $\pi$
is projective and $L:=-K_M$ is $\pi$-ample. The cone $C_0$ is normal
and affine by Theorem \ref{t:affine}, and $\pi:M\setminus E\to C_0\setminus\{o\}$ is a biholomorphism. 
By \cite[Lemma 2.15]{Conlon}, $M$ is $1$-convex. 
Since $\pi$ is a proper modification of the normal Stein space $C_0$, it is the Remmert reduction of $M$.
In particular, by the properties of the Remmert reduction, $\pi_*\mathcal{O}_M=\mathcal{O}_{C_0}$
and the fibres of $\pi$, including $E$, are connected.

We first explain how to identify $C_0$ once we know its completed
local ring at its apex $o$. Being a K\"ahler cone, $C_{0}$ admits a
$\mathbb{C}^*$-action with positive weights (cf.~Theorem \ref{t:affine}). Gurjar's theorem \cite{Gurjar} then tells us that
$\mathbb{C}[C_0]$ is determined as a $\mathbb{C}$-algebra by
$\widehat{\mathcal{O}}_{C_0,o}$, the completed local
ring at $o$, which determines $C_{0}$ as an affine variety.
If $o$ is smooth, then
$C_0$ is biholomorphic to $\mathbb{C}^3$ in which case we assume that 
$o$ is the origin.

If $\pi$ is a biholomorphism, then $o$ is smooth and both $M$ and $C_{0}$ are biholomorphic to $\mathbb{C}^{3}$.
In this case the exceptional set of the resolution is empty, so 
suppose henceforth that $\pi$ is not a biholomorphism and set
$E:=(\pi^{-1}(o))_{\mathrm{red}}$. This implies that $\dim E>0$.
Indeed, if $E$ were zero-dimensional, then being connected, it 
would comprise a single point. $\pi$ would then define a continuous proper bijection, hence a homeomorphism. The 
fact that $\pi_*\mathcal{O}_M=\mathcal{O}_{C_0}$
would then imply that $\pi$ is
a biholomorphism, contrary to our assumption.
If $E$ had a one-dimensional
component, then \cite[Proposition 4.1]{AW1} would assert that the
whole fibre is one-dimensional and that $o$ is smooth. The Jacobian
determinant of $\pi$ would then vanish along $E$ and nowhere else.
This is impossible because its vanishing locus, if non-empty, is a
divisor. As $E$ is connected, it follows that $E$ has pure dimension
two.

The possibilities for $(E,L|_E)$ are given in
\cite[Proposition 3.1(i)]{AW2}. The case when $E$ is biholomorphic to the first Hirzebruch surface $\mathbb{F}_1$ is excluded because the same proposition requires $\pi$ to map
a second divisor in $M$ down to a curve in $C_{0}$ which cannot happen because every fibre of $\pi$
over $C_0\setminus\{o\}$ comprises a single point. We consider each of the remaining cases in
turn.

\smallskip
\noindent\emph{A plane or a singular quadric.}
Since $E$ is a Cartier divisor in $M$, adjunction tells us that
$\mathcal{O}_E(E)=K_E\otimes L|_E$. Using that $K_{\mathbb{P}^2}=\mathcal{O}_{\mathbb{P}^2}(-3)$ and
$K_{Q_{\mathrm{sing}}}=\mathcal{O}_{Q_{\mathrm{sing}}}(-2)$,
we obtain the following table:
$$
\begin{array}{@{}l@{\qquad}l@{\qquad}l@{}}
E & L|_E & \mathcal{O}_E(E) \\ \hline
\mathbb{P}^2 & \mathcal{O}(2) & \mathcal{O}(-1)\\
\mathbb{P}^2 & \mathcal{O}(1) & \mathcal{O}(-2)\\
Q_{\mathrm{sing}} & \mathcal{O}_E(1) & \mathcal{O}_E(-1)
\end{array}
$$

To apply Mori's theorem \cite{MoriAnnals}, we compactify the resolution $\pi:M\to C_{0}$ at infinity 
as in \cite[Proposition 2.24]{cds} by a common divisor to obtain a birational morphism
$\overline{\pi}:\overline{M}\to\overline{C_0}$ between projective varieties $\overline{M}$ and $\overline{C_{0}}$, the compactifications of $M$ and $C_{0}$ respectively, 
that restricts to the original resolution $\pi:M\to C_{0}$ away from the compactifying divisor. By taking in addition a common resolution, 
we can assume that $\overline{M}$ and $\overline{C_{0}}\setminus\{o\}$ are smooth. $\overline{\pi}$ is then proper and
$-K_{\overline{M}}$ is $\overline{\pi}$-ample. 

In each of the three cases, $E$ has Picard number one. The curves contracted by $\overline{\pi}$ are precisely
those contained in $E$, so that $\overline{\pi}$ has relative Picard number
one. Since $-K_{\overline{M}}$ is positive on these curves,
$\overline{\pi}$ is the contraction of a $K_{\overline{M}}$-negative
extremal ray $R$ by \cite[Corollary (3.6)]{MoriAnnals}. In each row of the table, $\mathcal{O}_E(-E)$ is ample, and so the
effective divisor $E$ has negative intersection with $R$. It follows
from \cite[Corollary (3.4), part (3.4.1)]{MoriAnnals} that
$\overline{\pi}$ is the blow-up of $o$. Restricting to
$\pi:M\to C_{0}$ then gives that $M$ is biholomorphic to $\operatorname{Bl}_o C_0$.

If $E\simeq\mathbb{P}^2$ and $\mathcal{O}_E(E)=\mathcal{O}(-1)$,
then $o$ is smooth by \cite[Theorem (3.3), case (3.3.2)]{MoriAnnals}.
Thus, $C_0$ is $\mathbb{C}^3$ and $M$ is biholomorphic to the total
space of $\mathcal{O}_{\mathbb{P}^2}(-1)$.
If $E\simeq\mathbb{P}^2$ and $\mathcal{O}_E(E)=\mathcal{O}(-2)$,
then \cite[Corollary (3.4), part (3.4.3), case (3.3.5)]{MoriAnnals}
tells us that
$$
\widehat{\mathcal{O}}_{C_0,o}
\simeq\mathbb{C}[[z_1,z_2,z_3]]^{\{\pm1\}},
$$
where $-1$ acts by $z\mapsto-z$. Gurjar's theorem \cite{Gurjar} therefore identifies
$C_0$ with $\mathbb{C}^3/\{\pm1\}$. Blowing
up the apex results in the total space of $\mathcal{O}_{\mathbb{P}^2}(-2)$.

If $E=Q_{\mathrm{sing}}$, then \cite[Corollary (3.4),
part (3.4.3), case (3.3.4)]{MoriAnnals} gives
$$
\widehat{\mathcal{O}}_{C_0,o}
\simeq\mathbb{C}[[z_1,z_2,z_3,w]]/(z_1^2+z_2^2+z_3^2+w^3).
$$
This is the completed local ring of $V$ at the origin. Since the
defining polynomial of $V$ is homogeneous of degree six for the
weights $(3,3,3,2)$, Gurjar's theorem identifies $C_{0}$ with $V$
and correspondingly $M=\operatorname{Bl}_0 V$ with exceptional divisor
$Q_{\mathrm{sing}}$.

\smallskip
\noindent\emph{A smooth quadric.}
In this case $E$ is biholomorphic to $\mathbb{P}^1\times\mathbb{P}^1$ and
$L|_E=\mathcal{O}(1,1)$. Adjunction therefore tells us that the normal bundle of $E$ in $M$ is
$N:=N_{E/M}=\mathcal{O}(-1,-1)$, and so Grauert's theorem \cite{Grau:62} allows us to identify a
neighbourhood of $E$ in $M$ with a neighbourhood of the zero section
in $N$.\footnote{The criterion in \cite[corollary to Satz 7,
p. 363]{Grau:62} asks that $H^1(E,B)=H^1(E,T_E\otimes B)=0$ for
$B=(N^*)^{\otimes j}$, $j\geq1$. Here $B=\mathcal{O}(j,j)$ and
$T_E=\mathcal{O}(2,0)\oplus\mathcal{O}(0,2)$, so both vanishings
follow from the K\"unneth formula.}

Under the Segre embedding of $E$ in $\mathbb P^3$, the bundle
$N=\mathcal O_E(-1,-1)$ is the tautological line bundle, hence its total
space is the ordinary blow-up of the vertex of the affine
cone over $E$. Blowing down $E$ in $M$ and
the zero section in $N$ to points, we obtain an 
induced isomorphism of germs. Gurjar's theorem \cite{Gurjar} then identifies
$C_0$ with the blowdown of the zero section of $N$.
Since Grauert's map and the induced isomorphism of germs
identify $\pi$ near $o$ with the ordinary blow-up of $o$, we conclude
that $M$ is biholomorphic to the total space of $N$.

\smallskip
\noindent\emph{A plane meeting a ruled surface.}
The final case to consider is $E=P\cup S$, where $P\simeq\mathbb{P}^2$ and
$S\simeq\mathbb{F}_2$. These two components meet transversely along a
curve $D$, which is a line in $P$ and the negative section of the
ruling of $S$. Write $f$ for a fibre of this ruling. By
\cite[Proposition 3.1(i)]{AW2}, $L|_P=\mathcal{O}_P(1)$ and
$L|_S=\mathcal{O}_S(D+3f)$. Since $K_S=\mathcal{O}_S(-2D-4f)$,
adjunction implies that
$$
N_{P/M}\simeq\mathcal{O}_P(-2),
\qquad
N_{S/M}\simeq\mathcal{O}_S(-D-f).
$$
In particular, $N_{S/M}|_f\simeq\mathcal{O}_{\mathbb{P}^1}(-1)$ for
each $f$. By the Fujiki-Nakano criterion
\cite[Section 2]{FujikiNakano}, we may contract the ruling to a
smooth curve $\ell$ in a smooth threefold $Y$. The resulting map
$h\colon M\to Y$ is the ordinary blow-up of $\ell$.

Set $P':=h(P)$. Since $h$ is a biholomorphism off $S$ and $P$ meets
each ruling fibre in a single point, $h|_P$ is injective. Along $D$,
the kernel of $dh$ is the tangent line to the ruling fibre which is
transverse to $P$. $h|_P$ is therefore a proper injective immersion and
so identifies $P$ with $P'$ and $D$ with $\ell$, respectively.
Restricting $K_M=h^*K_Y+S$ to $P$ and using the fact that $S|_P=D$, we derive that
$$
(h|_P)^*(K_Y|_{P'})
\simeq K_M|_P\otimes\mathcal{O}_P(-D)
\simeq\mathcal{O}_P(-2),
$$
as $K_M|_P\simeq\mathcal{O}_P(-1)$ and $D$ is a line in $P$.
Applying adjunction to $P'\simeq\mathbb{P}^2$ now gives
$$
N_{P'/Y}\simeq K_{P'}\otimes(K_Y|_{P'})^{-1}
\simeq\mathcal{O}_{P'}(-3)\otimes\mathcal{O}_{P'}(2)
\simeq\mathcal{O}_{P'}(-1).
$$
Since $P'\simeq\mathbb{P}^2$ and $N_{P'/Y}\simeq\mathcal{O}_{P'}(-1)$,
we may apply the Fujiki-Nakano criterion once again to blow down $P'$
to a smooth point of a threefold $Z$. The resulting map
$q\colon Y\to Z$ is the ordinary blow-up of $Z$ at this point.

The maps $q\circ h$ and $\pi$ both contract $E$ to a point and are
biholomorphisms away from $E$. Since both targets are normal, the
identity on $M$ induces a biholomorphism $Z\simeq C_0$ sending
$q(P')$ to $o$. As $q(P')$ is smooth, the germ $(C_0,o)$ is
isomorphic to $(\mathbb{C}^3,0)$. By Gurjar's theorem \cite{Gurjar},
we can therefore identify $C_0$ with $\mathbb{C}^3$. Under this identification, $q$ is the blow-up of
the origin and $h$ is the blow-up of the line $\ell=h(D)$ in the
exceptional plane of $q$, leading us to the desired conclusion that
$M\simeq\operatorname{Bl}_{\ell}
\left(\operatorname{Bl}_0\mathbb{C}^3\right)$.
\end{proof}

\bibliographystyle{amsalpha}

\bibliography{ref2}

\end{document}